\documentclass[11pt,a4paper]{article}
\usepackage[T1]{fontenc}
\usepackage{lmodern,amsmath,amssymb,amsthm,mathtools,microtype}
\usepackage[margin=24mm,headheight=15pt,headsep=16pt,footskip=26pt]{geometry}
\usepackage{needspace,enumitem,xcolor,fancyhdr,titlesec,booktabs}
\usepackage[numbers,sort&compress]{natbib}
\usepackage{url}
\definecolor{ink}{HTML}{17324C}
\definecolor{accent}{HTML}{00655F}
\usepackage[bookmarksnumbered=true,colorlinks=true,linkcolor=accent,urlcolor=accent,citecolor=accent,
 pdfauthor={Maxim Divilkovskiy, Alexander Gasnikov, Nazarii Tupitsa},pdftitle={Stepsize-Based Acceleration of Gradient Descent with Unknown Smoothness Constants}]{hyperref}
\usepackage{doi}
\titleformat{\section}{\large\bfseries\color{ink}}{\thesection}{.65em}{}
\titleformat{\subsection}{\normalsize\bfseries\color{ink}}{\thesubsection}{.65em}{}
\titleformat{\part}[block]{\Large\bfseries\color{ink}}{Part \thepart.}{.5em}{}
\titlespacing*{\part}{0pt}{13pt}{4pt}
\setlist[enumerate]{leftmargin=1.8em,topsep=4pt,itemsep=3pt,parsep=1pt}
\allowdisplaybreaks[2]
\newcommand{\Lip}{\operatorname{Lip}}
\newcommand{\E}{\mathbb E}
\newtheorem{theorem}{Theorem}
\newtheorem{lemma}{Lemma}
\newtheorem{proposition}{Proposition}
\newcommand{\R}{\mathbb R}
\newcommand{\norm}[1]{\lVert #1\rVert}
\newcommand{\ip}[2]{\langle #1,#2\rangle}
\newcommand{\steps}{\operatorname{Steps}}
\newcommand{\algword}[1]{\textbf{\color{accent}#1}}
\newcounter{algline}
\newcommand{\lineof}[2]{\par\noindent\stepcounter{algline}%
  \makebox[1.65em][r]{\scriptsize\color{ink}\arabic{algline}}\hspace{.85em}%
  \hspace*{#1em}#2\strut\par}
\newcommand{\nextlevel}{\algword{next level}}
\newcommand{\algstart}[1]{\setcounter{algline}{0}\par\noindent{\color{ink}\rule{\linewidth}{.55pt}}\par\nobreak
  \noindent\textbf{\color{ink}#1}\par\nobreak}
\newcommand{\algend}{\par\nobreak\noindent{\color{ink}\rule{\linewidth}{.35pt}}\par\smallskip}
\begin{document}
\thispagestyle{plain}
\setlength{\abovedisplayskip}{7pt plus 2pt minus 3pt}
\setlength{\belowdisplayskip}{7pt plus 2pt minus 3pt}
\setlength{\belowdisplayshortskip}{5pt plus 2pt minus 2pt}
\begin{center}
{\fontsize{15}{18}\selectfont\bfseries\color{ink}Stepsize-Based Acceleration of Gradient Descent\\[4pt]
with Unknown Smoothness Constants\par}
\vspace{9pt}
{\large Maxim Divilkovskiy\qquad Alexander Gasnikov\qquad Nazarii Tupitsa\par}
\vspace{4pt}{\small 30 December 2026\par}
\end{center}
\begin{abstract}
We study gradient descent with exact gradients for convex optimization
under different smoothness assumptions. Our stepsize rules require no
prior knowledge of the smoothness constants, the initial distance to a
minimizer or the iteration horizon.

One deterministic rule adapts to the smoothness order. At every
iteration $N$, it guarantees an objective gap of $O(N^{-1})$ for a
Lipschitz gradient, $O(N^{-4/3})$ for a Lipschitz Hessian and
$O(N^{-1.5})$ for a Lipschitz third derivative. Given the order,
a second rule improves the last two rates to $O(N^{-1.4461})$ and $O(N^{-1.6})$,
respectively. For a third derivative with known H\"older exponent
$\alpha\in(0,1)$, we obtain $O(N^{-2+2/(3+\alpha)})$, which gives $O(N^{-10/7})$ for $\alpha=1/2$.

For a Lipschitz third derivative, $1.6$ is the optimal exponent among
deterministic scalar stepsize rules with dimension-independent bounds
at every iterate. It drops to $1.5$ if the same rule must also
guarantee $O(N^{-1})$ for a Lipschitz gradient.

Two randomized rules adapt to all three Lipschitz classes. For a
Lipschitz gradient, Hessian or third derivative, the first gives
expected gaps of $O(N^{-1.3608})$, $O(N^{-1.509})$ and $O(N^{-1.643})$,
respectively, at the iterate with the smallest gradient norm. The
second gives $O(N^{-1.306})$, $O(N^{-1.369})$ and $O(N^{-1.5})$ in
expectation at the current iterate.
\end{abstract}

\section{Introduction}
For convex functions with Lipschitz gradients, a suitable constant
stepsize gives an objective gap of order $1/N$ after $N$ steps.
Nesterov's method~\citep{nesterov1983method} uses extrapolation to
reach $O(1/N^2)$. Long steps~\citep{grimmer2023long} and the Silver
schedule~\citep{altschuler2025silver} improve on $1/N$ by varying only
the stepsize. Recent schedules~\citep{grimmer2026randomization,li2026choice,liu2026near}
use known smoothness bounds. We study how much acceleration is possible
without these bounds. We use the observed gradients to set both the scale and the length of each sequence of steps.

\subsection{Setting and oracle model}\label{sec:setting}
For $d\ge1$, let $f:\R^d\to\R$ be convex and differentiable with minimizer
$x_*$. Set $f_*=f(x_*)$. We use Euclidean and induced operator norms.
Start at $x_0$ and set $R=\norm{x_0-x_*}$. At iteration $k\ge0$ the rule
chooses a stepsize $h>0$ from its inputs, the gradients through $x_k$
and any internal random draws. It takes the step
\begin{equation}\label{eq:gd}
 x_{k+1}=x_k-h\nabla f(x_k).
\end{equation}
We measure the gap $f(x_N)-f_*$ after $N$ steps in exact arithmetic.
We keep every step and query one gradient per iterate, at most $N+1$
in total. At a zero gradient we repeat the minimizer without further
queries. The rules in Table~\ref{tab:main} use no function values,
Hessian--vector products or trial points. They require no knowledge
of $R$, $N$ or the smoothness constants.

\medskip\noindent\textbf{Smoothness order and constants.}
The order $p$ specifies the smoothness assumption.
For $p=2$ the gradient is Lipschitz with constant $L$, so
$\norm{\nabla f(x)-\nabla f(y)}\le L\norm{x-y}$.
For $p=3$ we assume $f\in C^2$ and a Lipschitz Hessian with constant $M_3\ge0$,
\begin{equation}\label{eq:reg}
 \norm{\nabla^2 f(x)-\nabla^2 f(y)}\le M_3\norm{x-y}.
\end{equation}
For $3<p\le4$ we assume $f\in C^3$ and a H\"older continuous third
derivative with exponent $p-3$ and constant $M_p\ge0$,
\begin{equation}\label{eq:highreg}
 \norm{\nabla^3 f(x)-\nabla^3 f(y)}\le M_p\norm{x-y}^{p-3}.
\end{equation}
At $p=4$ the third derivative is Lipschitz. Each row of Table~\ref{tab:main}
uses its own assumption. Bounds hold globally unless we specify a ball about $x_*$.

\newpage
\subsection{Contributions}
Table~\ref{tab:main} has one column per rule.
With \emph{given order} the rule receives $p$. With \emph{unknown order}
one rule covers all three rows. Entries give the exponent in
the gap bound, so $1.5$ means $O(N^{-3/2})$.

The current iterate is $x_N$. The recommended point $\widehat x_N$ is the
first of $x_0,\ldots,x_N$ with the smallest gradient norm. For fixed
$f,x_0,N$, $\E$ denotes expectation over the algorithm's random choices.
We select the point in each run and then average its objective gap.

\begin{center}
\refstepcounter{table}\label{tab:main}
\small
\textbf{Table \thetable.} Objective gap exponents with unknown smoothness constants.\par\smallskip
\setlength{\tabcolsep}{3pt}
\renewcommand{\arraystretch}{1.12}
\begin{tabular}{@{}lcccc@{}}
\toprule
 & \multicolumn{2}{c}{Deterministic} & \multicolumn{2}{c}{Randomized}\\
\cmidrule(lr){2-3}\cmidrule(lr){4-5}
Order & \makebox[.155\linewidth]{Unknown} & \makebox[.155\linewidth]{Given}
      & \makebox[.155\linewidth]{Unknown} & \makebox[.155\linewidth]{Unknown}\\
Objective gap & $f(x_N)-f_*$ & $f(x_N)-f_*$ &
 $\E[f(\widehat x_N)-f_*]$ & $\E[f(x_N)-f_*]$\\
\midrule
Lipschitz gradient ($p=2$) & $1$ & --- & $1.3608$ & $1.306$\\
Lipschitz Hessian ($p=3$) & $1.3333$ & $1.4461$ & $1.509$ & $1.369$\\
Lipschitz third derivative ($p=4$) & $1.5$ & $1.6$ & $1.643$ & $1.5$\\
\midrule
Algorithm & \ref{alg:three} & \ref{alg:given} & \ref{alg:rec} & \ref{alg:last}\\
Theorem & \ref{th:three} & \ref{th:given} & \ref{th:rec} & \ref{th:last}\\
\bottomrule
\end{tabular}
\par\smallskip{\footnotesize The entries $1.3333$ and $1.4461$ are rounded down from $4/3$ and $20259/14009$, respectively.
The dash indicates that Algorithm~\ref{alg:given} is defined only for $p=3,4$.}
\end{center}

\noindent\textbf{Deterministic rates.}
Algorithm~\ref{alg:three} adapts the length and scale of a block of
steps using the gradients it observes. It guarantees $O(N^{-1})$
for a Lipschitz gradient, $O(N^{-4/3})$ for a Lipschitz Hessian
without a logarithmic factor (Section~\ref{sec:comparisons}) and
$O(N^{-3/2})$ for a Lipschitz third derivative. Given the order,
Algorithm~\ref{alg:given} uses recursive blocks to improve the last
two rates to $O(N^{-20259/14009})$ and $O(N^{-8/5})$.

\medskip\noindent\textbf{The cost of an unknown smoothness order.}
For a Lipschitz third derivative, both rates are sharp among
deterministic rules with dimension-independent bounds at every
iterate. The optimal rate is $O(N^{-8/5})$ given the order. Requiring
the same rule to guarantee $O(N^{-1})$ for a Lipschitz gradient
limits it to $O(N^{-3/2})$ even on quadratics (Proposition~\ref{th:trade}).

\medskip\noindent\textbf{H\"older continuous third derivatives.}
For $3<p\le4$, Algorithm~\ref{alg:adapt} uses the H\"older
exponent $p-3$ of the third derivative. Theorem~\ref{th:adapt} gives
\[
 f(x_N)-f_*+\min_{0\le k\le N}\norm{\nabla f(x_k)}
 =O\!\left(\frac{1}{N^{2-2/p}}\right).
\]
For a $1/2$-H\"older third derivative ($p=7/2$) both errors are
$O(N^{-10/7})$. At $p=4$, Algorithm~\ref{alg:given} improves the $O(N^{-3/2})$ bound to $O(N^{-8/5})$.

\medskip\noindent\textbf{Randomized rates.}
For a Lipschitz gradient, Theorem~\ref{th:rec} gives
$\E[f(\widehat x_N)-f_*]=O(N^{-1.3608})$.
In fact, the supremum of $N^{1.3608}(f(\widehat x_N)-f_*)$ over
$N\ge1$ has finite expectation. Theorem~\ref{th:last} gives
$\E[f(x_N)-f_*]=O(N^{-1.306})$ for each $N$ fixed before the run.

\newpage
\subsection{Motivation}\label{sec:motivation}
Stepsize-based acceleration preserves the sparsity of the gradient
in each update. For any $h>0$, step~\eqref{eq:gd} changes exactly the
coordinates where $\nabla f(x_k)$ is nonzero.
If each coordinate appears in only a few
terms of $f$, a sparse step can make the next gradient cheaper to compute.

\medskip\noindent\textbf{Average consensus.}
Let $x_{k,i}$ be the value at vertex $i$ after $k$ steps on a fixed
connected undirected graph with $d\ge2$ vertices and edge set $E$.
The goal is to bring all values to their initial mean
$\bar x=d^{-1}\sum_{i=1}^d x_{0,i}$. We minimize
\[
 f(x)=\frac12\sum_{\{i,j\}\in E}(x_i-x_j)^2,\qquad
 [\nabla f(x)]_i=\sum_{j:\{i,j\}\in E}(x_i-x_j).
\]
Each edge contributes $x_i-x_j$ at vertex $i$ and $x_j-x_i$ at vertex
$j$. These contributions sum to zero, so every step preserves the mean.
At a minimizer all values agree.

On a path of six vertices, one unit step gives
\[
 x_0=(0,1,2,2,2,2)\ \longrightarrow\ x_1=(1,1,1,2,2,2),
 \qquad \nabla f(x_1)=(0,0,-1,1,0,0).
\]
Only the values at vertices $3$ and $4$ change in the next gradient
step. To obtain $\nabla f(x_2)$ from $\nabla f(x_1)$, we recompute the
contributions of the three incident edges $\{2,3\}$, $\{3,4\}$ and
$\{4,5\}$. We can reuse all other contributions, even if we append
arbitrarily many vertices of value $2$.

Adding the momentum term $\tfrac12(x_1-x_0)$ to a second unit step
also changes the value at vertex $1$ from $1$ to $3/2$. A fourth
edge, $\{1,2\}$, now contributes to the gradient update even though
$\nabla f(x_1)$ vanishes at both endpoints.

We count only the work of updating the gradient explicitly. Stepsize
selection may require global information. Some coordinate methods
represent momentum implicitly~\citep{lee2013efficient}.

\subsection{Stepsize adaptation}\label{sec:stepsizes}
We call a sequence of consecutive gradient steps a \emph{block}.
In Section~\ref{sec:construct}, a polynomial determines the relative
stepsizes within a block. Our adaptive rules use the observed gradients
to choose the block length and the scale of the steps.

\medskip\noindent\textbf{Block length.}
Let $t>0$ be the gradient norm at the start of a block. As $t$
decreases, a longer block fits within the region where the quadratic
model is accurate. For fixed positive smoothness bounds and small
$t$, the construction in Sections~\ref{sec:stability}--\ref{sec:known}
allows about $t^{-1/4}$ steps for a Lipschitz Hessian and
$t^{-1/3}$ for a Lipschitz third derivative.

\medskip\noindent\textbf{Local smoothness.}
The analysis needs only a local Lipschitz bound on the gradient.
For example, $f(x)=|x|^3/6$ has a globally $1$-Lipschitz second
derivative $f''(x)=|x|$. Its derivative $f'$ is $D$-Lipschitz on
$[-D,D]$ for every $D>0$ and has no global Lipschitz constant.

More generally, if the Hessian is $M_3$-Lipschitz, the gradient
Lipschitz constant on a ball of radius $D$ about $x_*$ is at most
$\norm{\nabla^2 f(x_*)}+M_3 D$. We bound the distance to $x_*$
to apply this estimate along the iterates.

\newpage
\noindent\textbf{Deterministic rules.}
A gradient at the end of a block from $x$ to $x^+$ gives a lower
bound on the objective decrease. With $\ip{\cdot}{\cdot}$ denoting
the Euclidean inner product, convexity gives
\begin{equation}\label{eq:support}
 f(x)-f(x^+)\ge \ip{\nabla f(x^+)}{x-x^+}.
\end{equation}
Algorithm~\ref{alg:three} evaluates the right side using stored
points and gradients. It also checks gradient growth and keeps a
budget $B>0$ for squared displacements. Each row of Table~\ref{tab:main}
has its own mode, initially with base stepsize one. If a test fails
or the budget is insufficient, the rule halves the base stepsize in
that mode alone. A longer block can still contain larger steps.

With a given smoothness order, Algorithm~\ref{alg:given} fixes the sum of the
stepsizes in each block. The gradients determine how to divide this
sum among shorter sequences. A change of scale can interrupt a block.
The method then starts a recovery sequence from the current iterate.
Theorem~\ref{th:transfer} gives conditions under which this procedure
preserves the rate of a rule designed for normalized smoothness bounds.

\medskip\noindent\textbf{Randomized rules.}
Both rules first try the mode for a Lipschitz third derivative.
After repeated failures to reach a target gradient norm, they try
lower orders. Algorithm~\ref{alg:rec} keeps the maximum of one and
all observed ratios
$\norm{\nabla f(x_{k+1})-\nabla f(x_k)}/\norm{x_{k+1}-x_k}$.
At the start of each epoch $j=1,2,\ldots$, it fixes the divisor
for that epoch at $(j+1)^4$ times the current maximum. It can recommend a point visited before a temporary
increase in the objective. In stage $j$ of Algorithm~\ref{alg:last},
the divisor for ordinary and tree steps is $(j+1)^6$. To control
the gap at the current iterate it randomizes the start of a sequence
and reserves time for recovery. All updates count towards $N$.

\medskip\noindent\textbf{Dependence on the scale.}
For fixed problem parameters, the constants in our bounds are
independent of the dimension. They can be large. Even on a quadratic,
the first step with unknown smoothness can preclude the dependence
on smoothness and distance in Theorem~\ref{th:known}
(Section~\ref{sec:initcost}). A large curvature estimate can also
persist long after the curvature falls (Section~\ref{sec:localdrop}).

\subsection{Paper organization}
Section~\ref{sec:related} reviews related work. Part~I builds the
deterministic rules from a quadratic model and proves the lower bounds.
Part~II develops the randomized rules, first for the recommended point
and then for the current iterate. Section~\ref{sec:conclusion} discusses
limitations and open problems. Appendices~\ref{app:restart}--\ref{app:three}
give the supporting deterministic proofs, Appendices~\ref{app:cert}
and~\ref{sec:exc} verify the randomized bounds, and
Appendices~\ref{app:transfer}--\ref{sec:verifyhigher} prove the rates
for Algorithm~\ref{alg:given}.

\clearpage
\section{Related work}\label{sec:related}
\subsection{Convergence rates for scalar gradient steps}
\textbf{Quadratics.}
On quadratics, permuting fixed stepsizes changes only intermediate
iterates. \citet{lebedev1973ordering} studied the order of Chebyshev
steps. \citet*{agarwal2021fractal} used recursive ordering
for stability. \citet{pasechnyuk2026chebyshev}
study sensitivity to Hessian variation for methods with a prescribed
terminal Chebyshev polynomial.

\medskip\noindent\textbf{Predetermined steps.}
For smooth convex functions, \citet*{grimmer2023long}
improved the inverse-linear rate using long steps.
The Silver schedule of \citet{altschuler2025silver} achieves
the gap bound $O(N^{-\log_2(1+\sqrt2)})$, where $\log_2(1+\sqrt2)\simeq1.2716$. See also~\citep{grimmer2025objective}.
For a given horizon, \citet{ye2026silver} proved this exponent
optimal for fixed nonnegative steps. \citet{jeong2026sharp}
proved a sharp lower bound for arbitrary fixed real steps. For one infinite deterministic
sequence of nonnegative steps, the optimal exponent guaranteed at
every iteration is about $1.1195$~\citep{zhang2025anytime,ye2026silver}.
For conditionally unbiased stochastic gradients, \citet{bai2026schedule}
derive matching bounds on the last-iterate complexity of predetermined
nonnegative schedules. In our setting the gradients are exact and
the stepsize rule supplies all randomness.

\medskip\noindent\textbf{Adaptation and randomization.}
Gradients can set the scale through local curvature estimates
\citep{malitsky2020adaptive} and guide the choice of a sequence.
Given a gradient Lipschitz bound and a horizon,
\citet[Theorems~2 and~4]{divilkovskiy2026adaptive} obtains $O(N^{-51/40})$
using function values and gradients. Sampling a schedule in advance
gives the same rate in expectation.

\citet*{grimmer2026randomization} join three independently sampled
sequences with two long steps. A coin toss splits a fixed sum
between the two steps. Their Theorem~1.2 bounds the expected gap
at $x_N$ for horizons $N=3^m-1$ with integer $m\ge1$. The exponent is
$\log_3(118/29)\simeq1.27742$.
The paragraph following the theorem reports an exponent of at least
$1.32$ and omits the construction. For a prescribed horizon,
\citet[Theorem~4.2]{zhang2026breaking} obtains $O(N^{-13/10})$ by coupling
different branches of a random tree.

\medskip\noindent\textbf{Choice of a schedule and knowledge of the scale.}
\citet[Section~3]{li2026choice} assumes that the algorithm knows both
the gradient Lipschitz constant $L$ and the horizon $N$ in advance.
Theorem~1.1 and Corollary~1.3 of that paper show that choosing from
polynomially many schedules cannot improve the Silver exponent, even
with full knowledge of the objective. With $N$ binary choices for $N$
steps, Li's Theorem~1.2 gives $O(N^{-1.2775})$ using only gradients
and $O(N^{-1.34})$ in expectation for a schedule sampled in advance.
Both bounds concern the final iterate $x_N$. The unknown scale in
Li's Section~6.6 is the initial distance $R$ to a minimizer.
The rules in Table~\ref{tab:main} require no prior knowledge of $L$,
$N$ or $R$.

\medskip\noindent\textbf{Gradient feedback in randomized sequences.}
As in \citet{grimmer2026randomization}, the normalized stepsizes
in a complete run have the same sum for every random choice.
We use the comparison of \citet{zhang2026breaking} for branches
that share an initial sequence. In our construction, branches
can have different lengths. In the higher-order modes, the
observed gradients also determine the length of the ordered
sequences at the bottom of the recursion.

For a Lipschitz gradient our expected gap is $O(N^{-1.306})$ at
$x_N$ (Theorem~\ref{th:last}). Recommending the point of smallest
gradient norm gives $O(N^{-1.3608})$ (Theorem~\ref{th:rec}).

\medskip\noindent\textbf{Higher-order smoothness and rescaling.}
\citet*[Definition~2]{wilson2019rescaled} exploit
a curvature bound along the gradient. For order three in the
Euclidean norm, their condition applied to $f(x)=x^2/2$ requires
$x^2\le C|x|^{5/2}$ near zero for a fixed $C$. This fails as $|x|$ tends to zero.
The same quadratic satisfies \eqref{eq:reg} with $M_3=0$.
\citet*{obzherin2026regime} use gradient-dependent bounds on derivative
variation to regularize Taylor models. Our methods use higher
derivatives only in the analysis.

\newpage
\subsection{Gradient descent with a Lipschitz Hessian}
\label{sec:comparisons}
\textbf{The convex bound of \citeauthor*{liu2026near}.}
Their Nonconvex Adaptively Clipped Chebyshev (NACC) method
\citep[Algorithm~1]{liu2026near} selects the length of a reversed Chebyshev
schedule from the starting gradient norm and clips a step if it
would exceed the remaining budget. The rule takes $L$ and $M_3$ as inputs.
Their convex result assumes that a minimizer exists
and that the gradient and Hessian are globally Lipschitz
\citep[Assumptions~2 and~12]{liu2026near}. Both $f(x_k)$ and
$\norm{x_k-x_*}$ are nonincreasing at every step
\citep[Proposition~14 and subsequent discussion]{liu2026near}.

Fix $M_3>0$ and a tolerance $\delta>0$ for the gradient norm. Write
$R_+=\max\{1,R\}$ as in their radius convention.
Their Theorem~16 guarantees a gradient norm at most
$\delta$ and a gap at most $R_+\delta$ at the same point within
\begin{equation}\label{eq:nacc}
 O\left(1+\sqrt{LR_+/\delta}
 + \sqrt L\,M_3^{1/4}R_+\,\delta^{-3/4}
 \sqrt{1+\log_2(1+L^2/(M_3\delta))}\right)
\end{equation}
steps, with one initial gradient query and one per step.
Under the same assumptions and with known $L,M_3$,
Theorem~\ref{th:known} at $p=3$ reaches $\norm{\nabla f(x_k)}\le\delta/12$
within distance $12R$ of $x_*$. Thus the gap at that point is at most
$R\delta$ by convexity. This takes at most
\[
 O\left(1+\sqrt{LR/\delta}
 +\sqrt L\,M_3^{1/4}R\,\delta^{-3/4}\right)
\]
gradient queries, including the initial one. For fixed $L,M_3,R>0$,
the leading order drops from $O(\delta^{-3/4}\sqrt{\log(1/\delta)})$
to $O(\delta^{-3/4})$. This comparison concerns the two upper
bounds. Our methods allow both the objective and the distance to
increase on the same step (Section~\ref{sec:nonmono}).

\medskip\noindent\textbf{Dependence on the height of the tree.}
For a power of two $n\ge2$, compare $n$ planned steps of NACC
with $n-1$ steps of our method. The largest NACC coefficient $\csc^2(\pi/(4n))$ is of order $n^2$, and
the tree has height $1+\log_2 n$. Both quantities enter the
length test squared \citep[Eqs.~(2.1) and~(3.2)]{liu2026near}.
Write $\lesssim$ for an inequality
up to an absolute constant. Unless fixed explicitly, $c,C$ denote
positive constants that may change between bounds.
At a block start $x$, the two tests take the form
\[
\begin{aligned}
 \text{NACC ($n$ steps)}\qquad
    &M_3\norm{\nabla f(x)}\, n^4(1+\log_2 n)^2\lesssim L^2,\\
 \text{Algorithm~\ref{alg:known} ($n-1$ steps)}\qquad
    &M_3\norm{\nabla f(x)}\, n^4\lesssim L^2 .
\end{aligned}
\]
The second line applies at $p=3$ to blocks with at least two steps. In
Section~\ref{sec:stability} we show that the error generated by the
first part of a block is small when its amplification by the remaining
steps is large. This removes the height from the bound.

\medskip\noindent\textbf{Convex convergence by restarts.}
\citet[Theorem~4.2]{he2026gradient} give a log-free
$O(\delta^{-7/4})$ stationarity bound for nonconvex objectives with
Lipschitz gradient and Hessian. They insert shorter sequences of steps around
large steps, cap the stepsizes and estimate the decrease from gradients.
Section~\ref{sec:order} describes the scalar recursion common to
the three methods.

We apply their result to a convex objective by restarting at successively
smaller tolerances. Once the gradient norm is at most $2\delta$, convexity
bounds the gap by $2\delta$ times the current distance to a minimizer.
If that distance stays bounded over restarts, the gap-dependent term
in the next run costs $O(\delta^{-3/4})$ queries. Appendix~\ref{app:restart} bounds the distance and proves
$f(x_N)-f_*=O(N^{-4/3})$ for fixed $M_3>0$. Its constant
deteriorates as $M_3$ tends to zero. Our construction below also
covers $M_3=0$ and provides gradient differences for learning the
stepsize scale.

\clearpage
\part{Deterministic gradient descent}
\section{From three gradient steps to a polynomial}\label{sec:construct}
\subsection{The effect of repeating a long step}
Consider a convex quadratic whose Hessian eigenvalues lie in $[0,L]$,
where $L>0$ is given. We first show why acceleration requires long
steps. Suppose the first $N\ge1$ stepsizes are at most $A/L$ for
some fixed $A\ge1$.
Take a diagonal quadratic with minimizer zero, initial point $(R,0)$
and eigenvalues $L/(2NA)$ and $L$, in that order. Each step retains
at least a fraction $1-1/(2N)$ of the first coordinate. Since
$(1-1/(2N))^N\ge1/2$, the gap after $N$ steps is at least
$LR^2/(16NA)$. A uniform improvement over the inverse-linear rate
therefore requires stepsizes that can exceed any fixed multiple of
$1/L$.

A long step can give a negative contribution to \eqref{eq:support}.
For example, take stepsizes $1/L$ and $2/L$. In a direction of
curvature $\xi$, the two steps multiply the gradient component by
$(1-\xi/L)(1-2\xi/L)$. For $\xi=3L/4$ the multiplier is $-1/8$.
For a nonzero initial component, the second step crosses the
minimizer in this coordinate. The final gradient component then
has the opposite sign to the displacement back to the starting point.

Repeating the second step changes the multiplier to
\[
 (1-\xi/L)(1-2\xi/L)^2 .
\]
It equals $1/16$ at $\xi=3L/4$ and lies in $[0,1]$ throughout
$[0,L]$. Every coordinate now contributes a nonnegative term.
The three stepsizes sum to $5/L$. This sum measures the progress
of the block in directions of small curvature.

\subsection{A scalar condition for progress}
A block is a sequence of consecutive gradient steps. Write $x$ and
$x^+$ for its starting point and endpoint. Let $S$ be the sum of its
stepsizes and $t=\norm{\nabla f(x)}$ the initial gradient norm.
A constant gradient would give
$\ip{\nabla f(x^+)}{x-x^+}=St^2$.
We want the same order of progress whenever the final gradient
norm is at least $t/2$. On a quadratic this follows from
\begin{equation}\label{eq:scalar}
 \ip{\nabla f(x^+)}{x-x^+}\ge\tfrac S4\norm{\nabla f(x^+)}^2 .
\end{equation}
Section~\ref{sec:stability} will bound the error for a varying Hessian.

\noindent Within a block let $h_i$ be the stepsize of its $i$th update, starting at $i=1$.
The global iterate index $k$ continues across blocks.
For a direction of curvature $\xi$, denote the gradient multiplier by
$Q(\xi)=\prod_i(1-h_i\xi)$. For $\xi>0$, the gradient change is $\xi$ times
the change in position. The component of $x-x^+$ therefore equals the
initial gradient component times $(1-Q(\xi))/\xi$. At $\xi=0$ the
gradient component is constant and the multiplier for $x-x^+$
is $S=-Q'(0)$.

Thus, for each positive eigenvalue, it suffices to verify
\[
 Q(\xi)\frac{1-Q(\xi)}{\xi}\ge \tfrac S4 Q(\xi)^2 .
\]
Multiplying by the squared initial gradient component and summing
over directions then gives \eqref{eq:scalar}. We will enforce
\[
 0\le Q(\xi)\le1,\qquad 1-Q(\xi)\ge \tfrac S4\,\xi Q(\xi).
\]
Near zero, the slope $-S$ gives the required decrease in $Q$.
For larger $\xi$ we need an upper bound of order $1/S$ on $\xi Q(\xi)$.

\subsection{Building the polynomial by doubling}
Let $h>0$ denote the first stepsize of the block. Throughout the
quadratic analysis assume $hL\le1$. The algorithms below will
choose $h$ according to the available smoothness information. Choose the angle
$\theta\in[0,\pi/2]$ so that $\sin^2\theta=h\xi$.
Then $1-h\xi=\cos^2\theta$ and $1-2h\xi=\cos(2\theta)$.
The three steps $h,2h,2h$ give $\cos^2\theta\,\cos^2(2\theta)$.

We extend the product by doubling the angle at each new factor.
Choose a power of two $n\ge2$ for a block of $n-1$ steps.
The example above has $n=4$. Denote the product of the first
$\log_2 n$ factors by $Q_n$. The double-angle identity gives
the normalized Fej\'er kernel
\begin{equation}\label{eq:fejer}
 Q_n(\xi)=\prod_{j=0}^{\log_2 n-1}\cos^2(2^j\theta)
   =\frac{\sin^2(n\theta)}{n^2\sin^2\theta},\qquad Q_n(0)=1 .
\end{equation}
Multiplication by $\xi$ cancels the denominator factor $\sin^2\theta=h\xi$.
To count steps, let $T_r$ be the Chebyshev polynomial of degree $r\ge1$
defined by $T_r(\cos\theta)=\cos(r\theta)$. Then
\[
 \cos^2(r\theta)=\frac{1+T_r(1-2h\xi)}2 .
\]
The degrees $1,2,4,\ldots,n/2$ sum to $n-1$, the number of steps in
the block. Since $T_r'(1)=r^2$, the stepsizes sum to
$-Q_n'(0)=h(1+4+\cdots+n^2/4)$. Thus
\begin{equation}\label{eq:sum}
 S=\frac{h(n^2-1)}{3},\qquad
 0\le Q_n(\xi)\le1,\qquad \xi Q_n(\xi)\le\frac1{hn^2}
 \qquad(0\le\xi\le1/h).
\end{equation}

\begin{lemma}[Progress on a quadratic]\label{lem:model}
Let $h>0$ and let $n\ge2$ be a power of two. A block with multiplier
$Q_n$ from \eqref{eq:fejer} satisfies \eqref{eq:scalar} on every quadratic
with Hessian spectrum in $[0,1/h]$, even if the quadratic has no minimizer.
\end{lemma}
\begin{proof}
For $0<\xi\le2/(hn^2)$, the inequalities
$2\theta/\pi\le\sin\theta=\sqrt{h\xi}\le\theta$ give
$n\theta/2\le\pi\sqrt2/4$. Applying the same sine bound to the
last factor in \eqref{eq:fejer} yields
\[
 1-Q_n(\xi)\ge\sin^2(n\theta/2)\ge hn^2\xi/\pi^2\ge S\xi/4.
\]
For $\xi\ge2/(hn^2)$, \eqref{eq:sum} gives $Q_n(\xi)\le1/2$
and $S\xi Q_n(\xi)\le1/3$. Both cases imply
$1-Q_n(\xi)\ge S\xi Q_n(\xi)/4$. The zero eigenvalue was covered
in the derivation of \eqref{eq:scalar}.
\end{proof}

\subsection{The order of the steps}\label{sec:order}
Reordering the steps on a quadratic preserves the endpoint.
It can change the intermediate gradients. We need these gradients to
control errors for a varying Hessian. For $r$ a power of two and
$\varphi\in(0,\pi]$, we recursively split the polynomial
\[
 \frac{T_r(1-2h\xi)-\cos\varphi}{1-\cos\varphi}.
\]
Taking $\varphi=\pi$ gives the cosine square of degree $r$.
For $r>1$, the identity $T_r=2T_{r/2}^2-1$ splits this polynomial into
two factors of degree $r/2$. Repeating the split gives a binary tree.
The left and right children have angles $\pi-\varphi/2$ and $\varphi/2$,
respectively. We visit the left child first because its polynomial has
magnitude at most one on $[0,1/h]$. Each leaf has degree one and
polynomial $1-h\xi/\sin^2(\varphi/2)$, which determines its stepsize.

We denote the resulting list of $n-1$ stepsizes by $\steps(n,h)$.
\par\smallskip\noindent\begin{minipage}{\linewidth}
\algstart{Generating $\steps(n,h)$ in order}
\lineof{0}{\algword{for} $r=1,2,4,\ldots,n/2$ \algword{do} \textsc{Visit}$(r,\pi)$}
\smallskip
\lineof{0}{\algword{procedure} \textsc{Visit}$(r,\varphi)$}
\lineof{1.5}{\algword{if} $r=1$ \algword{then emit} $h/\sin^2(\varphi/2)$ \algword{and return}}
\lineof{1.5}{\textsc{Visit}$(r/2,\pi-\varphi/2)$}
\lineof{1.5}{\textsc{Visit}$(r/2,\varphi/2)$}
\algend
\end{minipage}\par\smallskip
For example, $\steps(4,h)=(h,2h,2h)$. To obtain $\steps(8,h)$,
append the pair $((4-2\sqrt2)h,(4+2\sqrt2)h)$ twice.
In general the first step has size $h$. The remaining steps come
in pairs. Write $h_-$ for the first stepsize of a pair and $h_+$
for the second. If their common parent has angle $\varphi$, then
\begin{equation}\label{eq:pair}
 h_-=\frac{h}{\cos^2(\varphi/4)}\in[h,2h],
 \qquad h_+=\frac{h}{\sin^2(\varphi/4)}\ge2h .
\end{equation}
The recursive traversal uses $O(\log n)$ scalar stack entries.

\medskip\noindent\textbf{Relation to earlier schedules.}
\citet*[Eq.~(2.1) and Algorithm~1]{liu2026near} use the same split with
initial angle $\pi/2$ and scale $1/(2L)$. Each of our trees of
degree at least two starts at $\pi$ and splits into two identical
trees with angle $\pi/2$.

Equivalently, take the first $n/2$ entries of the raw table of
\citet[Eq.~(4)]{he2026gradient}. Keep the initial unit once. Divide
the remaining entries into consecutive layers of lengths $1,2,4,\ldots$
and take two consecutive copies of each layer. Scaling by $h$ gives
$\steps(n,h)$, since their recursion splits $1/\sin^2(\varphi/2)$
into $h_-/h$ and $h_+/h$ from \eqref{eq:pair}. Thus
$(1-h\xi)Q_n(\xi)$ is the square of the multiplier for their first
$n/2$ entries scaled by $h$. Our block uses the repeated layers
directly, without the insertions and clipping in their algorithm.

\medskip\noindent\textbf{Intermediate iterates.}
A prefix consists of the first several steps, possibly none.
A prefix lies in a ball if the ball contains the starting point
and all iterates up to and including the prefix endpoint.
For a proper prefix, follow the path to the first omitted leaf.
At each right turn, the entire left subtree has already been visited.
These left subtrees account for exactly the steps taken in that tree.
Their angles are at least $\pi/2$, so each multiplier has magnitude
at most one on $[0,1/h]$. We call such a multiplier nonexpansive.
Each complete tree rooted at angle $\pi$ is also nonexpansive,
hence so is every prefix of $\steps(n,h)$.

\subsection{Convergence on a quadratic}
Take $h=1/L$. In each eigendirection of curvature $\xi$, the component
of $x^+-x_*$ equals that of $x-x_*$ multiplied by $Q_n(\xi)$. Thus \eqref{eq:sum} gives
\[
 f(x^+)-f_*
 \le \tfrac12\max_{0\le\xi\le L}\xi Q_n(\xi)^2\,\norm{x-x_*}^2
 \le \frac{L}{2n^2}\norm{x-x_*}^2 .
\]
Run successive blocks with $n=2,4,8,\ldots$. Nonexpansiveness bounds
the gap and distance to $x_*$ by their values at the block start.
For $n\ge4$, the endpoint estimate for the preceding block with
parameter $n/2$ applies throughout the current block. Fewer than
$2n$ steps have been taken, giving $O(LR^2/(N+1)^2)$ at every
iterate. Smoothness covers the first block. Individual steps can
still increase the objective, as Section~\ref{sec:nonmono} illustrates.

\section{Stability for a Lipschitz Hessian}\label{sec:stability}
For one step from $y$ to $z=y-h_i\nabla f(y)$, Taylor's formula
under \eqref{eq:reg} gives
\[
 \norm{\nabla f(z)-\nabla f(y)+h_i\nabla^2 f(y)\nabla f(y)}
 \le \tfrac12 M_3h_i^2\norm{\nabla f(y)}^2 .
\]
The remaining steps can amplify this error. Even on the quadratic
model their multiplier can exceed one in magnitude. We use the
tree order of Section~\ref{sec:order} to bound this amplification
at each split.

\begin{lemma}[Stability of a block]\label{lem:stability}
Fix a ball on which the Hessian satisfies \eqref{eq:reg} and
$\norm{\nabla^2 f}\le L$ for some $L>0$.
Let $n\ge2$ be a power of two and $0<h\le1/L$. Start $\steps(n,h)$ at
$x$ and put $t=\norm{\nabla f(x)}$, $S=h(n^2-1)/3$. Assume $M_3S^2t\le10^{-4}$.
For a prefix with endpoint $w$, let $P$ be the product of
$1-h_i\xi$ over the steps in that prefix. If the prefix lies in this ball, then
\begin{equation}\label{eq:prefix}
 \begin{aligned}
 \norm{\nabla f(w)-P(\nabla^2 f(x))\nabla f(x)}&\le4M_3S^2t^2,\\
 \norm{\nabla f(w)}&\le(1+4M_3S^2t)t,\qquad
 \norm{w-x}\le(1+4M_3S^2t)St .
 \end{aligned}
\end{equation}
If the whole block lies in the ball, its endpoint $x^+$ satisfies
\begin{equation}\label{eq:terminal}
 \ip{\nabla f(x^+)}{x-x^+}\ge
 \begin{cases}
 St^2/20,&\norm{\nabla f(x^+)}\ge t/2,\\
 -9M_3S^3t^3,&\norm{\nabla f(x^+)}<t/2 .
 \end{cases}
\end{equation}
\end{lemma}

\begin{proof}
\emph{The two parts of a split.}
The right multiplier controls the error inherited from the left.
Its sensitivity to the Hessian controls the cost of changing the model.

A tree of degree $r$ and angle $\varphi$ has stepsize sum
$2hr^2/(1-\cos\varphi)$ by differentiation at zero.
For $r>1$, let $S_1,S_2$ be the sums for its left and right children.
The left child is nonexpansive. Every prefix of the right child has
magnitude at most
\[
 \frac{S_2}{S_1}
 =\frac{1+\cos(\varphi/2)}{1-\cos(\varphi/2)} .
\]
Indeed, this bounds the full right polynomial since $|T_{r/2}|\le1$
on $[-1,1]$, and a proper prefix is nonexpansive. For a list of several
trees starting at angle $\pi$, split off the first tree on the
left. Then $S_2\ge S_1$ and every prefix of the remaining list
is nonexpansive, so the same bound $S_2/S_1$ holds.

\emph{Dependence on the Hessian.}
A tree polynomial is Lipschitz in operator norm with constant
at most the sum of its stepsizes on symmetric matrices with
spectrum in $[0,1/h]$. To see this, take symmetric contractions
$X,Y$ (both of norm at most one). Since $X^2-Y^2=X(X-Y)+(X-Y)Y$, squaring is
$2$-Lipschitz on contractions. Both $T_r(X)$ and $T_r(Y)$
are contractions, so the double-angle identity gives
\[
 \norm{T_{2r}(X)-T_{2r}(Y)}
 \le4\norm{T_r(X)-T_r(Y)} .
\]
Starting with $T_1(X)=X$ gives a Lipschitz constant $r^2$ for
each power of two $r$. Rescaling the argument and dividing by
$1-\cos\varphi$ gives exactly the tree sum. A proper prefix is a
product of nonexpansive polynomials, so telescoping gives the same
estimate with the sum over the prefix. In particular, any prefix
on the right has Lipschitz constant at most $S_2$.

\emph{Induction over the splits.}
We prove the first inequality in \eqref{eq:prefix} by induction on the number of
leaves. For each tree or remaining list we use its own starting norm $t$
and sum $S$, assuming $M_3S^2t\le10^{-4}$. We allow the full
multiplier of a subtree to expand. The empty prefix has zero error.
Taylor's formula handles a leaf, and induction covers a prefix
confined to the left part.

Now let $y$ be the end of the left part and consider a prefix
entering the right part. All prefixes on the left are nonexpansive, so
induction and summation of the steps give
\[
 \norm{\nabla f(y)}\le(1+4M_3S_1^2t)t,\qquad
 \norm{y-x}\le 1.0004\,S_1t .
\]
The right part may thus start with a larger gradient norm. To
apply induction there and bound its error, we estimate
\[
 S_2^2(1+4M_3S_1^2t)^2
 \le S_2^2+9M_3S_2^2t\,S_1^2
 \le S_2^2+10^{-3}S_1^2\le S^2 .
\]
In particular $M_3S_2^2\norm{\nabla f(y)}\le M_3S^2t$, so induction
applies on the right.

First approximate the right prefix using the Hessian at $y$.
Next replace $\nabla f(y)$ by the left model gradient computed
at $x$. Finally replace $\nabla^2 f(y)$ in the right polynomial by
$\nabla^2 f(x)$. The resulting product is $P(\nabla^2 f(x))\nabla f(x)$.
The three errors satisfy
\begin{align*}
 \text{right prefix error}
 &\le4M_3S_2^2\norm{\nabla f(y)}^2
 \le4M_3(S_2^2+10^{-3}S_1^2)t^2,\\
 \text{amplified left error}
 &\le (S_2/S_1)\,4M_3S_1^2t^2=4M_3S_1S_2t^2,\\
 \text{change of Hessian}
 &\le S_2 M_3\norm{y-x}t\le 2M_3S_1S_2t^2 .
\end{align*}
The factor $S_2/S_1$ cancels one power of $S_1$ in the left error.
The cross term in $4M_3(S_1+S_2)^2t^2$ therefore covers both the
amplified error and the change of Hessian. The three errors sum to
at most $4M_3S^2t^2$, independently of the tree height.
For the original block every prefix is nonexpansive. This gives the
gradient bound in \eqref{eq:prefix} and, by summation, the displacement bound.

\emph{Progress at the endpoint.}
On the quadratic Taylor model at $x$, the final gradient has norm
at most $t$. The actual gradient differs from it by at most
$4M_3S^2t^2$. Summing the prefix errors with their stepsizes shows
that the actual displacement differs from the model displacement
by at most $4M_3S^3t^2$. Thus the endpoint inner product changes by
at most
\[
 (4M_3S^2t^2)(1.0004\,St)+t(4M_3S^3t^2)\le9M_3S^3t^3 .
\]
Lemma~\ref{lem:model} applies even if the model has a linear term on the
kernel of its Hessian. Its inner product is nonnegative. If the actual
final norm is at least $t/2$, the model norm is at least $0.4996\,t$.
The lower bound in \eqref{eq:terminal} follows since
$(0.4996)^2/4-9\cdot10^{-4}>1/20$.
\end{proof}

\section{Stability under higher-order smoothness}\label{sec:higher}
In Lemma~\ref{lem:stability} the error bound grows as $S^2$.
For a Lipschitz third derivative it grows as $S^{3/2}$, allowing
longer blocks at small $t$. We use convexity to limit curvature
variation in directions of small curvature.

\subsection{A Taylor estimate for a H\"older continuous third derivative}\label{sec:direction}
Assume the third derivative is H\"older continuous with exponent
$p-3$ and constant $M_p$ as in~\eqref{eq:highreg}, where $3<p\le4$.
Set $\alpha=1/(p-2)$. This exponent lies in $[1/2,1)$. We follow the
directional argument of \citet*[Lemma~4.2]{doikov2024super} and
use the resulting bound for matrix polynomials as well.

\medskip\noindent\textbf{The directional inequality.}
At a point $x$ and for a unit vector $u$, let
$s=\ip{\nabla^2 f(x)u}{u}$ be the directional curvature.
For a unit vector $v$ and $\tau>0$, expand the Hessian at $x$ along $v$.
Convexity at $x\pm\tau v$ gives
\[
 0\le s\pm\tau\nabla^3 f(x)[u,u,v]+\frac{M_p}{p-2}\tau^{p-2} .
\]
Divide by $\tau$. For $s,M_p>0$, balance the terms by taking $\tau=(s/M_p)^\alpha$.
If $s=0$ let $\tau\downarrow0$, and if $M_p=0$ let $\tau\to\infty$.
By homogeneity in $u$, for arbitrary $u$ and unit $v$ we obtain
\begin{equation}\label{e:dir}
 |\nabla^3 f(x)[u,u,v]|
 \le 2M_p^\alpha\norm{u}^{2\alpha}
       \ip{\nabla^2 f(x)u}{u}^{1-\alpha}.
\end{equation}
At $p=4$ the bound is proportional to the square root of the
directional curvature. For example, for $f(x)=x^4/24$ the two
sides of \eqref{e:dir} scale as $|x|$ for unit directions.

\medskip\noindent\textbf{Taylor error measured by the two endpoint gradients.}
Now let $v$ be any displacement and set $\Delta=\nabla f(x+v)-\nabla f(x)$.
Identifying linear forms with their Euclidean vectors gives
\[
 \Delta-\nabla^2 f(x)v=\int_0^1(1-\tau)\nabla^3 f(x+\tau v)[v,v,\,\cdot\,]\,d\tau .
\]
Apply~\eqref{e:dir}, drop the weight $1-\tau$, and use concavity of the
power $1-\alpha$. The integral of $\ip{\nabla^2 f(x+\tau v)v}{v}$
over $[0,1]$ equals $\ip{\Delta}{v}$. Thus
\begin{equation}\label{e:taylor}
 \norm{\Delta-\nabla^2 f(x)v}
 \le 2M_p^\alpha\norm{v}^{2\alpha}\ip{\Delta}{v}^{1-\alpha}
 \le 2M_p^\alpha\norm{v}^{1+\alpha}\norm{\Delta}^{1-\alpha}.
\end{equation}
At $p=3$ set $\alpha=1$, interpreting a factor raised to
power zero as one. The Lipschitz Hessian remainder then implies
\eqref{e:taylor} directly.
For $p=4$, if both gradient norms on step $i$ are at most twice
the starting norm $t$ of the block, the Taylor error is
$O(\sqrt{M_4}\,h_i^{3/2}t^2)$. We will keep the final norm in
the estimate until we can bound it.

\medskip\noindent\textbf{Local version.}
For $p>3$ suppose $\norm{\nabla^2f}\le L$ on an inner ball and
\eqref{eq:highreg} holds on a concentric ball whose radius is larger by $a>0$.
Let $B>0$ be the budget for squared moves in Algorithm~\ref{alg:adapt}.
For Theorems~\ref{th:known} and~\ref{th:adapt} take the inner radius
to be $12R$ and $\sqrt{R^2+B}$, respectively, with center $x_*$.
Use $M_p+L/a^{p-2}$ in place of $M_p$ in \eqref{e:dir} and all bounds
derived from it. For a unit vector $u$ we have $\ip{\nabla^2 f(x)u}{u}\le L$,
so the chosen $\tau$ is at most $a$. The substitution applies to
both the rule with known bounds and its rate. For Algorithm~\ref{alg:adapt}
only the proof constants depend on $a$.
For $p=3$, \eqref{eq:reg} on the inner ball suffices.

\subsection{Variation of a polynomial along a segment}\label{sec:poly}
The change of Hessian at a split must satisfy a sharper bound as well.
For the rest of this section assume \eqref{eq:highreg} with
$3<p\le4$ and $\alpha=1/(p-2)$. The next estimate depends on the
degree $r$ through $r^{2\alpha}$, which is linear in $r$ at $p=4$.

\begin{lemma}[Variation of a matrix polynomial]\label{lem:variation}
Let $P$ be a real polynomial of degree at most $r$ for an integer $r\ge1$.
Suppose $\norm{\nabla^2f}\le L$ on a segment $[x,y]$ for some $L>0$.
For $0<h\le1/(4L)$, write $\norm{P}_\infty=\max_{[0,1/h]}|P|$. Then
\begin{equation}\label{e:poly}
 \norm{P(\nabla^2 f(y))-P(\nabla^2 f(x))}
 \le32\norm{P}_\infty (M_p hr^2)^\alpha\norm{y-x}.
\end{equation}
\end{lemma}
\begin{proof}
The left side vanishes for $x=y$ or $P\equiv0$, and also for $M_p=0$
by \eqref{e:dir}. Otherwise set $v=(y-x)/\norm{y-x}$. At $z\in[x,y]$
we approximate the Hessian along $v$ by a quadratic matrix polynomial.
It has the same value and derivative at zero as the Hessian along
the line. We choose the quadratic term to control the spectrum.
Set $\rho=1/(hr^2)$, $A=M_p^{2\alpha}\rho^{1-2\alpha}$ and, with
$I$ the identity matrix,
\[
 W(\tau)=\nabla^2 f(z)+\tau\nabla^3 f(z)[\cdot,\cdot,v]+A\tau^2 I .
\]
For a unit vector $u$, put $s=\ip{\nabla^2 f(z)u}{u}$. Since
$1-\alpha\in[0,1/2]$, splitting at $s=\rho$ gives
$s^{1-\alpha}\le\rho^{1/2-\alpha}\sqrt{s+\rho}$. By~\eqref{e:dir},
$|\nabla^3 f(z)[u,u,v]|\le 2\sqrt{A(s+\rho)}$. Completing the square gives
\[
 \ip{W(\tau)u}{u}\ge(\sqrt{s+\rho}-|\tau|\sqrt A)^2-\rho\ge-\rho .
\]
On $|\tau|\le 1/(4\sqrt{hA})$, the upper bound is
$h\ip{W(\tau)u}{u}\le 1/4+\sqrt{5/4}/2+1/16<1$.
Thus the spectrum lies in $[-\rho,1/h]$ throughout this interval.

The extension by $\rho$ increases the polynomial bound by at most
a numerical factor. Indeed, rescale $[0,1/h]$ to $[-1,1]$. The
extremal property of the Chebyshev polynomial $T_r$ gives
\[
 \max_{[-\rho,\,1/h]}|P|\le \norm{P}_\infty\,T_r(1+2/r^2)
 \le \norm{P}_\infty\cosh(2)<4\norm{P}_\infty
\]
since $\cosh(2/r)\ge1+2/r^2$. To see the extremal property,
suppose the rescaled polynomial exceeds the Chebyshev bound in
magnitude at an exterior point. Subtract a multiple of $T_r$ that
matches its value there. The difference alternates in sign at the
$r+1$ extrema of $T_r$, giving $r$ roots in addition to the exterior root.

For each unit vector $u$, the polynomial $\ip{P(W(\tau))u}{u}$ has degree at most $2r$.
On $|\tau|\le1/(4\sqrt{hA})$, Bernstein's inequality bounds the
derivative at zero by $8r\sqrt{hA}$ times the supremum norm.
This gives $32\norm{P}_\infty r\sqrt{hA}=32\norm{P}_\infty(M_p hr^2)^\alpha$.
By construction this also bounds the directional derivative of
$\ip{P(\nabla^2 f(z))u}{u}$ along $v$. Taking the supremum over
$u$ bounds the operator norm since the matrix derivative is symmetric.
Integrating along the segment proves~\eqref{e:poly}.

\end{proof}

\medskip\noindent\textbf{Bernstein's inequality at the center.}
For a nonzero scalar polynomial as above, rescale the interval to $[-1,1]$ and the supremum norm to one.
Its odd part has norm at most one, degree at most $m=2r-1$
and the same derivative at zero. If its derivative there had magnitude
greater than $m$, rescale the odd part to match $T_m'(0)=\pm m$.
Its norm is now strictly less than one. Its difference from $T_m$
alternates in sign at the $m+1$ extrema of $T_m$, giving $m$ distinct
roots. Zero is a root of multiplicity at least three by oddness and the
matched derivative. This contradicts the degree bound.

\subsection{Accumulating errors in a tree}\label{sec:induct}
Consider a tree of degree $r$ and angle $\varphi$. Its stepsizes sum to
$S=hr^2/\sin^2(\varphi/2)$. For $r>1$ the left and right children have sums
\[
 S_1=S\sin^2(\varphi/4),\qquad S_2=S\cos^2(\varphi/4).
\]
By Lemma~\ref{lem:stability} and its proof, the right child amplifies
the left error by at most $S_2/S_1$. For a Lipschitz third derivative
($\alpha=1/2$), an induction based only on the $3/2$ power of each
stepsize sum would require
\[
 S_2\bigl(\sqrt{S_1}+\sqrt{S_2}\bigr)\le S^{3/2}.
\]
For $\varphi=\pi/2$ the left side is about $1.115\,S^{3/2}$.
We therefore add an angle-dependent term to the weight per unit stepsize,
\[
 F=S^\alpha+16(hr^2)^\alpha(1+\cos(\varphi/2)).
\]

\medskip\noindent\textbf{The split inequality.}
For $r>1$ let $F_1,F_2$ be the weights of the children.
Amplification by $S_2/S_1$ turns the left weight $S_1F_1$ into
$S_2F_1$. Adding the right weight leaves the following margin for
the change of Hessian in \eqref{e:poly}.
\begin{equation}\label{e:slack}
 SF-S_2(F_1+F_2)\ge S(hr^2)^\alpha .
\end{equation}
The first terms of the weights contribute at least $-S_2 S_1^\alpha$,
which is at least $-S(hr^2)^\alpha$ since $S_1=hr^2/(4\cos^2(\varphi/4))$.
For the remaining terms use $S(1+\cos(\varphi/2))=2S_2$.
The two half-angle cosines for the children sum to
$\sin(\varphi/4)+\cos(\varphi/4)\le\sqrt2$. Their degrees are $r/2$.
Thus the contribution of the remaining terms is at least
\[
 16S_2(hr^2)^\alpha\bigl[2-4^{-\alpha}(2+\sqrt2)\bigr]
 \ge 2S(hr^2)^\alpha ,
\]
where $S_2\ge S/2$ and $\alpha\ge1/2$. This proves~\eqref{e:slack}.

\medskip\noindent\textbf{Error inside a tree.}
Fix a block prefix inside a ball with Hessian bound $L$ and $hL\le1/4$.
Let $t$ be the initial gradient norm. Suppose each step starts with
gradient norm at most $2t$. This leaves the last gradient unrestricted.
Let $V$ be the larger of $2t$ and the final gradient norm. Keep $t,V$
fixed throughout the induction. For each visited subtree, $S,F$
refer to the entire subtree. Use $x,w$ for the starting point and
endpoint of the executed prefix and $P$ for its multiplier. We claim
\begin{equation}\label{e:tree-error}
 \norm{\nabla f(w)-P(\nabla^2 f(x))\nabla f(x)}
 \le 32 M_p^\alpha tV\,SF .
\end{equation}
At a leaf the displacement is at most $2St$ and the gradient change
at most $2V$. By \eqref{e:taylor} the error is at most
$8M_p^\alpha tV S^{1+\alpha}$, using $t\le V$. A prefix confined to
the left child is covered by \eqref{e:slack} since $S_1\le S_2$.

Otherwise let $y$ be the end of the left child. First model the
right prefix at $y$, then replace the left gradient by its model
value. The two errors are bounded by $32M_p^\alpha tV S_2(F_1+F_2)$
because the factor $S_2/S_1$ multiplies the left error.
Finally replace $\nabla^2 f(y)$ in the right polynomial by
$\nabla^2 f(x)$. We have $\norm{y-x}\le2S_1t$, and the left model
gradient has norm at most $2t\le V$. Apply \eqref{e:poly} with degree
bound $r/2$ and supremum norm at most $S_2/S_1$. The cost is at most
\[
 32 (M_p hr^2/4)^\alpha (S_2/S_1)(2S_1t)V
 \le 32M_p^\alpha tV S(hr^2)^\alpha .
\]
The split inequality absorbs this error and closes the induction.

\subsection{Stability of the full block}\label{sec:stable}
\begin{lemma}[Higher-order smoothness]\label{lem:higher}
Assume \eqref{eq:highreg} with $3<p\le4$ and $\alpha=1/(p-2)$.
Fix a ball on which $\norm{\nabla^2 f}\le L$ for some $L>0$.
Start $\steps(n,h)$ at $x$, where $n\ge2$ is a power of two and $0<h\le1/(4L)$.
Set $t=\norm{\nabla f(x)}$, $S=h(n^2-1)/3$ and $\eta=400M_p^\alpha S^{1+\alpha}t$.
Suppose $\eta\le10^{-4}$. For a prefix lying in this ball,
let $w$ be its endpoint and $P$ its multiplier. Then
\begin{equation}\label{e:block}
\begin{aligned}
 \norm{\nabla f(w)-P(\nabla^2 f(x))\nabla f(x)}&\le4\eta t,\\
 \norm{\nabla f(w)}&\le(1+4\eta)t,\qquad
 \norm{w-x}\le(1+4\eta)St.
\end{aligned}
\end{equation}
If the full block lies there, its endpoint $x^+$ satisfies
\begin{equation}\label{e:support}
 \ip{\nabla f(x^+)}{x-x^+}
 \ge \begin{cases} St^2/20 &\norm{\nabla f(x^+)}\ge t/2,\\
                    -9\eta St^2 &\norm{\nabla f(x^+)}<t/2 .
     \end{cases}
\end{equation}
\end{lemma}
\begin{proof}
\emph{Joining the trees.}
Suppose each step in the prefix starts with
gradient norm at most $2t$. Set $V=\max\{2t,\norm{\nabla f(w)}\}$
and let $S$ be the sum for the full block. A prefix contains complete
trees and possibly part of one more. The tree of degree $r$ has root angle $\pi$,
sum $S_r=hr^2$ and weight $17 S_r^\alpha$. Since $\sum_r S_r^{1+\alpha}\le S^{1+\alpha}$,
the errors in \eqref{e:tree-error} sum to at most
$544 M_p^\alpha tV S^{1+\alpha}$.

Each tree starts within $2St$ of $x$ with gradient norm at most $V$.
Replacing its starting Hessian by $\nabla^2 f(x)$ therefore costs,
by \eqref{e:poly}, at most $64 M_p^\alpha tV S\, S_r^\alpha$.
These errors add because all subsequent root multipliers and their
prefixes are nonexpansive. The terms $S_r^\alpha$ grow by a factor
$4^\alpha\ge2$, so their sum is at most $2S^\alpha$.

\emph{Controlling the final gradient.}
The combined error is at most
\[
 (544+128)M_p^\alpha tV S^{1+\alpha}\le2\eta V .
\]
If a prefix first ends with norm $V>2t$, every step up to that
point starts with norm at most $2t$. The model gradient has norm
at most $t$, so the preceding estimate gives $V\le t+2\eta V$,
a contradiction. Hence $V=2t$ for every prefix and the error
is at most $4\eta t$. Summing the step lengths proves the
displacement bound in \eqref{e:block}. For $t=0$ the point stays fixed.

The endpoint argument of Lemma~\ref{lem:stability} now applies
with $M_3S^2t$ replaced by $\eta$. The displacement error is at
most $4\eta St$ and the inner product changes by at most
$4(2+4\eta)\eta St^2\le9\eta St^2$, proving~\eqref{e:support}.
\end{proof}

\section{A reference rule with known smoothness bounds}\label{sec:known}
We first choose a block length using known smoothness bounds.
Section~\ref{sec:unknown} adapts this choice to observed gradients.
Let $L>0$ bound the Hessian norm. For $p=3$ let $M_3$ be a Lipschitz
constant of the Hessian. For $3<p\le4$ let $M_p$ be the constant
in~\eqref{eq:highreg}. Set $\alpha=1/(p-2)$.
The corresponding first stepsize $h$ and error coefficient $K$ are
\begin{equation}\label{eq:constants}
 (h,K)=
 \begin{cases}
 (1/L,M_3) & p=3,\\
 (1/(4L),400 M_p^\alpha) & 3<p\le4 .
 \end{cases}
\end{equation}
At a block start $x$, let $t=\norm{\nabla f(x)}$. For a power of two
$n\ge2$, denote the stepsize sum of $\steps(n,h)$ by $S=h(n^2-1)/3$.
We write $S(n)$ when comparing block lengths. Lemmas~\ref{lem:stability} and~\ref{lem:higher}
require the error parameter $\eta$ to satisfy
\[
 \eta=KS^{1+\alpha}t\le10^{-4}.
\]
Under this condition both lemmas give \eqref{e:block} and
\eqref{e:support} on the relevant ball.

\subsection{From the block length to the rate}
Suppose $K>0$ and $t>0$. Set $b=1/(1+\alpha)=(p-2)/(p-1)$.
Solving the bound on $\eta$ for $S$ gives $S\le(10^{-4}/(Kt))^b$.
At small $t$ the largest admissible block therefore has stepsize sum
of order $t^{-b}$ and costs $O(t^{-b/2})$ steps.
If the final gradient norm is at least $t/2$, convexity and
\eqref{e:support} give a gap decrease of at least $St^2/20$.
Otherwise $t^{2-b}$ falls by a constant fraction and the gap can
increase by at most $9\eta St^2$. Both estimates involve $t^{2-b}$.

This suggests adding a multiple of $t^{2-b}$ to the gap. Starting
with a potential of order $Rt$, a decrease of order $t^{2-b}$
per block allows $O(t^{b-1})$ blocks at comparable gradient norms.
These blocks take $O(t^{-1+b/2})$ steps for fixed parameters.
Inverting this count gives the exponent $2/(2-b)=2-2/p$ for the gap.
The table gives the resulting orders for fixed $h,K>0$ as $t$ tends to zero.

\begin{center}\small
\begin{tabular}{@{}lccc@{}}
\toprule
Regularity & Order of $S$ as $t\downarrow0$ & Steps per block & Objective gap\\
\midrule
Lipschitz Hessian & $t^{-1/2}$ & $O(t^{-1/4})$ & $O(N^{-4/3})$\\
$1/2$-H\"older third derivative & $t^{-3/5}$ & $O(t^{-3/10})$ & $O(N^{-10/7})$\\
Lipschitz third derivative & $t^{-2/3}$ & $O(t^{-1/3})$ & $O(N^{-3/2})$\\
\bottomrule
\end{tabular}
\end{center}

\subsection{The algorithm}
The length suggested by the stability test diverges as $K$ tends
to zero. To obtain a guarantee even during the first few steps,
we start with one step and double $n$ after each completed block
while the test passes. After the first failure we choose the
length afresh at each block. A smaller threshold then limits the
total increase in distance to $x_*$. A single step of size $h$
is always allowed.

In every algorithm, query the gradient at $x_0$ and at every new
iterate. Reuse it in all tests and stop immediately if it vanishes.

\newcounter{algorithm}
\par\medskip\noindent\begin{minipage}{\linewidth}
\refstepcounter{algorithm}\label{alg:known}
\algstart{Algorithm \thealgorithm. Reference with known $L,M_p,p$\hfill\normalfont\small $(h,K)$ from \eqref{eq:constants}, \ $S(n)=h(n^2-1)/3$}
\lineof{0}{$x\gets x_0,\quad n\gets2,\quad\alpha\gets 1/(p-2)$}
\lineof{0}{\algword{while} $KS(n)^{1+\alpha}\norm{\nabla f(x)}\le10^{-4}$ \algword{do}}
\lineof{1.5}{\algword{for} $h_i$ \algword{in} $\steps(n,h)$ \algword{do}\quad $x\gets x-h_i\nabla f(x)$}
\lineof{1.5}{$n\gets 2n$}
\smallskip
\lineof{0}{\algword{repeat}}
\lineof{1.5}{$n\gets2$}
\lineof{1.5}{\algword{while} $KS(2n)^{1+\alpha}\norm{\nabla f(x)}\le10^{-12}$ \algword{do}\quad $n\gets2n$}
\lineof{1.5}{\algword{for} $h_i$ \algword{in} $\steps(n,h)$ \algword{do}\quad $x\gets x-h_i\nabla f(x)$}
\algend
\end{minipage}\par\smallskip
Only lines 3 and 8 take steps. Line 2 tests the current $n$.
Its first failure ends the doubling phase at the current point.
Line 7 tests the next doubling, so $n=2$ is always available.
For $K=0$, doubling continues indefinitely unless a gradient vanishes.

\begin{theorem}[Reference rule with known bounds]\label{th:known}
Let $3\le p\le4$ and $L>0$. Assume $\norm{\nabla^2 f}\le L$ on the
closed ball of radius $12R$ about $x_*$. For $p=3$ assume \eqref{eq:reg}
there. For $p>3$ assume \eqref{eq:highreg}.
All iterates of Algorithm~\ref{alg:known} lie in this ball.
For some universal $C$ and every $N\ge0$,
\begin{equation}\label{eq:main}
 f(x_N)-f_*+R\min_{0\le k\le N}\norm{\nabla f(x_k)}
 \le \frac{C LR^2}{(N+1)^2}
 \left[1+\bigl(M_p R^{p-2}(N+1)^2/L\bigr)^{1/p}\right].
\end{equation}
For $\delta>0$, the first query with $\norm{\nabla f(x_k)}\le\delta/12$
satisfies $f(x_k)-f_*\le R\delta$. It occurs within
\begin{equation}\label{eq:complex}
 C\left(1+\sqrt{L/\delta}\,
       \left[\sqrt R+R\,(M_p/\delta)^{1/(2p-2)}\right]\right)
\end{equation}
gradient evaluations. The rule uses neither $R$ nor the horizon
nor the target accuracy.
\end{theorem}

As long as $M_pR^{p-2}(N+1)^2\le L$, the bracket in
\eqref{eq:main} is at most two. The gap is then $O(LR^2/(N+1)^2)$.
For $M_p=0$ this holds at every iterate. The term involving $M_p$
decays as $(N+1)^{-2+2/p}$.

\subsection{Distance and gradient bounds during doubling}
\begin{lemma}\label{lem:doubling}
Under the assumptions of Theorem~\ref{th:known}, let $x$ be the point at
a test in line 2 and put $t=\norm{\nabla f(x)}$. Even at the first failure,
\begin{equation}\label{eq:doubling}
 \norm{x-x_*}\le3R/2,\qquad S(n)t\le5R .
\end{equation}
Every iterate during doubling is within $12R$ of $x_*$.
\end{lemma}
\begin{proof}
Initially $\norm{x_0-x_*}=R$ and $S(2)t=ht\le R$. Assume \eqref{eq:doubling}
holds at a passing test with stepsize sum $S$. While the prefix lies in
the ball, \eqref{e:block} bounds each gradient norm by $2t$.
The path length including the \emph{next} step is at most $2St\le10R$.
Since $3R/2+10R<12R$, induction from the empty prefix keeps
the entire block in the ball.

Let $r=\norm{x-x_*}$ be the starting distance and
$t^+=\norm{\nabla f(x^+)}$ the endpoint gradient norm.
To make $x_*$ a minimizer of the quadratic model at $x$, replace
the initial gradient by $\nabla^2 f(x)(x-x_*)$. The replacement error is at most
$2M_p^\alpha r^{1+\alpha}t^{1-\alpha}$ by~\eqref{e:taylor} applied
from $x$ to $x_*$. The modified model ends at distance
at most $r$ from $x_*$ with gradient norm at
most $r/(hn^2)$ by~\eqref{eq:sum}. Restoring the original input
changes each model gradient by at most the replacement error and
the displacement by at most $S$ times that error.

The actual gradients differ from those on the original model by
at most $4\eta t$. Using $S/(hn^2)\le1/3$ and $M_p^\alpha\le K$ gives
\[
 \max\{\norm{x^+-x_*}-r,\ St^+-r/3\}
 \le K S^\alpha\big[2r^{1+\alpha}(St)^{1-\alpha}+4(St)^2\big]
 \le110K S^\alpha R^2 .
\]
Indeed, by the induction hypothesis the bracket divided by $R^2$
is at most $100+2(3/2)^{1+\alpha}5^{1-\alpha}\le100+2(3/2)^{3/2}\sqrt5<110$.
Here $R>0$ since otherwise we stop immediately.
As $4<S(2n)/S(n)\le5$, positive values of $KS^\alpha R$ at least
double. While $KS^\alpha R\le10^{-3}$ the geometric sum bounds the
distance increase by $2\cdot110\cdot10^{-3}R=0.22R$, and
$St^+\le R/2+0.11R=0.61R$. For $K=0$ this covers all blocks.

When $KS^\alpha R>10^{-3}$, the test itself bounds the path length.
Each passing test gives $St\le10^{-4}/(KS^\alpha)<0.1R$.
By \eqref{e:block} we have $St^+\le1.0004\,St$. Since $KS^\alpha$
at least doubles, the total
remaining path length in this phase is at most
$2\cdot1.0004\cdot0.1R<0.21R$.
In both ranges $S(2n)t^+\le5R$ and the cumulative distance increase
is less than $R/2$. This closes the induction.
\end{proof}

\subsection{Progress after doubling}
When the test in line 2 first fails, $K>0$. Denote the gradient
norm at that point by $t_{\rm in}$. With $b=(p-2)/(p-1)$, set
$\lambda=(10^{-12}/K)^b$.
At a new block start with gradient norm $t>0$, line 7 passes exactly when
$S(2n)\le\lambda t^{-b}$. Multiplying the threshold by $t^2$
suggests the potential
\[
 \Phi(x)=f(x)-f_*+\lambda\norm{\nabla f(x)}^{2-b}.
\]
Write $\Phi_{\rm in}$ for its value at the switch.

\begin{lemma}\label{lem:progress}
Under the assumptions of Theorem~\ref{th:known}, each block in line 8 starts
at a point $x$ within $2R$ of $x_*$ with $\Phi(x)\le3Rt$, where
$t=\norm{\nabla f(x)}>0$. Its stepsize sum $S$ and endpoint $x^+$ satisfy
\begin{equation}\label{e:dec}
 S\ge\lambda t^{-b}/5,\qquad \Phi(x)-\Phi(x^+)\ge St^2/40 .
\end{equation}
At any prefix endpoint $w$ we have $\norm{w-x_*}\le4R$ and
$f(w)-f_*\le4\Phi(x)$.
\end{lemma}
\begin{proof}
The smaller threshold in line 7 makes the penalty small at the
switch. Let $S$ denote the sum for the candidate that failed line 2.
Then $KS^{1+\alpha}t_{\rm in}>10^{-4}$ and $St_{\rm in}\le5R$, giving
\begin{equation}\label{eq:entry}
 \lambda t_{\rm in}^{1-b}
 <10^{-8b}St_{\rm in}\le R/2000
\end{equation}
since $b\ge1/2$. At entry, convexity and Lemma~\ref{lem:doubling}
give $\Phi_{\rm in}\le2Rt_{\rm in}$.
As long as $\Phi(x)\le\Phi_{\rm in}$, the penalty divided by $t$
is at most $R$. Indeed, for $t\le2t_{\rm in}$ use \eqref{eq:entry}.
For larger $t$ use $\Phi(x)/t\le2Rt_{\rm in}/t$.
Thus $\Phi(x)\le3Rt$ whenever the distance is at most $2R$.

\emph{Progress from such a start.}
For the block in line 8, the next proposed sum $S(2n)$ exceeds
$\lambda t^{-b}$ and is at most $5S$. This gives the first bound
in \eqref{e:dec}. If $n=2$, the step $h\le1/L$ decreases $f$ by
at least $ht^2/2$. Averaging the Hessian over $[x_*,x]$ first
shows that the distance cannot increase, so the endpoint stays
in the ball. Averaging over the step then bounds the new gradient
norm by $t$.

For $n>2$ we have $S\le\lambda t^{-b}$, so $St\le R$ and
$\eta\le10^{-12}$. The confinement argument of
Lemma~\ref{lem:doubling} gives \eqref{e:block} and \eqref{e:support}.
Each prefix endpoint $w$ lies within $2St$ of $x$, and
$f(w)-f(x)\le\norm{\nabla f(w)}\norm{w-x}\le4St^2$.
Since $St^2$ is at most the penalty, $f(w)-f_*\le4\Phi(x)$.
If the final gradient norm is at least $t/2$, the objective drops
by at least $St^2/20$. The penalty is initially at most $5St^2$
and grows by a factor of at most $(1+4\eta)^{2-b}<1.001$.
Otherwise the penalty drops by at least $St^2/2$ while the
objective can increase by at most $9\eta St^2$. This proves
\eqref{e:dec} in both cases.

\emph{Distance induction.}
For each step $w=y-h_i\nabla f(y)$, convexity gives
\begin{equation}\label{eq:dist}
 \norm{w-x_*}^2\le\norm{y-x_*}^2-2h_i(f(y)-f_*)+h_i^2\norm{\nabla f(y)}^2 .
\end{equation}
We control the increase in squared distance by the decrease
$\Delta\Phi=\Phi(x)-\Phi(x^+)$. For $n>2$, sum \eqref{eq:dist}
and use \eqref{e:dec}, $S\le\lambda t^{-b}$ and $\Phi(x)\le3Rt$ to get
\[
 \norm{x^+-x_*}^2-\norm{x-x_*}^2
 \le4S^2t^2\le160S\Delta\Phi
 \le160\lambda(3R)^b\Phi(x)^{-b}\Delta\Phi .
\]
For $n=2$ the last upper bound holds directly by distance contraction.
Concavity turns the last expression into a telescoping bound since
\[
 \Phi(x)^{-b}\Delta\Phi
 \le \frac{\Phi(x)^{1-b}-\Phi(x^+)^{1-b}}{1-b}.
\]
Summing up to a first possible violation of the distance bound,
and using $1/(1-b)\le3$, $\Phi_{\rm in}\le2Rt_{\rm in}$ and
\eqref{eq:entry}, bounds the total increase by
\[
 480\lambda(3R)^b\Phi_{\rm in}^{1-b}
 \le 1440R\,\lambda t_{\rm in}^{1-b}\le0.72R^2 .
\]
The entry distance is at most $3R/2$, so the squared distance
remains below $4R^2$. This closes the induction.
\end{proof}

\subsection{Counting steps at every horizon}\label{sec:count}
\begin{proof}[Proof of Theorem~\ref{th:known}]
Here $\lesssim$ hides only numerical constants.
The claim at $N=0$ follows from $\norm{\nabla f(x_0)}\le LR$ and convexity.
Suppose $N\ge1$ and no gradient has vanished. We count the two
phases separately. If step $N$ is in a doubling block of parameter
$n$, then $N+1\le2n$. At the block start
$t\le5R/S(n)\le80LR/n^2$ by \eqref{eq:doubling}.
Gradients in the block are bounded by $2t$ and distances by $12R$.
Convexity gives the first term of \eqref{eq:main}.
If doubling accounts for at least $N/2$ steps and ends before
step $N$, the failed candidate satisfies $N+1\le4n$. The same bound on $t$ holds
there, and subsequent gaps are at most $4\Phi_{\rm in}\le8Rt_{\rm in}$.

Otherwise more than half the steps are in the second phase. Let $t_{\min}$
be the smallest starting gradient norm among second-phase blocks
contributing to the first $N$ steps. At a start attaining it,
$\Phi(x)\le3Rt_{\min}$. The potential decreases at block endpoints,
so Lemma~\ref{lem:progress} gives $f(x_N)-f_*\le12Rt_{\min}$
even inside the last block. To bound $t_{\min}$, count the steps
per unit decrease in $\Phi$. Include the whole planned block
containing step $N$, continuing by zero moves at stationarity.
We have $n-1\le\sqrt{12LS}$ and
\[
 \frac{n-1}{\Phi(x)-\Phi(x^+)}
 \le\frac{40\sqrt{12 L}}{\sqrt S\,t^2}
 \le 40\sqrt{60L/\lambda}\,t^{-2+b/2}.
\]
Group starts with $2^j t_{\min}\le t<2^{j+1}t_{\min}$, $j=0,1,\dots$.
The decreases of $\Phi$ in one group sum to at most its value at the first
such start, hence at most $6R\,2^jt_{\min}$. This holds even if a group is
visited several times. Since $\lambda^{-1/2}=10^{6b} K^{b/2}$, summing gives
\[
 N/2\lesssim\sqrt L K^{b/2} R
 \sum_{j\ge0}(2^jt_{\min})^{-1+b/2}
 \lesssim\sqrt L K^{b/2} R\, t_{\min}^{-1+b/2}.
\]
Using $2/(2-b)=2-2/p$, $\alpha b/(2-b)=1/p$ and \eqref{eq:constants} gives
\[
 t_{\min}\lesssim L^{1-1/p}M_p^{1/p}\bigl(R/(N+1)\bigr)^{2-2/p}.
\]
The smallest observed norm is at most $t_{\min}$, proving \eqref{eq:main}.
At stationarity the left side vanishes.
For $R>0$ divide by $R$ and make both terms at
most $\delta/24$ to obtain \eqref{eq:complex}. The bound on the
distance and convexity give the gap at that query.
For $R=0$ the starting point is optimal.
\end{proof}

\section{Adapting to unknown smoothness constants}\label{sec:unknown}
The only smoothness information we use is the order $3\le p\le4$. A Lipschitz
Hessian corresponds to $p=3$. For a H\"older continuous third
derivative, $p$ is three plus the H\"older exponent. The algorithm
chooses the base stepsize $h$ and block length from observed gradients.
It retains the rate $f(x_N)-f_*=O((N+1)^{-2+2/p})$.

In their experiments \citet*[Sections~1 and~5.1]{liu2026near} use
function decrease to adjust smoothness estimates. Their Theorem~16
uses supplied bounds. \citet{malitsky2020adaptive} use consecutive
gradients to adapt to local curvature without a line search. We use
the gradient difference on a short step to test the next long step.

We keep the block lengths suggested by Section~\ref{sec:known}.
At a block start $x$ set
$t=\norm{\nabla f(x)}$ and $b=(p-2)/(p-1)$. For small $t$ choose
a power of two $n\ge2$ of order $t^{-b/2}$. The $n-1$ steps have
sum $S=h(n^2-1)/3$ of order $ht^{-b}$. Recall $\alpha=1/(p-2)$
and $K$ from \eqref{eq:constants}. Since $b(1+\alpha)=1$, the powers
of $t$ cancel in $\eta=KS^{1+\alpha}t$. Reducing $h$ thus controls
the error uniformly at small $t$, with $\eta$ of order $Kh^{1+\alpha}$.
Only the proof uses $K$ and $\eta$.

\subsection{The tests}
\textbf{At every step.}
We interrupt the block whenever a new gradient norm exceeds $2t$.
Every executed step, including the one that triggers an interruption,
therefore starts with gradient norm at most $2t$. The path length
is at most $2St$. By \eqref{eq:dist}, the increase in squared distance
to $x_*$ is at most the sum of squared moves, hence at most $4S^2t^2$.
We can reserve this amount before starting the block.

\medskip\noindent\textbf{Changing the scale.}
Choose an initial scale $h_{\rm init}>0$ and a total budget $B>0$
for squared moves. A level consists of the blocks attempted at one scale.
The first level receives $B/4$. Each time we change level we halve
the scale and multiply the allocation by $3/4$. These allocations
sum to $B$. Section~\ref{sec:levels} shows that the budget needed at
a sufficiently small scale is at most a constant times $h$.
The allocations decrease more slowly than $h$, so finitely many
reductions suffice.

The current iterate is $y$. We save it as $x$ at the start of a
block and as $w$ just before each update. The level index $e$
counts reductions of $h$, starting at zero. The instruction \mbox{\nextlevel} exits the inner loops and
resumes at the current $y$ with the next allocation. Every update
is retained, and a zero gradient stops the method immediately.

\medskip\noindent\textbf{Before a long step.}
For a pair $h_-,h_+$ as in \eqref{eq:pair}, the short step takes
$w$ to $y=w-h_-\nabla f(w)$. We rescale the observed gradient change
to predict the change on the long step. We take that step only if
\begin{equation}\label{eq:guard}
 \frac{h_+}{h_-}\norm{\nabla f(w)-\nabla f(y)}\le8t .
\end{equation}
For each odd step $i\ge3$ in the block, line 11 uses
$h_-=h_{i-1}$ and $h_+=h_i$. Both gradients are already available.

\medskip\noindent\textbf{At the endpoint.}
Let $y$ denote the final point of the block. For small $t$ the
predicted decrease $St^2$ has order $ht^{2-b}$. We therefore use
$h$ as the coefficient of the gradient penalty in the potential
of Section~\ref{sec:known} and require
\begin{equation}\label{eq:check}
 \ip{\nabla f(y)}{x-y}
 +h\bigl(t^{2-b}-\norm{\nabla f(y)}^{2-b}\bigr)
 \ge \frac{ht^{2-b}}{1024}.
\end{equation}
By convexity, the first term bounds the objective decrease from
below. The second measures the change in the gradient penalty.

\par\medskip\noindent\begin{minipage}{\linewidth}
\refstepcounter{algorithm}\label{alg:adapt}
\algstart{Algorithm \thealgorithm. Adaptive scale with a given order\hfill\normalfont\small $3\le p\le4,\quad h_{\rm init},B>0$}
\lineof{0}{$y\gets x_0,\qquad b\gets(p-2)/(p-1)$}
\lineof{0}{\algword{for} $e=0,1,2,\ldots$ \algword{do}}
\lineof{1.5}{$h\gets h_{\rm init}\,2^{-e},\qquad \mathrm{budget}\gets (B/4)(3/4)^e$}
\lineof{1.5}{\algword{repeat}}
\lineof{3}{$x\gets y,\quad t\gets\norm{\nabla f(x)},\quad n\gets2$\qquad\algword{if} $t=0$ \algword{then stop}}
\lineof{3}{\algword{while} $(2n)^2 t^b\le1$ \algword{do}\quad $n\gets2n$}
\lineof{3}{$S\gets h(n^2-1)/3$}
\lineof{3}{\algword{if} $4S^2t^2>\mathrm{budget}$ \algword{then} \nextlevel}
\lineof{3}{$\mathrm{budget}\gets\mathrm{budget}-4S^2t^2$}
\lineof{3}{\algword{for} $h_i$ \algword{in} $\steps(n,h)$, $i=1,\ldots,n-1$ \algword{do}}
\lineof{4.5}{\algword{if} $i=3,5,\ldots$ \algword{and} the pair test \eqref{eq:guard} fails \algword{then} \nextlevel}
\lineof{4.5}{$w\gets y,\qquad y\gets y-h_i\nabla f(y)$}
\lineof{4.5}{\algword{if} $\norm{\nabla f(y)}>2t$ \algword{then} \nextlevel}
\lineof{3}{\algword{if} the endpoint test \eqref{eq:check} fails \algword{then} \nextlevel}
\algend
\end{minipage}\par\smallskip
Only line 12 updates the iterate. A block succeeds if it passes all tests.

\begin{theorem}[Adaptive scale with a given order]\label{th:adapt}
Choose an initial stepsize $h_{\rm init}>0$ and a budget $B>0$.
Set $D=\sqrt{R^2+B}$. For $p=3$ assume an $M_3$-Lipschitz Hessian
on the closed ball of radius $D$ about $x_*$. For $3<p\le4$ assume
a globally H\"older continuous third derivative with exponent $p-3$
and constant $M_p$. Algorithm~\ref{alg:adapt} stays in this ball.
For every $N\ge0$,
\begin{equation}\label{eq:adapt}
 f(x_N)-f_*+\norm{\nabla f(x_N)}^{p/(p-1)}+\min_{0\le k\le N}\norm{\nabla f(x_k)}
 \le C(N+1)^{-2+2/p} .
\end{equation}
The number of level changes is bounded and all stepsizes are
bounded away from zero. These bounds and $C$ depend only on
$p,D,B,h_{\rm init},M_p$ and $\norm{\nabla^2 f(x_*)}$.
\end{theorem}

For a $1/2$-H\"older continuous third derivative, $p=7/2$.
The gap and the smallest gradient norm through step $N$ are both
$O((N+1)^{-10/7})$. In \eqref{eq:adapt} the current gradient norm
is raised to the power $7/5$.

\subsection{Confinement and block size}
\begin{proof}[Proof of Theorem~\ref{th:adapt}]
We use $b=(p-2)/(p-1)$ from Algorithm~\ref{alg:adapt}, so
$2-b=p/(p-1)$. Summing~\eqref{eq:dist} gives
\[
 \norm{x_N-x_*}^2\le R^2+\sum_{k=0}^{N-1}\norm{x_{k+1}-x_k}^2
 \le R^2+B.
\]
The same argument puts the endpoint of a proposed long step
in the ball. Its starting gradient norm is at most $2t$ and the
block charge already covers the step. This lets us analyze the
pair test even when it prevents the update.

For the analysis take $L=1+2\norm{\nabla^2 f(x_*)}+2M_pD^{p-2}$.
For $p>3$, expand $\nabla^2 f(x_*\pm v)$ at $x_*$ for $\norm v\le D$.
The linear terms cancel in the sum and each remainder has norm
at most $M_pD^{p-2}/(p-2)$. Both Hessians are positive semidefinite,
so each has norm at most $L$. For $p=3$ use \eqref{eq:reg} directly.
Thus $t\le LD$. In the local version of Section~\ref{sec:direction}, fix
this $L$ before increasing $M_p$ for the error estimates.

From now on $\lesssim$ allows only the dependencies in Theorem~\ref{th:adapt}.
For $t>0$ the choice of $n$ gives
\begin{equation}\label{e:scales}
 ht^{-b}/16\le S\lesssim ht^{-b},\qquad n-1\lesssim t^{-b/2}.
\end{equation}
For $t^{-b/2}\ge2$, $n$ lies between $t^{-b/2}/2$ and $t^{-b/2}$, and
$n^2-1\ge3n^2/4$. Otherwise $S=h$ and we use $t\le LD$.
In particular $\eta=KS^{1+\alpha}t\lesssim h^{1+\alpha}$.

\subsection{Control of the long steps}\label{sec:guard}
We need the pair test to pass at small scales and to control
every long step we take at larger scales. At line 11 the short
step of size $h_-$ has taken $w$ to $y$. Both gradient norms
are at most $2t$. Let $G$ be the predicted
change on the left of \eqref{eq:guard}. For the analysis let
$z=y-h_+\nabla f(y)$ be the proposed endpoint and
$u=\norm{\nabla f(z)}/t$ its gradient norm relative to the starting norm.
The test uses stored gradients. If it passes, $z$ becomes the next
iterate and we evaluate its gradient. We claim
\begin{equation}\label{e:pair}
 \big|\,\norm{\nabla f(z)-\nabla f(y)}-G\,\big|
 \le h_- L G + 16\eta t\sqrt{2+u}.
\end{equation}
Compare $\nabla f(y)-\nabla f(z)$ with
$(h_+/h_-)(\nabla f(w)-\nabla f(y))$. Expanding at $y$, the linear
terms differ by $h_+\nabla^2 f(y)(\nabla f(y)-\nabla f(w))$,
of norm at most $h_-LG$. For the long step, the displacement and
gradient change are at most $2h_+t$ and $(2+u)t$. For the short step
they are at most $2h_-t$ and $4t$. Apply \eqref{e:taylor} and rescale
the short remainder by $h_+/h_-$. Since $h_\pm\le S$ and $M_p^\alpha\le K$,
the two remainders sum in norm to at most
\[
 \eta t\bigl[2^{2+\alpha}(2+u)^{1-\alpha}+2^{4-\alpha}\bigr]
 \le16\eta t\sqrt{2+u},
\]
since each term in brackets divided by $\sqrt{2+u}$ is at most eight
for $1/2\le\alpha\le1$. The reverse triangle inequality proves \eqref{e:pair}.

\emph{Sufficiently small scales.}
Take $h$ small enough that $hL\le1/4$ and $\eta\le10^{-5}$ uniformly.
The prefix estimate~\eqref{e:block} applies up to any first
interruption and also at the proposed point $z$. Hence
$u\le1+4\eta$ and \eqref{e:pair} gives
\[
 (1-h_-L)G\le\bigl[2(1+4\eta)+16\eta\sqrt{3+4\eta}\bigr]t<3t .
\]
Since $h_-L\le1/2$, we have $G<6t$. Thus the pair test passes,
and the prefix bound also rules out an interruption in line 13.

If the block ends at $x^+$ with $\norm{\nabla f(x^+)}\ge t/2$,
\eqref{e:support} gives an inner product of at least
$St^2/20\ge ht^{2-b}/320$. The penalty increases by at most
$8\eta ht^{2-b}$. Otherwise the penalty drops by at least
$ht^{2-b}/2$ and the inner product is at least $-9\eta St^2$.
Since $\eta St^2\lesssim h^{1+\alpha}ht^{2-b}$, both cases give
\eqref{eq:check} for sufficiently small $h$.

\emph{Control at any scale.}
For an executed long step, $G\le8t$. By \eqref{e:pair},
\[
 u\le 2+8(1+2h_{\rm init}L)+16\eta\sqrt{2+u}.
\]
Equation~\eqref{e:scales} bounds $\eta$ uniformly since $h\le h_{\rm init}$.
The right side grows only as $\sqrt u$, so $u$ is bounded.
For the initial and short steps the gradient norm at the endpoint
is at most $2(1+2h_{\rm init}L)t$ by smoothness. Thus each executed
prefix ends with norm $O(t)$, even if it triggers a level change.

\subsection{Finite adaptation and convergence}\label{sec:levels}
At a level with scale $h$ define
\[
 \Phi_h(x)=f(x)-f_*+h\norm{\nabla f(x)}^{2-b}.
\]
By convexity, $\Phi_h(x)\le(D+h_{\rm init}(LD)^{1-b})t$ at a block start. At an
executed prefix endpoint $z$ the path length is at most $2St$. By the last
bound in Section~\ref{sec:guard},
\[
 f(z)-f(x)\le\norm{\nabla f(z)}\norm{z-x}\lesssim ht^{2-b},
 \qquad \Phi_h(z)\lesssim\Phi_h(x).
\]
For a successful block from $x$ to $x^+$, write
$\Delta\Phi_h=\Phi_h(x)-\Phi_h(x^+)$ for the decrease. Convexity and
\eqref{eq:check} give $\Delta\Phi_h\ge ht^{2-b}/1024$. At a level change the
penalty at the retained point can only decrease.

\emph{Number of scale changes.}
We bound the total charge at one level by summing decreases of
$\Phi_h^{1-b}$. For consecutive successes at that level,
\[
 4S^2t^2\lesssim h^2 t^{2-2b}
 \lesssim h\,\Phi_h(x)^{-b}\Delta\Phi_h
 \le\frac{h}{1-b}\left(\Phi_h(x)^{1-b}-\Phi_h(x^+)^{1-b}\right)
\]
The middle estimate uses $\Phi_h(x)\lesssim t$ and the lower
bound on $\Delta\Phi_h$. Summing gives a total charge of $O(h)$
since $t\le LD$. The next charge is $O(h^2)$. The ratio of $h$
to the level's initial allowance is $(4h_{\rm init}/B)(2/3)^e$.
At all sufficiently high levels the next block therefore fits
after any number of successes. By
Section~\ref{sec:guard}, it must then succeed or reach stationarity. This gives
a uniform level bound even counting changes made without a gradient query.
Every stepsize is at least its level scale $h$ by construction,
so the uniform level bound gives a positive lower bound on stepsizes.

\emph{Counting at any horizon.}
Take $N\ge1$ before stationarity. Let $t_{\min}$ be the smallest starting
norm of blocks that contributed steps up to $N$. From a start attaining it,
the potential is at most a constant times $t_{\min}$ for the rest of the run.
Indeed, success decreases it, a partial or unsuccessful block costs at most a
constant factor, and only a bounded number of interruptions can occur.
The positive lower scale gives
\[
 f(x_N)-f_*+\norm{\nabla f(x_N)}^{2-b}\lesssim t_{\min}.
\]
Within one level, each success satisfies
$(n-1)/\Delta\Phi_h\lesssim t^{-2+b/2}$. As in Section~\ref{sec:count}, group by
$2^jt_{\min}\le t<2^{j+1}t_{\min}$ for $j=0,1,\ldots$.
The first potential in each group is $O(2^jt_{\min})$ and bounds
the sum of the decreases there. Summing the geometric series, successful
blocks use $O(t_{\min}^{-1+b/2})$ steps in total. At most one interrupted
or unfinished block per level contributes $O(t_{\min}^{-b/2})$ further steps.
Since $t_{\min}\le LD$ and $b<1$, this gives $N+1\lesssim t_{\min}^{-1+b/2}$.
Since $\min_{0\le k\le N}\norm{\nabla f(x_k)}\le t_{\min}$ and
$2/(2-b)=2-2/p$, inversion gives \eqref{eq:adapt}. Increase the constant
for $N=0$. At stationarity the left side vanishes.
\end{proof}

\section{Adapting to the order of smoothness}\label{sec:orderfree}
At a small starting gradient norm $t$, Algorithm~\ref{alg:adapt}
uses about $t^{-1/4}$ steps for a Lipschitz Hessian and $t^{-1/3}$
for a Lipschitz third derivative. We now choose between these lengths
without knowing which assumption holds. We first control the cost
of trying the longer block under the weaker assumption. Then we
add a single-step option for functions with a Lipschitz gradient.

\subsection{Choosing between two block lengths}
Mode 3 uses the block for a Lipschitz Hessian. Mode 4 uses the block
for a Lipschitz third derivative. Each mode starts with scale one.
Fix a budget $B>0$ for squared moves. For $i=3,4$ let $e_i$
count the reductions in mode $i$. Its scale is $s_i=2^{-e_i}$ and its allowance
at the start of that level is
$(B/8)(3/4)^{e_i}$.
Switching modes preserves the unused allowance of the inactive mode.
The sum of all allowances is at most $B$.

At a block start $x$ let $t=\norm{\nabla f(x)}$ and let $m$ be
the smallest such norm so far, including the current one.
We select mode 4 exactly when
\begin{equation}\label{eq:select}
 s_4 t\le m,\qquad t\le s_4^{12}.
\end{equation}
The first inequality limits the possible loss in terms of the
smallest starting norm. The second gives $s_4\ge t^{1/12}$.
This keeps the number of steps per unit decrease in mode 4
within the mode 3 bound, since $5/3+1/12=7/4$.

In mode $i$ the base stepsize is $h=s_i$ and the block length
uses $b=(i-2)/(i-1)$. We call Algorithm~\ref{alg:adapt} from the
current point $y$ with the remaining allowance of mode $i$.
The step index in that call is local. The selected mode $i$ and
starting norm $t$ stay fixed throughout the call.
On reaching a \emph{next level} instruction, return immediately with
an interruption and the point already reached. The caller handles
all scale changes. A zero gradient stops the whole algorithm.

\par\smallskip\noindent\begin{minipage}{\linewidth}
\refstepcounter{algorithm}\label{alg:orderfree}
\algstart{Algorithm \thealgorithm. Two modes for an unknown order\hfill\normalfont\small $B>0$}
\lineof{0}{$y\gets x_0,\quad m\gets+\infty,\quad e_3,e_4\gets0$}
\lineof{0}{Set both allowances to $B/8$. Use $s_i=2^{-e_i}$ throughout.}
\lineof{0}{\algword{repeat}}
\lineof{1.5}{$t\gets\norm{\nabla f(y)},\quad m\gets\min\{m,t\}$\qquad\algword{if} $t=0$ \algword{then stop}}
\lineof{1.5}{$i\gets4$ \algword{if} $s_4t\le m$ \algword{and} $t\le s_4^{12}$,\quad\algword{else} $i\gets3$}
\lineof{1.5}{Run lines 5--14 of Algorithm~\ref{alg:adapt} with $h=s_i$ and $b=(i-2)/(i-1)$.}
\lineof{1.5}{\algword{if} interrupted \algword{or} $(i=4\ \text{and}\ \norm{\nabla f(y)}>t)$ \algword{then}}
\lineof{3}{\algword{repeat}\quad $e_i\gets e_i+1$}
\lineof{3}{\algword{until} $i=3$ \algword{or} $s_4\norm{\nabla f(y)}\le m$}
\lineof{3}{Reset the budget of mode $i$ to $(B/8)(3/4)^{e_i}$.}
\algend
\end{minipage}\par\smallskip
We call either event on line 7 an interruption, including a completed
mode 4 block with increased gradient norm. All other completed blocks succeed.
In particular, success in mode 4 implies that the next block
also uses mode 4. Indeed, the norm has not increased, and if it
sets a new minimum then $s_4\le1$ gives the first test in
\eqref{eq:select}. All reductions retain the current iterate.

\begin{theorem}[Two modes for an unknown order]\label{th:orderfree}
Let $B>0$ and $D=\sqrt{R^2+B}$. All iterates of
Algorithm~\ref{alg:orderfree} lie within distance $D$ of $x_*$.
If the Hessian is $M_3$-Lipschitz on this ball, then for every $N\ge0$,
\begin{equation}\label{eq:order3}
 f(x_N)-f_*+\norm{\nabla f(x_N)}^{3/2}
       +\min_{0\le k\le N}\norm{\nabla f(x_k)}
 \le C_3(N+1)^{-4/3}.
\end{equation}
If the third derivative is globally $M_4$-Lipschitz, then for every $N\ge0$,
\begin{equation}\label{eq:order4}
 f(x_N)-f_*+\norm{\nabla f(x_N)}
 \le C_4(N+1)^{-3/2}.
\end{equation}
Each $C_i$ depends only on $B,D,M_i$ and $\norm{\nabla^2 f(x_*)}$.
Both bounds include steps that interrupt a block.
\end{theorem}

\subsection{Control of the gradient during a long block}
For mode 4 to keep its scale, line 7 requires the endpoint
gradient norm to be at most $t$. The factor $1+4\eta$ in
\eqref{e:block} permits a small increase. Appendix~\ref{app:relative}
proves the sharper estimate needed here.

\begin{lemma}[Gradient norm at the end of a block]\label{lem:endnorm}
Assume \eqref{eq:highreg} with $p=4$. Consider a complete block
$\steps(n,h)$ from $x$ to $x^+$, contained in a ball where
$\norm{\nabla^2 f}\le L$. Let $S$ be the sum of its stepsizes.
There is a numerical $c>0$ such that
\[
 hL\le1/4,\qquad \sqrt{M_4}\,S^{3/2}\norm{\nabla f(x)}\le c
 \quad\Longrightarrow\quad
 \norm{\nabla f(x^+)}\le\norm{\nabla f(x)}.
\]
\end{lemma}

\begin{proof}[Proof of Theorem~\ref{th:orderfree}]
We first bound the cost of a mode 4 attempt under the weaker
assumption. We then control the scales and count steps across
changes of mode.
At a block start $x$ in mode $i$ we use $t=\norm{\nabla f(x)}$,
$h=s_i$ and $b=(i-2)/(i-1)$. The planned block has $n-1$ steps
with sum $S=h(n^2-1)/3$.
In this proof the constants in $\lesssim$
have the dependencies in the theorem. The notation $\asymp$ means
that the bound holds in both directions.

By \eqref{eq:dist} and the total allowance, the iterates lie in the stated
ball, including each proposed endpoint covered by a block charge.
As in Section~\ref{sec:unknown}, the Hessian and gradient are bounded there.
Under the stronger assumption, \eqref{e:dir} and polarization give
a bound on the third derivative there in terms of $M_4$ and the Hessian
bound. Thus the Lipschitz Hessian analysis applies in both cases.
By \eqref{e:scales},
\[
 S\asymp ht^{-b},\qquad n-1\lesssim t^{-b/2}.
\]
In mode 3, Section~\ref{sec:guard} gives $\norm{\nabla f(y)}\lesssim t$ at every
prefix endpoint $y$, and all gradient tests pass for sufficiently small
$h$. This also holds in mode 4 under the stronger assumption, using
Lemma~\ref{lem:endnorm} for the last test since
$\sqrt{M_4}S^{3/2}t\lesssim h^{3/2}$.

In a mode 4 block with only a Lipschitz Hessian, the parameter
$\eta=M_3 S^2t$ can grow as $t$ decreases. Return to the Taylor
remainders in the proof of \eqref{e:pair}. At $\alpha=1$ their
sum is at most $16 M_3 S^2t^2$, independently of the proposed
endpoint gradient. Thus the pair test gives
\[
 \norm{\nabla f(y)}\lesssim t+S^2t^2\lesssim h^2t^{2/3}
\]
at the endpoint of a long step, including one that interrupts the block.
The initial step and each short step satisfy the same bound by smoothness.
The last inequality uses $S\lesssim ht^{-2/3}$ and
$t^{1/3}\le h^4\le h^2$ by \eqref{eq:select}.
Since $\norm{y-x}\le2St$, convexity yields for every prefix
\begin{equation}\label{eq:wrong}
 f(y)-f(x)\le 2St\,\norm{\nabla f(y)}\lesssim h^3t,\qquad
 \norm{\nabla f(y)}^{3/2}\lesssim h^3t .
\end{equation}
This is the cost of using the longer block when its regularity
assumption may fail.

\subsection{Controlling the scales}
At a fixed level of mode $i$, set $h=s_i$ and $b=(i-2)/(i-1)$.
The potential $\Phi_h(x)=f(x)-f_*+h\norm{\nabla f(x)}^{2-b}$ of
Section~\ref{sec:levels} satisfies $\Phi_h(x)\lesssim t$.
By \eqref{eq:check}, a successful block from $x$ to $x^+$ gives
$\Delta\Phi_h=\Phi_h(x)-\Phi_h(x^+)\ge ht^{2-b}/1024$.
By the charge estimate in Section~\ref{sec:levels}, a run of
consecutive successes starting at $u$ uses at most
$Ch\Phi_h(u)^{1-b}$ of its allowance. The next charge is $O(h^2)$.

At one level of mode 3 there may be several such runs.
Apart from the first, each starts after an interruption of mode 4.
If the interrupted block started at $x$ with gradient norm $t$
and scale $s_4$, then $f(x)-f_*\le Dt$. By \eqref{eq:wrong}, the
mode 3 potential at the return point $u$ satisfies
$\Phi_h(u)\lesssim t\le s_4^{12}$. The values of $s_4$ at these
interruptions decrease at least geometrically. Hence the sum of
$\Phi_h(u)^{1/2}$ over the runs is bounded. The entire level uses
$O(s_3)$ of its allowance. The allowance divided by $s_3$ grows
as $(3/2)^{e_3}$. At sufficiently small scales the allowance suffices
and all gradient tests pass. The number of mode 3 interruptions
is bounded, so $s_3$ stays bounded away from zero.

Under the stronger assumption the same conclusion holds for $s_4$.
Each level of mode 4 contains at most one run, by the observation
after Algorithm~\ref{alg:orderfree}. At an interruption $\norm{\nabla f(y)}\lesssim t$
and the old scale satisfies $s_4t\le m$. Only boundedly many halvings
are needed in lines 8--9, so even a reduction that skips several levels
leaves $s_4$ bounded away from zero. Under either assumption, at a
fixed nonstationary point only finitely many interruptions without an
update are possible, since $t\le s_4^{12}$ is needed to select mode 4.

\subsection{Counting steps in the two modes}
We first bound the total decrease available across both modes.
Fix $z>0$ and a block start with gradient norm at most $2z$.
The potential there is $O(z)$ and from then on $m\le2z$.
On entering mode 4 at scale $h$ the new penalty satisfies
$ht^{4/3}\le 2zh^4$ by \eqref{eq:select}.
At an interruption of mode 4 the increase in the gap and the
mode 3 penalty at the new point are both $O(zh^2)$ by \eqref{eq:wrong}.
If the next block again uses mode 4, we charge its entry separately.
All these costs sum to $O(z)$ over distinct, geometrically decreasing
mode 4 scales. On a mode 3 interruption, the potential can grow by
at most a constant factor, as in Section~\ref{sec:levels}.
There are only boundedly many such factors.

At each later block start, the current potential and the sum of
successful decreases since the chosen start are both $O(z)$. Indeed,
adding the accumulated decreases to the potential preserves the
same additive and multiplicative bounds. To control an intermediate
iterate $y$ in mode 3, use the positive lower bound on $s_3$ and
the prefix estimate of Section~\ref{sec:levels}. In mode 4 apply
\eqref{eq:wrong} directly. In either case
\begin{equation}\label{eq:tailfree}
 f(y)-f_*+\norm{\nabla f(y)}^{3/2}\lesssim z .
\end{equation}

Group block starts by $z\le t<2z$ for $z>0$. On a success the number of steps
per unit decrease is bounded by
\[
 \frac{n-1}{\Delta\Phi_h}\lesssim
 \begin{cases}
 t^{-7/4} &\text{in mode 3},\\
 h^{-1}t^{-5/3}\le t^{-7/4} &\text{in mode 4}.
 \end{cases}
\]
Here $h\ge t^{1/12}$ in mode 4. From the first visit to the group,
the decreases sum to $O(z)$, so its successes take $O(z^{-3/4})$ steps.
In mode 4 at most $O(1+\max\{0,\log(1/z)\})$ interruptions start in
this group, since $h\ge z^{1/12}$. Each costs $O(z^{-1/3})$ steps.
Mode 3 has boundedly many interruptions, each costing $O(z^{-1/4})$.
Including a final unfinished block, the same total $O(z^{-3/4})$
therefore suffices, since $t$ is bounded.

For $N\ge1$ before stationarity, let $t_{\min}$ be the least starting
norm of blocks contributing steps through update $N$.
Summing over $z=2^j t_{\min}$, $j\ge0$, gives $N+1\lesssim t_{\min}^{-3/4}$.
Apply \eqref{eq:tailfree} from a start attaining $t_{\min}$ and use
$\min_{0\le k\le N}\norm{\nabla f(x_k)}\le t_{\min}$. This proves \eqref{eq:order3}.

\medskip\noindent\textbf{Under a Lipschitz third derivative.}
Both scales now have positive lower bounds. We show that only
a bounded number of steps use mode 3. At the initial selection,
mode 3 requires $t>1$. Just after an interruption of mode 4, the first
test in \eqref{eq:select} holds by lines 8--9, even after updating $m$.
Hence a return to mode 3 implies $t>s_4^{12}$ and $m\ge s_4t>s_4^{13}$.
During this run $s_4$ stays fixed. A new minimum at most $s_4^{12}$
immediately selects mode~4. Thus $m\ge s_4^{13}$ at each mode 3
start, so the starting norms in mode~3 are bounded away from zero.
The number of runs is bounded by the number of interruptions plus one.
On each run every success decreases a bounded potential by at least
a fixed positive amount. Mode 3 therefore takes only boundedly many steps.

For mode 4 the step count per unit decrease is now $O(t^{-5/3})$.
The same grouping gives $O(z^{-2/3})$ steps per group, including
interruptions and a possible final prefix. Hence
$N+1\lesssim t_{\min}^{-2/3}$. After reaching $t_{\min}$, successful blocks
in mode 4 never increase the endpoint norm. Every interruption,
every mode 3 block and the last prefix multiply it by at most
a constant, and there are only boundedly many of them. Thus
$\norm{\nabla f(x_N)}\lesssim t_{\min}$. The bound
$f(x_N)-f_*\le D\norm{\nabla f(x_N)}$ proves \eqref{eq:order4}.
The initial and stationary cases follow directly.
\end{proof}

\subsection{A single rule for all three classes}\label{sec:allthree}
To cover functions with a Lipschitz gradient, Algorithm~\ref{alg:three}
adds a single gradient step in mode 2. It retains the two types of
blocks from Algorithm~\ref{alg:orderfree} and replaces \eqref{eq:select}
by tests within epochs of $T=1,2,4,8,\ldots$ updates. In modes 3
and 4 we limit the path length per block to order $T^{-1/2}$.
Together with the bound on the starting norm, this limits any
increase in the objective to $O(T^{-1})$, even on failure.

\medskip\noindent\textbf{Block selection and tests.}
Each mode $i$ starts at level $e_i=0$ with scale $s_i=2^{-e_i}$. For a given $B>0$,
allocate $(B/12)(3/4)^{e_i}$ to each new level of each of the three
modes. Levels and unspent allowances persist across epoch boundaries.
At a block start $x$, set $t=\norm{\nabla f(x)}$ and stop if $t=0$.
Choose the first applicable row. In modes 3 and 4 the exponent $b$
determines the block length $n-1$.
\begin{center}\small
\begin{tabular}{@{}cll@{}}
\toprule
Mode & Condition & Steps\\
\midrule
4 & $t\le T^{-1}$ and $s_4\ge T^{-1/12}$ &
 $\steps(n,s_4)$ with $b=2/3$\\
3 & $t\le T^{-1/2}$ and $s_3\ge T^{-1/4}$ &
 $\steps(n,s_3)$ with $b=1/2$\\
2 & Always & One step of size $s_2$\\
\bottomrule
\end{tabular}
\end{center}
Set $h=s_i$ and denote the sum of the planned stepsizes by $S$,
so $S=h$ in mode 2.
In modes 3 and 4 set the threshold for doubling to
\[
 U=\min\{t^{-b},T^{-1/2}/t\}.
\]
Choose the largest power of two $n\ge2$ with $n^2\le U$.
If $U<4$, take $n=2$. Since $U\ge1$, \eqref{eq:sum} gives in both cases
\begin{equation}\label{three:size}
 hU/16\le S\le hU,\qquad n-1\le 2\sqrt U,\qquad St\le h/\sqrt T .
\end{equation}

In mode 2, take the step from $x$ to $y$ and then check
\[
 \norm{\nabla f(y)}\le t,\qquad \ip{\nabla f(y)}{x-y}\ge ht^2/2.
\]
In modes 3 and 4 keep $t$ fixed and let $y$ denote the current iterate.
Apply \eqref{eq:guard} before steps $3,5,\ldots$ in the block and
require $\norm{\nabla f(y)}\le2t$ after each step.
At the end of a full block, evaluate each penalty $\rho$ on the
starting and final gradient norms. For a norm $v$, mode 3 tests both
$\rho(v)=\min\{v^{3/2},T^{-1/2}v\}$ and $\rho(v)=v^{3/2}$.
The first penalty controls losses under a Lipschitz gradient.
The second gives the sharper rate under a Lipschitz Hessian.
Mode 4 uses $\rho(v)=v^{4/3}$ and also requires $\norm{\nabla f(y)}\le t$.
For each penalty the endpoint test is
\begin{equation}\label{three:test}
 \ip{\nabla f(y)}{x-y}+h\big(\rho(t)-\rho(\norm{\nabla f(y)})\big)\ge St^2/1024 .
\end{equation}

\par\smallskip\noindent\begin{minipage}{\linewidth}
\refstepcounter{algorithm}\label{alg:three}
\algstart{Algorithm \thealgorithm. Three modes for an unknown order\hfill\normalfont\small $B>0$}
\lineof{0}{Start at $x_0$ with all levels zero and allowances $B/12$.}
\lineof{0}{\algword{for} $T=1,2,4,\ldots$ \algword{do}}
\lineof{1.5}{\algword{while} fewer than $T$ updates have been made in this epoch \algword{do}}
\lineof{3}{Choose mode $i$ and its list from the first applicable row above.}
\lineof{3}{Deduct $4S^2t^2$ from the allowance of mode $i$ if available. Otherwise fail.}
\lineof{3}{If charged, follow the list until a test fails or the list or epoch ends.}
\lineof{3}{\algword{if} failure \algword{then} set $e_i\gets e_i+1$ and renew that mode's allowance.}
\algend
\end{minipage}\par\smallskip
Insufficient allowance causes failure without an update. A failed
test ends the attempt immediately. Retain every update and stop at
any zero gradient. Apply all tests due on the final step of the
epoch, including the endpoint tests if the list ends there. For
an unfinished list with no failure, discard the unexecuted steps
and keep the full charge and the same level.
An epoch therefore goes from $x_{T-1}$ to $x_{2T-1}$.
A success means a completed list passing all tests. A success in
mode 4 retains that mode for the next block of the same epoch.

\begin{theorem}[Three modes for an unknown order]\label{th:three}
Let $f$ be convex and differentiable with minimizer $x_*$.
All iterates of Algorithm~\ref{alg:three} lie in the closed ball
of radius $D=\sqrt{R^2+B}$ about $x_*$. For $p=2$ assume a Lipschitz
gradient on this ball, for $p=3$ a Lipschitz Hessian on the ball and
for $p=4$ a globally Lipschitz third derivative. For every $N\ge0$,
\begin{align*}
 f(x_N)-f_*+\min_{0\le k\le N}\norm{\nabla f(x_k)}
 &\le C_2(N+1)^{-1} && (p=2),\\
 f(x_N)-f_*+\norm{\nabla f(x_N)}^{3/2}+\min_{0\le k\le N}\norm{\nabla f(x_k)}
 &\le C_3(N+1)^{-4/3} && (p=3),\\
 f(x_N)-f_*+\norm{\nabla f(x_N)}
 &\le C_4(N+1)^{-3/2} && (p=4).
\end{align*}
The constants depend only on $B,R$, the corresponding Lipschitz
constant and, in the last two cases, $\norm{\nabla^2 f(x_*)}$.
\end{theorem}

\noindent
The proof in Appendix~\ref{app:three} bounds the effect of an
interruption in each mode and counts the updates in an epoch.

\needspace{12\baselineskip}\section{Limitations of the deterministic rules}\label{sec:discussion}
\subsection{Nonmonotone steps}\label{sec:nonmono}
Algorithms~\ref{alg:known} and~\ref{alg:adapt} can increase both the objective and the distance
to the minimizer on a single step. Consider the quadratic
\[
 f(x,y)=\tfrac12 x^2+\tfrac38 y^2
 \qquad\text{with starting point } (0,2^{-12}).
\]
Take $p=3$, $L=1$ and $M_3=0$. Algorithm~\ref{alg:known} reaches $n=8$
by doubling. Algorithm~\ref{alg:adapt} with $h_{\rm init}=B=1$
starts with $n=8$ because its initial gradient norm is
$(3/4)2^{-12}$. The budget charge is below $1/4$ since $S=21$.
Every prefix has gradient norm at most the starting norm.
For each pair starting at $w$ with second stepsize $h_+$,
the left side of \eqref{eq:guard} is $(3/4)h_+\norm{\nabla f(w)}$.
The test passes since $h_+\le4+2\sqrt2<8$.

In both runs the first step of size $4+2\sqrt2$ acts on a nonzero
second coordinate. All preceding stepsizes are among
$1,2,4-2\sqrt2$, none of which annihilates that coordinate.
This step multiplies its magnitude by
\[
 \left|1-\tfrac34(4+2\sqrt2)\right|=2+\tfrac32\sqrt2>4 .
\]
Thus the fifth step of this block increases the objective by a
factor of $17/2+6\sqrt2\approx16.99$. The objective still lies
below its value at the block start.

\subsection{A decrease in local curvature}\label{sec:localdrop}
The scales in Algorithm~\ref{alg:three} can only decrease.
The following example quantifies the delay when the local
curvature drops. For $0<\mu<1/16$ take
\[
 f(x)=\frac{\mu x^2}{2}+\frac{3-4\mu}{8}\max\{x-1,0\}^4,
 \qquad x_0=2,\quad B=120.
\]
The third derivative is globally $9$-Lipschitz. Since $f'(2)=3/2$,
the first epoch uses mode 2 with stepsize one. The charge is $9\le B/12$.
At $x_1=1/2$ the curvature has fallen from $9/2-5\mu$ to $\mu$.
The new gradient norm is $\mu/2$, so the norm test passes.
The second test fails since $f'(x_1)(x_0-x_1)=3\mu/4<9/8$.
The algorithm keeps $x_1$, halves $s_2$ and leaves $s_3=s_4=1$.

From $x_1$ onward, consider a block starting at $x\in(1/4,1/2]$.
Its starting norm $t=\mu x$ lies in $(\mu/4,\mu/2]$.
Let $S$ be its planned stepsize sum. In modes 3 and 4, \eqref{three:size}
gives $S\le(4/\mu)^{2/3}<1/\mu$. In mode 2, $S=s_2\le1/2$.
Thus each step keeps the point positive and decreases it, proving
the same bounds on $t$ until the first crossing of $1/4$.

For any executed prefix of $q$ steps up to the crossing, the
stepsizes sum to at most $4q^2/3$. On entering a tree of degree $r$,
the preceding trees have used $r-1$ steps. Thus $r\le q$, and
the sum through that tree is at most $(4r^2-1)/3$ by \eqref{eq:sum}.
The bound also holds for a single step in mode 2.
The choice of $n$ gives $q\le(4/\mu)^{1/3}$, also for a one-step
block. Since each gradient norm is at most $\mu/2$, the displacement
is at most $2\mu q^2/3=O(q\mu^{2/3})$. Summing over the executed blocks and the final
prefix shows that halving the distance from $x_1$ to zero takes
$\Omega(\mu^{-2/3})$ further steps.

\needspace{8\baselineskip}\subsection{Current and minimum gradient norms}
For Algorithm~\ref{alg:orderfree}, the $O(N^{-4/3})$ rate in
\eqref{eq:order3} for the smallest gradient norm need not hold
for the current norm. In this example the gradient stays constant
until one long step crosses into a region of positive curvature.

Take a large power of two $n$, set $B=1$ and consider $J=4n$ blocks.
At scale one the stepsize sum in $\steps(n,1)$ is $S=(n^2-1)/3$
and the last stepsize is
$h_{n-1}=1/\sin^2(\pi/n)$, by following the rightmost path of the last tree.
Choose the starting gradient $t>0$ as the unique solution of
\[
 (JS-h_{n-1}/2)t+\sqrt{2t}=1.
\]
Set $u=\sqrt{2t}$ and define a univariate function by
\[
 f(0)=0,\quad f'(u)=t,\quad f''(x)=\min\{1,\max\{0,u-x\}\}.
\]
Then $f'(0)=0$ and the Hessian is $1$-Lipschitz. Start at $x_0=1$.
The gradient equals $t$ on $[u,\infty)$. Since $t\sim 3/(4n^3)$,
we have $1/4<n^2t^{2/3}<1$ for large $n$. Thus the algorithm selects
mode 4 at scale one with this $n$ while the iterates stay in that interval.
All pair tests there have zero left side. At the end of each of
the first $J-1$ blocks the left side of \eqref{eq:check} is
$St^2\ge t^{4/3}/1024$, and $4JS^2t^2=O(1/n)<1/8$.

The last step of block $J$ takes the point from $u+h_{n-1}t/2$ to $u-h_{n-1}t/2$.
Indeed these positions follow from the equation defining $t$, so all
earlier steps stay in the constant-gradient region. Since $h_{n-1}t/2=O(1/n)<1$
for large $n$, integrating $f''(x)=u-x$ from $u-h_{n-1}t/2$ to $u$ gives,
at $N=J(n-1)$,
\[
 |f'(x_N)|=|t-(h_{n-1}t)^2/8|=\Theta(n^{-2})=\Theta(N^{-1}).
\]
The norm test fails at this point. The algorithm retains the update.
Adding $y^2/2$ with $y_0=0$ fixes the Hessian norm at the minimizer
at one, while $R$, $B$ and $M_3$ also remain fixed. Hence a uniform
$O(N^{-4/3})$ bound for the current gradient norm is impossible
for Algorithm~\ref{alg:orderfree}. The sharp exponent for its current
gradient norm remains open.

\subsection{The initial step and the cost of adaptation}\label{sec:initcost}
A bound of the form \eqref{eq:main} with a universal constant at
every iterate requires some initial scale information. Take
$f(x)=a x^2/2+x$ with $a>0$ and $x_0=0$. The first gradient is
always one. Without $L$ or $R$, the
first stepsize $h>0$ is independent of $a$. Here $L=a$, $R=1/a$
and $M_3=0$. At the first iterate,
\[
 f(-h)-f_*=\frac{(ah-1)^2}{2a},
 \qquad \frac{C LR^2}{(1+1)^2}=\frac{C}{4a}.
\]
Their ratio is unbounded as $a$ grows. The same obstruction holds
in expectation for random $h$, since $h$ exceeds some fixed positive
number with positive probability.

Quantifying the initialization cost in~\eqref{eq:main} remains open.
One goal is a single deterministic rule with
$f(x_N)-f_*=O(N^{-2+2/p})$ for every $p\in[3,4]$ without knowing $p$.
Another is a rule for a Lipschitz Hessian with
$\norm{\nabla f(x_N)}=O(N^{-4/3})$.
Section~\ref{sec:limits} gives the restrictions that such a gradient
bound imposes on the objective gap.

The polynomial bound in Section~\ref{sec:higher} and the split
inequality~\eqref{e:slack} both use $\alpha=1/(p-2)\ge1/2$. Extending the argument to higher orders would
also require a different treatment of the Taylor error. For
$f(x)=x^4/24$ the fourth derivative is constant. The error in
linearizing $f'$ at $x=1$ with displacement $d$ equals
$d^2/2+d^3/6$. A bound on this error that vanishes with the
Lipschitz constant of the fourth derivative is therefore impossible.

\needspace{9\baselineskip}\section{Faster deterministic rates for a given order}\label{sec:given}

Algorithm~\ref{alg:adapt} ends a block when a test interrupts the
planned sequence. If we know which derivative is Lipschitz, we can
use the remaining stepsize sum to build shorter sequences suited to
the observed gradients. This improves the rate from $O(N^{-4/3})$
to $O(N^{-20259/14009})$ for a Lipschitz Hessian and from
$O(N^{-3/2})$ to $O(N^{-8/5})$ for a Lipschitz third derivative.

\subsection{Choosing a sequence from the starting gradient}

Fix the smoothness order $p\in\{3,4\}$. We first work with a
normalized objective $\phi$. Its gradient and
derivative of order $p-1$ have Lipschitz constants at most $1/16$.
We set $\min\phi=0$ for the analysis. The initial distance to a
minimizer is at most one.
Section~\ref{sec:giventransfer} gives the scaling rule for unknown bounds.

Let $X$ be the starting point of an outer block in these coordinates
and let $t=\norm{\nabla\phi(X)}$. The \emph{mass} $M$ of the block
is the sum of its stepsizes, including one unit
reserved for the final step. Fix a small numerical cutoff $t_0>0$.
For $t>t_0$ take one unit step. For $0<t\le t_0$ choose
\[
 M=t^{-1+1/p},\qquad Mt=t^{1/p}.
\]
If the gradient were constant, the block would move a distance
$Mt$. On an actual trajectory the gradient can change substantially.
The construction keeps the displacement of every prefix within a
constant times $Mt$. This explains the choice of $M$. On this scale the Taylor remainder
in the objective is $O((Mt)^p)=O(t)$, the size of the gap we allow
inside the block. The remaining task is to cover the prescribed
stepsize sum in as few updates as possible.

\medskip\noindent\textbf{A Lipschitz third derivative.}
For $p=4$ we start with a recursive block of mass $M=t^{-3/4}$.
Each call reserves part of its mass for a left subblock. The middle
sequence uses the polynomial construction of Appendix~\ref{sec:local}
with extra short sequences on each side of a long step. Tests on
the observed gradients control the movement and the next long step.
When a test fails, the right subblock receives the remaining mass.
An early interruption makes this right subblock more expensive.
The comparison in~\eqref{eq:guard-join} bounds the extra work
in terms of the decrease in squared gradient norm.

To count the updates, group together all blocks whose initial
gradient norms lie in $[s,2s)$ for a fixed $s>0$. There are
$O(s^{-1/4})$ such blocks. Each costs $O(\sqrt M)=O(s^{-3/8})$
updates before we account for interruptions. The
additional cost summed over this range is $O(s^{1/2}s^{-9/8})$
by Appendix~\ref{sec:guarded}. Thus the total is
\[
 O(s^{-1/4}s^{-3/8}+s^{1/2}s^{-9/8})=O(s^{-5/8}).
\]

\medskip\noindent\textbf{A Lipschitz Hessian.}
At $p=3$ the Taylor error after a long step is larger. Before a long
step the rule can use a reset list to reduce the effect of high
curvature on the final gradient. In each round of this list the
Fej\'er blocks get shorter. The stepsize sums increase from round
to round (Appendices~\ref{sec:round} and~\ref{sec:leaf}).
The rule also decides after two
subblocks whether to run a third, using the gradients and the number
of steps already taken. It keeps the total mass of the outer block
equal to $t^{-2/3}$. The split in Appendix~\ref{sec:cubic} sets the
mass threshold for switching to the movement tests. At the switch, the mass
is at least a constant times $t^{-11006/20259}$. For blocks with initial gradient norms
in $[s,2s)$, the total number of steps is $O(s^{-14009/20259})$.

\subsection{Unknown scales and recovery}\label{sec:giventransfer}
A change of scale can interrupt a block at a point with a large
gradient. Starting a fresh run there would make the next block
depend on this temporary increase. We save the start of the
interrupted block and begin recovery from the current iterate. Recovery
succeeds only if the final gradient norm is at most three times the
saved norm, both measured in the new units, and all its tests pass. The procedure uses
no gradient evaluations away from the trajectory.

For starting norms in $[s,2s)$, write $\beta$ for the exponent in
the update count $O(s^{-\beta})$. Thus $\beta=14009/20259$ for a
Lipschitz Hessian and $\beta=5/8$ for a Lipschitz third derivative.
The sum of these counts over dyadic ranges down to $t$ is
$O(t^{-\beta})$. This motivates a test on the elapsed time and
the gradient norm at the start of the current block.

At level $j=1,2,\ldots$ the coordinate scale is $B=2^{j^2}$.
For an original point $x$ use $y=x/B$ and
$\nabla\phi(y)=\nabla f(x)/(16B^{p-1/2})$.
The normalized stepsize $h$ corresponds to $h/(16B^{p-3/2})$
for the original objective.

For a fresh run let $u$ be its initial gradient norm and $n$ its
update count, initially zero. At each block start $X$ require
$t=\norm{\nabla\phi(X)}\le1$. Before each update require $(n+1)t^\beta\le j$.
At block end, with new norm $s$ and updated count $n$, check
$s\le\min\{1,ju\}$ and $(n+1)s^\beta\le j$. These tests cover the
case where the next block fails before its first step. Apply the
common tests in Appendix~\ref{app:tests} throughout. An internal
interruption can redistribute mass within the block. An outer failure
ends the level.

The auxiliary constants in Appendices~\ref{sec:guarded}--\ref{sec:cubic}
are fixed once for the given order, independently of the objective.
The estimates there hold for all sufficiently small cutoffs $t_0$.
At every level, apply the internal checks first. For a step requested
by the resulting list, apply the outer pretests before taking the step
and the outer posttests immediately afterwards. Stop at a zero
gradient before any further test.

\needspace{31\baselineskip}
\par\smallskip\noindent\begin{minipage}{\linewidth}
\refstepcounter{algorithm}\label{alg:given}
\algstart{Algorithm \thealgorithm. Recursive blocks with a given order\hfill\normalfont\small $p\in\{3,4\}$}
\lineof{0}{Start at $x_0$ with no saved block. Stop at any zero gradient.}
\lineof{0}{\algword{for} $j=1,2,\ldots$ \algword{do}}
\lineof{1.5}{Rescale the current iterate, the saved point if present and their gradients.}
\lineof{1.5}{\algword{if} a block is saved \algword{then} run the recovery in Appendix~\ref{app:transfer}.}
\lineof{1.5}{\algword{if} recovery fails \algword{then} keep both points and go to the next level.}
\lineof{1.5}{Start a fresh run here. Set $n\gets0$ and $u$ to the current gradient norm.}
\lineof{1.5}{\algword{repeat}}
\lineof{3}{Save the current iterate as $X$ and its gradient. Set $t=\norm{\nabla\phi(X)}$.}
\lineof{3}{\algword{if} $t>t_0$ \algword{then} take one unit step.}
\lineof{3}{\algword{else} use mass $t^{-1+1/p}$ as in Appendix~\ref{sec:cubic} ($p=3$) or~\ref{sec:guarded} ($p=4$).}
\lineof{1.5}{\algword{until} an outer test fails. Keep the current iterate and the last saved $X$.}
\algend
\end{minipage}\par\smallskip
A failed outer test cancels only an unexecuted step. Keep all
updates, including the one that triggered a failure. Check
\eqref{trans:end} before replacing $X$ on line 8. A failed recovery
keeps its last iterate and the same saved block start.

\begin{theorem}[Recursive blocks with a given order]\label{th:given}
Let $f$ be convex with a minimizer $x_*$. The method is given $p=3$
for a globally $M_3$-Lipschitz Hessian or $p=4$ for a globally
$M_4$-Lipschitz third derivative.
For every $N\ge0$, Algorithm~\ref{alg:given} satisfies
\[
 f(x_N)-f_*+\min_{0\le k\le N}\norm{\nabla f(x_k)}
 \le
 \begin{cases}
 C(N+1)^{-20259/14009} & \text{if }p=3,\\
 C(N+1)^{-8/5} & \text{if }p=4.
 \end{cases}
\]
The constant is uniform in the dimension and for fixed upper bounds
on $R,\norm{\nabla^2f(x_*)}$ and $M_p$. The rule uses only the given order and observed gradients.
\end{theorem}
\begin{proof}
Appendices~\ref{sec:guarded} and~\ref{sec:cubic} count updates
through the end of the block containing $x_N$. This includes the
cost of the entire block even when $x_N$ lies in its interior.
Appendix~\ref{sec:verifyhigher} bounds the displacement of each prefix
and verifies the hypotheses of Theorem~\ref{th:transfer}.

With recovery radius $D=t^{1/p}$, Lemma~\ref{lem:recnear} gives a
smaller exponent for recovery than for the main run in each case.
We have $13/27<14009/20259$ for $p=3$ and $5/12<5/8$ for $p=4$.
Thus the transfer preserves the count exponent $\beta$. Equation~\eqref{trans:output}
then gives the rate exponent $1/\beta$.
\end{proof}

\noindent
For a Lipschitz third derivative the $O(N^{-8/5})$ bound on the
gradient norm concerns the smallest norm seen so far. For the norm at
$x_N$, the optimal dimension-independent rate for deterministic rules
with a guarantee at every iterate is $O(N^{-3/2})$
(Section~\ref{sec:lower}).

\needspace{10\baselineskip}\section{The cost of an unknown smoothness order}\label{sec:lower}

For a Lipschitz third derivative, the rates in Table~\ref{tab:main}
are $O(N^{-8/5})$ with the order given and $O(N^{-3/2})$ for the
deterministic rule that also guarantees $O(N^{-1})$ for a Lipschitz
gradient. Both rates are sharp for deterministic scalar gradient
steps with a dimension-independent gap bound at every iterate.

We change the curvature of a quadratic just beyond the visited
points. The values and gradients seen so far stay fixed, so a
deterministic rule takes the same next step on both functions.
Controlling the error on the modified function limits the step
on the quadratic.

\subsection{A lower bound on quadratic inputs}
In any finite dimension consider convex functions with a globally
$1$-Lipschitz gradient and $R\le1$. This is the normalized class for
$p=2$. For $p=3$ also require a globally $1$-Lipschitz Hessian.
For $3<p\le4$ also require $f\in C^3$ and \eqref{eq:highreg} with $M_p\le1$.

For example, a short move of length $d$ beyond the observed points can
add a gap of order $d^4$ and change the gradient by order $d^3$
when the third derivative is Lipschitz. In general, let $r$ denote
the corresponding power of $d$ in~\eqref{eq:Q5}. Use $r=p$ for
the gap and $r=p-1$ for the gradient norm.

\begin{proposition}[Tradeoff on quadratics]\label{th:trade}
Fix $C>0$ and a rate exponent $0<s\le 2r/(r+1)$. Consider a deterministic method
of the form~\eqref{eq:gd} with finite nonnegative stepsizes.
It may use all iterates, their function values and gradients,
the horizon $N$, the order and the common class bounds.
It receives no other queries, minimizer or optimum value.
For the chosen error, suppose the corresponding bound holds on
the entire normalized class at every index $0\le i\le N$.
\begin{equation}\label{eq:Q1}
 \begin{aligned}
 f(x_i)-f_* &\le C(i+1)^{-s} &&\text{if }r=p,\\
 \norm{\nabla f(x_i)} &\le C(i+1)^{-s} &&\text{if }r=p-1.
 \end{aligned}
\end{equation}
Set $q=2-s/r$. For every sufficiently large $N$ there is a positive definite
quadratic in dimension at most $4N$ on which this same method satisfies
\begin{equation}\label{eq:Q2}
 f(x_N)-f_*\ge c N^{-q},\qquad
 \min_{0\le k\le N}\norm{\nabla f(x_k)}\ge c N^{-q}.
\end{equation}
The constant $c>0$ and the threshold depend only on $C,p,s$
and the choice of error.
\end{proposition}

The method receives no indication that the objective is quadratic.
It must meet \eqref{eq:Q1} at every iterate, even with a given
horizon. For $s=2r/(r+1)$ we have $q=s$. A faster uniform rate
would imply \eqref{eq:Q1} for this $s$ and contradict \eqref{eq:Q2}.

The quadratic has one direction of very small curvature. To halve
the error in this direction, the method needs a large sum of
stepsizes. The other directions limit the sum of stepsizes below
any given cutoff. We then modify the function beyond the points
visited so far to obtain a cutoff for each step. Combining the two
constraints keeps at least half of the initial error in the first
direction through step $N$.

\needspace{5\baselineskip}\subsection{A quadratic that controls sums of steps}

For a constant $0<\delta\le1/2$ to be fixed later, set $\mu=\delta N^{-q}$. Write $a$ for one scalar coordinate and $z$ for all other coordinates. For every dyadic integer $n=1,2,4,\dots,2^{\lceil\log_2N\rceil}$ introduce $n$ coordinates with curvatures
\[
\lambda_{n,j}=\sin^2(j\pi/(2n)),\qquad 1\le j\le n .
\]

Write $a_k$ and $z_{n,j,k}$ for the corresponding coordinates of $x_k$.
Use the quadratic and starting point
\[
F(a,z)=\tfrac12\mu a^2+\tfrac12\sum_{n,j}\lambda_{n,j}z_{n,j}^2,
\qquad a_0=\tfrac12,\qquad z_{n,j,0}=\tfrac1{8n}.
\]

The squared radius is bounded by $1/4+\sum_n1/(64n)\le 9/32$. All curvatures are in $(0,1]$. The number of coordinates is $2\cdot 2^{\lceil\log_2 N\rceil}$.

Let $h_i$ be the stepsize at $x_i$ for the move to $x_{i+1}$ on $F$,
starting at $i=0$. Define
\[
P_k(\lambda)=\prod_{i=0}^{k-1}(1-h_i\lambda),\qquad S_k=\sum_{i=0}^{k-1}h_i .
\]

Each $h_i$ may depend on all observations through $x_i$. For the sequence actually chosen, $z_{n,j,k}=P_k(\lambda_{n,j})/(8n)$. Since $\lambda_{n,j}\ge n^{-2}$ and either error is bounded by $C$ in \eqref{eq:Q1}, we have
\[
|P_k(\lambda_{n,j})|\le C_0 n^3,\qquad C_0=\max\{1,8C,8\sqrt{2C}\}.
\]

Indeed the norm controls each component $\lambda_{n,j}z_{n,j,k}$, while the gap controls $\lambda_{n,j}z_{n,j,k}^2/2$. Add the node $\lambda_{n,0}=0$, at which $P_k=1$.

Let $T_n$ be the Chebyshev polynomial defined by $T_n(\cos\theta)=\cos(n\theta)$.
For $k\le\min(n,N)$ and a cutoff $H>0$, Lagrange interpolation gives
\begin{equation}
1+S_k/H\le P_k(-1/H)
\le C_0 n^3 T_n(1+2/H)
\le C_0 n^3\exp(2n/\sqrt H).\label{eq:Q3}
\end{equation}

To see the middle bound, the Lagrange basis function at node $j$ has sign $(-1)^j$ to the left of every node. The same alternating signs are the values of the Chebyshev polynomial $T_n(1-2\lambda)$ at the nodes. Interpolating it evaluates the sum of absolute Lagrange weights exactly. The exponential bound follows from $\operatorname{arcosh}(1+2/H)\le2/\sqrt H$. The first inequality uses nonnegativity of the steps.

For every subset $I\subseteq\{0,\ldots,k-1\}$ with $h_i\le H$ on $I$, taking logarithms and using $\log(1+v)\ge v/2$ for $0\le v\le1$ gives
\begin{equation}
\sum_{i\in I}h_i\le 2H\log(C_0n^3)+4n\sqrt H .\label{eq:Q4}
\end{equation}

Only the steps indexed by $I$ must satisfy the cutoff $H$ in
\eqref{eq:Q4}. We will use this freedom to apply a smaller cutoff
to later steps, when the required error in~\eqref{eq:Q1} is smaller.

\needspace{5\baselineskip}\subsection{A change in curvature beyond the observed points}

Let $m$ be the first $k\le N$ with $\mu S_k\ge1/2$, or $N$ if there is no such $k$. For every $0\le i<m$, the scalar coordinates observed through $i$ are nonincreasing and
\[
\tfrac14\le a_i=\tfrac12\prod_{\ell<i}(1-\mu h_\ell)\le\tfrac12
\]
because the product is at least $1-\mu S_i$. The move from $a_i$ to $a_{i+1}$ has length $d_i=h_i\mu a_i$, including a possible crossing move.

Write $u_+=\max\{u,0\}$. For $p=2$ set $W(u)=u_+^2/16$. For $3\le p\le4$ define $W(0)=W'(0)=0$ and
\[
W''(u)=\tfrac18\left(\frac{u_+}{1+u_+}\right)^{p-2}.
\]

This function is convex and vanishes on the negative half-line. At $p=3$ its second derivative is $1/8$-Lipschitz. For $p>3$ put $w=u_+/(1+u_+)$. Then $W'''=(p-2)w^{p-3}(1+u_+)^{-2}/8$.
The two variable factors lie in $[0,1]$. Their H\"older constants for exponent
$p-3$ are at most one and two, respectively, since $w$ is $1$-Lipschitz
and $(1+u_+)^{-2}$ is $2$-Lipschitz. Thus the third derivative has H\"older constant at most $3(p-2)/8\le1$. For $d\ge0$, the formula at $p=2$ and integration over $[d/4,d/2]$ at higher orders give a numerical $c_1>0$ with
\begin{equation}
W(d)\ge c_1\min(d^p,d^2),\qquad
W'(d)\ge c_1\min(d^{p-1},d).\label{eq:Q5}
\end{equation}

Fix $i<m$. To bound the next step on $F$, consider the objective
\[
F_i(a,z)=F(a,z)+W(a_i-a).
\]

The Lipschitz constant of its scalar derivative is at most $\mu+1/8\le1$, and its minimizer has $z=0$ and $a\in[0,a_i]$ by the signs of its scalar derivative at the two endpoints. It satisfies the same upper bounds, including the radius bound. At each earlier point $a_k\ge a_i$, so the added term and its
gradient vanish through iterate $i$. The rule therefore takes the
same step from $x_i$ on $F_i$ and on $F$. Each index $i$ gives a
separate application of the uniform guarantee to a fixed function.

At the new iterate for $F_i$, comparison with $(a_i,0)$ gives a gap of at least $W(d_i)-\mu/8$. The scalar derivative gives a norm of at least $W'(d_i)-\mu/2$, since $a_{i+1}\le1/2$. Apply \eqref{eq:Q1} at $i+1$. As $q\ge s$, we have $\mu\le(i+1)^{-s}$. By \eqref{eq:Q5} there is a constant $C_1$ independent of $\delta,N$ such that
\begin{equation}
d_i\le C_1(i+1)^{-s/r},\qquad
h_i\le4C_1\mu^{-1}(i+1)^{-s/r}.\label{eq:Q6}
\end{equation}

For $d_i\le1$ take the $r$-th root. For $d_i>1$ the relevant
power in \eqref{eq:Q5} is two for the gap and one for the gradient
norm. Each is at most $r$, so the same estimate follows after
increasing $C_1$. Finally $a_i\ge1/4$ gives the stepsize bound.

\needspace{5\baselineskip}\subsection{Combining the constraints}

Fix a power of two $K\le N$ independent of $N$. By \eqref{eq:Q3} at $n=K,H=1$, the sum of the first $\min(m,K)$ steps is at most $C_0 K^3 e^{2K}$. For each larger dyadic $n$ consider the steps with $n/2<i+1\le\min(m,n)$.

In each nonempty group, \eqref{eq:Q6} bounds all the stepsizes by $H=4C_1 2^{s/r}\mu^{-1} n^{-s/r}$. Apply \eqref{eq:Q4} and multiply by $\mu$. The contribution of this group is
\[
O\left(n^{-s/r}\log(2n)+\sqrt\mu\,n^{1-s/(2r)}\right).
\]

The first term sums to a constant times its value at the smallest
scale. Since $0<s/r<2$, the second term sums to a constant times
its value at the largest scale. Hence
\begin{equation}
\mu S_m\le C_0 \mu K^3 e^{2K}
+ C_2 K^{-s/r}\log(2K)
+ C_3\sqrt\mu\,N^{1-s/(2r)}.\label{eq:Q7}
\end{equation}

All constants are independent of $K,\delta,N$. By $q=2-s/r$ the last term is $C_3\sqrt\delta$. Choose $K$ large enough, then $\delta$ small enough, then $N$ large enough to put each term below $1/8$. This rules out a crossing even on the last step. Thus $a_i\ge1/4$ through $N$ on the unperturbed quadratic. Its gap is at least $\mu/32$ and its gradient norm at least $\mu/4$ at every such iterate. This proves Proposition~\ref{th:trade}.

\subsection{Consequences for the choice of order}\label{sec:limits}

\noindent\textbf{Given order.}
For a Lipschitz third derivative, put $p=4$.
For the objective gap we have $r=4$, so $2r/(r+1)=8/5$.
Theorem~\ref{th:given} attains the optimal rate $O(N^{-8/5})$.
For the gradient norm at $x_N$, we have $r=3$.
The optimal rate is $O(N^{-3/2})$ by Theorem~\ref{th:three}.
For a Lipschitz Hessian the optimal power for the objective gap lies
between $20259/14009$ and $3/2$.

\medskip\noindent\textbf{Unknown order.}
Suppose the same rule is used across orders and has the guarantee
$f(x_i)-f_*\le C(i+1)^{-s}$ on the class of order $p$,
with $0<s\le2p/(p+1)$. Take $r=p$ in \eqref{eq:Q2}. Some quadratic then gives
$f(x_N)-f_*\ge cN^{-(2-s/p)}$. It belongs to all the smoother
classes and the rule receives the same information in each.

\begin{center}\small
\begin{tabular}{@{}lcc@{}}
\toprule
Assumption & Required gap bound & Lower bound on quadratics\\
\midrule
Lipschitz gradient & $O(N^{-1})$ & $\Omega(N^{-3/2})$\\
Lipschitz Hessian & $O(N^{-4/3})$ & $\Omega(N^{-14/9})$\\
Lipschitz Hessian & $O(N^{-20259/14009})$ & $\Omega(N^{-21265/14009})$\\
\bottomrule
\end{tabular}
\end{center}
The first row shows that the $O(N^{-3/2})$ rate in Theorem~\ref{th:three}
is sharp. The last two rows show that one rule with unknown order cannot
attain both rates of Theorem~\ref{th:given}. To achieve $O(N^{-8/5})$ on
quadratics, a rule needs $2-s/3\ge8/5$ on the Lipschitz Hessian
class, hence $s\le6/5$.

A guarantee $\norm{\nabla f(x_i)}=O((i+1)^{-s})$ with $s>1$ on the Lipschitz Hessian
class also precludes a uniform gap bound of $O(N^{-3/2})$ on quadratics.
Indeed, we can cap $s$ at $4/3$ and use $r=2$ to get $2-s/2<3/2$.
The optimal rate for the current gradient norm on the Lipschitz
Hessian class remains open (Section~\ref{sec:initcost}).

The proof relies on determinism and an error bound at every iterate.
Part~II studies expected errors and allows a choice of a visited point.

\clearpage
\part{Randomized gradient descent}
\section{Randomizing a sequence of gradient steps}\label{sec:tree}

Fix $f$ and $x_0$. All gradients are exact. Throughout Part~II,
$\E$ averages over the random choices of the algorithm.
Section~\ref{sec:rec} bounds the expected objective gap at a
recommended iterate. Section~\ref{sec:last} gives a bound at the
current iterate.

Both methods choose stepsizes along random paths through a tree.
For a given run, every complete path has the same stepsize sum,
even though the number of updates can vary. We first compare a
single run with a fixed point and then average over paths.

\subsection{A comparison for a list of steps}
For a scale $K>0$, define $\phi=(f-f_*)/K$. A normalized stepsize
$a$ gives the update $u-a\nabla\phi(u)=u-(a/K)\nabla f(u)$.
The method applies $a/K$ to $f$ using only gradients. The shift
by $f_*$ enters only the proof. Throughout this section we assume
that $\nabla\phi$ is $1/4$-Lipschitz. Sections~\ref{sec:rec} and~\ref{sec:last}
specify how to choose $K$ when the smoothness constants are unknown.

A \emph{run} consists of a list of steps from $x$ to $z$ followed
by a unit step to $y=z-\nabla\phi(z)$. Its \emph{mass} $m$ is the
sum of the normalized stepsizes, including the final unit step.
The list alone has stepsize sum $m-1$.
Number the updates within a run from zero. Write $x_i$ for the
input of update $i$ and $a_i$ for its normalized stepsize. Summing
over all updates, including the final unit step, define
\[
 b=\frac{x-y}{m},\qquad
 V_m=\sum_i a_i\norm{\nabla\phi(x_i)-b}^2,\qquad
 U=\sum_i a_i^2\norm{\nabla\phi(x_i)}^2 .
\]
The mean gradient $b$ uses weights $a_i/m$. The sum $V_m$ measures
variation about this mean. We call the sum of squared displacements
$U$ the \emph{energy}. For a unit step from $v$, write $Y_v$ for the
new point and $q_v$ for an upper bound on its objective value.
For any points $u,v$ set
\[
 Y_v=v-\nabla\phi(v),\qquad q_v=\phi(v)-\tfrac12\norm{\nabla\phi(v)}^2,
 \qquad I(u,v)=q_v-q_u-\ip{\nabla\phi(u)}{Y_v-Y_u}.
\]
The convex function $\phi(\cdot)-\ip{\nabla\phi(u)}{\cdot}$ has a
minimum at $u$. A gradient step of size four from $v$ on this function gives
\[
 \phi(v)-\phi(u)-\ip{\nabla\phi(u)}{v-u}\ge
 2\norm{\nabla\phi(v)-\nabla\phi(u)}^2 .
\]
Thus $I(u,v)\ge\tfrac32\norm{\nabla\phi(v)-\nabla\phi(u)}^2$.
Also $q_z\ge\phi(y)$ and $\norm{\nabla\phi(y)}\le\norm{\nabla\phi(z)}$,
the latter by adding the interpolation inequalities in both directions.

We will control the final gradient by choosing random lists for
which the following residual has nonnegative expectation.
\begin{equation}\label{tree:D}
 D_m=\sum_i a_i\left[2(\phi(x_i)-\phi(z))+
      (1-a_i)\norm{\nabla\phi(x_i)}^2\right]
        -m(m-1)\norm{\nabla\phi(z)}^2 .
\end{equation}
The final unit step contributes zero to this sum. For a comparison
point $v$, expand $\norm{x_i-a_i\nabla\phi(x_i)-Y_v}^2$ and sum
to obtain the comparison function
\begin{equation}\label{tree:G}
 \begin{aligned}
 G_m(v)&=\norm{x-Y_v}^2-\norm{y-Y_v}^2
       +2m(q_v-q_z)-m^2\norm{\nabla\phi(z)}^2\\
 &=D_m+2\sum_i a_i I(x_i,v)\ \ge\ D_m+3V_m .
 \end{aligned}
\end{equation}
The inequality holds because $b$ minimizes the weighted sum of
squared deviations.
In particular $G_m(z)=m^2(\norm b^2-\norm{\nabla\phi(z)}^2)$.
Thus $\E D_m\ge0$ implies $\E\norm{\nabla\phi(z)}^2\le\E\norm b^2$.
For an affine objective $D_m=0$ for every list.

\subsection{Building a random list from shorter lists}

We use two finite rooted trees, Tree A and Tree B. Each tree has 198 internal
vertices, each with one leaf child and possibly other internal
children. The file \texttt{anc/certificates.py} specifies each tree
by integer arrays and a common denominator.
Appendix~\ref{app:cert} describes the encoding and proves the properties
used below. We use the same tree at every level of the recursion.
Index vertices by $a$, with $a=0$ at the root. Each vertex has
a mass fraction $m_a\in(0,1)$, a connector
coefficient $u_a\ge0$ and a visit probability $\pi_a>0$.
At the root $u_0=0$ and $\pi_0=1$. A leaf $\ell$ is selected with
probability $\pi_\ell$. Its ancestors form the rest of the path.
On each path the sum of $m_a+u_a$ is one.

Fix a cutoff $B\ge48192$ for Tree A or $B\ge99981$ for Tree B.
These values ensure that $Bm_a\ge1$ at every vertex.
We call a list with mass $1\le m\le B$ a \emph{bottom list} and
construct it directly as described below.
For $m>B$, draw a path and follow it from the root. Before entering
each vertex $a\ne0$, take a step of size $1+m\,u_a$ from the end
of the preceding list. This \emph{connector} incorporates the final
unit step of the preceding child run. At every vertex $a$, including
the root, execute the child list of mass $m\,m_a$ recursively.
Draw each new path independently. Append one separate unit step
at the end of the outermost list.
A path with $k$ vertices uses $k-1$ connectors. The stepsizes sum to
$\sum_a(m\,m_a-1)+\sum_{a\ne0}(1+m\,u_a)=m-1$ along the path.
Counting the final unit step, the number of updates is the sum
of the child run counts on the path. The recursion terminates
because $\max_a m_a<1$.
At a zero gradient the algorithm stops. For the analysis we may
complete the run with zero displacements.

For the proof, generate the list at every vertex after generating
those at its ancestors. Drawing the path independently afterwards
gives the same distribution of executed steps.
Let $X_a$ be the starting point of child $a$ and $z_a$ its endpoint
before the final unit step. In $D_a,G_a,b_a,V_a$ the subscript
identifies the vertex. These quantities refer to the child run of
mass $m\,m_a$ ending at $Y_{z_a}$. If $i$ is the parent of $a$, then
\[
 X_a=Y_{z_i}-m u_a\nabla\phi(z_i).
\]
Thus the final unit step of child $i$ forms part of a longer step
using the same gradient. No gradient is queried at the intermediate
point $Y_{z_i}$. The cumulative mass fraction through vertex $a$ is
$T_0=m_0$ at the root and $T_a=T_i+u_a+m_a$ when $i$ is the parent of $a$.
Thus $T_\ell=1$ at each leaf.

The next identity expresses the average residual at one level in
terms of child residuals, comparisons and a quadratic form. The
bounds on this form will also control the energy of a run.

\begin{lemma}[One branching]\label{lem:cert}
Let $i$ range over internal vertices and $a,v$ over all vertices.
Write $\E_{\rm path}$ for the average over paths with the child
lists fixed. For either tree there are fixed nonnegative arrays
$\alpha,\beta$ with $\alpha_{0v}=0$ and a nonnegative quadratic
form $\mathcal W$ in the child endpoints and gradients such that
\begin{equation}\label{tree:cert}
 \E_{\rm path}D_m=\sum_a\pi_a D_a+
 \sum_{a>0,v}\alpha_{av}G_a(z_v)
 +m\sum_{i,v}\beta_{iv}I(z_i,z_v)+\mathcal W .
\end{equation}
With constants depending only on the tree,
\begin{equation}\label{tree:coerc}
 \begin{aligned}
 m^2\norm{b_a-\nabla\phi(z_0)}^2&\lesssim\mathcal W &&(a>0),\\
 m^2\norm{\nabla\phi(z_i)-\nabla\phi(z_0)}^2&\lesssim\mathcal W
 &&(i\text{ internal}),\\
 \norm{Y_{z_a}-Y_{z_0}+(T_a-T_0)m\nabla\phi(z_0)}^2
 &\lesssim\mathcal W &&(\text{all }a).
 \end{aligned}
\end{equation}
For every leaf $\ell$, $\alpha_{\ell\ell}>0$.
For Tree B, $\beta_{i\ell}>0$ for every internal $i$ and every leaf
$\ell$. Each $a>0$ in Tree B has $\alpha_{aa}>0$ and $\alpha_{ak}>0$
for some $k$ with $T_k<T_a$.
\end{lemma}
Appendix~\ref{app:cert} proves the lemma. By \eqref{tree:G},
$\E D_m\ge\sum_a(\pi_a+\sum_v\alpha_{av})\E D_a$.
Condition on each child's input before averaging over its fresh
draws. If the expected residual is nonnegative for every input
at the bottom, the inequality propagates this property through
the recursion, even for stepsizes chosen from observed gradients.

\subsection{Filling the bottom lists}

The mode $p\in\{2,3,4\}$ specifies how to fill each bottom list.
Mode 2 needs only the Lipschitz bound on $\nabla\phi$. It uses unit steps and,
if needed, a fractional step to reach the sum $m-1$.
Modes 3 and 4 use longer blocks. In this section $M_p$ denotes the
global Lipschitz constant of $\nabla^{p-1}\phi$, obtained by dividing
the corresponding bound for $f$ by $K$. We assume $M_3\le1$ for
the Hessian in mode 3 and $M_4\le1$ for the third derivative in
mode 4. Set the block exponents $r_3=5/27$, $r_4=1/3$ and choose
a scale $J\ge1$.

In modes 3 and 4 let $A$ be the sum of stepsizes used so far
in this bottom list, initially zero. While $A<m-1$, set
$t=\norm{\nabla\phi(x)}$ at the current iterate $x$. Fix a single
multiplier $V\in[1,2]$ for all candidate lengths of this block. Choose the largest power of two $n\ge2$ with
\begin{equation}\label{tree:fill}
 S=\frac{n^2-1}{3}\le\min\{m-1-A,\ A/J,\ (Vt)^{-2r_p}/J\}.
\end{equation}
For $t=0$ omit the last bound. Execute $\steps(n,1)$ if such an $n$
exists. Otherwise take one step of size $S=\min\{1,m-1-A\}$.
In either case add $S$ to $A$.

The first bound in \eqref{tree:fill} fits the block into the
remaining mass. The second controls the residual when we append the
block, and the third limits gradient variation within it.

The next lemma refines Lemma~\ref{lem:endnorm}. It bounds the
variation of the gradients within a block in terms of the decrease
in the squared gradient norm between its endpoints.
\begin{lemma}[Gradient variation within a block]\label{lem:strong}
For a block $\steps(n,1)$ from $x$ to $z$ on $\phi$, let
$t=\norm{\nabla\phi(x)}$ and let $S=(n^2-1)/3$. Define
\[
 W^2=\max_{u\text{ in the block}}\norm{\nabla\phi(u)-\nabla\phi(x)}^2
       +\ip{\nabla\phi(x)-\nabla\phi(z)}{x-z}/S .
\]
If $\sqrt{M_3t}\,S^{27/20}$ in mode 3 or $\sqrt{M_4}\,t S^{3/2}$
in mode 4 is sufficiently small, then all gradient norms in the block are at most $2t$
and $t^2-\norm{\nabla\phi(z)}^2\ge cW^2$ for a numerical $c>0$.
\end{lemma}
Appendix~\ref{app:relative} proves the lemma. The conditions in
\eqref{tree:fill} imply the respective smallness assumptions for
large $J$, since $2r_3(27/20)=1/2$ and $2r_4(3/2)=1$.

\begin{lemma}[Cost of a bottom list and of Tree B]\label{lem:cost}
Let $N_m$ count the updates in a run of mass $m$, including the
final unit step. In modes 3 and 4, for all sufficiently large $J$,
a bottom list of mass $m$ satisfies $D_m\ge0$ and
\begin{equation}\label{tree:bottom}
 N_m\le CJ\left(\sqrt m+m\norm b^{r_p}\right).
\end{equation}
In mode 2, $D_m\ge0$ at the bottom for any $J$. For a full
run of Tree B in mode 2 with cutoff $99981$,
$\E N_m\le C m^{1442/1963}$.
\end{lemma}
\begin{proof}
For each prefix, compute its residual by appending a unit step
for the comparison. Suppose the prefix has stepsize sum $A$ and
ends at $u$. Extend it by a block of sum $S$ ending at $v$.
Let $D_{1+S}^{\rm block}$ be the residual of this block alone.
Write $t=\norm{\nabla\phi(u)}$,
$t_+=\norm{\nabla\phi(v)}$. By \eqref{tree:D} the residual increases by
\[
 D_{1+S}^{\rm block}+ A(A+1)(t^2-t_+^2)
     +2A\left[\phi(u)-\phi(v)-St_+^2\right].
\]
For a single step $S\le1$, interpolation gives
$\ip{\nabla\phi(v)}{\nabla\phi(u)-\nabla\phi(v)}
\ge(4/S-1)\norm{\nabla\phi(u)-\nabla\phi(v)}^2$.
It follows that $t_+\le t$ and $\phi(u)-\phi(v)\ge St_+^2$.
The residual of this step is at least $S(1-S)(t^2-t_+^2)$.

For a Fej\'er block use $W^2$ from Lemma~\ref{lem:strong}.
The projection bounds in Appendix~\ref{app:relative}
show that any two gradients in the block have inner product
$t^2+O(W^2)$. By convexity the objective decrease on each subinterval
of stepsize sum $s$ lies between the projections of its displacement
onto the gradients at its ends, hence equals $st^2+O(sW^2)$.
Substituting the estimates for all suffixes into \eqref{tree:D}
gives $|D_{1+S}^{\rm block}|\lesssim S^2W^2$, since for the block
steps alone $2\sum_{i\le k}a_i a_k+\sum_i a_i(1-a_i)=S(S+1)$.
The bracketed term in the residual increment is $O(SW^2)$.
By Lemma~\ref{lem:strong} and $S\le A/J$, the increase in the
residual is therefore at least $A(A+1)(t^2-t_+^2)/2$ for large $J$.
This proves nonnegativity in every mode.

To count the updates in modes 3 and 4, we first bound a weighted
sum of squared gradient norms at block starts. Summation by parts
over all blocks before the final unit step, including single steps, gives
\begin{align*}
 \sum S(2A+S+1)t^2
 &=m(m-1)\norm{\nabla\phi(z)}^2
     +\sum(A+S)(A+S+1)(t^2-t_+^2)\\
 &\lesssim m^2\norm{\nabla\phi(z)}^2+D_m\le m^2\norm b^2 .
\end{align*}
Indeed $A+S\le2A$ for $A\ge1$. For the first step $t_+\ge3t/4$.
Hence the first term in the sum of decreases is bounded by
$C t_+^2$. Write this squared norm as the sum of the subsequent
decreases and the final squared norm. Whenever a second block
exists, the first step has size one, so $A\ge1$ in every subsequent
block and its decrease is controlled by the residual increment.
The last inequality follows from $G_m(z)\ge D_m$.

Group blocks by the active bound in \eqref{tree:fill}.
A block with $S\ge1$ takes at most $2\sqrt S$ updates.
Consecutive candidate sums differ by at most a factor of five.
When the restriction $A/J$ is active, $A$ grows by a factor at
least $1+1/(5J)$ after the first $\lceil J\rceil$ units.
When the remaining sum limits the block, at most $4/5$ of that
sum remains after the block, apart from the final fractional step.
Summing the corresponding geometric series of square roots gives
$O(J\sqrt m)$ updates.
When the gradient bound is active, let $r=r_p$. Then
$\sqrt S\lesssim\sqrt J\,St^r$ even when this bound forces a unit step.
H\"older's inequality gives
\[
 \sum S t^r\le
 \left(\sum S(1+A)t^2\right)^{r/2}
 \left(\sum S(1+A)^{-r/(2-r)}\right)^{1-r/2}\lesssim m\norm b^r.
\]
The preceding weighted sum controls the first factor. For the second,
compare the sum with the integral on $[0,m-1]$ using $S\le 1+A$.
This proves \eqref{tree:bottom}.
For Tree B, Appendix~\ref{app:cert} verifies
$\sum_a\pi_a m_a^{1442/1963}<1$. Induction on the recursion depth
proves the cost bound since counts add and the bottom cost is bounded.
\end{proof}

\subsection{Two comparisons for a complete run}
Comparing with a minimizer bounds the final gap and gradient
in terms of the initial distance. Comparing with the starting
point lets us bound the energy by the expected objective decrease.
\begin{lemma}[Run estimates]\label{lem:run}
Fix the starting point $x$ and use either tree under the assumptions
above. In modes 3 and 4 take $J$ sufficiently large.
Then $\E D_m\ge0$ and
\begin{align}
 \E\left[\norm{y-x_*}^2+2m\phi(y)+m^2\norm{\nabla\phi(z)}^2
       +D_m+3V_m\right]&\le\norm{x-x_*}^2,\label{tree:star}\\
 \begin{split}
 \E\left[D_m+3V_m+m^2\norm{\nabla\phi(z)}^2+
                   \norm{y-Y_x}^2\right]+(m-1)\norm{\nabla\phi(x)}^2\\
 &\le 2m\big(\phi(x)-\E\phi(y)\big),
 \end{split}\label{tree:input}\\
 \E U&\le C\E\left[D_m+m^2\norm{\nabla\phi(z)}^2\right].
 \label{tree:energy}
\end{align}
\end{lemma}
\begin{proof}
Nonnegativity follows from Lemmas~\ref{lem:cert} and~\ref{lem:cost}.
Take $v=x_*$ and then $v=x$ in \eqref{tree:G}, using $q_z\ge\phi(y)$.
This proves \eqref{tree:star} and \eqref{tree:input}.

We prove \eqref{tree:energy} by induction. At the bottom, each block
contributes at most $4S^2t^2$ to the energy by Lemma~\ref{lem:strong}
or by direct calculation for a single step. Apply the summation by
parts bound and include the final unit step.

At a branching call, track the final gradient norm and the part
of the expected residual left after subtracting the child terms.
Set
\[
 Z=m^2\E\norm{\nabla\phi(z)}^2,\qquad
 H=\E D_m-\sum_a\pi_a\E D_a .
\]
By \eqref{tree:cert}, $H$ bounds $\E\mathcal W$ and
$\alpha_{\ell\ell}\E G_\ell(z_\ell)$ for every leaf $\ell$,
since every comparison has nonnegative expectation. We have
$G_\ell(z_\ell)=(m\,m_\ell)^2
(\norm{b_\ell}^2-\norm{\nabla\phi(z_\ell)}^2)$.
By \eqref{tree:coerc} and Young's inequality, for every $\epsilon>0$
\[
 m^2\E\norm{\nabla\phi(z_0)}^2
 \le(1+\epsilon)m^2\E\norm{\nabla\phi(z_\ell)}^2+C_\epsilon H .
\]
Averaging with the leaf probabilities bounds the left side by
$(1+\epsilon)Z+C_\epsilon H$. To control the gradients at internal
vertices, use \eqref{tree:coerc}. At leaves, first use
$\E\norm{\nabla\phi(z_\ell)}^2\le\E\norm{b_\ell}^2$.
After adjusting $\epsilon$, we obtain for every vertex $a$
\begin{equation}\label{tree:rad}
 m^2\E\norm{\nabla\phi(z_a)}^2\le(1+\epsilon)Z+C_\epsilon H .
\end{equation}
Since $\sum_a\pi_a m_a^2<1/2$ for both trees, the sum of the
children's $Z$ terms weighted by $\pi_a$ is at most
$\theta Z+CH$ for some $\theta<1$.
Replacing final unit steps by connectors increases the expected
energy by at most $C(Z+H)$ by \eqref{tree:rad}, since the tree
has a fixed number of vertices. To close the induction with bound
$C_1 Z+C_2\E D_m$, choose $C_1$ large enough to absorb this extra
coefficient of $Z$ using $1-\theta$, and then $C_2$ large enough
to absorb the coefficient of $H$.
\end{proof}

In particular $\E U\lesssim m(\phi(x)-\E\phi(y))$.
This bounds the probability of exceeding an energy budget,
which the method can check using squared displacements alone.

\section{Recommending a point after any number of steps}\label{sec:rec}

Under the assumptions of Lemma~\ref{lem:run}, a run of mass $M$ from $x$ ends at
a point $y$ with $\E\norm{\nabla\phi(y)}\le\norm{x-x_*}/M$ by
\eqref{tree:star} and norm monotonicity on the final unit step.
Within the run a long step may increase the objective. We therefore
keep the iterate with the smallest gradient norm so far.
After $N$ updates the recommended point $\widehat x_N$ is the first
of $x_0,\ldots,x_N$ attaining this minimum. The method stores the
recommendation and continues from $x_N$.

\subsection{Choosing the smoothness order and limiting each attempt}
Each epoch has a target gradient norm. We first try the mode for a
Lipschitz third derivative, which allows the fewest updates.
After repeated failures we try the mode for a Lipschitz Hessian and
then the mode for a Lipschitz gradient. A separate energy budget
keeps all iterates in a common ball even when the chosen smoothness
assumption fails.

All three modes here use Tree A of Section~\ref{sec:tree}. In epoch
$j\ge1$, each run of mass $M=2^i$ ($1\le i\le j$) uses the same
cutoff $B$ throughout the recursion. Mode 2 takes $B=48192$ and
uses unit steps with a possible fractional last step at the bottom.
In modes $p=3,4$, let $d_p$ be the cutoff exponent in
Table~\ref{rec:table}. Use
\[
 B=\max\{48192,2^{\lfloor d_p i\rfloor}\}
\]
and rule~\eqref{tree:fill} with $J=j$ and $V=1$.
The exponent $r_p$ controls the block length and $\eta_p$ sets
the update limit. The proof uses $\sigma_p$ to estimate this limit.
In the first column $p$ is a mode selected by the algorithm. In the
last column it specifies the smoothness assumption under which the
full algorithm achieves the stated rate.

\begin{center}
\refstepcounter{table}\label{rec:table}
\small
\textbf{Table \thetable.} Parameters for the recommendation rule
and rates from Theorem~\ref{th:rec}.\par\smallskip
\begin{tabular}{@{}cccccc@{}}
\toprule
Mode $p$ & $r_p$ & $\sigma_p$ & $d_p$ & $\eta_p$ & $\E[f(\widehat x_N)-f_*]$\\
\midrule
4 & $1/3$ & $129/160$ & $43/80$ & $165643/272160$ & $O(N^{-1.643})$\\
3 & $5/27$ & $83/100$ & $83/270$ & $608683/918540$ & $O(N^{-1.509})$\\
2 & --- & --- & --- & $1250/1701-10^{-8}$ & $O(N^{-1.3608})$\\
\bottomrule
\end{tabular}
\end{center}

Initialize the estimate of the gradient Lipschitz constant at
$\ell=1$. After each update replace $\ell$ by the larger of its
current value and
$\norm{\nabla f(x_{k+1})-\nabla f(x_k)}/\norm{x_{k+1}-x_k}$.
Set $K=(j+1)^4\ell$ at the start of epoch $j$. Keep $K$ fixed
while updating $\ell$ for the next epoch.
A normalized stepsize $a$ gives the update $x-(a/K)\nabla f(x)$.
Each attempt starts from the current iterate with both counters
reset to zero. Each run uses fresh random choices and starts where
the preceding run ended. Including all final unit steps, the limits
on one attempt are
\begin{equation}\label{rec:limits}
 \#\text{ updates}\le (j+1)^8\,2^{\lceil\eta_p j\rceil},
 \qquad
 \sum_{\text{updates}}\norm{x_{k+1}-x_k}^2\le(j+1)^{-3}.
\end{equation}
Before each update, check both limits using the proposed displacement
length $(a/K)\norm{\nabla f(x)}$. If either limit would be exceeded,
end the attempt at the current iterate. Keep every executed step.
An attempt is complete only when all its runs finish.

\par\smallskip\noindent\begin{minipage}{\linewidth}
\refstepcounter{algorithm}\label{alg:rec}
\algstart{Algorithm \thealgorithm. Randomized gradient descent with a recommendation}
\lineof{0}{$x\gets x_0,\quad \widehat x\gets x_0,\quad \ell\gets1$}
\lineof{0}{\algword{for} $j=1,2,\ldots$ \algword{do}}
\lineof{1.5}{$K\gets(j+1)^4\ell$}
\lineof{1.5}{\algword{for} $p=4,3,2$ \algword{in order do}}
\lineof{3}{\algword{repeat} $j$ \algword{times}}
\lineof{4.5}{Try masses $2,4,\ldots,2^j$ in order, with $(j+1)^5$ runs per mass.}
\lineof{4.5}{Check \eqref{rec:limits} before each step. After each step update $x$ and $\ell$.}
\lineof{4.5}{At each update set $\widehat x\gets x$ if $\norm{\nabla f(x)}<\norm{\nabla f(\widehat x)}$.}
\lineof{4.5}{\algword{if} complete \algword{and} $\norm{\nabla f(x)}\le (j+1)^5 2^{-j}$ \algword{then next epoch}}
\algend
\end{minipage}\par\smallskip
Lines 6--8 describe one attempt. Every failed attempt leaves $K$
unchanged. If all $3j$ attempts fail, start the next epoch.
At a zero gradient, recommend that iterate and stop immediately.

\begin{theorem}[Recommended point]\label{th:rec}
Let $D=\sqrt{R^2+3}$. Choose the rate exponent $P$ according
to the smoothness of $f$. For a globally Lipschitz gradient ($p=2$)
take $P=1.3608$. On the closed ball of radius $3D$ about $x_*$,
a Lipschitz Hessian ($p=3$) gives $P=1.509$ and a Lipschitz third
derivative ($p=4$) gives $P=1.643$. In each case,
Algorithm~\ref{alg:rec} satisfies
\begin{equation}\label{rec:result}
 \E\left[\sup_{N\ge0}(N+1)^P
 \left(f(\widehat x_N)-f_*+\norm{\nabla f(\widehat x_N)}\right)\right]\le C .
\end{equation}
Here $C$ depends only on $R$, the indicated Lipschitz constant
and, for $p=3,4$, $\norm{\nabla^2 f(x_*)}$. More generally the bound
holds for any fixed $0<P<1/\eta_p$, where Table~\ref{rec:table}
gives $\eta_p$. In this case $C$ may also depend on $P$.
\end{theorem}

For every fixed $N$, \eqref{rec:result} gives
$\E[f(\widehat x_N)-f_*]\le C(N+1)^{-P}$. We take the supremum
on each trajectory and then average over all paths, including those
in interrupted runs. Thus the bound on the expected scaled error
also holds at any finite stopping time based on the observed gradients.

\subsection{Local smoothness and unrestricted runs}
By \eqref{eq:dist} and \eqref{rec:limits}, every iterate is within
distance $D$ of $x_*$, since
\[
 \sum_{k\ge0}\norm{x_{k+1}-x_k}^2
 \le 3\sum_{j\ge1}j(j+1)^{-3}\le 3\sum_{j\ge1}\frac1{j(j+1)}=3 .
\]
To estimate the probability of interruption, we analyze the same
attempt with both limits removed. The next lemma extends the
objective so that the run estimates apply even if this unrestricted
attempt leaves the ball.

\begin{lemma}[Extension from a ball]\label{lem:extension}
Fix $D>0$ and $p\in\{3,4\}$. Suppose $\nabla^{p-1}f$ is Lipschitz
on the ball of radius $3D$ about $x_*$. Then $f-f_*$ extends from
the concentric ball of radius $D$ to a convex function on $\R^d$
with globally Lipschitz gradient
and globally Lipschitz derivative of order $p-1$. Their constants
depend only on $D$, $\norm{\nabla^2 f(x_*)}$ and the given Lipschitz
constant on the ball of radius $3D$.
\end{lemma}
\begin{proof}
On the larger ball the Hessian bound follows directly for $p=3$.
For $p=4$, let $M_4$ be the local Lipschitz constant of the third
derivative. Expand the positive semidefinite Hessians at $x_*\pm Dv$
about $x_*$ for any unit vector $v$. The remainder bound gives
\[
 \norm{\nabla^3 f(x_*)[v,\cdot,\cdot]}
 \le \norm{\nabla^2 f(x_*)}/D+M_4D/2 .
\]
Integration bounds all derivatives through order $p-1$ and $f-f_*$
on the larger ball.

A cutoff localizes the objective. A convex radial term will offset
any negative curvature in the transition region.
Write $\rho=\norm{x-x_*}/D$. Choose a smooth cutoff $\chi$ equal to
one on $[0,2]$ and zero on $[3,\infty)$. Take a smooth $\psi$ vanishing
on $[0,1]$ with $\psi''\ge0$ and $\psi''=1$ on $[3/2,\infty)$.
For a constant $C_0>0$ to be chosen, define the extension by
\[
 \chi(\rho)(f(x)-f_*)+C_0D^2\psi(\rho).
\]
On $2\le\rho\le3$ the radial and tangential eigenvalues of the
Hessian of $D^2\psi(\rho)$ are $1$ and $\psi'(\rho)/\rho\ge1/4$.
A sufficiently large $C_0$ gives convexity there, and both summands
are convex on the remaining regions. The radial factors are constant
near the center of the ball. Away from the center the derivatives of order
$k$ of the Euclidean norm are bounded by a numerical multiple of
$\norm{x-x_*}^{1-k}$ for $1\le k\le4$, by direct differentiation.
The product rule on the compact transition region and the quadratic
form of $\psi$ for $\rho\ge3/2$ give the asserted dimension-free bounds.
\end{proof}

\subsection{Cost of a run with a fixed cutoff}

We bound the expected number of updates in a full run of Tree A in two ways.
For the recommended point we use the initial distance to a minimizer.
For the current iterate we use the expected decrease in the normalized
objective $\phi$. Let $q=1250/1701$ be the exponent for Tree A
verified in Appendix~\ref{app:cert}.

\begin{lemma}[Cost for Tree A]\label{rec:cost}
Under the assumptions of Lemmas~\ref{lem:run} and~\ref{lem:cost},
take a run of Tree A from $x$ to $y$ of mass $M\ge2$. Let $N_M$
count its updates, including the final unit step. In mode 2 with
cutoff $48192$, $\E N_M\le C M^{\eta_2}$.
For $p=3,4$ take $r=r_p$, $\sigma=\sigma_p$ from Table~\ref{rec:table}
and $48192\le B\le M$. Take $J$ sufficiently large and
$V\in[1,2]$ in \eqref{tree:fill}, fixed or drawn independently
at each block. With either $W=\norm{x-x_*}$
or $W=\sqrt{M(\phi(x)-\E\phi(y))}$ we have
\begin{equation}\label{rec:generic}
 \E N_M\le C J (M/B)^q
 \left(\sqrt B+B M^{-\sigma r} W^r\right).
\end{equation}
In particular, with the cutoffs and parameters of
Algorithm~\ref{alg:rec}, for $p=3,4$, sufficiently large $j$ and all $M=2^i$ with $1\le i\le j$,
\begin{equation}\label{rec:price}
 \E N_M\le C j M^{\eta_p}(1+\norm{x-x_*}^{r_p}).
\end{equation}
\end{lemma}

\begin{proof}
For mode 2 use the visit probabilities $\pi_a$ and mass fractions
$m_a$ of Tree A. By Appendix~\ref{app:cert},
$\sum_a\pi_a m_a^q<1-12\cdot10^{-8}$.
Since $m_a\ge1/48192$ and $\log(48192)<12$,
$m_a^{10^{-8}}>1-12\cdot10^{-8}$. Hence
$\sum_a\pi_a m_a^{\eta_2}<1$. Counting the final unit step makes
the update count additive over the child runs on a path. This count
is uniformly bounded at the bottom in mode 2, so induction proves
the claim.

\medskip\noindent\textbf{Two bounds on changes in the mean gradient.}
In modes 3 and 4 the cost in \eqref{tree:bottom} depends on the
mean gradient of each bottom run. We express it as the root mean
$b=(x-y)/M$ plus the changes along the path to the run.
At the root let $z$ be the point before the final unit step.
For either scale $W$ in the statement of this lemma,
\begin{equation}\label{rec:initial}
 \E(D_M+V_M)+M^2\E\norm{\nabla\phi(z)}^2+
 M^2\E\norm{b}^2\lesssim W^2.
\end{equation}
For the radius bound use \eqref{tree:G} at $x_*$,
\eqref{tree:star} and $Mb=x-y$.
For the decrease bound use \eqref{tree:input} and
$\norm{x-y}^2\le2\norm{x-\nabla\phi(x)-y}^2+2\norm{\nabla\phi(x)}^2$,
with $M-1\ge1$.

Index each recursive call by the sequence $v$ of child indices
leading to it. The empty sequence $\varnothing$ denotes the root, and $va$ denotes
child $a$ of call $v$. A call at depth
$|v|$ has mass $M_v=M\prod_{a\in v}m_a$. For any vertex weights $w_a$
write $w(v)=\prod_{a\in v}w_a$, counting repetitions. We consider only calls allowed by
the cutoff. The probability of visiting $v$ is $\pi(v)=\prod_{a\in v}\pi_a$, and $\E_v$
denotes expectation conditional on this visit. Let $b_v$ be the
mean gradient in call $v$. For each nonroot call with parent $v^-$,
let $\Delta_v=b_v-b_{v^-}$ on the same realization. We use two
sets of weights to bound these changes and later combine the
bounds by H\"older's inequality. Define
\[
 w_a=\pi_a m_a^q,\qquad
 c_a=\pi_a+\sum_k\alpha_{ak},\qquad
 e_a=\min\left\{0.999c_a,\;
 \frac{1.35\,\pi_a\lceil10^{14}m_a^q\rceil}{10^{14}m_a^2}\right\},
\]
where $\alpha_{ak}$ are the multipliers in \eqref{tree:cert}, with
$\alpha_{0k}=0$. By Appendix~\ref{app:cert},
$e_0<1$ and $\sum_a e_a m_a^2<0.989$. At every depth $l\ge1$
the changes in mean gradient satisfy
\begin{equation}\label{tree:gen}
 \sum_{|v|=l} c(v)M_v\E_v\norm{\Delta_v}^2+
 \sum_{|v|=l} e(v)M_v^2\E_v\norm{\Delta_v}^2\lesssim W^2.
\end{equation}

To bound the first sum in \eqref{tree:gen}, fix the input of a call of mass $m$.
A subscript $a$ on a quantity now refers to the child of mass $m\,m_a$.
Let $\mathcal P$ be the chosen path. The weighted sum defining
$V_m$ includes all gradients from the children on this path. For each connector, the
part of its stepsize above one gives additional weight to the
gradient at its starting point. Thus
\[
 V_m\ge\sum_{a\in\mathcal P}
 \left(V_a+m\,m_a\norm{b_a-b}^2\right).
\]
In \eqref{tree:cert}, $G_a(z_k)\ge D_a+3V_a$ by \eqref{tree:G}.
Adding the variance inequality shows that $\E(D_m+V_m)$ bounds
the sum of $\E(D_a+V_a)$ with weights $c_a$ plus the expected sum
of $m\,m_a\norm{b_a-b}^2$ along the path.
We may generate all children before drawing the path, so conditioning
on a visit leaves the child's law unchanged. The parent mean $b$
depends on the path. We therefore retain the conditioning for
$b_a-b$. Iterate to depth $l-1$ and replace $\pi_a$ by $c_a$
on the last edge at a cost of at most $\max_a c_a/\pi_a$.
Now \eqref{rec:initial} gives the first bound.

For the second sum, weight child residuals by $e_a$ in place of
the visit probabilities. Write the resulting remainder and the
scaled final gradient term as
\[
 H=\E D_m-\sum_a e_a\E D_a,\qquad
 Z=m^2\E\norm{\nabla\phi(z)}^2 .
\]
The certificate gives $H\ge\E\mathcal W$ and
$\E G_a(z_a)\lesssim H$ for each leaf $a$ of Tree A. Indeed, reserve
$0.001$ of every comparison in \eqref{tree:cert}. The rest covers
the weighted child residuals because $e_a\le0.999c_a$ and
$\E D_a\ge0$. Each leaf has $\alpha_{aa}>0$.
By \eqref{tree:coerc}, for $a>0$,
$m^2\E\norm{b_a-\nabla\phi(z_0)}^2\lesssim H$, and for each internal
vertex $i$ the same bound holds with $\nabla\phi(z_i)$ in place of
$b_a$. At a leaf use
\[
 G_a(z_a)=(m\,m_a)^2
  \big(\norm{b_a}^2-\norm{\nabla\phi(z_a)}^2\big).
\]
It follows that $m^2\E\norm{\nabla\phi(z_a)}^2$ and
$m^2\E\norm{\nabla\phi(z_0)}^2$ each bound the other up to a factor
$1+\epsilon$ and an additive $C_\epsilon H$, for any $\epsilon>0$.
Averaging over the leaves gives the same comparison
with $Z$. As $\sum_a e_a m_a^2<1$, choosing $\epsilon$ small yields
\[
 \sum_a e_a(m\,m_a)^2\E\norm{\nabla\phi(z_a)}^2\le\theta Z+C H
 \quad\text{for some }\theta<1 .
\]
Summing the expected values of $H$ over branching calls with
weights $e(v)$ gives a telescoping sum bounded by $\E D_M$.
Summing the contraction and using \eqref{rec:initial} then bounds
the corresponding sum of $Z$ over all calls by $C W^2$.

These estimates give $m^2\E\norm{b_a}^2\lesssim Z+H$ for $a>0$.
The first child starts at the same point as the parent, so
\[
 m\,m_0 b_0=mb+y-Y_{z_0}.
\]
The expected squared norm of the last difference is $O(Z+H)$.
Indeed, the displacement after the first child's unit step is the
sum of $-m\,m_a b_a$ for subsequent children and the extra connector
moves along a path of bounded length. Each extra move uses the
gradient of an internal vertex. Since $e_0<1$, Young's inequality gives
\[
 \sum_a e_a(m\,m_a)^2\E\norm{b_a}^2
 \le \theta' m^2\E\norm b^2+C(Z+H),\qquad \theta'<1 .
\]
The same argument bounds the sum of $e(v)M_v^2\E_v\norm{b_v}^2$
by $C W^2$. Replacing $b_v$ by $\Delta_v$ changes this bound by at
most a constant factor. Indeed, conditioning on a visit to child $a$
increases the expected squared norm of the parent mean gradient
by a factor of at most $1/\pi_a$, and $\sum_a e_a m_a^2/\pi_a$
is finite. This proves \eqref{tree:gen}.

\medskip\noindent\textbf{From mean gradients to the expected number of updates.}
Each change $\Delta_v$ contributes to all bottom calls below $v$.
For a visited call $v$, let $Q_v$ be the sum of
$(M_u/M_v)^q$ over its visited bottom descendants $u$, including
$v$ itself if it is a bottom call. These sums depend only on
branching. Their first moments are at most one by
$\sum_a w_a<1$. Their second moments are uniformly bounded as well.
Indeed, conditionally on a path the branching in distinct child
calls is independent. For the path $\mathcal P$ chosen at $v$ we have
$Q_v=\sum_{a\in\mathcal P}m_a^q Q_{va}$ at each branching call.
On squaring, mixed terms are bounded in expectation by the
first moments. The sum of coefficients of second moments after
averaging is $\sum_a\pi_a m_a^{2q}<1$.

Write the mean gradient of each bottom call as the mean gradient
at the root plus the changes along the path to that call.
By subadditivity of the power $r$, the contribution from depth
$l\ge1$ to
$\E\sum_{u\ \mathrm{visited\ bottom}}(M_u/M)^q\norm{b_u}^r$
is at most $\sum_{|v|=l}w(v)\E_v[\norm{\Delta_v}^r Q_v]$.
Put $h=2-2\sigma$. H\"older's inequality with reciprocal exponents
$hr/2,(1-h)r/2,1-r/2$, applied to the two sums in \eqref{tree:gen}
and the remaining factor, yields a geometric bound. With
\begin{equation}\label{rec:rho}
 \rho=\sum_a w_a
 \left[(w_a/c_a)^h(w_a/e_a)^{1-h}m_a^{-2\sigma}\right]^{r/(2-r)}
\end{equation}
we obtain
\[
 \sum_{|v|=l}w(v)\E_v[\norm{\Delta_v}^r Q_v]
 \lesssim W^r M^{-\sigma r}\rho^{l(1-r/2)}.
\]
Here $h+2(1-h)=2\sigma$. The remaining weights multiply along each
sequence, so their sum at depth $l$ is at most $\rho^l$. The required
moment of $Q_v$ has order $2/(2-r)\le2$, and $Q_v$ may depend on
$\Delta_v$. The root contributes $O((W/M)^r)$ by \eqref{rec:initial}
and H\"older's inequality. Appendix~\ref{app:cert} gives $\rho<0.99992$
in mode 3 and $\rho<0.99982$ in mode 4. Summing over depths
therefore bounds the weighted bottom sum by $C W^r M^{-\sigma r}$.

For $B\le M$ every bottom mass lies in $[B/48192,B]$. Adding the costs
in \eqref{tree:bottom} and using the first moment bound for the
root sum $Q_\varnothing$ gives \eqref{rec:generic}.
In Algorithm~\ref{alg:rec}, $B\asymp M^{d_p}$ with
$d_p=2\sigma_p r_p$ and $\eta_p=q-(q-1/2)d_p$.
This choice balances the powers of $M$ in the two terms of
\eqref{rec:generic}. The radius bound gives \eqref{rec:price}.
For $M<48192$ the cost is bounded by a numerical constant.
\end{proof}

\subsection{Completing an attempt}
\begin{proof}[Proof of Theorem~\ref{th:rec}]
Fix a class $p$ for which the assumptions hold. In classes 3 and 4,
extend $f-f_*$ by Lemma~\ref{lem:extension}. In class 2 use $f-f_*$
itself. Let $L$ bound the Lipschitz constant of the gradient of
this global function. Throughout epoch $j$,
\[
 (j+1)^4\le K\le(j+1)^4\max\{1,L\}.
\]
The first move of every attempt has length at most $LD/K$, so
for sufficiently large $j$ it satisfies both limits. Thus every
sufficiently late epoch takes at least one step unless the method
has already stopped.

Condition on the history before an attempt in mode $p$. Divide
the global function by $K$ to obtain $\phi$. For sufficiently
large $j$, the run and cost estimates apply to $\phi$. We first
estimate all three failure probabilities on an unrestricted attempt.
At a zero gradient we may complete the run with zero displacements
by omitting the gradient constraint in \eqref{tree:fill}. Each run
starts at the endpoint of the preceding run.

For a run of mass $m$ from $x$ to $y$, \eqref{tree:star} gives
\[
 \E\left[\norm{y-x_*}^2+2m\phi(y)+m^2\norm{\nabla\phi(y)}^2\right]
 \le\norm{x-x_*}^2 ,
\]
since the final unit step cannot increase the gradient norm.
By \eqref{tree:input} and \eqref{tree:energy}, the energy $U$ satisfies
\[
 \E U\le C m\left(\phi(x)-\E\phi(y)\right).
\]
In particular the expected objective is nonincreasing at successive
run endpoints. Both comparisons hold conditionally on the input.

Put $n=(j+1)^5$. Let $X_0$ be the initial point of the attempt
and $X_i$ the endpoint of the group of $n$ runs of mass $2^i$.
The first comparison bounds each expected squared input distance by
$D^2$. Summing over a group and using monotonicity in expectation gives
\[
 \E\phi(X_i)\le D^2/(2n\,2^i).
\]
The second comparison telescopes within each group. The expected
energy of the entire attempt is at most
\[
 C\sum_{i=1}^j 2^i\big(\E\phi(X_{i-1})-\E\phi(X_i)\big)
 \lesssim K^{-1}+j/n\lesssim(j+1)^{-4},
\]
since $\phi(X_0)\le LD^2/(2K)$. By Lemma~\ref{rec:cost} and Jensen's
inequality the expected total number of updates is at most
\[
 C j n\sum_{i=1}^j2^{\eta_p i}\lesssim (j+1)^6 2^{\eta_p j}.
\]
For the last run, $\E\norm{\nabla\phi(X_j)}^2\le D^2 2^{-2j}$.
To apply the final test, multiply this squared norm by $K^2$ to
return to the scale of the global function.
Markov's inequality gives failure probabilities $O(1/j)$ for the
energy limit, $O(j^{-2})$ for the update limit and
$O(j^{-2})$ for the final norm test.

Use the same random choices in the unrestricted and actual attempts.
The proposed moves agree until the first interruption, since each
check uses only the stepsize, current gradient and counters.
Every accepted move stays within the ball of radius $D$ by the
cumulative energy bound, so the gradients still agree after scaling.
Hence the actual attempt succeeds whenever the unrestricted one
meets both limits and passes the final test. This bounds the
conditional failure probability in mode $p$ by $C/j$ for large $j$,
uniformly over the entry history.

\medskip\noindent\textbf{A uniform bound over all stopping times.}
Call epoch $j$ bad if it reaches mode $p$ and all $j$ attempts
in that mode fail. A subsequent success in a slower mode leaves
this classification unchanged. A zero gradient counts as success
in the mode that reaches it. Epochs after termination are good and
cost no steps. Successive conditioning bounds the probability of
a bad epoch by $(C/j)^j$ for large $j$.
Let $B_*$ be the index of the last bad epoch, with $B_*=0$ if
there are none and $B_*=\infty$ if there are infinitely many. For any $s>0$,
\[
 \E\,2^{sB_*}\le1+\sum_{j\ge1}2^{sj}\Pr\{j\text{ is bad}\}<\infty .
\]
In particular $B_*$ is finite almost surely.

Let $T_j$ count the updates through epoch $j$, with $T_0=0$.
Since $\eta_4<\eta_3<\eta_2$, a good epoch takes at most
$6j(j+1)^8 2^{\eta_p j}$ updates. A bad epoch satisfies the same
bound with $\eta_2$. Summation gives
\[
 T_j\le C(j+1)^9 2^{\eta_p j}2^{(\eta_2-\eta_p)B_*}.
\]
Take $T_{j-1}\le N<T_j$ before stationarity. If $j>B_*+1$, the
preceding epoch ended with gradient norm at most $j^5 2^{-(j-1)}$.
The recommended point has at most this gradient norm. By convexity
its objective gap is at most
$D\norm{\nabla f(\widehat x_N)}$. Hence for $0<P<1/\eta_p$,
\begin{align*}
 &(N+1)^P\big(f(\widehat x_N)-f_*+\norm{\nabla f(\widehat x_N)}\big)\\
 &\qquad\le C 2^{P(\eta_2-\eta_p)B_*}
 (j+1)^{9P+5}2^{-j(1-P\eta_p)} .
\end{align*}
Since $1-P\eta_p>0$, the exponential decay dominates the polynomial
in $j$, so the last two factors have bounded product.
For $j\le B_*+1$ use the initial gradient norm and the same bound
on $T_j$, which give $C 2^{s(B_*+1)}$ for some $s>0$.
After stationarity both errors vanish. Taking the expected supremum
proves \eqref{rec:result}. Each stated exponent satisfies $P\eta_p<1$.
\end{proof}

For $p=2$ and $P=1.3608$, we have $1-P\eta_2=1701/(1250\cdot10^8)$. This small margin
can lead to a large constant when we absorb the polynomial in $j$.
The comparison of exponents is asymptotic.

\section{A randomized guarantee at the current iterate}\label{sec:last}

A long step can raise the objective even when the run ends with
a small gradient. To bound $\E[f(x_N)-f_*]$ at a fixed iteration
$N$, we begin each attempt with a random number of very short
steps. This delay spreads the effect of a temporary increase over
many possible positions. Ordinary steps at the end of the attempt
reduce any remaining excess before the next attempt starts.

\subsection{An attempt and its three possible modes}\label{last:attempt}
Each stage tries modes 4, 3 and 2 in that order. These modes use
the rules for a Lipschitz third derivative, Hessian and gradient,
respectively.
At stage $j=1,2,\ldots$ set the target scale $\delta=2^{-j}$.
Use $J=j+1$ to define the divisor $K=J^6$ and the energy cap
$E_{\max}=1/(100J^4)$. Energy is the sum of squared displacements.
An ordinary step has stepsize $1/K$.

Each mode sets an update limit $H$ and an energy limit
$E\le E_{\max}$ for the main sequence. An attempt lasts $3H$
updates, including the random delay, the main sequence and ordinary
steps for recovery.

Given the entry history, the delay, tree paths and threshold draws
are independent. Each test involving $V$ uses a fresh uniform draw
on $[1,2]$.
Only the candidate lengths of a single block share a draw.
Passing the target test $\norm{\nabla f(x)}\le V\delta$ starts
recovery. Passing the stage test $\norm{\nabla f(x)}\le2\delta$
ends the stage. Apply the latter test after all $3H$ updates and
after each fallback update.

\par\medskip\noindent\begin{minipage}{\linewidth}
\refstepcounter{algorithm}\label{alg:last}
\algstart{Algorithm \thealgorithm. Randomized gradient descent with recovery}
\lineof{0}{$x\gets x_0$}
\lineof{0}{\algword{for} $j=1,2,\ldots$ \algword{do}}
\lineof{1.5}{\algword{for} each attempt in the order below \algword{do}}
\lineof{3}{Draw $s$ uniformly from $\{0,\ldots,H-1\}$.}
\lineof{3}{Take $s$ steps of size $2^{-H^3}$.}
\lineof{3}{Run the main sequence with the tests below for at most $H$ updates.}
\lineof{3}{Take ordinary steps to complete $3H$ updates in this attempt.}
\lineof{3}{\algword{if} $\norm{\nabla f(x)}\le 2\delta$ \algword{then go to the next stage}}
\lineof{1.5}{Use the fallback rule until $\norm{\nabla f(x)}\le2\delta$.}
\algend
\end{minipage}\par\smallskip
In mode 4 apply the block stepsizes directly to $f$.
In modes 3 and 2 run the trees on $\phi=(f-f_*)/K$.
Thus a normalized tree stepsize $a$ gives $x\gets x-(a/K)\nabla f(x)$.
Keep all updates. A zero gradient stops the algorithm immediately.
In the analysis we repeat the final point after stopping.

\medskip\noindent\textbf{Common limits.}
Check the target at entry to the main sequence and at each
boundary specified below, once per boundary.
Start recovery (line 7) as soon as the target is met, the
prescribed sequence ends, or the main count reaches $H$.
The energy check and the mode 4 safeguards below can also
start recovery.
At least $H$ ordinary steps remain for recovery.

Reset the main energy counter at each attempt. Before each
main step, use the current gradient to compute the proposed
displacement. If the resulting cumulative energy would exceed
$VE/2$, skip the step and start recovery. The initial ordinary
steps in mode 2 use a separate budget and are excluded from this test.

In each attempt give the delay and recovery separate budgets
$E_{\max}$. In mode 2 give the initial ordinary steps a further
$E_{\max}$. If a step in any of these
series would use more than half its remaining budget, shorten it
to use exactly half. Deduct the actual squared displacement.

\medskip\noindent\textbf{Mode 4.}
Index the attempts by $e=0,\ldots,\lfloor j^{1/3}\rfloor$ in order.
Set the block scale $h$, limits $H,E$ and block parameter $n$ to
\[
 h=2^{-2e^2},\quad H=\lceil 2^{3e^2}\delta^{-2/3}\rceil,\quad
 E=\min\{E_{\max},\delta^{1/3}\},\quad n=2^{\max\{1,\lfloor j/3\rfloor\}}.
\]
Repeat $\steps(n,h)$, testing the target at each block boundary.
At a block start $x$ where the target is missed, set
$t=\norm{\nabla f(x)}$ and enter recovery if $t>V2^e\delta$.
Keep this $t$ fixed throughout the block. Number steps in the
block from one. Before steps $i=3,5,\ldots$, apply the pair test
\eqref{eq:guard} with right side $(7+V)t$ before the energy check. If the pair test
fails, skip the step and start recovery. After every executed step,
start recovery if the new gradient norm exceeds $(1+V)t$.

\medskip\noindent\textbf{Mode 3.}
Make up to $j$ attempts, each with $n$ runs of mass $M$.
Choose the mass, count and limits as follows.
\begin{equation}\label{last:three}
 M=2^{\lceil j/1.3694\rceil},\quad n=\left\lceil J^{16}/(M\delta)\right\rceil,\quad
 H=J^{24}M,\quad E=\min\{E_{\max},J^4M\delta\}.
\end{equation}
Use Tree A and test the target after each run. In the block rule
use $r=r_3=5/27$. Set the cutoff exponent $d$
and the recursion cutoff $B$ to
\[
 d=1999/4500,\qquad B=\max\{48192,2^{\lfloor d\log_2 M\rfloor}\}.
\]
In \eqref{tree:fill} use $J=j+1$ and draw one $V$ for all candidate
sizes at each block selection. Thus the gradient condition for a
candidate of sum $S$ is $V\norm{\nabla\phi(x)}\le(JS)^{-1/(2r)}$.

\medskip\noindent\textbf{Mode 2.}
Make up to $\lceil j^{2/3}\rceil$ attempts. Use Tree B with cutoff
$99981$. Each bottom list consists of normalized unit steps and,
if needed, a final fractional step. Let $\eta=1442/1963$ be the cost
exponent for Tree B from Lemma~\ref{lem:cost}. Each group has $n$
runs of the same mass, with $M$ the largest mass. Set
\begin{align}
 \beta&=(1-\eta)/(3-\eta)=521/4447,\qquad
 \lambda=\beta+(1-\beta)\eta=1-2\beta=3405/4447,\notag\\
 n&=2^{\lceil\beta j+\sqrt j\rceil},\qquad M=2^{\lceil(1-\beta)j\rceil},
 \qquad H=\lceil 2^{4\sqrt j+\lambda j}\rceil,\qquad E=E_{\max} .
 \label{last:two}
\end{align}
Start with $\lfloor H/3\rfloor$ ordinary steps. They count toward
$H$ and use their own budget $E_{\max}$.
Then perform one group for each mass $m=n,2n,4n,\ldots,M$.
Test the target after the initial ordinary steps and after every run.
Omit the tree runs if $n>M$. In modes 3 and 2 draw paths with
their original probabilities, without conditioning on run length.

\medskip\noindent\textbf{Fallback.}
For $k=j+1,j+2,\ldots$, take up to $k^8\delta^{-2}$ steps of size
$1/k^6$ using a fresh budget $1/(100k^4)$ per series, with the same
shortening rule. Leave the stage as soon as an update gives
$\norm{\nabla f(x)}\le2\delta$. If a series ends without meeting
this test, continue at $k+1$ from the point reached.

\begin{theorem}[Current iterate]\label{th:last}
Let $D=\sqrt{R^2+3}$. Choose a smoothness assumption and a rate
exponent $P$ from the same row below. For every fixed $N\ge0$,
Algorithm~\ref{alg:last} satisfies
\[
 \E[f(x_N)-f_*]\le C_P(N+1)^{-P}.
\]
\begin{center}\normalfont\small
\begin{tabular}{@{}clcc@{}}
\toprule
Class $p$ & Assumption & Admissible $P>0$ & Example rate\\
\midrule
2 & Globally Lipschitz gradient & $P<4447/3405$ & $O(N^{-1.306})$\\
3 & Lipschitz Hessian within distance $3D$ of $x_*$ &
 $P<1.3694$ & $O(N^{-1.369})$\\
4 & Lipschitz third derivative on the same ball &
 $P\le3/2$ & $O(N^{-1.5})$\\
\bottomrule
\end{tabular}
\end{center}
For a Lipschitz third derivative, every realization satisfies
\[
 f(x_N)-f_*+\norm{\nabla f(x_N)}\le C(N+1)^{-3/2}.
\]
Constants can depend on $R$, the indicated Lipschitz constant,
the exponent and, in classes 3 and 4, $\norm{\nabla^2 f(x_*)}$.
They are independent of dimension. The method uses none of these
parameters and does not require the horizon.
\end{theorem}

For a Lipschitz gradient or Hessian, fix $N$ before drawing the
delays, paths and thresholds. The expectation includes runs still
in progress at step $N$. The rate for $\norm{\nabla f(x_N)}$ in
these two classes remains open.

\subsection{Confinement and ordinary steps}
In the proof write $F(x)=f(x)-f_*$ and $t(x)=\norm{\nabla f(x)}$.
We omit the argument when the point is clear.
Each stage has at most $3J$ attempts, each using energy at most
$4E_{\max}$. Including fallback, the total energy is
bounded, on every realization, by
\[
 \sum_{j\ge1}\frac{12}{100(j+1)^3}+
 \sum_{j\ge1}\sum_{k>j}\frac1{100k^4}<1.
\]
By \eqref{eq:dist} all executed iterates lie in the ball of radius
$D$ about $x_*$. Convexity gives $F(x)\le Dt(x)$ there. For the
analysis of unrestricted runs in classes 3 and 4, extend the objective
from this ball by Lemma~\ref{lem:extension}. Use the original
objective in class 2. Write $L$ for a global gradient Lipschitz
bound and retain $F,t$ for the gap and gradient norm.

For $K\ge L$, an ordinary step decreases $F$ by at least $K/2$
times its squared displacement and cannot increase $t$, by
cocoercivity. Summing gives an energy bound of twice the entry
gap divided by $K$, hence $O(J^{-6})$, for an unrestricted series.
For large $j$ this is less than $E_{\max}/2$, so shortening never occurs.
Bounded gradients give the same conclusion for the delay, since
its energy is at most $CH2^{-2H^3}$. The ordinary-step argument
with $K=k^6$ applies to fallback for large $k$. A full fallback series
starting each step with norm above $2\delta$ would decrease the gap
by at least $2k^2$. This proves termination with total fallback cost
$O(J^8\delta^{-2})$, including a change of constant for early stages.
At entry to stage $j\ge2$ we have $t\le4\delta$ and $F\le4D\delta$.

In what follows $j$ is sufficiently large. All bounds are uniform over
the starting history whenever the stated entry conditions hold.
We use $C$ for constants with the dependencies of Theorem~\ref{th:last}
and allow these constants to change between inequalities.

\subsection{Total excess, recovery and a random start}\label{last:shift}

The random delay converts a bound on the total excess above the
entry value into a bound at one position. Consider any sequence of updates
$x_{i+1}=x_i-h_i\nabla f(x_i)$ starting at $x$ with actual
stepsizes $h_i>0$ and energy $U$.
Write $v_+=\max\{v,0\}$.
Convexity gives
\begin{equation}\label{last:record}
 2\sum_i h_i(F(x_i)-F(x))_+\le U .
\end{equation}
Indeed, start a new segment at each strict running minimum of $F$.
On a segment starting at $w$, the excess is at most $F(x_i)-F(w)$,
and
\[
 2h_i(F(x_i)-F(w))\le\norm{x_i-w}^2-\norm{x_{i+1}-w}^2
                              +\norm{x_{i+1}-x_i}^2 .
\]
The squared distances telescope up to the next record or the
end of the sequence. Summing over segments gives \eqref{last:record}.
Only the proof uses objective values.

Now let $K\ge L$. Append at least $H$ full ordinary steps,
writing $F_{\rm end}$ for the resulting gap. Here $U$ counts only
the energy before recovery. Then
\begin{equation}\label{last:repair}
 F_{\rm end}\le F(x)+KU/H,\qquad
 \sum_{i\ {\rm in\ recovery}}(F(x_i)-F(x))_+\le C K U .
\end{equation}
Before recovery the gap increases by at most $LU/2$. This follows
by summing the smoothness bound and discarding its nonpositive
linear term at each step.
As long as the gap stays above $F(x)$, the recovery energy is at most
$LU/K\le U$. Apply \eqref{last:record} to both parts together.
If the final gap exceeds $F(x)$, all recovery gaps are at least
$F_{\rm end}$, proving the first inequality. For the sum, stop just
before the step crossing the initial level and bound the excess at
the start of that step separately by $LU/2$.

For $Q>0$, if all main steps have size at least $1/Q$, their
unweighted excess sum is at most $QU/2$ by \eqref{last:record}.
If smaller steps occur in isolation, the bound becomes $C(Q+L)U$.
Indeed, the excess at the start of each such step is bounded by the
preceding excess plus $L/2$ times the squared displacement of the
preceding step. The initial excess is zero.

\medskip\noindent\textbf{Control at a fixed position.}
Condition on the entry history and fix a position
$\ell\in\{0,\ldots,3H-1\}$. Construct an auxiliary path $Z_i$
from the attempt input $Z_0$. Start the main sequence immediately,
apply all tests and limits, and append $3H$ recovery steps. Use the
same paths and thresholds as in the actual attempt. The auxiliary
path is independent of the delay $s$. Inserting $s$ idle steps
at the start would put the iterate at $Z_{(\ell-s)_+}$ at position
$\ell$.
Let $A\ge F(Z_0)$ be any reference value determined by the auxiliary
path. The current iterate $x_{\rm pos}$ at position $\ell$ in the
actual attempt satisfies
\begin{equation}\label{last:delay}
 \E F(x_{\rm pos})\le
 \E A+\frac1H\E\sum_{i=0}^{3H-1}(F(Z_i)-A)_++O(2^{-H}).
\end{equation}
First consider the path with idle steps. Given the whole auxiliary
path, including $A$, each positive index has probability at most
$1/H$ of being selected. Index zero contributes no excess above
$A$. This gives the first two terms.

We now account for the actual delay steps of size $2^{-H^3}$.
At the start of the two main sequences the iterates differ by at
most $CH2^{-H^3}$. Until the first discrepancy in test outcomes,
the stepsizes agree because the discrete choices and masses agree
and shortening is inactive. A step of size $h_i$ on $f$
amplifies distance by at most $1+Lh_i$. All masses, stepsizes and
pair ratios are bounded by fixed powers of $H$ by the displayed
parameters. Thus the distance over $3H$ positions is at most
\[
 CH2^{-H^3}(1+CH^C)^{3H+1}\le2^{-H^2}.
\]
The same bound covers positions during the initial delay. Both
paths stay in the stated ball by the energy budgets. The extra
ordinary steps on the auxiliary path are covered by the same
unrestricted descent bound. To couple stationary paths, continue
all tests with zero moves at a zero gradient, omitting the last
constraint of \eqref{tree:fill} there. This leaves the iterates fixed.

We use the random thresholds to bound the probability of a first
discrepancy through line 7. Up to that point, norms, gradient
differences and accumulated energies differ by at most $CH^C2^{-H^2}$.
The widths
$\delta$, $2^e\delta$ and $E/2$ are bounded below by $H^{-C}$.
For pair and prefix tests divide by the block starting norm,
which exceeds $\delta$ on both paths if both miss the target.
The resulting ratios still differ by at most $CH^C2^{-H^2}$. In mode 3, rewrite
each candidate test as
$\norm{\nabla\phi(x)}(JS)^{1/(2r)}\le1/V$. The density of $1/V$
is bounded. Take a union bound over candidates \emph{before}
conditioning on their shared draw. There are only polynomially many
comparisons in $H$, since every list uses a fixed finite branching
tree of depth $O(1+\log M)$ and each size search is dyadic.
Consequently the probability of any discrepancy is at most
$CH^C2^{-H^2}$ by conditioning before each fresh draw. Line 8 is
tested only after all $3H$ steps. Boundedness and Lipschitz continuity
of $F$ on the ball now prove \eqref{last:delay}. The average retains
the full law of the auxiliary path given the entry history, including
paths on which a discrepancy occurs.

\subsection{Mode 4 and the pathwise bound}
In every class, \eqref{last:repair} bounds the total increase over
the mode 4 attempts of one stage by
$\sum_{e\ge0}K\delta\,2^{-3e^2}\le CK\delta$. Here and below
we apply \eqref{last:repair} from the end of the delay, which can
only decrease the gap for large $j$.
Every main step has size at least $h$. Taking the entry gap as $A$
in \eqref{last:delay}, the expected increase at any fixed
position is at most $C(K+h^{-1})E/H+O(2^{-H})\le CK\delta$.

Suppose now that the third derivative of the extension is
$M_4$-Lipschitz. We first bound the gradient during any fixed
number of attempts, then show that a fixed attempt index suffices
for success at every large stage. For a block starting with gradient
norm $t$, put
$S=h(n^2-1)/3\asymp h\delta^{-2/3}$. The upper threshold gives
$t\le2^{e+1}\delta$, hence
\[
 \varepsilon=400\sqrt{M_4}\,tS^{3/2}\le C\,2^{e-3e^2}.
\]
For fixed $e$ the gradient norm at the end of each executed prefix
is at most $C_e t$, including after a step that triggers an
interruption. The norm before each step is at most $3t$.
For initial and short steps use smoothness.
For a long step, repeat \eqref{e:pair} with $3t$ in place of $2t$.
Write $h_-,h_+$ for the short and long stepsizes of the pair and
$u$ for the final gradient norm divided by $t$. The two
displacements are bounded by $3h_-t,3h_+t$ and the corresponding
gradient differences by $6t,(3+u)t$. By \eqref{e:taylor} and the
pair threshold,
\[
 u\le 3+9(1+2hL)+C\varepsilon\sqrt{3+u}.
\]
This bounds $u$. Together with ordinary descent and the upper test
at block starts, this proves $t(x)\le C_e\delta$ throughout any
fixed finite initial set of attempts, starting with $t(x)\le4\delta$.

For sufficiently large $e$, $hL\le1/4$ and $\varepsilon$ is
sufficiently small. Lemma~\ref{lem:higher} and the small-scale
argument of Section~\ref{sec:guard} guarantee all pair and prefix
tests, with prefix norms at most $2t$. By Lemma~\ref{lem:endnorm}
the endpoint norm is at most $t$. By \eqref{e:support}, a full
block decreases the potential $x\mapsto F(x)+S\norm{\nabla f(x)}^2$
by at least $St^2/20$.
Indeed if the norm drops below $t/2$, the penalty decrease
$3St^2/4$ covers a possible gap increase of $9\varepsilon St^2$.

Fix such an $e$ and suppose the first block starts. Continue complete
blocks for analysis until the norm falls to $\delta$ or below,
ignoring upper thresholds and limits. At every block start the norm
remains at most $2^{e+1}\delta$. The initial potential is at most
$C2^e\delta$, since $F\le Dt$ at entry and $S2^e\delta\le C$.
Each block uses $n-1$ steps and energy at most $4S^2t^2$.
Summing the potential decrease gives bounds
\[
 \frac{C(n-1)2^e\delta}{S\delta^2}
    \le C2^{e+2e^2}\delta^{-2/3}\le H,\qquad
 CS2^e\delta\le C2^{e-2e^2}\delta^{1/3}\le E/2
\]
for sufficiently large $e$ and $j$. Thus, from a fixed index
$e_1$ on, an attempt can end its main sequence only at a block
boundary, upon passing the target or exceeding the upper threshold.
In particular the norm cannot increase between these attempts.
The earlier attempts leave the gradient norm bounded by $C_1\delta$.
Choose a fixed $e_*\ge e_1$ with $2^{e_*}\ge C_1$. The norm then
satisfies the upper threshold throughout attempt $e_*$, so the
stage succeeds by that attempt.
All these indices are available for large $j$.

The gradient norm is $O(\delta)$ throughout the stage, which costs
$O(\delta^{-2/3})$ steps. Summing the preceding stage lengths
geometrically and using $F\le Dt$ proves the pathwise assertion.

\subsection{Mode 3 and a common mass}
In both remaining classes the entry gap is at most $CK\delta$.
Each attempt can increase it by at most $KE/H\le J^{-14}\delta$
by \eqref{last:repair} and \eqref{last:three}. Thus every attempt
and the subsequent mode start with the same $O(K\delta)$ bound.
All normalized steps are at least one except for isolated fractional
steps in the bottom lists, separated by connectors or final units.
By \eqref{last:record}--\eqref{last:delay} any fixed position in
the attempt has expected gap at most $CK\delta$.

In class 3, condition on the input to the main sequence. Analyze
all $n$ runs without the update and energy limits or target tests.
The normalized gap $\phi=F/K$ has gradient Lipschitz constant at
most $1/4$ and Hessian Lipschitz constant at most one. Let $y_i$ be
the run endpoints and $U_i$ the run energies. The initial gap for $\phi$ is
$O(\delta)$. Summing \eqref{tree:input} and \eqref{tree:energy}
and using monotonicity of the gradient norm on the final unit step gives
\[
 \E\sum_i U_i\le CM\delta,\qquad
 \E\sum_i t(y_i)^2\le C K^2\delta/M .
\]
Hence the probability of exceeding $E/2$ or failing to obtain
a norm at most $\delta$ is at most
$C(M\delta/E+K^2/(nM\delta))\le CJ^{-4}$.

To check the update limit, use the cost estimate based on objective
decrease. Let $W_i^2$ be $M$ times the expected decrease in $\phi$
during run $i$, conditional on its input. Recall the exponents $r=5/27$,
$\sigma=83/100$ and $q=1250/1701$ from Lemma~\ref{rec:cost}.
By \eqref{rec:generic} the conditional expected number of updates
in run $i$ is at most
\[
 CJ(M/B)^q\big(\sqrt B+B M^{-\sigma r}W_i^r\big).
\]
Telescoping gives $n^{-1}\sum_i\E W_i^2\le CM\delta/n
\le C(M\delta)^2$. By \eqref{last:three}, $M\delta\asymp M^{-0.3694}$.
Concavity therefore bounds the average of $\E W_i^r$ by
$CM^{-0.3694r}$. With $B\asymp M^d$, our choice
$d=2r(\sigma+0.3694)=1999/4500$ balances the two terms. The total
expected cost is at most
$CJnM^{q-(q-1/2)d}$. Since
\[
 2-1.3694-q+(q-1/2)d=2641/38272500>0,
\]
Markov's inequality bounds the probability of exceeding $H$ steps
by $CJ^{-7}$.

Couple the unrestricted runs to the actual runs up to the first
interruption. Each executed iterate stays within the ball of
agreement of the functions. If the full energy is at most $E/2$,
no energy test can fail. With the update limit also satisfied, a
run endpoint of norm at most $\delta$ passes every possible target
threshold unless recovery already began at an earlier success.
In either case the norm remains at most $2\delta$ in recovery.
Thus the conditional failure probability is at most $CJ^{-4}$.
Conditioning successively on the attempt inputs bounds the
probability of reaching mode 2 in class 3 by $(CJ^{-4})^j$.

\subsection{Mode 2 and increasing masses}\label{last:groups}
An attempt in this mode may start anywhere in the ball.
From the end of the delay, analyze the complete main sequence
without target tests or limits. The same estimates apply to the
auxiliary path in \eqref{last:delay}.
Use the parameters of \eqref{last:two} and the normalized gap
$\phi=F/K$. Each group has $n$ runs of one mass $m$, with $M$
the largest mass. We have $n\le M$ and $H\ge n^2$ for large $j$.

\medskip\noindent\textbf{The input to a group.}
Each group must supply a small gap and a small gradient for the
next mass. For the first group, the $\lfloor H/3\rfloor$ ordinary steps give
$\phi\le C/H$ and $\norm{\nabla\phi}^2\le C/H^2$.
On the first half, telescope squared distances using
$2\phi(x-\nabla\phi(x))\le\norm{x-x_*}^2-
\norm{x-\nabla\phi(x)-x_*}^2$, by convexity and smoothness.
On the second half sum the decrease in $\phi$, at least
$\norm{\nabla\phi}^2/2$ per step, and use norm monotonicity.

Write $X_i$ for the point after $i$ runs of the current mass $m$,
$i=0,\ldots,n$. By \eqref{tree:star}, the expected squared distance
at every run boundary remains at most $D^2$. Summing this inequality
over the first $i$ runs and using monotonicity of the expected
objective from \eqref{tree:input}, we obtain
\[
 \E\phi(X_i)\le D^2/(2im),\qquad i\ge1 .
\]
Over the second half of the group, \eqref{tree:input} bounds the sum
of the expected squared norms of $\nabla\phi$ at run endpoints
by $C/(nm^2)$.
By Lemma~\ref{lem:exc} in Appendix~\ref{sec:exc}, one run can
multiply the conditional expected squared norm by at most $1+1/m^2$.
Since $(1+1/m^2)^n\le\exp(n/m^2)\le\mathrm e$, the last squared norm
in expectation is at most $\mathrm e$ times the average over the
second half. Thus $\E\norm{\nabla\phi(X_n)}^2\le C/(nm)^2$.
Apply these endpoint bounds at mass $m/2$, or the initial series
bounds when $m=n$, then propagate through the group to get
\begin{equation}\label{last:group}
 \E\phi(X_i)\le C/(nm),\qquad
 \E\norm{\nabla\phi(X_i)}^2\le C/(nm)^2,\quad 0\le i\le n .
\end{equation}

\medskip\noindent\textbf{Summing the cost of excursions.}
A constant gradient can produce a large displacement while the
objective decreases. Separating this contribution will give a
sharper bound on the energy needed for recovery. Index the runs
by $0\le i<n$. For the run from $X_i$ to $X_{i+1}$, let
$t_i=\norm{\nabla\phi(X_i)}=t(X_i)/K$ be the normalized gradient norm.
A constant gradient of this norm would give squared displacement
$B_i=m^2t_i^2$. Let $z_i$ be the point before the final unit step
and let $\E_i$ condition on the history at $X_i$. Set
\[
 A_i=(m^2+2)t_i^2-m^2\E_i\norm{\nabla\phi(z_i)}^2 .
\]
These $A_i,B_i$ are the quantities $A,B$ in Lemma~\ref{lem:exc}
for this run. We have
\[
 \sum_{i<n}\E B_i\le C/n,\qquad
 \sum_{i<n}\E A_i
 \le m^2\E t_0^2+2\sum_{i<n}\E t_i^2\le C/n^2 .
\]
The second estimate telescopes since $t_{i+1}\le\norm{\nabla\phi(z_i)}$,
and uses \eqref{last:group} and $m\ge n$. Let $U_i$ be the energy
of the run. Let $P_i$ be the sum of $(\phi(x)-\phi(X_i))_+$ over its
iterates $x$, including both endpoints. By \eqref{eq:exc},
\begin{equation}\label{last:excess}
 \E\sum_{i<n}\big[P_i+(U_i-2B_i)_+\big]\le C J^6/n^2 .
\end{equation}
Use the same draws for the complete sequence and its executed
prefix. Truncating a run can only reduce its summand, so
\eqref{last:excess} holds for the executed prefix without conditioning
on the interruption. Adding back the constant-gradient contribution
bounds the expected energy of the full group by $C/n+CJ^6/n^2$.

\medskip\noindent\textbf{Success probability.}
There are at most $J$ groups. Summing the geometric series of
costs from Lemma~\ref{lem:cost} bounds the expected number of
updates in all tree runs by $CnM^\eta$.
By Markov's inequality the probability that the trees use more than
$E/2$ energy, exceed the remaining update budget, or end the final
group with $\norm{\nabla f(X_n)}>\delta$ is bounded by
\[
 C\left(\frac{J^{11}}{n}+\frac{nM^\eta}{H}
         +\frac{K^2}{(nM\delta)^2}\right)\le 2^{-c\sqrt j}
\]
for some $c>0$, by \eqref{last:group} and \eqref{last:two}.
The executed attempt follows this complete sequence up to
interruption. If the target is reached earlier, then $t\le2\delta$
throughout recovery. The conditional bound applies
at each attempt, so fallback has probability at most $2^{-c j^{7/6}}$.

\subsection{An interruption selected by the history}\label{last:interrupt}
The $O(1/n)$ bound on expected group energy suffices for the
success probability. For recovery we need a sharper bound on the
energy of the final incomplete run. Its index can depend on all
preceding steps, so we take a maximum over the complete sequence.

Within a group, $(1+1/m^2)^{-i} B_i$ is a nonnegative
supermartingale by Lemma~\ref{lem:exc}. Its initial expectation
is at most $C/n^2$ by \eqref{last:group}. Stopping at the first
crossing of a level $u>0$ and using $(1+1/m^2)^n\le\mathrm e$ gives
\[
 \Pr\!\left(\max_{i<n}B_i>u\right)\le C/(un^2),\qquad
 \E\min\{1,\max_{i<n}B_i\}\le C(1+\log n)/n^2 .
\]
The second bound integrates the first, capped at one, up to $u=1$.
If recovery begins inside run $i$, let $U'$ be the energy spent on
the executed prefix of that run. It is at most both $1$ and $U_i$, hence
\[
 U'\le (U_i-2B_i)_++2\min\{1,B_i\}.
\]
At a boundary set $U'=0$. Only one run can be interrupted, so on
each realization of the complete sequence,
\[
 U'\le\sum_{\rm groups}\left[
       \sum_{i<n}(U_i-2B_i)_++2\min\{1,\max_{i<n}B_i\}\right].
\]
Apply \eqref{last:excess} and the group maximum estimate, then sum
over at most $J$ groups. This gives $\E U'\le CJ^7/n^2$ without
conditioning on the selected run.

\medskip\noindent\textbf{An upper bound at the visited boundaries.}
Let $F_0$ denote the gap at the start of the attempt. By
\eqref{tree:input}, the gaps at run endpoints in the complete
sequence form a nonnegative supermartingale with initial value at
most $F_0$.
For their maximum $Z$ and $u>0$ we have $\Pr(Z>u)\le F_0/u$.
Let $A$ be the maximum of $F_0$ and the gaps at all visited
run boundaries, including the input of a possible unfinished run.
Choose $C_0\ge1$ bounding $F$ on the working ball. Then
$A\le F_0+\min(C_0,Z)$. Integrating from $\delta^2$ to $C_0$ and
bounding the remaining integral by $\delta^2$ gives
$\E A\le CJ F_0+\delta^2$.

\medskip\noindent\textbf{An arbitrary position.}
Apply this bound to the auxiliary path in \eqref{last:delay}.
Its boundary maximum $A$ is independent of the shift $s$ conditional
on the entry history. During the initial ordinary steps the gap is
at most $F_0$. Within each tree run the sum of excesses above $A$
is bounded by $K P_i$. If recovery begins inside a run, apply
\eqref{last:repair} from its input. If recovery begins at a
boundary, ordinary steps decrease the objective. Thus the total
expected excess above $A$ is at most
$CKJ^7/n^2$, also for the longer auxiliary recovery. It follows that
\begin{equation}\label{last:position}
 \E F(x_{\rm pos})\le CJ F_0+C\delta^2+
             CKJ^7/(Hn^2)+O(2^{-H})\le CJ F_0+C\delta .
\end{equation}
Indeed $Hn^2\ge2^{j+4\sqrt j}$ by $\lambda+2\beta=1$.
For the final position of the actual attempt the same bound follows
directly from $F_{\rm end}\le A+KU'/H$, using the boundary maximum
of the actual attempt, even for a fixed shift $s$.
The choice of $\beta$ balances the exponents in $nM^\eta$ for the
tree updates and $1/(n^2\delta)$ for recovery.

\medskip\noindent\textbf{Repeated attempts.}
The first mode 2 attempt starts with gap at most $CK\delta$.
For each attempt, count its starting and ending gaps as zero if
the attempt is never reached. The starting gap of each subsequent
attempt is then at most the ending gap of the preceding attempt.
Apply \eqref{last:position} conditionally. With at most
$\lceil j^{2/3}\rceil$ attempts this costs a factor of at most
$(CJ)^{1+\lceil j^{2/3}\rceil}=2^{o(j)}$, in addition to $CK$.
Thus each reached position, weighted by the indicator of reaching
its attempt, contributes at most $2^{-j+o(j)}$ in expectation.

\subsection{From stages to a fixed iteration}
\begin{proof}[Completion of the proof of Theorem~\ref{th:last}]
In classes 2 and 3 fix an admissible rate exponent $P$ and an
iteration $N$. Let $j_N$ be the stage that takes the step from
$x_N$. Set $j_N=\infty$ after termination, when the gap is zero.
An attempt starting at $x_r$ has a budget of $3H$ steps. Before
any draw in this attempt we know whether $r\le N<r+3H$ and, if so,
the position $N-r$. If a zero gradient ends it early, extend the
interval by stationary steps with zero gap. Apply the conditional
bound at that position. Keep the indicator of reaching the attempt.
By nonnegativity we can drop the indicator that the attempt contains
$N$ from the upper bound.

In class 2 sum over the $O(J)$ attempts and bound the contribution
of fallback by $C2^{-c j^{7/6}}$, by confinement. In class 3
reaching mode 2 or fallback contributes at most $C(CJ^{-4})^j$.
The preceding bounds for modes 4 and 3 therefore give, in both
classes, uniformly in $N$,
\[
 \E[F(x_N)\mathbf1_{\{j_N=j\}}]\le2^{-j+o(j)} .
\]
The event $j_N=j$ enters through the indicator. We condition only
on the history at the start of an attempt.

Outside the exceptional events just bounded, stage $j$ takes at most
$2^{\lambda j+o(j)}$ steps in class 2 and $2^{j/1.3694+o(j)}$ in class 3,
by \eqref{last:two} and \eqref{last:three}. These bounds include the
$2^{2j/3+O(j^{2/3})}$ steps in mode 4. On every realization a stage
takes at most $CJ^8 2^{2j}$ steps.

We now bound the probability that iteration $N$ still lies in an
early stage. Choose $P'>P$ with $P'<1/\lambda$ in class 2 and
$P'<1.3694$ in class 3.
Put $\ell=\lfloor P'\log_2(N+1)\rfloor$. Stages $j<\ell/5$ together take
$o(N)$ steps even at their maximum lengths. If no exception occurs from
$\ell/5$ through $\ell$, the sum of the stage bounds over this range is
also $o(N)$ by the strict upper bound on $P'$.
The probability of any exception in this range decays faster than
every inverse power of $N$. Hence
\[
 \E F(x_N)\le C\Pr(j_N<\ell)+\sum_{j\ge \ell} 2^{-j+o(j)}
             \le C_P(N+1)^{-P}.
\]
An increase of the constant covers the finitely many early stages.
\end{proof}

\clearpage
\makeatletter
\def\toclevel@section{0}
\makeatother
\section{Discussion}\label{sec:conclusion}
\noindent\textbf{Open rates.}
Consider deterministic scalar gradient steps with a dimension-independent
gap bound at every iterate. For a Lipschitz Hessian,
Theorem~\ref{th:given} gives $O(N^{-20259/14009})$
and Proposition~\ref{th:trade} gives a lower bound of $\Omega(N^{-3/2})$.
Closing this gap remains open. A second goal is to attain the upper
bound without knowing the order while retaining the other two rates
of Algorithm~\ref{alg:three}.

For $3<p<4$, suppose the H\"older exponent $p-3$ of the third derivative is given.
Then Theorem~\ref{th:adapt} gives $O(N^{-2+2/p})$.
Proposition~\ref{th:trade} gives $\Omega(N^{-2+2/(p+1)})$ for
deterministic rules with uniform bounds at every iterate. For example,
at exponent $1/2$ these bounds are $O(N^{-10/7})$ and $\Omega(N^{-14/9})$.

For randomized rules, the choice of point matters. The rates in
Table~\ref{rec:table} concern the point with the smallest observed
gradient norm. It remains open whether one rule with unknown order
and horizon can attain all these rates for $\E[f(x_N)-f_*]$ at
each fixed $N$.

\medskip
\noindent\textbf{Forgetting old curvature observations.}
Algorithm~\ref{alg:rec} updates its estimate $\ell$ of the gradient
Lipschitz constant after each step. At the start of epoch $j$ it
sets the divisor $K=(j+1)^4\ell$ and keeps it fixed throughout the epoch. The new observations enter $K$ at the next epoch.
The proof of Theorem~\ref{th:rec} uses only the bounds $1\le\ell\le\max\{1,L\}$, where
$L$ bounds the gradient Lipschitz constant of $f$ or its extension.
This leaves some freedom in the update. We can keep $\ell=1$
throughout or write $\ell_k$ for the estimate at $x_k$ and use
\[
 \ell_{k+1}=\max\left\{1,\frac{\ell_k}{2},
 \frac{\norm{\nabla f(x_{k+1})-\nabla f(x_k)}}{\norm{x_{k+1}-x_k}}\right\},
 \qquad \ell_0=1 .
\]
Each ratio is at most $L$, so induction gives the required bounds.
In the second variant, the contribution of a large observation to
the estimate halves at every step. The stepsizes respond to the
updated estimate only at the next epoch boundary, when the rule
also increases the factor $(j+1)^4$.

\medskip\noindent\textbf{Randomized stepsizes on changing graphs.}
Our guarantees concern a fixed objective. Consider an extension of
Section~\ref{sec:motivation} to connected undirected weighted graphs on the
same vertices. Let $\mathcal L_k$ be the graph Laplacian in round $k$.
All rounds share the target $\bar x\mathbf 1$, where $\mathbf 1$ is the
all-ones vector. With $e_k=x_k-\bar x\mathbf 1$, the objective and
the disagreement update are
\[
 f_k(x)=\tfrac12 x^\top\mathcal L_k x,\qquad
 e_{k+1}=(I-h_k\mathcal L_k)e_k .
\]
Assume a known horizon $N$, spectral bounds
$0<\mu<L$ and a drift bound $0<\delta<L-\mu$. Require all nonzero
eigenvalues to lie in $[\mu,L]$ and $\norm{\mathcal L_{k+1}-\mathcal L_k}\le\delta$.

All vertices use the same stepsize sequence $h$ drawn from a distribution
$P$ on $(0,\infty)^N$. An adversary knows $P$ and fixes the initial state
and all graphs before the draw. Thus the network cannot react to the
realized timing of long steps. We propose to compare the minimax
expected squared disagreement
\[
 \inf_P\ \sup_{\substack{\mathcal L_0,\ldots,\mathcal L_{N-1}\\
                         e_0\perp\mathbf 1,\ \norm{e_0}=1}}
       \E_{h\sim P}\norm{e_N}^2
\]
with the best deterministic guarantee, obtained by restricting $P$ to point masses.

\medskip\noindent\textbf{Practical limitations.}
Noise can distort the gradient ratios and the block tests.
The trees are large, and stepsizes in the random delay of
Algorithm~\ref{alg:last} can round to zero in floating-point arithmetic.

\section*{Use of generative AI}
The authors used ChatGPT (OpenAI) to design and analyze stepsize
rules, derive and check parts of the proofs, construct examples,
develop and verify finite certificates, review related work and
draft and edit the manuscript and its \LaTeX{} source. The authors take full
responsibility for the results, proofs, references and presentation.

\clearpage
\makeatletter
\def\toclevel@section{1}
\makeatother
\pdfbookmark[0]{Appendices}{supplement}
\appendix
\section{Convex convergence by restarting the method of He and Jiang}\label{app:restart}
Under the global gradient and Hessian Lipschitz bounds $L,M_3>0$
of Section~\ref{sec:comparisons}, we prove $f(x_N)-f_*=O(N^{-4/3})$
by restarting the method of \citet{he2026gradient}.
For a target gradient norm $\delta>0$ their Theorem~4.2 contains
the term $\bigl(f(x_0)-f_*\bigr)\sqrt L\,M_3^{1/4}\delta^{-7/4}$. We halve the tolerance at each
restart. The initial norm of each run is then at most twice its own
tolerance. A bound on the distance to a minimizer converts this
norm bound into a gap bound by convexity. This supplies a factor
of $\delta$ in the initial gap and reduces the cost per run to
order $\delta^{-3/4}$. To get a rate at every iterate, we must also
bound the gap between successive restarts.
Here $\lesssim$ hides only numerical constants.

\begin{lemma}[Geometric restarts]\label{lem:restart}
Let $f$ be convex with a minimizer $x_*$. Assume its gradient and
Hessian are globally Lipschitz
with constants $L,M_3>0$. Let
$\delta_0=\norm{\nabla f(x_0)}>0$ and
$\widehat R=R+\sqrt{\delta_0/M_3}$. Starting at $x_0$, run the method
of \citet[Algorithm~1]{he2026gradient} with tolerances $\delta_j=2^{-j}\delta_0$,
$j=1,2,\ldots$. Restart at the last iterate of each run and reuse its gradient.
Stop at a zero gradient.
Then all iterates have distance $O(\widehat R)$ from $x_*$. For
$0<\delta<\delta_0$, an iterate with gradient norm at most $\delta$
and gap $O(\widehat R\delta)$ is reached within
\begin{equation}\label{eq:restart}
 O\left(1+\sqrt L\,M_3^{1/4}\widehat R\,\delta^{-3/4}\right)
\end{equation}
queries. Moreover, at every iterate
\[
 f(x_N)-f_*+\widehat R\min_{0\le k\le N}\norm{\nabla f(x_k)}
 \le C(\widehat R+L/M_3)
       \left(\frac{\sqrt L\,M_3^{1/4}\widehat R}{N+1}\right)^{4/3}
\]
for a numerical constant $C$.
\end{lemma}
\begin{proof}
Let $y_j$ be the starting point of run $j$ and write
$D_j=\norm{y_j-x_*}$. Since $\norm{\nabla f(y_j)}\le\delta_{j-1}=2\delta_j$,
convexity gives $f(y_j)-f_*\le2D_j\delta_j$.
Skip a run at no cost if the stored gradient meets its tolerance.
The stepsize list in Algorithm~1 of \citet{he2026gradient} uses
the largest power of two $n$ at most $\max\{1,(L^2/(M_3\delta_j))^{1/4}\}$.
Each epoch ends on exhausting its budget or meeting the tolerance.
For $n=1$ every step has size $1/L$, so neither distance nor gap increases.
Otherwise $n^4\le L^2/(M_3\delta_j)$.

\emph{Distance during one run.}
For $n\ge2$ the dimensionless coefficients in that list sum to
$\Theta(n^2)$ by Appendix~A of \citet{he2026gradient}. The initial budget
$B_0$ is this sum times $\delta_j^2/2$. While the target has not been
met, every squared gradient norm exceeds $\delta_j^2$. Hence a full
unclipped list would exhaust the budget. Each epoch therefore ends
within the length of the list. By Proposition~4.1 of \citet{he2026gradient}, at most
a constant number of completed epochs fail, each increasing the
objective by at most $O(B_0/L)$. Each failure halves the budget,
so it stays above a fixed fraction of $B_0$. Every completed
passing epoch decreases the objective by at least a constant times
$B_0/L$. Including the terminal prefix gives $O(1+D_j\delta_j L/B_0)$
epochs.

We next bound the increase in squared distance per epoch. The first
step of size $1/L$ cannot increase the distance to $x_*$.
If this step exhausts the clipping budget, the epoch ends.
For an epoch of at least two steps,
write $w_i$ for the point before its $i$th step and $h_i$ for
the actual stepsize, including the factor $1/L$. The clipping rule
and the sum of the list coefficients give
\[
 \sum_i h_i\norm{\nabla f(w_i)}^2\le B_0/L,\qquad
 \sum_i h_i=O(n^2/L),
\]
also for the terminal prefix. Thus the path length $\ell=\sum_i h_i\norm{\nabla f(w_i)}$ satisfies
\[
 \ell^2\le\left(\sum_i h_i\right)
          \left(\sum_i h_i\norm{\nabla f(w_i)}^2\right)
        =O(n^2 B_0/L^2).
\]
Summing \eqref{eq:dist} bounds the increase in squared distance
during any such epoch by $\ell^2$.
Thus at any point $x$ in run $j$, using $n^4\le L^2/(M_3\delta_j)$,
\[
 \norm{x-x_*}^2-D_j^2
 \lesssim (1+D_j\delta_j L/B_0)\, n^2 B_0/L^2
 \lesssim \delta_j/M_3 + D_j\sqrt{\delta_j/M_3}.
\]
Taking square roots bounds the distance by
$D_j+O(\sqrt{\delta_j/M_3})$. Summing over the decreasing tolerances
gives $O(\widehat R)$ uniformly in the number of runs.

\emph{Query count.}
For $n\ge2$ each epoch takes at most $4n$ steps by the list construction
of \citet{he2026gradient}. Multiplying by the epoch bound gives
$O(n+D_jL/(n\delta_j))$ steps. For $n=1$, each step taken before
termination decreases the objective by at least $\delta_j^2/(2L)$,
so the same bound holds. Since $n$ is within a factor two of
$\max\{1,(L^2/(M_3\delta_j))^{1/4}\}$, the query count is
\[
 O\bigl(1+(L^2/(M_3\delta_j))^{1/4}
          +D_j\sqrt L\,M_3^{1/4}\delta_j^{-3/4}\bigr)
 = O\left(\sqrt L\,M_3^{1/4}\widehat R\,\delta_j^{-3/4}\right).
\]
Indeed $\widehat R\ge\sqrt{\delta_j/M_3}$ and
$\widehat R\ge\delta_j/L$, so the last expression bounds both the
middle term and one. Sum over the nonempty runs through the
first target $\delta_j\le\delta$. Since $\delta_j>\delta/2$, the
geometric sum and convexity give \eqref{eq:restart}.

\emph{Intermediate objectives.}
Fix a run $j$. We use the path length estimate again, this time
to control the gap between the start and the end of an epoch.
For $n\ge2$ the gap at each epoch start is at most
$2D_j\delta_j+O(B_0/L)=O(\widehat R\delta_j)$, using
$B_0/L=O(\delta_j\sqrt{\delta_j/M_3})$. Within an epoch with more than
one step, $\ell^2=O(\delta_j/M_3)$. At its start $y$ we have
$\norm{\nabla f(y)}^2\le2L(f(y)-f_*)$. By smoothness, every prefix
endpoint $x$ satisfies
\[
 f(x)-f_*\le 2(f(y)-f_*)+L\ell^2
 =O\bigl((\widehat R+L/M_3)\delta_j\bigr).
\]
When $n=1$ the initial bound $2D_j\delta_j$ holds throughout by
descent. A one-step epoch for any $n$ also preserves the bound. At the start of run $j$
we have already observed a gradient of norm at most $2\delta_j$.
For any iterate $x_N$ of this run the geometric sum gives
$N+1\le C\sqrt L\,M_3^{1/4}\widehat R\,\delta_j^{-3/4}$.
Thus $\delta_j\le(C\sqrt L\,M_3^{1/4}\widehat R/(N+1))^{4/3}$.
Substitute this into the gap estimate and the bound on the smallest
observed gradient norm. Both errors vanish after a zero gradient.
\end{proof}

\section{Gradient contraction at block endpoints}\label{app:relative}
The error bound in Lemma~\ref{lem:higher} can exceed the gradient
change over a block. To prove Lemma~\ref{lem:endnorm}, we measure
the error relative to the gradient variation. Consider $\steps(n,h)$ from $x$ to $z$ under the
assumptions of Lemma~\ref{lem:endnorm}, including $hL\le1/4$.
Write $S=h(n^2-1)/3$ and $t=\norm{\nabla f(x)}$. For $t=0$ all
steps have zero displacement. For $t>0$ set
\[
 \sigma=\sqrt{M_4}\,t,\qquad \varepsilon=\sigma S^{3/2}.
\]
We take $\varepsilon$ sufficiently small throughout.
Lemma~\ref{lem:higher} then bounds all gradient norms by $2t$.
Throughout this appendix $c,C$ denote positive numerical constants,
and $\lesssim$ and $\asymp$ allow numerical factors only.

\subsection{An error estimate relative to gradient variation}
Let $d=(x-z)/S$ be the stepsize-weighted average gradient and
$\Delta=\nabla f(x)-\nabla f(z)$ the endpoint gradient difference.
We combine their inner product $E$ with the largest gradient
change $U$ from the start. Set
\[
 E=\ip{\Delta}{d},\qquad
 U=\max_{y\ \mathrm{in\ the\ block}}\norm{\nabla f(y)-\nabla f(x)},
 \qquad W=\sqrt{E+U^2}.
\]
The maximum includes the endpoint $z$. Convexity gives $E\ge0$.
We will prove $t^2-\norm{\nabla f(z)}^2\ge cW^2$. This also gives
the mode 4 bound in Lemma~\ref{lem:strong}.

We first control Taylor errors between arbitrary iterates.
Every stepsize-weighted average gradient on a subinterval differs
from $\nabla f(x)$ by at most $U$. For any iterate $y$ in the block,
apply gradient monotonicity on the segments from $x$ to $y$ and
from $y$ to $z$ to obtain
\[
 -U^2\le\ip{\nabla f(x)-\nabla f(y)}{\nabla f(x)}
 \le E+3U^2 .
\]
Indeed, for the lower bound replace the average from $x$ to $y$
by $\nabla f(x)$. For the upper bound the same replacement on
$[y,z]$ costs at most $2U^2$, and replacing $d$ in $E$ costs
at most $U^2$. Zero-length cases follow directly.

For iterates $a,b$ separated by steps of sum $s$, subtract the
two projection estimates. Replacing $\nabla f(x)$ by the average
gradient on this subinterval costs at most $2U^2$. Thus
\[
 0\le\ip{\nabla f(b)-\nabla f(a)}{b-a}\le C sW^2 .
\]
Since $\norm{b-a}\le2st$, the first inequality in \eqref{e:taylor}
with $\alpha=1/2$ yields
\begin{equation}\label{eq:relativeTaylor}
 \norm{\nabla f(b)-\nabla f(a)-\nabla^2 f(a)(b-a)}
 \le C\sigma s^{3/2}W .
\end{equation}
The same bound holds in the reverse direction.

\subsection{Changing the base point of a polynomial}
We claim that every prefix ending at $y$, with multiplier $P$, satisfies
\begin{equation}\label{eq:relprefix}
 \norm{\nabla f(y)-P(\nabla^2 f(x))\nabla f(x)}
 \le C\varepsilon W .
\end{equation}
To retain the factor $W$ when changing the Hessian, we separate
the average gradient on the left child from the variation about
that average. Consider a split of degree $r$ and angle $\varphi$
with stepsize sums $S_1\le S_2$. Let $a,b$ be the starting point
and endpoint of the left child and $w=(a-b)/S_1$ its average
gradient. For the multiplier $P$ of a right prefix define
\[
 J(\xi)=\frac{P(\xi)-1}{\xi}\quad(\xi\ne0),\qquad J(0)=P'(0).
\]
Section~\ref{sec:order} and the
split estimate in Lemma~\ref{lem:stability} give
$|P|\le S_2/S_1$ and $|J|\le S_2$ on $[0,1/h]$.
For the latter, telescope the product to write $J$ as the negative
sum of stepsizes times their preceding proper prefixes.
Each proper prefix of a single tree has magnitude at most one.

Applying \eqref{eq:relativeTaylor} in both directions and dividing by $S_1$ gives
\[
 \norm{(\nabla^2 f(b)-\nabla^2 f(a))w}
 \lesssim \sigma\sqrt{S_1}W,\qquad
 \norm{\nabla^2 f(a)w}\lesssim W/S_1 .
\]
The second bound uses $\norm{\nabla f(a)-\nabla f(b)}\le 2U$ and
$\sigma S_1^{3/2}\le\varepsilon$. Write $P_a=P(\nabla^2 f(a))$
and similarly for $P_b,J_a,J_b$. To apply both bounds to the part
along $w$, use $P(\xi)=1+\xi J(\xi)$ to write
\begin{align*}
 (P_b-P_a)\nabla f(b)
 &= (P_b-P_a)(\nabla f(b)-w)\\
 &\quad+J_b(\nabla^2 f(b)-\nabla^2 f(a))w
       +(J_b-J_a)\nabla^2 f(a)w .
\end{align*}
Here $\norm{\nabla f(b)-w}\le2U$. Apply Lemma~\ref{lem:variation}
to $P$ and $J$ with degree bound $r$ and $\norm{b-a}\le2S_1t$.
The first and third terms have norms bounded by
$C\sigma W S_2\sqrt h\,r$. The middle term satisfies the same bound
since $S_1=hr^2/(4\cos^2(\varphi/4))\le hr^2$.
Thus
\begin{equation}\label{eq:relbase}
 \norm{(P_b-P_a)\nabla f(b)}\lesssim \sigma W S_2\sqrt h\,r .
\end{equation}

\subsection{Propagation through the block}
Use the weight from Section~\ref{sec:induct} at $\alpha=1/2$.
For a tree of sum $s$, degree $r$ and angle $\varphi$ it is
\[
 F=\sqrt s+16\sqrt h\,r(1+\cos(\varphi/2)).
\]
We bound the error in any prefix of this tree, relative to the model
at its own input, by $C\sigma W sF$ with one common constant.
A leaf satisfies this by \eqref{eq:relativeTaylor}.
At a split, let the children have sums $S_1,S_2$ and weights $F_1,F_2$.
The order of the replacements matters because \eqref{eq:relbase}
uses the actual gradient at $b$. For a prefix entering the right
child at $b$, first apply that child's error estimate. Then change
its base point using \eqref{eq:relbase} before replacing
$\nabla f(b)$ by the left model gradient. The left error is
multiplied by at most $S_2/S_1$. Thus the two child errors together
are bounded by $C\sigma W S_2(F_1+F_2)$. By \eqref{e:slack},
\[
 sF-S_2(F_1+F_2)\ge s\sqrt h\,r .
\]
This absorbs \eqref{eq:relbase} for a sufficiently large common $C$.
It also covers a prefix confined to the left child.

To join the trees of degrees $r=1,2,\ldots,n/2$ in powers of two,
apply the same change of base point with $a=x$ and $b$ the start of
the tree of degree $r\ge2$. Here $S_1=h(r^2-1)/3$ and $S_2=hr^2$.
The estimates for $P,J$ still hold, since every prefix of a tree
rooted at $\pi$ is nonexpansive and $S_1\le S_2$.
The tree error and the change of base point each cost at most
$C\sigma W(hr^2)^{3/2}$. Earlier errors are multiplied by at most
one. Summing the geometric series proves \eqref{eq:relprefix}.

\subsection{Relating the gradient change to the displacement}
To bound $W$ using endpoint data, let $X=S\nabla^2 f(x)$ be the
scaled initial Hessian. For $0\le v\le S/h$ set $a(v)=1-Q_n(v/S)$,
where $Q_n$ is the block multiplier from \eqref{eq:fejer}.
By Lemma~\ref{lem:model} and \eqref{eq:sum},
\[
 a(v)\asymp\min\{v,1\},\qquad 0\le a(v)\le\min\{v,1\}.
\]
Indeed the lower bound follows from $a(v)\ge v(1-a(v))/4$.
For every prefix with multiplier $P$, telescoping gives
$|1-P(v/S)|\le\min\{v,2\}$. Applying this at the endpoint and using
$0\le Q_n\le1$ gives the upper bound.
Extend $a(v)/v$ to $v=0$ by its limit one, since $-Q_n'(0)=S$.
For $a(X)/X$ we apply this scalar function by spectral calculus,
including on the kernel of $X$. For step $j$ let $h_j$ be its stepsize
and $P_{j-1}$ the product of the preceding factors, with $P_0=1$.
Telescoping the product for $Q_n$ gives
\[
 \frac{a(v)}v=\sum_{j=1}^{n-1}\frac{h_j}{S}P_{j-1}(v/S).
\]
Averaging \eqref{eq:relprefix} with these weights
and using the final prefix separately gives
\begin{align*}
 \norm{d-(a(X)/X)\nabla f(x)}&\lesssim \varepsilon W,\\
 \norm{\Delta-a(X)\nabla f(x)}&\lesssim \varepsilon W .
\end{align*}
Since $|1-P(v/S)|\le\min\{v,2\}\lesssim a(v)$, \eqref{eq:relprefix}
gives $U\lesssim\norm{a(X)\nabla f(x)}+\varepsilon W
\lesssim\norm{\Delta}+\varepsilon W$. Squaring and using $W^2=E+U^2$ gives
\begin{equation}\label{eq:relW}
 W^2\lesssim E+\norm{\Delta}^2
\end{equation}
after absorption for small $\varepsilon$.

To relate $d$ and $\Delta$, define $\psi(v)=1/a(v)-1/v$ for $0<v\le S/h$.
Then $\psi(v)\ge0$ and $\psi(v)\ge1-1/v$. The prefix bound and
weighted average give $|v-a(v)|\le v^2$, so $\psi$ is bounded near
zero. It extends continuously there since $a$ is a polynomial with
$a'(0)=1$. For $v\ge1$ the lower bound on $a$ gives a uniform bound
on $\psi$. The identity $1-a(v)/v=\psi(v)a(v)$ and the two vector bounds give
\begin{equation}\label{eq:relB}
 \norm{\nabla f(x)-d-\psi(X)\Delta}\lesssim\varepsilon W .
\end{equation}

\subsection{Comparison along the chord}
To bound the decrease in the squared norm, we need a lower
bound on $E$ in terms of $\Delta$. Let
$A=S\int_0^1\nabla^2 f(x+\tau(z-x))\,d\tau$ be the scaled average
Hessian along the chord. Then $\Delta=Ad$. For any unit vector $u$,
\eqref{e:dir} and
$\norm{z-x}\le2St$ bound the linear term in the expansion of the
scaled Hessian along the chord in direction $u$ by
$4\varepsilon\sqrt{\ip{Xu}{u}}$. The remainder is at most
$2\varepsilon^2$. Write $\preceq$ for the positive semidefinite
order and $I$ for the identity. For small enough $\varepsilon$,
Young's inequality gives
\[
 0\preceq A\preceq (17X+I)/16,\qquad
 E\ge16\ip{\Delta}{(17X+I)^{-1}\Delta}.
\]
For the second inequality use $\Delta=Ad$ and
$16A(17X+I)^{-1}A\preceq A$, which holds even for singular $A$.

Expand the squared norm of $\nabla f(x)-\Delta$ and apply
\eqref{eq:relB} to the inner product with $\Delta$. This gives
\[
 t^2-\norm{\nabla f(z)}^2
 \ge 2E+2\ip{\Delta}{\psi(X)\Delta}-\norm{\Delta}^2-C\varepsilon W^2 .
\]
Retain $E/4$ and use the chord bound on $7E/4$. For $0\le v\le1$,
use $\psi(v)\ge0$, and for $v\ge1$ use $\psi(v)\ge1-1/v$. In either case
\[
 \frac{28}{17v+1}+2\psi(v)-1\ge\frac12 .
\]
For the second range, $17v+1\le18v$ suffices. The decrease is at
least $E/4+\norm{\Delta}^2/2-C\varepsilon W^2$. By \eqref{eq:relW}
this is at least $cW^2$ for sufficiently small $\varepsilon$.
This proves Lemma~\ref{lem:endnorm}. \hfill$\square$

\subsection{The additional estimate for a Lipschitz Hessian}\label{sec:angularweight}
The bound by $cW^2$ also proves Lemma~\ref{lem:strong} in mode 4
with $h=1$ and the normalized objective $f=\phi$ of
Section~\ref{sec:tree}. For mode 3 keep $h=1$ and $f=\phi$, now with
a globally $M_3$-Lipschitz Hessian and $\norm{\nabla^2 f}\le1/4$.
We need a new Taylor estimate and a different weight at each split.
In this mode redefine $\sigma$ and $\varepsilon$ by
\[
 \sigma=\sqrt{M_3t},\qquad \varepsilon=\sigma S^{27/20}.
\]
We still have the prefix bound $2t$ by Lemma~\ref{lem:stability}
since $M_3tS^2\le\varepsilon^2$ for $S\ge1$.
The projection bounds at the start of this appendix use only
convexity. To replace \eqref{eq:relativeTaylor} take two points
$a,b$ and consider the nonnegative function
\[
 v\longmapsto f(b+v)-f(a+v)-\ip{\nabla f(a+v)}{b-a}.
\]
Its gradient at zero is the Taylor remainder of $\nabla f$.
The gradient is $2M_3\norm{b-a}$-Lipschitz. Indeed, it is the
difference between the average Hessian along the translated chord
and $\nabla^2 f(a+v)$, applied to $b-a$. The descent lemma bounds
its squared norm at zero by twice this Lipschitz constant times
the function value there. Adding the nonnegative value with
$a,b$ interchanged gives
\[
 \norm{\nabla f(b)-\nabla f(a)-\nabla^2 f(a)(b-a)}^2
 \le 4 M_3\norm{b-a}\ip{\nabla f(b)-\nabla f(a)}{b-a}.
\]
This includes $M_3=0$ by affinity of the gradient. For iterates
separated by steps of sum $s$ the remainder is thus at most
$C\sigma s W$ in either direction.

Return to the split in \eqref{eq:relbase}. For the left child from
$a$ to $b$ with stepsize sum $S_1$ and average gradient $w=(a-b)/S_1$,
the new bounds are
\[
 \norm{(\nabla^2 f(b)-\nabla^2 f(a))w}\lesssim\sigma W,
 \qquad \norm{\nabla^2 f(a)w}\lesssim W/S_1 .
\]
For a right prefix, recall its multiplier $P$ and the polynomial
$J(\xi)=(P(\xi)-1)/\xi$ extended at zero. Their operator Lipschitz
constants are at most $S_2$ and $S_2^2$, respectively, by the polynomial
argument in Lemma~\ref{lem:stability} and the telescoping representation
of $J$. Since $\norm{\nabla^2 f(b)-\nabla^2 f(a)}\le 2\sigma^2 S_1$,
the three terms of the change of base point are bounded, respectively,
by constant multiples of $\sigma^2 S_1 S_2 W$, $\sigma S_2W$ and
$\sigma^2 S_2^2 W$. Their sum is $O(\sigma W S_2)$ since
$\sigma S\le\varepsilon$.

For a tree of degree $r$, angle $\varphi$ and stepsize sum $s$,
put $\xi=\cos(\varphi/2)$. The following operator combines both
child weights after amplification. For functions $\omega$ on $[0,1]$ define
\[
 (\mathcal T \omega)(\xi)=\frac{1+\xi}{2}
 \left[\omega\left(\sqrt{(1-\xi)/2}\right)+\omega\left(\sqrt{(1+\xi)/2}\right)\right].
\]
Let $\omega$ be the result of applying $\mathcal T$ four times to
the function $\xi\mapsto 1+\xi$.
Section~\ref{sec:angularcheck} verifies
$\omega\ge1$ and $\mathcal T \omega\le(203/125)\omega$ on the entire interval.
We claim a prefix error bound of $C\sigma W s r^{7/10}\omega(\xi)$.
The leaf estimate was just proved. Since $S_2/s=(1+\xi)/2$,
amplifying the left error by $S_2/S_1$ and adding the right error
gives the same bound with $\omega$ replaced by $2^{-7/10}\mathcal T \omega$.
This leaves a fixed positive fraction of the bound to absorb the
change of base point, as $203/125<2^{7/10}$. For a prefix staying
in the left child we simply omit the right error.

At the top level, trees of degrees $r=1,2,4,\ldots,n/2$ have stepsize sum
$r^2$ each. Joining them as before costs $O(\sigma W r^2)$ per
change of base point. Summing the errors gives
$O(\sigma W S^{1+7/20})=O(\varepsilon W)$, proving
\eqref{eq:relprefix} in mode 3. For the chord estimate,
the scaled average Hessian $A$ satisfies
$A\preceq X+2M_3t S^2 I$ with $X=S\nabla^2 f(x)$. Since
$M_3t S^2\le\varepsilon^2$, this implies the same chord bound
for small $\varepsilon$. The argument from \eqref{eq:relprefix}
to the final lower bound now applies.
\hfill$\square$

\section{Proof of Theorem~\ref{th:three}}\label{app:three}
We bound the cost of failures and show that each completed epoch
contains a block start with small gradient norm. We then control
the gap through the next epoch.

In the notation of Section~\ref{sec:allthree}, the budget for squared
moves is $B$, the radius is $D=\sqrt{R^2+B}$ and the epoch has $T$ updates.
At level $e_i$ in mode $i$, the base stepsize is $h=s_i=2^{-e_i}$.
Write $S$ for the planned stepsize sum of the current block.
Let $x$ be its start and $y$ any point reached in the block.
Write $F(y)=f(y)-f_*$ and $t(y)=\norm{\nabla f(y)}$.
Use $t=t(x)$ for the starting gradient norm.
\subsection{Control within a block}
\begin{proof}[Proof of Theorem~\ref{th:three}]
Classes $p=2,3,4$ assume a Lipschitz gradient, Hessian and third
derivative, respectively. Algorithm~\ref{alg:three} chooses mode
$i$ without knowing $p$. Constants
in $\lesssim$ have the dependencies in the theorem. As in
Theorem~\ref{th:orderfree}, class 4 implies class 3 on the ball
and both imply class 2, with the stated dependencies. In all cases
the confinement argument uses only convexity. The sum of the allowances
is $B$, and the charge covers the squared moves even through the
step triggering failure, since each step starts with norm at most $2t$.
Thus \eqref{eq:dist} gives the claimed radius and also covers a
proposed long step in the analysis.

Let $L>0$ be a Lipschitz bound for the gradient on this ball.
At every block start, $F(x)\le Dt$, $t\le LD$ and $t^2\le 2LF(x)$.
Indeed, the gradient is $1/L$-cocoercive on the ball. On interior segments one can integrate
the Hessian of a smooth convex mollification with spectrum in $[0,L]$
and then pass to the limit, including boundary points by continuity.
In particular $\norm{\nabla f(x)}^2\le L\ip{\nabla f(x)}{x-x_*}$.
Hence $x-\nabla f(x)/L$ lies in the ball, and the smoothness bound
on this step proves $t^2\le2LF(x)$. In mode 2 it follows that
$t(y)\lesssim t$ and $F(y)\lesssim F(x)$ even on failure.
For $hL\le1/2$ cocoercivity gives $t(y)\le t$, and Lipschitz
continuity gives the required inner product.

In modes 3 and 4 every executed prefix, including one that
triggers failure, satisfies
\begin{equation}\label{three:rough}
 \norm{y-x}\le 2St\le2h/\sqrt T,\quad
 t(y)\le t+2Lh/\sqrt T,\quad F(y)-F(x)\lesssim h/T.
\end{equation}
For the last inequality use smoothness and $t\le T^{-1/2}$.
With a Lipschitz Hessian, a mode 4 attempt satisfies the stronger bounds
\begin{equation}\label{three:wrong}
 t(y)\lesssim t+S^2t^2\lesssim T^{-1},\qquad
 F(y)-F(x)\le 2St\,t(y)\lesssim h T^{-3/2}.
\end{equation}
Indeed the first estimate is the pair argument preceding \eqref{eq:wrong},
now using $t\le T^{-1}$ and \eqref{three:size}.

Consider mode $i=3,4$ when its corresponding smoothness assumption
holds. Recall $b=(i-2)/(i-1)$ and take $K$ from \eqref{eq:constants}
for order $i$. Since $1/b=1+1/(i-2)$, the error parameter of
Section~\ref{sec:known} satisfies $\eta=KS^{1/b}t\le Kh^{1/b}$ by
\eqref{three:size}. The estimates in Section~\ref{sec:guard} up to
the endpoint test thus remain valid. For every scale $h\le1$,
\begin{equation}\label{three:right}
 t(y)\lesssim t,\qquad F(y)-F(x)\lesssim St^2\le h t^{2-b}
\end{equation}
at each executed prefix. For sufficiently small $h$ the pair and
prefix tests pass and the norm is at most $(1+4\eta)t$.
In mode 4 the endpoint norm is at most $t$ by Lemma~\ref{lem:endnorm}.

For each endpoint penalty $\rho$ in \eqref{three:test}, $h\rho(t)\ge St^2$ and
$\rho(t/2)\le\rho(t)/2$. If $t(y)<t/2$,
the penalty drops by at least $St^2/2$ and the inner product
is at least $-9\eta St^2$ by \eqref{e:support}. Otherwise the
inner product is at least $St^2/20$. In mode 4 the penalty cannot
increase. In mode 3 its increase is bounded by $8\eta h t^{3/2}$
for either choice, since the truncated function grows no faster
than $v^{3/2}$. The ratio $\eta h t^{3/2}/(St^2)=KhSt^{1/2}$
is at most $Kh^2$. Hence all tests pass for sufficiently small $h$
provided the allowance suffices.

\subsection{A Lipschitz gradient}
We count updates in epochs completed before stationarity.
The bounds on partial epochs hold up to the first zero gradient.
To control the cost of switching modes we use a common potential
for modes 2 and 3. Its truncated penalty limits the loss when a
mode 3 block fails. With gap $F$ and norm $t$ at the same point, set
\[
 P_3=F+s_3\min\{t^{3/2},T^{-1/2}t\}\quad\text{in modes 2 and 3},
 \qquad P_4=F+s_4 t^{4/3}\quad\text{in mode 4}.
\]
Both potentials are at most $Ct$. On a successful block let $\Delta P$ be
the decrease of the active potential, using its scale at entry.
By convexity and \eqref{three:test}, $\Delta P\ge St^2/1024$ in
modes 3 and 4. In mode 2, $\Delta P\ge s_2t^2/2$ since the norm
does not increase.

In one epoch each of modes 3 and 4 fails at most $C\log(2T)$ times
by the scale thresholds and halving. The truncated penalty function
is $3/(2\sqrt T)$-Lipschitz. Hence \eqref{three:rough} bounds the increase
of $P_3$ on a mode 3 failure or a final prefix by $Cs_3/T$.
A reduction of $s_3$ only lowers the potential.
Switching to mode 4 adds at most $s_4 T^{-4/3}$.
Returning to $P_3$ after a mode 4 failure or at any final prefix
costs at most
\[
 Cs_4/T+T^{-1/2}t(y)\lesssim s_4/T+T^{-3/2},
\]
by \eqref{three:rough} and the entry condition $t\le T^{-1}$.
This also bounds the return cost after a completed success,
since then $t(y)\le T^{-1}$. Each run of mode 4 continues until
failure or the end of the interval. The sum of mode 4 entry scales
is therefore at most two, by geometric decay. The same bound holds
for the sum of failure scales separately in modes 3 and 4. Thus
switches, failures in these modes and a final prefix together cost
$O(T^{-1}+T^{-3/2}\log(2T))=O(T^{-1})$ on any interval starting at
a block boundary. Use $P_3$ at the epoch boundary, where doubling
$T$ can only decrease it.

These costs are summable over dyadic $T$. We can now bound the
total charge at one level of mode 2. Sum the potential decreases
up to the first failure at that level or any earlier block boundary.
The starting potential is bounded. Dropping the decreases in modes
3 and 4 gives
$\sum s_2t^2\lesssim1$ on mode 2 successes. Thus its successful
charges total at most $Cs_2$, and the next charge is at most
$Cs_2^2$. The allowance divided by $s_2$ grows as $(3/2)^{e_2}$,
so at sufficiently small scales the allowance suffices and both
tests pass. This proves $s_2\ge c>0$ and bounds the number of mode 2
failures. Together with the thresholds in the other modes it also
excludes infinitely many attempts without an update.

A mode 2 failure multiplies $P_3$ by at most a constant, since
$F(y)\lesssim F(x)$ and $t(y)\lesssim t$. Adding the accumulated
successful decreases to the current potential preserves both the
additive and the multiplicative bounds. Consequently for any block
start $u$ and any later point $v$ of the same epoch,
\begin{equation}\label{three:tail2}
 P_3(v)+\sum_{\rm successes}\Delta P\lesssim P_3(u)+T^{-1},
\end{equation}
where the sum includes only complete successes between $u$ and $v$.
If $u$ starts in mode 4, its entry cost was included above. At a
point $v$ inside a mode 4 block we use the return estimate there
without changing the actual trajectory.

We use \eqref{three:tail2} to count updates before the starting
gradient norm becomes small. Group block starts by $z\le t<2z$ for
$z>0$. In modes 3 and 4 the threshold
$U=\min\{t^{-b},T^{-1/2}/t\}$ determines the length
$n-1$ of the block. On success, \eqref{three:size} gives
\begin{equation}\label{three:ratio}
 \frac{n-1}{\Delta P}\lesssim \frac1{h\sqrt U\,t^2}
 \lesssim h^{-1}\big(z^{-2+b/2}+T^{1/4}z^{-3/2}\big).
\end{equation}
In mode 2 the ratio is at most $Cz^{-2}$.
From the first visit to a group with $z\ge T^{-1}$,
\eqref{three:tail2} bounds the sum of decreases by $Cz$.
Multiplying by the preceding ratios and using the two scale
thresholds bounds the successful steps in this group by
\[
 C\big(z^{-1}+T^{1/4}z^{-3/4}+T^{1/2}z^{-1/2}\big).
\]
Here $z\le1$ in modes 3 and 4. For $z>1$ only mode 2 contributes.

Fix $A\ge1$. If every start had $t\ge A/T$, summing over
$z=2^j A/T$, $j\ge0$, would give at most $CT/\sqrt A$
successful steps. The failures and single possible unfinished block
take at most $C\log(2T)(1+(T/A)^{1/3})$ steps by \eqref{three:size}.
Choosing $A$ and then $T$ sufficiently large makes the total less
than $T$, a contradiction. Thus there is a start with $t\lesssim T^{-1}$.
Apply \eqref{three:tail2} from this start to the end of the epoch
and again throughout the next epoch. Both $P_3$ and the smallest
gradient norm seen so far are at most $C/T$ throughout the next
epoch, where $2T\le N+1\le4T$. This proves the first rate.

\subsection{Finitely many scale changes under higher-order smoothness}
Consider a fixed level of mode $i=3,4$ whose smoothness assumption
holds. For its successes, keep the potentials of the preceding
subsection. As in Section~\ref{sec:levels}, $S\le s_i t^{-b}$,
$P_i(x)\lesssim t$ and the decrease bound imply
\[
 4S^2t^2\lesssim s_i P_i(x)^{-b}\Delta P
 \le \frac{s_i}{1-b}\big(P_i(x)^{1-b}-P_i(y)^{1-b}\big).
\]
Within each epoch, group these successes into runs. A mode 3 run
can include intervening mode 2 successes, since they also decrease
$P_3$. Failures and switches into or out of mode 4 create at most
$C\log(2T)$ runs. At every run start $P_i\lesssim T^{-1}$ by the
preceding bound on $P_3$ and the entry rule for mode 4.
Hence the total successful charge at this level is at most
\[
 C s_i\sum_{T=1,2,4,\ldots}\log(2T)T^{-(1-b)}\lesssim s_i .
\]
There is at most one unfinished block per epoch, charged at most
$4s_i^2/T$ by \eqref{three:size}. The next charge is $O(s_i^2)$.
The same allowance argument as for mode 2 now gives $s_i\ge c>0$
and a bounded number of failures of this mode.

\subsection{A Lipschitz Hessian}
With a Lipschitz Hessian we use the full penalty in modes 2 and 3.
Set $P_3=F+s_3t^{3/2}$. The second penalty in the mode 3 endpoint
test \eqref{three:test} gives the same decrease bound for this choice.
In mode 2 the norm cannot increase on success. Entry into mode 4 costs
at most $s_4T^{-4/3}$. By \eqref{three:wrong}, on a failure or
a final prefix in mode 4,
\[
 P_3(y)\le F(x)+C T^{-3/2}.
\]
The return after a full success costs at most $T^{-3/2}$ as well.
Thus the losses on switching and on mode 4 failures sum to at most
$C(T^{-4/3}+\log(2T)T^{-3/2})\lesssim T^{-4/3}$ per epoch.
Mode 2 and 3 failures and a final mode 3 prefix multiply $P_3$
by at most a constant by \eqref{three:right} and the mode 2 bounds.
Indeed, the gap increase in mode 3 is $O(s_3 t^{3/2})$ and the
new penalty is also $O(s_3t^{3/2})$.
There are only boundedly many such factors. For any block start
$u$ and later point $v$ of the same epoch we thus obtain, as in
\eqref{three:tail2},
\begin{equation}\label{three:tail3}
 P_3(v)+\sum_{\rm successes}\Delta P\lesssim P_3(u)+T^{-4/3}.
\end{equation}

For large $T$, $s_3$ exceeds its threshold, so mode 2 requires
$t>T^{-1/2}$. From the first visit to a group with $z\ge T^{-4/3}$
the total decrease is at most $Cz$. Applying \eqref{three:ratio},
using $s_3\ge c$ and $s_4\ge T^{-1/12}$ when selected, gives the
following bounds up to a constant.
\begin{center}\small
\begin{tabular}{@{}cl@{}}
\toprule
Mode & Successful steps with starting norm in $[z,2z)$\\
\midrule
2 & $z^{-1}$ if $2z>T^{-1/2}$, zero otherwise\\
3 & $z^{-3/4}+T^{1/4}z^{-1/2}$\\
4 & $T^{1/12}z^{-2/3}+T^{1/3}z^{-1/2}$\\
\bottomrule
\end{tabular}
\end{center}
Suppose all starting norms are at least $A T^{-4/3}$ for $A\ge1$.
Summing over dyadic groups from $z=A T^{-4/3}$ bounds the successful
steps by $C(\sqrt T+T/\sqrt A)$. Failures and the last prefix take
at most $C\log(2T)(1+T^{4/9})=o(T)$ steps. For large $A$ and then
large $T$ this accounts for fewer than $T$ steps. Hence some start
has $t\lesssim T^{-4/3}$. Applying \eqref{three:tail3}
to the remainder of the epoch and then to the next one gives
the second assertion since $s_3\ge c$.

\subsection{A Lipschitz third derivative}
Assume the third derivative is globally Lipschitz. Both $s_3$ and
$s_4$ now have positive lower bounds. For large $T$,
modes 2 and 3 require $t>T^{-1}$. The first two rows above,
summed from $z=1/(2T)$, bound their successful steps by $O(T^{3/4})$.
Mode 4 has boundedly many runs in this epoch. In each run, from
the first visit to $[z,2z)$ the decreases in $P_4$ sum to at most
$Cz$ since $P_4\lesssim t$. By \eqref{three:ratio} the mode 4
successes in the group cost at most
$C(z^{-2/3}+T^{1/4}z^{-1/2})$ steps. Summing from $A T^{-3/2}$
gives at most $CT/\sqrt A$. With this lower bound on starting
norms, all failures and the last prefix cost $O(T^{1/2})$ steps.
Choosing $A$ and then $T$ large makes the total strictly smaller
than $T$. Thus $t\le A T^{-3/2}$ at some block start.

We show that every selection from this start through the next
epoch uses mode 4. Successful blocks in this mode never increase
the norm. By \eqref{three:right}, each failure or final prefix can
multiply it by at most a constant. There are boundedly many failures
and at most one final prefix per epoch. Even with these factors,
$CA T^{-3/2}<(2T)^{-1}$ for large $T$. Thus the mode 4 conditions
continue to hold at every selection, including at the epoch boundary.
This gives $t(x_N)\lesssim(N+1)^{-3/2}$ throughout the next epoch,
and $F(x_N)\le D t(x_N)$ completes the proof.
In each class enlarge the constant for finitely many initial
epochs. After stationarity all claims hold with zero left side.
\end{proof}

\section{Verification of the two tree certificates}\label{app:cert}

To prove Lemma~\ref{lem:cert}, we subtract weighted comparisons
from the average residual. The objective values cancel, leaving
a quadratic form. Both trees have 198 internal vertices, each with
one leaf child. Eliminating leaf variables and a null direction
reduces the proof to a positive definiteness test of order 394.
We also give the finite checks used in the cost and stability estimates.

The accompanying file \texttt{anc/certificates.py} contains the data
as \texttt{TREE\_A} and \texttt{TREE\_B}. From the project directory,
run \texttt{python3 anc/certificates.py} with Python 3.10 or later
and assertions enabled. The checks use the standard library.
Number the internal vertices from $0$ to $\ell=197$. Write $i'$
for the leaf attached to vertex $i$. The four arrays are \texttt{parent},
\texttt{mass}, \texttt{connector} and \texttt{visit}. Divide the
last three arrays and the sparse multiplier numerators by
\texttt{scale}, which equals $10^{16}$ for Tree A and $10^{17}$
for Tree B. Each array stores vertex $i$ at $2i$ and its leaf
$i'$ at $2i+1$. The sparse triples in \texttt{alpha}
and \texttt{beta} give the internal row and column indices $i,j$
and the integer numerator of $\alpha_{ij}$ or $\beta_{ij}/2$,
respectively. These multipliers in \eqref{tree:cert} are used
only in the proof.

\subsection{The contribution from one path}
Use $i,j$ for internal vertices and $a,k$ for arbitrary vertices.
For $a\ne0$ let $h(a)$ be its parent. Recall that $\pi_a$ is the visit probability,
$m_a$ the mass fraction and $u_a$ the connector coefficient.
The probability at each internal vertex equals the sum of the
probabilities of its children, and $\pi_0=1$.
Let $r_a$ and $T_a$ be the cumulative mass fractions just before
and just after the child run at vertex $a$, counting its final unit
step in $T_a$. Then
\[
 r_a=T_a-m_a,\qquad r_0=0,\qquad r_a=T_{h(a)}+u_a\quad(a\ne0).
\]
The data satisfy $T_{i'}=1$ at each leaf. For every internal $i$
the remaining fraction $\tau_i=1-T_i=m_{i'}+u_{i'}$ is positive.

Fix a branching call of mass $m$ and condition on all generated child
lists. Only the path remains random. Here $D_a,G_a$ denote
the residual and comparison function of the child run of mass
$m\,m_a$. For child $a$ let $z_a$ be the
point before its final unit step and $Y_a=Y_{z_a}$ the point after
that step. Recall $q_v=\phi(v)-\norm{\nabla\phi(v)}^2/2$. We scale
the gradient and this adjusted value by $m$, writing
\[
 v_a=m\nabla\phi(z_a),\qquad P_a=mq_{z_a}.
\]
Child $a>0$ starts at $Y_{h(a)}-u_a v_{h(a)}$. Write $S$ for the
expected residual after subtracting the child contributions. Then
\begin{align}
 S&=\E_{\rm path}D_m-\sum_a\pi_aD_a\notag\\
 &=\sum_{a>0}\pi_a
 \left[2r_a(P_{h(a)}-P_a)
 +(m_{h(a)}^2-u_a^2)\norm{v_{h(a)}}^2\right]\notag\\
 &\quad-\sum_i \pi_{i'}(1-m_{i'}^2)\norm{v_{i'}}^2 .
 \label{cert:path}
\end{align}
To verify the identity, first subtract the child residuals on a
fixed path. On an edge from $i$ to $a$, the list at $i$ and the
connector contribute $2(m_i+u_a)P_i+(m_i^2-u_a^2)\norm{v_i}^2$.
The terminal value term is $-2(1-m_{i'})P_{i'}$
at leaf $i'$. Collecting these value terms along the path gives the
differences in \eqref{cert:path}.

The two kinds of comparison used in \eqref{tree:cert} have the forms
\begin{align*}
 G_a(z_k)
 &=\norm{Y_{h(a)}-u_a v_{h(a)}-Y_k}^2-\norm{Y_a-Y_k}^2
   -m_a^2\norm{v_a}^2+2m_a(P_k-P_a),\\
 m I(z_i,z_k)&=P_k-P_i-\ip{v_i}{Y_k-Y_i}.
\end{align*}
The first identity uses $a>0$. We choose nonnegative multipliers
so that
\begin{equation}\label{cert:diff}
 \mathcal W=S-\sum_{a>0,k}\alpha_{ak}G_a(z_k)
               -m\sum_{i,k}\beta_{ik}I(z_i,z_k)
\end{equation}
is a nonnegative quadratic form in $Y_a,v_a$ satisfying
\eqref{tree:coerc}.

\subsection{Reconstruction of the multipliers}
For an internal vertex $i>0$, the entries $\alpha_{ik}$ from the
array \texttt{alpha} use internal indices only. Absent entries are
zero. To cancel the $P_a$ terms in \eqref{cert:diff}, we impose
a moment identity on each row. With $c_a$ the visit probability
plus the row sum, we require
\[
 c_a=\pi_a+\sum_k\alpha_{ak},\qquad
 \sum_k\alpha_{ak}T_k=c_a r_a .
\]
The root row is zero. In row $i>0$ choose the smallest index $j$
maximizing $|\alpha_{ij}(T_j-r_i)|$ and add
\[
 \frac{\pi_i r_i-\sum_k\alpha_{ik}(T_k-r_i)}{T_j-r_i}
\]
to $\alpha_{ij}$. The script checks that the denominator is nonzero and
the adjusted entry is nonnegative.

For leaf row $i'$ let $A_i$ be the desired row sum and $d_i$ the
entry in the last internal column. Normalize these entries to weights
$\omega_i$ by setting
\[
 A_i=\pi_{i'}(m_{i'}^{-2}-1),\qquad
 d_i=\pi_{i'}(m_{i'}^{-1}-1)/\tau_\ell,\qquad \omega_i=d_i/\sum_j d_j.
\]
Set $\alpha_{i',\ell}=d_i$ and $\alpha_{i',j'}=(A_i-d_i)\omega_j$,
with all other entries zero. Then $A_i>d_i>0$ and
$c_{i'}=\pi_{i'}/m_{i'}^2$. The moment identity follows from
$A_i-d_i\tau_\ell=c_{i'}(1-m_{i'})$.
In particular every leaf has $\alpha_{i',i'}>0$.

Let $\Gamma$ be a matrix indexed by the internal vertices. We use
it to express the multipliers $\beta$ as
\begin{align}
 \beta_{ij}/2&=\Gamma_{ij}+
 \sum_{a:\,h(a)=i}u_a\alpha_{aj}\qquad(j\ne i),\notag\\
 \beta_{i,j'}/2&=\left[u_{i'}(A_i-d_i)-\sum_{k=0}^{\ell}\Gamma_{ik}\right]\omega_j .
 \label{cert:beta}
\end{align}
We set $\beta_{ii}=0$. For $i,j<\ell$, $i\ne j$, the array
\texttt{beta} gives $\beta_{ij}/2$ in the same sparse format,
so the first equation determines $\Gamma_{ij}$.
A constant gradient gives equality in the certificate. We use
this requirement to determine the remaining entries.

\subsection{Reduction to a positive definite matrix}
To separate the leaf positions, center all positions at
$\overline Y=\sum_i\omega_i Y_{i'}$ and set
$\xi_i=Y_i-\overline Y$, $\zeta_i=Y_{i'}-\overline Y$.
Define the scalar coefficients
\[
 \rho_i=c_i m_i^2-\pi_{i'}(u_{i'}/m_{i'})^2-
 \sum_{\substack{j\ {\rm internal}\\h(j)=i}} c_j u_j^2
\]
and form $\xi$ by stacking the internal vectors $\xi_i$. Define the
symmetric matrix $W$ by the quadratic form
\begin{align*}
 \xi^\top W\xi
 &=\sum_{j=1}^{\ell}\sum_{k=0}^{\ell}\alpha_{jk}
 \left(\norm{\xi_j-\xi_k}^2-\norm{\xi_{h(j)}-\xi_k}^2\right)\\
 &\quad-\sum_i A_i\norm{\xi_i}^2+2\sum_i d_i\ip{\xi_i}{\xi_\ell}.
\end{align*}
Products of two vector entries denote inner products. The quadratic part
of \eqref{cert:diff} equals
\begin{equation}\label{cert:center}
 \sum_i A_i\norm{\zeta_i}^2+\xi^\top W\xi+
  2\sum_{i,j=0}^{\ell}\Gamma_{ij}\ip{v_i}{\xi_j}
  +\sum_i\rho_i\norm{v_i}^2 .
\end{equation}
Indeed, the leaf position terms in row $i'$ are
$A_i(\norm{\zeta_i}^2-\norm{\xi_i}^2)
 +2d_i\ip{\xi_i-\zeta_i}{\xi_\ell}$.
The terms involving $d_i\zeta_i$ sum to zero because $d_i$ is
proportional to $\omega_i$. The coefficients of
$\norm{v_{i'}}^2$ vanish by $c_{i'}m_{i'}^2=\pi_{i'}$. For internal $i$,
the mixed terms are the sum over $k$ of
\[
 2\left(\beta_{ik}/2-\sum_{a:\,h(a)=i}u_a\alpha_{ak}\right)
 \ip{v_i}{Y_k-Y_i}.
\]
Using \eqref{cert:beta} and $\sum_j\omega_j\zeta_j=0$ gives the
mixed term of \eqref{cert:center}.

Write $\tau$ and $\rho$ for the vectors with entries $\tau_i$ and
$\rho_i$. Set $\Gamma_{\ell j}=0$ for $j<\ell$. First fill the diagonal for
$i<\ell$, then the last column for all $i$, by
\[
 \Gamma_{ii}=-(W\tau)_i-\sum_{j\ne i}\Gamma_{ji},\qquad
 \Gamma_{i\ell}=-\frac{\rho_i+\sum_{j<\ell}\Gamma_{ij}\tau_j}{\tau_\ell}.
\]
Let $\mathbf 1$ be the vector of ones. The script checks the signs
in \eqref{cert:beta} and verifies
\[
 W\tau+\Gamma^\top\mathbf 1=0,\qquad \Gamma\tau+\rho=0 .
\]
In one dimension the choices $\xi_i=\tau_i$, $v_i=1$ and
$\zeta_i=0$ therefore give a null direction of the quadratic part.

We can now isolate the coefficients of the $P_a$ by differentiating
at this null direction. In one dimension set $Y_a=1-T_a$ and
$v_a=1$. At each vertex vary $Y_a$ and $P_a$ together by
$\delta Y_a=\delta P_a=\lambda_a$, with arbitrary $\lambda_a$.
Every interpolation term has zero derivative. The derivative of $G_a(z_k)$ is
$2(T_k-r_a)(\lambda_{h(a)}-\lambda_a)$. By the moment identities,
its weighted sum equals the derivative of $S$ in \eqref{cert:path}.
The quadratic part already has zero derivative by the null equations.
Consequently all the linear coefficients are zero. The script
also verifies this cancellation separately in rational arithmetic.

Since $\tau_\ell>0$, subtract a multiple of the null direction
to set $\xi_\ell=0$ without changing the form. Then $v_\ell$ occurs only through
$\rho_\ell\norm{v_\ell}^2$, with $\rho_\ell>0$. Restrict $W,\Gamma$
and $\rho$ to indices $0,\ldots,\ell-1$, denoting the restriction
by a minus subscript. The remaining matrix is
\[
 \mathcal H=
 \begin{pmatrix}
 W_{-,-} & \Gamma_{-,-}^{\top}\\
 \Gamma_{-,-} & \operatorname{diag}(\rho_-)
 \end{pmatrix}.
\]
For each tree the integer test below gives $\mathcal H\succ0$,
which proves \eqref{tree:cert}. In every null direction, the positions
and scaled internal gradients satisfy
$Y_a-Y_0=-(T_a-T_0)v_0$ and $v_i=v_0$ for every internal $i$.
Each left side in \eqref{tree:coerc} vanishes there. For the mean
gradient of child $a>0$ this follows from
\[
 m\,m_a b_a=Y_{h(a)}-u_a v_{h(a)}-Y_a.
\]
By positive definiteness on the complementary subspace each such
squared norm is bounded by a fixed multiple of $\mathcal W$.
The scalar estimate sums over coordinates with the same constant.
This proves the coercivity assertion of Lemma~\ref{lem:cert}.

\subsection{Integer checks and strict inequalities}
We certify positive definiteness by rounding down after each
elimination step. The matrix $\mathcal H$ has order $2\ell=394$.
Multiply by $10^{24}$,
take the floor of each entry and subtract $394$ from each diagonal entry.
The difference between the original scaled matrix and this lower
bound is positive definite by strict diagonal dominance. Starting
with $v_{\ell-1},\xi_{\ell-1}$ and proceeding in reverse vertex order,
take the Schur complement of one positive pivot at a time.
At each step apply the same downward rounding and diagonal subtraction
to the remaining matrix. Each rounded matrix is a lower bound in the
positive semidefinite order. Positive definiteness follows by backward
induction from the last pivot. The script defers each diagonal
subtraction until the corresponding pivot is used. Each intermediate
correction depends only on the current pivot and its off-diagonal
column.
At step $k$, starting at zero, the subtraction is therefore $394(k+1)$.
All 394 pivots are positive for both trees.

All mass fractions lie strictly between zero and one. For each tree
$u_0=0$, and all other $u_a$ and all $\pi_a$ are positive.
For both trees, $\sum_a\pi_a m_a^2<1/2$. The table gives a lower
bound on the mass fractions and the cost exponent $\gamma$ used
for each tree. The cost check prints $1/\gamma$, hence $1701/1250$
for Tree A. Here $\gamma=q$ from Lemma~\ref{rec:cost}. The strict
slack permits the slightly smaller exponent $\eta_2=q-10^{-8}$.
For Tree B, $\gamma=\eta$ in \eqref{last:two}.
\begin{center}\small
\begin{tabular}{@{}lccc@{}}
\toprule
Tree & Lower bound on $\min_a m_a$ & $\gamma$ &
Upper bound on $\sum_a\pi_a m_a^\gamma$\\
\midrule
A & $1/48192$ & $1250/1701$ & $0.999999285$\\
B & $1/99981$ & $1442/1963$ & $0.999999229$\\
\bottomrule
\end{tabular}
\end{center}
For Tree B, $m_0=7610489495992354/10^{17}$, so $99981m_0>2$.
For every internal $i$ and leaf $k'$ we have
$\beta_{i,k'}/2>19\cdot10^{-19}$. The remaining strict checks give
\[
 \min_{a>0}\alpha_{aa}m_a^2\ge10^{-19},\qquad
 \min_{a>0}\max_{k:T_k<T_a}\alpha_{ak}(T_a-T_k)^2>10^{-19}.
\]
For the last bound, each leaf row can use column $\ell$.

For Tree A the weights used in \eqref{tree:gen} satisfy $0<e_a<c_a$,
$e_0<1$ and $\sum_a e_a m_a^2<0.989$. The ratios in \eqref{rec:rho}
are less than $0.99992$ in mode 3 and $0.99982$ in mode 4.
To verify a rational power $x^{a/b}$ of positive rational $x$,
with positive integers $a,b$, the script chooses a grid point
$k/10^{14}$ and checks
\[
 (k-1)^b<10^{14b}x^a\le k^b
\]
by integer arithmetic after clearing denominators. For a negative
exponent use $1/x$. The script uses the resulting upper bounds for
$w_a$ to form the exact $e_a$ in the definition preceding
\eqref{tree:gen}. With those $e_a$ fixed, the summands in
\eqref{rec:rho} increase with $w_a$, so the same upper bounds
apply. Floating-point calculations supply candidate grid points
for the integer checks. The additional cost test on the coarser
grid $10^{-12}$ uses only the upper inequality.

\subsection{The angular inequality}\label{sec:angularcheck}
We verify the bounds on the angular weight $\omega$ and the operator
$\mathcal T$ of Section~\ref{sec:angularweight} by interval arithmetic.
Partition $[0,1]$ at $1-(i/4096)^2$, $0\le i\le4096$.
On each subinterval $[a,b]$ the two child arguments range over
\[
 \left[\sqrt{(1-b)/2},\sqrt{(1-a)/2}\right],\qquad
 \left[\sqrt{(1+a)/2},\sqrt{(1+b)/2}\right].
\]
Round all endpoints outwards on the $10^{-14}$ grid using integer
square roots, intersecting argument intervals with $[0,1]$.
All factors are nonnegative, so endpoint arithmetic gives lower and
upper bounds at every recursion depth. The routine \texttt{check\_angle}
verifies that every lower bound for $\omega$ is at least one.
Over the 4096 intervals, the largest ratio of the upper bound
for $\mathcal T\omega$ to the lower bound for $\omega$ is
\[
 \frac{606693786060282}{374008133692483}<\frac{203}{125}<2^{7/10}.
\]
The last inequality follows by taking tenth powers. This covers
all angles between the partition points.

\section{Objective increases inside a random tree}\label{sec:exc}
A run may be interrupted after any update. For the random delay
in Section~\ref{last:shift}, we need the sum of positive excesses
above the initial objective value. For recovery, we need the energy
of the executed prefix. Both estimates follow from controlling
departures from motion along the initial gradient.

Consider a full run of Tree B with mass $m\ge2$, recursion cutoff
$99981$ and a convex objective $\phi$ with $1/4$-Lipschitz gradient.
The bottom lists use unit steps followed by a fractional step
if needed. Number the updates locally from $0$ to $n-1$, with
$n$ the length of the run. Write $x=x_0,\ldots,x_n=y$ for the
iterates and $a_i$ for the normalized stepsize at $x_i$. The final
unit step starts at $z=x_{n-1}$. Thus $y=Y_z$ and $\sum_{i<n}a_i=m$.
Fix $x$ and average over the paths of Tree B. The update count $n$
can depend on the path. Put $t=\norm{\nabla\phi(x)}$. We use
$S$ to track the change in expected squared gradient norm and $A$
to bound the errors within the run. Let $B$ be the squared displacement
for a constant gradient of norm $t$. Set
\[
 S=(m^2+1)t^2-m^2\E\norm{\nabla\phi(z)}^2,\qquad
 A=S+t^2,\qquad B=m^2 t^2 .
\]
Write $u_+=\max\{u,0\}$. The total positive excess $P$ and energy
$U$ of the run are
\[
 P=\sum_{i=0}^n(\phi(x_i)-\phi(x))_+,\qquad
 U=\sum_{i<n}a_i^2\norm{\nabla\phi(x_i)}^2 .
\]

\begin{lemma}[Cost inside a run]\label{lem:exc}
We have $S\ge0$, $m^2\E\norm{\nabla\phi(y)}^2\le (m^2+1)t^2-S$ and
\begin{equation}\label{eq:exc}
 \E\big[P+(U-2B)_+\big]\le C(1+\log m)^6 A .
\end{equation}
The constant depends only on the tree and cutoff. The estimate also
holds when the left side is computed along any prefix selected from
the observations, with $A,B$ still defined for the full run.
\end{lemma}
For run $i$ in Section~\ref{last:groups}, condition on the history
at $X_i$ and take $x=X_i$. Our $A,B,P,U$ then equal
$A_i,B_i,P_i,U_i$ there. On each path truncation can only reduce
the left side of \eqref{eq:exc} before averaging. Thus it suffices
to prove the estimate for the full run under the original path law.

\subsection{The comparison at the input}
\begin{proof}[Proof of Lemma~\ref{lem:exc}]
Recall the mean gradient $b=(x-y)/m$ and the comparison
$G_m$ from \eqref{tree:G}, with $I$ the interpolation term
and $D_m$ the residual from \eqref{tree:D}.
Expanding $G_m(x)$ and completing the square gives
\begin{equation}\label{eq:excinput}
 \E G_m(x)+2m\E I(x,z)
 +\E\norm{mb-(m+1)\nabla\phi(x)}^2=S .
\end{equation}
Indeed $Y_z=y$ and $Y_x=x-\nabla\phi(x)$, so the terms in $q_x-q_z$
cancel and the cross term before completing the square is
$2m(m+1)\ip{b}{\nabla\phi(x)}$.
Write $B_\phi(w,u)=\phi(w)-\phi(u)-\ip{\nabla\phi(u)}{w-u}$.
By smooth convex interpolation,
\[
 I(u,w)=B_\phi(w,u)-\tfrac12\norm{\nabla\phi(w)-\nabla\phi(u)}^2
 \ge \tfrac34 B_\phi(w,u)\ge \tfrac32\norm{\nabla\phi(w)-\nabla\phi(u)}^2.
\]
Since $G_m(x)=D_m+2\sum_{i<n}a_i I(x_i,x)$ and $\E D_m\ge0$,
all three terms on the left of \eqref{eq:excinput} are nonnegative. In particular
\begin{equation}\label{eq:excstart}
 \begin{aligned}
 \E D_m&\le S,\qquad m\E B_\phi(z,x)\le S,\\
 \E\sum_{i<n}a_i\norm{\nabla\phi(x_i)-\nabla\phi(x)}^2&\le S/3,\qquad
 m^2\E\norm{b-\nabla\phi(x)}^2\le 2A .
 \end{aligned}
\end{equation}
The final unit step cannot increase the gradient norm, giving the
bound at $y$. To prove \eqref{eq:exc}, we need more control over
long steps. We first bound changes in mean gradient at one branching
call, then sum these bounds over the recursion.

\subsection{Comparisons at one branching call}
Consider a branching call of mass $M>99981$. Condition on reaching
the call, averaging over both its input and its random draws.
Generate all child calls before drawing the path independently.
Return to the vertex notation of Section~\ref{sec:tree}. For child
$a$, $X_a$ is its input, $z_a$ the point before its final unit step,
and $b_a=(X_a-Y_{z_a})/(m_a M)$ its mean gradient. At any leaf
$\ell$ the cumulative mass fraction $T_\ell$ equals one.
For internal $i$ and arbitrary $k$ write the centered endpoints,
scaled gradients and scaled interpolation terms as
\[
 y_a=Y_{z_a}-Y_{z_0},\qquad v_a=M\nabla\phi(z_a),\qquad
 I_{ik}=M I(z_i,z_k).
\]
As in Lemma~\ref{lem:run}, let $D_a,G_a$ refer to child $a$ and
write the difference of expected residuals as
$H=\E D_M-\sum_a\pi_a\E D_a$. By \eqref{tree:cert},
\begin{equation}\label{eq:exccert}
 H=\E\mathcal W+\sum_{a>0,k}\alpha_{ak}\E G_a(z_k)
                   +\sum_{i,k}\beta_{ik}\E I_{ik}.
\end{equation}
Each term on the right of \eqref{eq:exccert} is nonnegative.
Indeed, $G_a(w)\ge D_a$ holds pointwise for all $w$, including
random comparison points, and conditioning on the child input
gives $\E D_a\ge0$.

Taking expectations in \eqref{tree:coerc} gives
\begin{equation}\label{eq:excdir}
 \E\norm{y_a+(T_a-T_0)v_0}^2\le CH,\qquad
 \E\norm{v_i-v_0}^2\le CH,\qquad
 \E\norm{M b_a-v_0}^2\le CH\quad(a>0).
\end{equation}
The first bound holds at every vertex, the second at internal vertices.

We first extend the interpolation bounds from leaves to internal
vertices. For internal $i,k$ and a leaf $\ell$ use
\[
 I_{i\ell}=I_{ik}+I_{k\ell}+\ip{v_k-v_i}{y_\ell-y_k}.
\]
Both leaf comparisons have expectations at most $CH$ since
$\beta_{i\ell},\beta_{k\ell}>0$ by Lemma~\ref{lem:cert}. Substituting
\eqref{eq:excdir} and applying Cauchy--Schwarz to the product of the
two errors gives
\[
 \E I_{ik}=(1-T_k)\E\ip{v_k-v_i}{v_0}+O(H).
\]
Divide by $1-T_k>0$ and add the reversed identity divided by $1-T_i$.
The inner products cancel. Nonnegativity yields $\E I_{ik}\le CH$.
In particular $\E I_{0k}\le CH$ at every vertex $k$.

Next we bound comparisons even at vertices with zero multiplier.
For any $a>0$, subtract the comparison at $z_a$ to obtain
\begin{align*}
 G_a(z_k)-G_a(z_a)
 &=2m_a\big[I_{0k}-I_{0a}+\ip{v_0-Mb_a}{y_k-y_a}\big],\\
 \E[G_a(z_k)-G_a(z_a)]
 &=2m_a(T_a-T_k)\E\ip{v_0-Mb_a}{v_0}+O(H).
\end{align*}
Lemma~\ref{lem:cert} gives $\alpha_{aa}>0$ as well as $\alpha_{ak}>0$
for some $k$ with $T_k<T_a$. For this $k$, both $\E G_a(z_k)$ and
$\E G_a(z_a)$ lie in $[0,CH]$. Hence $\E\ip{v_0-Mb_a}{v_0}=O(H)$.
Substitution for arbitrary $k$ proves
\begin{equation}\label{eq:exccomp}
 0\le\E G_a(z_k)\le CH\qquad(a>0,\ \text{all }k).
\end{equation}
This supplies a comparison at $z_0$ even when $\alpha_{a0}=0$.

\subsection{Chains of first children}
The bound on $b_a$ in \eqref{eq:excdir} covers $a>0$. To treat
child $0$, use the same two comparison points along a chain of first
children. This keeps the constant independent of the chain length.

Fix $a>0$ at the current branching call. Put
\[
 \theta=\frac{m_a}{T_a-T_0},\qquad
 d=\theta Y_{z_0}+(1-\theta)Y_{z_a}-X_a .
\]
We have $0<\theta\le1$ since $T_a-m_a\ge T_0$.
Also $\E\norm d^2\le CH$ by \eqref{eq:excdir}, since
$d=-m_a M b_a-\theta y_a$.
An overline denotes the weighted average of two comparisons at
$z_0,z_a$ with weights $\theta,1-\theta$. In particular
$\E\overline G_a\le CH$ by \eqref{eq:exccomp}.

Index recursive calls by sequences of child indices as in the proof
of Lemma~\ref{rec:cost}. Appending $0$ selects the first child.
For each call $v$ let $M_v$ be its mass and $z_v$ the point before
its final unit step. Here $G_v,D_v$ denote the comparison and
residual of that call. Every descendant $v=a0\ldots0$ with at least
one trailing zero has the same input $X_a$. For this chain define
\[
 b_v=(X_a-Y_{z_v})/M_v,\qquad R_v=M_v(b_v-\nabla\phi(z_v)).
\]
An expansion of the comparison for this call gives
\[
 G_v(w)=-2\ip{Y_w-X_a}{R_v}-\norm{R_v}^2+2M_v I(z_v,w).
\]
Each $v$ is the first child of a branching call. Every path through
its parent therefore includes a connector from $z_v$ within the
list of $a$. Its stepsize is at least $c M_v$ since $u_k>0$ for
$k>0$. Keeping just this connector in \eqref{tree:G} gives
\[
 2c M_v\E\overline{I(z_v,\cdot)}
 \le\E(\overline G_a-D_a)\le CH.
\]
Here $\overline{I(z_v,\cdot)}$ averages only the second argument.
Using $\E\overline G_v\ge\E D_v\ge0$ and completing the square now yields
\begin{equation}\label{eq:excchain}
 \E\norm{R_v+d}^2\le\E\norm d^2+CH,\qquad \E\norm{R_v}^2\le CH .
\end{equation}
On the chain consisting entirely of zeros from the root, replace
$X_a$ by the run input $x$ in the definitions of $b_v$ and $R_v$.
Use $x$ as the sole comparison point and $\E G_m(x)\le S$.
Here $d=Y_x-x=-\nabla\phi(x)$.
Thus $\E\norm{R_v}^2\le CA$ on every nonempty all-zero chain.

\subsection{Directions throughout the recursion}
Let $\pi(v)$ be the probability of reaching call $v$ and $H_v$ the
quantity $H$ computed conditional on reaching it. With
$L_m=1+\log m$, the depth is bounded by $C L_m$ because
$\max_a m_a<1$. Telescoping over branching calls gives
\[
 \sum_{v\ {\rm branching}}\pi(v) H_v\le\E D_m\le S .
\]
Conditional on reaching $v$, the path visits child $a$ with
probability $\pi_a$ independently of the child list. Thus
$\pi(va)=\pi(v)\pi_a$, so the weights $\pi(v)$ make the differences
$H_v$ telescope. The remaining bottom residuals have nonnegative
expectations. The random sums below include only visited calls.

Group first children by their last nonzero index. Every sequence
$v0$ consists entirely of zeros or has the form $ua0\ldots0$
with $a>0$. For each $u$ there are a bounded number of choices of $a$
and at most $C L_m$ lengths of the chain. All first children on
that chain are mandatory. Applying \eqref{eq:excchain} at $u$ gives
\[
 \E\sum_{v\ {\rm branching}}\norm{R_{v0}}^2
 \le C L_m\Big(A+\sum_{u\ {\rm branching}} \pi(u) H_u\Big)\le C L_m A ,
\]
where the sum on the right is over all possible branching calls.
At a visited $v$, let $\mathcal L_v$ denote its selected path and
$\mathcal I_v$ the internal vertices on that path.
Write $b_v$ for the mean gradient of call $v$ at its own input.
It is the weighted mean of the $b_{va}$ and the connector gradients
$\nabla\phi(z_{vi})$ with weights $m_a$ and $u_a$, respectively, where
$i$ is the parent of $a$ for each $a>0$. This counts the unit part of
each connector in the preceding child.
Compare every vector to $\nabla\phi(z_{v0})$ using \eqref{eq:excdir},
and for the first child use $M_{v0}=m_0 M_v$ and $R_{v0}$.
The bound on the path length in the fixed tree gives
\begin{equation}\label{eq:excedge}
 \E\sum_{v\ {\rm branching}}M_v^2\left(
 \sum_{a\in\mathcal L_v}\norm{b_{va}-b_v}^2+
 \sum_{i\in\mathcal I_v}\norm{\nabla\phi(z_{vi})-b_v}^2
 \right)\le C L_m A .
\end{equation}
To pass from these local differences to deviations from the initial
gradient, fix a visited call $u$. At any depth below $u$ the masses
of its visited descendants sum to at most $M_u$, so their squared
masses sum to at most $M_u^2$.
Telescope $b_v-\nabla\phi(x)$ from the root to $v$ and use
Cauchy--Schwarz with at most $C L_m$ terms. Summing each edge
contribution over its descendants at the remaining depths costs
a further factor $C L_m$. By \eqref{eq:excstart} and \eqref{eq:excedge},
\begin{equation}\label{eq:excglobal}
 \E\sum_v M_v^2\norm{b_v-\nabla\phi(x)}^2+
 \E\sum_{v\ {\rm branching}}M_v^2
 \sum_{i\in\mathcal I_v}\norm{\nabla\phi(z_{vi})-\nabla\phi(x)}^2
 \le C L_m^3 A .
\end{equation}

\subsection{From an intermediate point to the final unit step}
We now relate each intermediate objective value to $\phi(z)$.
From each $x_i$ before the final unit step, partition the steps
up to $z$ into at most $C L_m$ segments. In a bottom list take the
remaining steps one at a time. Upon leaving a child $a$ of a call $v$
at $z_{va}$, take a single segment to $z_v$ if $a$ is internal.
If $a$ is the last child, these two points coincide. Repeat up to the
root. For a start just before a connector, begin with its corresponding
segment to the end of the enclosing list.

For a segment from $u$ to $w$, let $h$ be its stepsize sum.
Define its displacement error $e$ and gradient difference $d$ by
\[
 e=u-w-h\nabla\phi(x),\qquad d=\nabla\phi(u)-\nabla\phi(x).
\]
For a segment from $z_{va}$ to $z_v$, let $k$ range over vertices
following $a$ on $\mathcal L_v$, and let $i(k)$ be the predecessor
of $k$. Then
\begin{align*}
 e={}&\sum_{k\ {\rm after}\ a} M_{vk}(b_{vk}-\nabla\phi(x))
       +\nabla\phi(z_{va})-\nabla\phi(z_v)\\
 &+\sum_{k\ {\rm after}\ a} M_v u_k
          \big(\nabla\phi(z_{v i(k)})-\nabla\phi(x)\big).
\end{align*}
Indeed, summing the child displacements and connector remainders
gives $Y_{z_{va}}-Y_{z_v}$. The two additional gradients convert
this into $z_{va}-z_v$. The number of summands is bounded by a
constant of the fixed tree.

One bound on squared segment errors will control both terms in
\eqref{eq:exc}. For a branching call $v$, let $W_v$ be the sum
of $\norm e^2+M_v^2\norm d^2$
over these segments, one per internal vertex of $\mathcal L_v$.
For a bottom call use $W_v=\sum_i a_i\norm{\nabla\phi(x_i)-\nabla\phi(x)}^2$
over its own steps. Put
\[
 W=\sum_v W_v+m^2\norm{b-\nabla\phi(x)}^2
     +\sum_{i<n}a_i\norm{\nabla\phi(x_i)-\nabla\phi(x)}^2 .
\]
In the full run a step of size at least one follows each $z_v$.
This can be the final unit step. At most $C L_m$ nested lists
can end at the same step index. Thus the terms involving $\nabla\phi(z_v)-\nabla\phi(x)$
without a mass factor are covered by \eqref{eq:excstart} with this
multiplicity. All other terms are covered by \eqref{eq:excglobal}
or \eqref{eq:excstart}. Consequently $\E W\le C L_m^3 A$.

\subsection{Summing the excess above the initial objective value}
Convexity along a segment of call $v$ gives
\[
 \phi(u)-\phi(w)
 \le\ip{\nabla\phi(x)+d}{h\nabla\phi(x)+e}
 \le h t^2+C t\sqrt W+C W_v/M_v .
\]
For a long segment, use $h\le M_v$ and the definition of $W_v$.
For a bottom step, $e=h d$, $h\le1$ and $M_v\le99981$.
Since $x-z=mb-\nabla\phi(z)$, we also have
\[
 \phi(z)-\phi(x)
 \le -(m-1)t^2+C t\sqrt W+B_\phi(z,x).
\]
Let $s_i=\sum_{k<i}a_k$ be the stepsize sum before $x_i$ and
$\mathcal P_i$ the set of calls contributing segments from $x_i$
to $z$. The stepsizes in these segments sum to $m-1-s_i$.
Adding the bounds gives
\[
 \phi(x_i)-\phi(x)\le -s_i t^2+C L_m t\sqrt W
             +C\sum_{v\in\mathcal P_i} W_v/M_v+B_\phi(z,x).
\]
The constant $C$ absorbs the number of bottom steps per call.
For $i>0$, completing the square bounds the first two terms
together by $C L_m^2W/s_i$.
At $i=0$ the increase is zero.

We show that summing $1/s_i$ costs only a logarithm.
The first step has size one. In fact $m_0=7610489495992354/10^{17}$
for Tree B, so following first children reaches a bottom mass of at
least two whenever the starting mass is at least two.
For $i>0$ the ratios $a_i/s_i$ are uniformly bounded. Indeed,
a connector inside a call of mass $M_v$ is preceded within that
call by steps of total size at least $m_0M_v-1$, and the connector
has size at most $1+M_v$. Thus
\[
 \sum_{0<i<n}\frac{a_i}{s_i}
 \le C\sum_{0<i<n}\log\frac{s_{i+1}}{s_i}=C\log m .
\]
Each fractional step is followed by one of size at least one.
As $s_i\ge1$ for $i>0$, a fractional step satisfies
$1/s_i\le2/s_{i+1}\le2a_{i+1}/s_{i+1}$.
Hence $\sum_{0<i<n}1/s_i\le C L_m$ as well.

It remains to sum the local errors. A list of mass $M_v$ contains
at most $2M_v$ steps since fractional steps are isolated.
Only starts within this list can use its segments. Thus
$\sum_{i<n}\sum_{v\in\mathcal P_i}W_v/M_v\le 2\sum_v W_v$.
The final unit step decreases the objective, so the excess at $y$
is at most the excess at $z$.
We obtain
\[
 \E P\le C L_m^3\E W+C m\E B_\phi(z,x)\le C L_m^6 A .
\]

Finally, each connector in a call $v$ starts a long segment counted
in $W_v$ and has size at most $1+M_v$. On all other steps,
including the final unit step, $a_i^2\le a_i$. Therefore
\[
 \sum_{i<n} a_i^2\norm{\nabla\phi(x_i)-\nabla\phi(x)}^2\le C W .
\]
Using $\sum_{i<n}a_i^2\le m^2$ yields $U\le 2B+C W$, proving
\eqref{eq:exc}.
\end{proof}

\section{Removing smoothness bounds for a given order}\label{app:transfer}

Fix $p=3$ or $4$. A change of scale can occur arbitrarily late.
Suppose a block starts with gradient norm $t$ and an update leaves
an objective gap of order $t$. Even for a smooth convex function,
the gradient norm at the new point can be of order $\sqrt t$.
If we used that norm to set the next gap bound, we could lose
a factor of order $1/\sqrt t$ for small $t$. We keep the block start
for comparison. From the current iterate we run a short sequence
that brings the norm back to $O(t)$ while maintaining an $O(t)$
gap throughout. We first analyze this recovery and then show how
to pay for it within the update count of the normalized method.

\subsection{Recovery by a single sequence}\label{app:recovery}
Let $\phi$ be convex with minimum zero, $1/4$-Lipschitz gradient
and $1$-Lipschitz derivative of order $p-1$. For any point $v$,
recall the unit step $Y_v=v-\nabla\phi(v)$ and the bound
$q_v=\phi(v)-\norm{\nabla\phi(v)}^2/2$ on $\phi(Y_v)$
from Section~\ref{sec:tree}. Fix a comparison point $X$ and write
$t=\norm{\nabla\phi(X)}>0$. In the block length test~\eqref{tree:fill}
we take the multiplier $V=1$ and use $r_3=5/27$ or $r_4=1/3$.

\begin{lemma}[Recovery from a nearby point]\label{lem:recnear}
Fix a radius $D\ge t$ and suppose $\phi(x)\le t$ and $\norm{x-X}\le D$.
For a sufficiently large length parameter $J$, start at $x$ and run
one deterministic bottom list of mass $m=D/t$ in mode $p$ by~\eqref{tree:fill}.
Include the final unit step. Every visited point $w$ satisfies
\[
 \norm{w-X}\le 12D,\qquad \phi(w)\le 10t .
\]
The endpoint $y$ satisfies $\norm{\nabla\phi(y)}\le3t$. The number
of updates is at most $CJ(\sqrt m+mt^{r_p})$.
\end{lemma}
\begin{proof}
We apply the same prefix inequality at two comparison points.
The saved point $X$ controls displacement, and the point $x$ where
recovery starts controls the gap.

At a block boundary $z$, let $a$ be one plus the stepsize sum so
far. This is the mass of the prefix after a formal unit step
to $Y_z=z-\nabla\phi(z)$. At the start $a=1$. The proof of
Lemma~\ref{lem:cost} gives $D_a\ge0$ in \eqref{tree:D} after
each such prefix. Thus \eqref{tree:G} gives $G_a(v)\ge0$ for every $v$.
Let $s=\norm{\nabla\phi(z)}$ and $d=\norm{Y_z-Y_X}$.
The shifted support inequality of Section~\ref{sec:tree} gives
$q_X-q_z\le\ip{\nabla\phi(X)}{Y_X-Y_z}\le td$.
Using $G_a(X)\ge0$ in~\eqref{tree:G} gives
\[
 (d-at)^2+a^2s^2\le\norm{x-Y_X}^2+a^2t^2\le5D^2.
\]
Here $at\le mt=D$ and $\norm{x-Y_X}\le D+t$. At $v=x$ the same
comparison gives
\[
 a^2s^2+\norm{Y_z-Y_x}^2+(a-1)\norm{\nabla\phi(x)}^2
 \le 2a(\phi(x)-q_z)\le 2at ,
\]
since $q_z\ge\phi(Y_z)\ge0$. Thus $\phi(z)=q_z+s^2/2\le2t$ and
$\norm{z-X}\le4d/3$ by Lipschitz continuity of the gradient.

The next block has stepsize sum $S\le a$ by~\eqref{tree:fill}, also for
a single short step. Lemma~\ref{lem:strong} bounds its gradients by
$2s$, and a short step satisfies this directly. Every prefix moves
by at most $2Ss\le2\sqrt5D$. Convexity at its endpoint bounds the
increase by $4Ss^2\le8t$. Together with $d\le(1+\sqrt5)D$
these inequalities give the stated bounds. At $a=m$ the unit step
is actually taken. Its endpoint $y=Y_z$ satisfies the same bounds
and $\norm{\nabla\phi(y)}\le s\le\sqrt5t$.
Finally $\norm{x-y}\le\norm{x-Y_X}+d\le6D$, so
the stepsize-weighted mean gradient has norm $\norm{x-y}/m\le6t$.
The cost bound follows from~\eqref{tree:bottom}.
\end{proof}

For $D=t^{1/p}$ and $0<t\le1$, let $\rho_p$ denote the exponent in
the recovery cost $O(Jt^{-\rho_p})$. Substituting $m=t^{-1+1/p}$ gives
\[
 \rho_3=2/3-5/27=13/27,\qquad \rho_4=3/4-1/3=5/12 .
\]
These exponents are below $14009/20259$ and $5/8$, respectively,
the exponents for the main runs in Section~\ref{sec:given}.

\subsection{Conditions on the normalized method}
Recovery uses the starting norm of the interrupted block to set
both its radius and its length. We therefore state the hypotheses
in terms of that norm, even for a block interrupted near its end.

Consider a deterministic rule that uses only gradients at visited
points and the given order. It makes positive finite scalar steps
in successive nonempty blocks, identifies block boundaries as it
runs and needs no horizon. The rule can start at any point. A normalized
objective $\phi$ has minimum zero, Lipschitz constants at most $1/16$ for
the gradient and the derivative of order $p-1$, and initial distance
at most one to a minimizer. On these convex instances each block
is finite and the rule continues until stationarity or indefinitely.
On any other history it must still supply a finite next action,
possibly a declaration of failure.

Let $u$ be the initial gradient norm. In each block let $X$ denote
the starting point, $t=\norm{\nabla\phi(X)}>0$ and $n_{\rm end}$
the number of updates since initialization through the end of the
block, including a block ending at stationarity. For a fixed
$\beta\ge\rho_p$ assume
\begin{equation}\label{trans:input}
 \begin{gathered}
 t\le Cu,\qquad (n_{\rm end}+1)t^\beta\le C,\\
 \phi(w)\le Ct,\qquad \norm{w-X}\le Ct^{1/p}
 \quad\text{at every point $w$ in the block}.
 \end{gathered}
\end{equation}
Assume also that all block starts remain within a fixed distance
of the minimizer and that each step larger than two immediately
follows a step of size at most two in the same block. The constants
are independent of the objective, dimension and block number.

\begin{theorem}[Transfer to unknown smoothness constants]\label{th:transfer}
Suppose a normalized rule satisfies \eqref{trans:input} and the
conditions above. Let $f$ be convex with a minimizer $x_*$ and a
globally $M_p$-Lipschitz derivative of order $p-1$. Given the rule,
$p$ and the power $\beta$ in the step count, we can choose stepsizes
without smoothness bounds, the initial distance or the horizon.
The resulting deterministic method takes only scalar gradient steps.
It retains every update and satisfies, for all $N\ge0$,
\begin{equation}\label{trans:output}
 f(x_N)-f_*+\min_{0\le k\le N}\norm{\nabla f(x_k)}
 \le C_f(N+1)^{-1/\beta}.
\end{equation}
Besides the rule and its constants, $C_f$ depends only on $p,R$,
$\norm{\nabla^2f(x_*)}$ and $M_p$.
\end{theorem}

\noindent\textbf{Example.}
For $p=4$, form each normalized block from one bottom list in
mode $4$ with $V=1$, a sufficiently large fixed $J$, mass $m=t^{-3/4}$
and its final unit step. At stationarity we may complete the list
formally with zero displacements. By~\eqref{tree:G} at the minimizer, distances
at block boundaries never increase. By Lemma~\ref{lem:strong} the
boundary norms are nonincreasing and every intermediate norm is
at most $2t$. Thus $t\le1/16$, each prefix moves by at most
$2mt=2t^{1/4}$ and its gap is $O(t)$ by convexity. The pairing
condition follows from~\eqref{eq:pair}. Each block costs
$O(t^{-5/12})$ by~\eqref{tree:bottom}, since the mean gradient
has norm at most $2t$. For $s>0$ and starting norms in $[s,2s)$ the first gap is at most $2s$.
Except possibly for the last block in this range, the final norm
is at least $s$, so~\eqref{tree:input} gives a decrease of at least
$ms^2/2$. There are $O(s^{-1/4})$ such blocks. Summing the costs
over dyadic ranges down to $t$ gives $O(t^{-2/3})$ updates.
Thus~\eqref{trans:input} holds with $\beta=2/3$, recovering the
exponent $3/2$ by a different construction.

\subsection{Choice of scale and tests}\label{app:tests}
The tests enforce the bounds we need during the early levels,
when the normalized problem may violate the smoothness assumptions.
Increasing the scale reduces the normalized derivatives. Eventually
the normalized method passes every test.

At level $j=1,2,\ldots$ use the coordinate scale $B_j=2^{j^2}$.
Within this level write $B=B_j$. For a point $x$ in the original
coordinates define
\[
 y=x/B,\qquad \phi(y)=\frac{f(By)-f_*}{16 B^{p+1/2}},\qquad
 \nabla\phi(y)=\frac{\nabla f(By)}{16 B^{p-1/2}} .
\]
The normalized stepsize $h$ corresponds to $h/(16 B^{p-3/2})$ for
$f$. The shift by $f_*$ and the condition $\phi(x)\le t$ of
Lemma~\ref{lem:recnear} are used only in the proof. All tests use
points, gradients, stepsizes and counts.
Store points and gradients in the original coordinates and
rescale them on entry to each level. Denote
the entry point in the new coordinates by $Y$. Each level consists
of at most one recovery and one fresh run of the normalized method.
At level one start directly with a fresh run. Stop at any zero
gradient, taking precedence over all tests.

\medskip\noindent\textbf{Fresh run.}
Let $u$ be its initial gradient norm and $n$ the number of its
updates so far, starting at zero. At a block start save the point
$X$ and put $t=\norm{\nabla\phi(X)}$, $D=t^{1/p}$. Require $t\le1$.
Before each update require $(n+1)t^\beta\le j$ and count every
executed update. At the end of a block, with new norm $s$ and
updated count $n$, require
\begin{equation}\label{trans:end}
 s\le\min\{1,ju\},\qquad (n+1)s^\beta\le j .
\end{equation}
Check both inequalities before replacing $X$. Thus if the next
block fails before its first move, the elapsed time is already
controlled at its starting norm.

\medskip\noindent\textbf{Failure and recovery.}
On any failure keep the iterate reached and the saved $X$, advance
to level $j+1$ and start recovery. In the new level recompute $t,D$
at $X$, require $0<t\le1$ and run the list in Lemma~\ref{lem:recnear}
from the current iterate. Use the new index $j$, set $J=\sqrt j$,
$m=D/t$, and use \eqref{tree:fill} with $V=1$ even at early levels.
The saved gradient determines $t$ and $m$. The gradient at the current
point determines each successive block length. Start a separate
recovery count at zero. Fail before any update that would exceed
$\lceil jt^{-\beta}\rceil$ updates, counting the final unit.
After this unit require the new norm to be at most $3t$.
On success start a fresh run there at this level. On failure carry
both the current iterate and the same saved point to the next level.

\medskip\noindent\textbf{Tests common to both parts.}
At the start of a block or recovery and after each update, let $y$
be the current point in normalized coordinates. Require
\begin{equation}\label{trans:safe}
 \norm{y-X}\le jD,\qquad \ip{\nabla\phi(y)}{y-X}\le jt .
\end{equation}
Before moving from $y$ by $-h\nabla\phi(y)$, check that the new
position is within $jD$ of $X$ and within $j$ of $Y$. For $h>2$,
require an immediately preceding step of size $\theta\le2$ in this
block or recovery. Let $q$ be its input gradient. Require
\begin{equation}\label{trans:long}
 \norm q\le2\norm{\nabla\phi(y)},\qquad
 \frac{h^2}{\theta}\ip q{q-\nabla\phi(y)}\le jt .
\end{equation}
Check the proposed position using the current gradient, without a
query there. A failed pretest or a failure declared by the rule
makes no move. If a posttest fails, retain and count the executed
update. In either case end the level. An internal test that only
changes the remaining list is handled within the normalized rule.

\subsection{Proof of the transfer theorem}
\begin{proof}[Proof of Theorem~\ref{th:transfer}]
We first estimate the smoothness on the region accessible at one
level. We then show that a step that triggers a failure leaves the
iterate close enough for recovery at the next sufficiently large
level. Finally we count updates across levels, including the ones
in interrupted blocks.

\medskip\noindent\textbf{Smoothness in the rescaled coordinates.}
By the radius test, every point and saved block start through level
$j$ lies within $\sum_{i\le j}iB_i\le2jB_j$ of $x_0$ in the original
coordinates. This includes proposed points passing the radius
test. In the current coordinates they are within $r=R+3j+3$ of
$x_*/B$. On the ball of radius $3r$ around this minimizer, write
$\nabla^0\phi=\phi$ and use $\Lip$ for a Lipschitz constant. Then
\[
 \sup \norm{\nabla^i\phi}\le C B^{-1/2}r^{p-i}
 \quad(0\le i<p),\qquad
 \operatorname{Lip}(\nabla^{p-1}\phi)\le M_p/(16\sqrt B).
\]
These estimates follow by Taylor expansion
at the minimizer. For $p=4$, \eqref{e:dir} and polarization bound
the third derivative of $f$ there in terms of $M_4$ and the Hessian.

Apply Lemma~\ref{lem:extension} to
$B^{1/2}r^{-p}\phi(x_*/B+r\,\cdot)$ on the unit ball.
The displayed bounds give uniform constants for that extension.
Scaling back gives a convex extension from the radius-$r$ ball with
gradient and order-$(p-1)$ Lipschitz constants at most
$CB^{-1/2}r^{p-2}$ and $CB^{-1/2}$, respectively. Both bounds tend to zero.
All queries agree with the extension up to a possible first failure.
In particular the unrestricted method on the extension proposes
the same displacement at the first failed position test.

\medskip\noindent\textbf{The first failed step.}
Write $\ell$ for the gradient Lipschitz bound of the extension
and $\mu$ for its order-$(p-1)$ derivative Lipschitz bound. By convexity,
\eqref{trans:safe} gives $\phi(y)\le\phi(X)+jt$.
If $h\le2$, smoothness and $\norm{\nabla\phi(y)}^2\le2\ell\phi(y)$
bound the next gap by $(1+4\ell^2)\phi(y)$.

For $h>2$ the estimate must use curvature in the direction of the
step. The preceding short step supplies a gradient difference in a
nearby direction. Recall that the preceding step of size $\theta$ used
the gradient $q$. Put $v=\nabla\phi(y)$ and let
$A=\int_0^1\nabla^2\phi(y+s\theta q)\,ds$ be the mean curvature
matrix along the preceding step. Set $P=\ip q{q-v}/\theta=q^\top A q$
and $Q=v^\top\nabla^2\phi(y)v$. Since $v=(I-\theta A)q$,
\[
 v^\top A v\le(1+2\ell)^2P .
\]
For $p=3$ the difference between $Q$ and $v^\top A v$ is at most
$\mu\theta\norm q\norm v^2$. For $p=4$, \eqref{e:dir} shows that
$w\mapsto\sqrt{v^\top\nabla^2\phi(w)v}$ is Lipschitz with constant
$\sqrt\mu\,\norm v$. This follows by adding a positive constant
under the square root, differentiating and passing to the limit.
Squaring the resulting bound along the short segment and averaging
gives $Q\le2v^\top A v+2\mu\theta^2\norm q^2\norm v^2$.
Consequently $Q\lesssim P+\norm v^p$ in both cases.
Taylor expansion along the proposed step gives
\[
 \phi(y-hv)-\phi(y)
 \lesssim h^2Q+(h\norm v)^p
 \lesssim h^2P+(h\norm v)^p\lesssim (j+j^p)t .
\]
For $p=4$ the cubic term is bounded by a constant times
$h^3\norm v^2\sqrt Q$ by~\eqref{e:dir}, so the first inequality
follows from Young's inequality. The second uses $h>2$ and the
last uses~\eqref{trans:long} and $h\norm v\le2jD$. Thus even an
update failing a subsequent test leaves gap at most
$C(\phi(X)+(j+j^p)t)$.

\medskip\noindent\textbf{Validity of the tests at small scales.}
We now use the comparison in reverse. A bound on the gap along
each proposed step will imply the test on the observed gradient
difference. Suppose $\ell,\mu\le1/16$ and all the points of a block or recovery,
including $X$, have gap at most $Ct$ and lie within $CD$ of $X$
for a fixed numerical $C$. On any chord between these points
parameterized over $[0,1]$, the gap lies in $[0,Ct]$. The Taylor
polynomial of degree $p-1$ at either endpoint has uniform error
$O(\mu D^p)=O(t)$. Evaluation at $p$ fixed distinct nodes bounds
all its coefficients by $O(t)$ since the evaluation matrix has a
fixed inverse. The first derivative on the chord from $y$ to $X$
bounds the inner product in~\eqref{trans:safe}. The second derivative
on the proposed step gives $h^2Q=O(t)$.

For a long step, $I-\theta A\succeq(7/8)I$, so
$\norm q\le(8/7)\norm v$ and $P\le(8/7)^2 v^\top A v$.
Reversing the preceding comparison along the short segment gives
$v^\top A v\lesssim Q+\norm v^p$. Consequently $h^2P=O(t)$
and all tests in~\eqref{trans:safe}--\eqref{trans:long} hold at
sufficiently large levels. The preceding short step is available
also in recovery by~\eqref{eq:pair}.

\medskip\noindent\textbf{A uniform bound on the level.}
At failure let $a$ and $x$ denote the saved point $X$ and the current
iterate in the original coordinates. Set $\tau=\norm{\nabla f(a)}$.
Let $t_j$ be the gradient norm at the saved point in level $j$ coordinates.
This norm and the corresponding radius in the original coordinates satisfy
\[
 t_j=\frac{\tau}{16 B_j^{p-1/2}},\qquad
 B_jt_j^{1/p}=(\tau/16)^{1/p}B_j^{1/(2p)} .
\]
Convexity gives $f(a)-f_*\le(R+2jB_j)\tau$. By the radius tests
and the failed-step bound,
\begin{equation}\label{trans:fail}
 \norm{x-a}\le jB_jt_j^{1/p},\qquad
 f(x)-f_*\le C(1+j)^pB_j\tau .
\end{equation}
An immediate failure at $a$ satisfies these bounds directly. For
a recovery failing on entry with no move, the preceding bounds
remain valid since both right sides grow with $j$.

The ratio $B_{j+1}/B_j=2^{2j+1}$ absorbs the polynomial factors
in~\eqref{trans:fail}, also after taking its $1/(2p)$ power for
the radius. Thus at entry to every sufficiently late recovery,
in its new coordinates, $\norm{y-X}\le D$ and $\phi(y)\le t$.
The point and $X$ are both within
$(R+2(j-1)B_{j-1})/B_j=o(1)$ of the minimizer. Hence $t=o(1)$,
$D=o(1)$ and $\phi(X)\le t$ by convexity.
Lemma~\ref{lem:recnear} gives the prefix bounds used above, a final
norm at most $3t$ and cost at most $C\sqrt j\,t^{-\rho_p}$.
This fits the allotted count because $\beta\ge\rho_p$.
Apply these estimates first to the unrestricted recovery on the
convex extension. They put its prefixes inside the agreement ball
and within the level radius for large $j$. Up to any first failed
test, both procedures have the same data. The chord bounds therefore
exclude such a failure, including before a proposed update. Recovery
finishes within distance one of the minimizer.

On the resulting fresh run, the normalized hypotheses now hold.
All block starts and prefixes stay at bounded distance by
\eqref{trans:input} and the bound on block starts. In particular
the level radius suffices. Since $t\le Cu=o(1)$, the time and endpoint tests follow
from~\eqref{trans:input}, using the next block for~\eqref{trans:end}
unless already stationary. The chord argument gives the remaining
tests on the unrestricted run on the extension, so the same
first-failure argument applies. Hence the number of levels is
uniformly bounded.

\medskip\noindent\textbf{Accounting for all updates.}
The bounded number of levels gives a uniform bound on the conversion
factors between original and normalized units. We can now combine
the separate counts into a single estimate in the original units.

At the start of a fresh run, let $N_0$ be the number of
past updates and $\tau_0$ the initial gradient norm in the original
coordinates. Maintain $(N_0+1)\tau_0^\beta\lesssim1$. This holds initially by the assumed
smoothness and the bound on the initial distance.
Let $\tau$ be the norm of the gradient of $f$ at a block start.
Then $\tau\le j\tau_0$ by~\eqref{trans:end}, with $\tau=\tau_0$
at entry.
After $n$ updates of the run through any prefix in that block,
$n\tau^\beta\lesssim1$ by the time test. For a prefix of length
zero this follows from the preceding endpoint test or $n=0$.
Hence $(N_0+n+1)\tau^\beta\lesssim1$.

Recoveries following a failure keep the same $a$ and take a total
of $O(\tau^{-\beta})$ steps by their caps and the bounded number of
levels. The ceiling contributes only a bounded amount since the gradients
of $f$ are bounded on the region visited. The exit norm is at most $3\tau$. This propagates
the invariant with a bounded number of changes to its constant.
Throughout the block and these recoveries the gap is $O(\tau)$ by
\eqref{trans:safe}, convexity at $a$ and~\eqref{trans:fail}. The
gradient at $a$ has already been observed. Thus at every such time
$N$, both terms on the left of~\eqref{trans:output} are bounded by
$C\tau\le C'(N+1)^{-1/\beta}$. This includes all interrupted blocks.
\end{proof}

\needspace{12\baselineskip}\section{Local estimates for the longer blocks}\label{sec:local}

Both rates in Theorem~\ref{th:given} rely on a sequence of steps that
covers a long interval in few gradient evaluations. We construct this
sequence and estimate the deviation of its iterates from a straight line.
Appendix~\ref{sec:guarded} uses the estimates to bound the cost of
interruptions. For a Lipschitz third derivative this gives the rate
\(O((N+1)^{-8/5})\) in normalized units. For a Lipschitz Hessian we also
reduce the gradient norm before a long step. Appendices~\ref{sec:round}
and~\ref{sec:leaf} construct a sequence for this purpose, called a Fej\'er
reset list. Appendix~\ref{sec:cubic} combines the two sequences to obtain
\(O((N+1)^{-20259/14009})\). Appendix~\ref{sec:verifyhigher} verifies the
conditions for removing the smoothness bounds in both cases.

We call a finite ordered list of positive stepsizes a \emph{word}.
Its length is the number of steps. We use the sum of its stepsizes
as a time variable and call this sum the \emph{duration} of the word.
The size \(n\) of a word is a power of two, \(n\ge 2\). We will
obtain \(O(n)\) steps and a duration of order \(n^2\) before rescaling.

\subsection{Construction and cost}

At each level we place a long step between two shorter words.
Two additional words, called padding, damp the effect of large curvatures.
The root has size \(n\), phase zero and depth zero. A node of size
\(l\le1\) gives the empty word. At a node of size \(l\ge2\), phase
\(\varphi\in[0,\pi]\) and depth \(j\), set the two child phases
\(\alpha=\varphi/2\), \(\beta=\pi-\alpha\) and the padding divisor
\(f_j=2^{\lceil 2\log_2(j+2)\rceil}\). Use a single step of size
\(c=\csc^2(\beta/l)\), called the connector. Concatenate the five parts in this order.
\[
 \text{Left child},\quad \text{padding},\quad c,\quad
 \text{padding},\quad \text{right child}.
\]
The two ordinary children have size \(l/2\), depth \(j+1\) and phases
\(\alpha,\beta\), respectively. Each padding word has size \(l/f_j\),
depth \(j+\log_2 f_j\) and phase zero.
We call the stepsizes before rescaling \emph{raw stepsizes}.
All are at least one. Each stepsize larger than two immediately
follows a stepsize in \([1,2]\) because the
preceding nonempty child ends with the connector of a size-two node.

Every nonempty node has raw duration between \(l^2/\pi^2\) and
\(8l^2/3\). The connector alone gives the lower bound since
\(l^2/\pi^2\le c\le l^2\). The upper bound follows by induction
because the squared sizes of all four children sum to at most \(5l^2/8\).

To count steps, add one to the length and divide by \(l\) for \(l\ge1\).
This normalized count equals one at \(l=1\). At \(l\ge2\) the extra
unit and the connector supply the two units in the normalized counts
of the ordinary children. Thus these children contribute their average.
Each nonempty padding word adds at most \(1/f_j\) times the largest
normalized count below the node. Induction bounds the normalized count
by \(\prod_{i\ge j}(1+2/f_i)\). This product converges since
\(f_i\ge(i+2)^2\). Hence the word has \(O(l)\) steps.
We will also use a bound of \(C2^d\) on the number of descendants at
relative depth \(d\). Indeed, after division by \(2^d\), ordinary edges
have total weight one and a padding jump from depth \(i\) has total
weight \(2/f_i\). Summing over the possible sets of starting depths of
jumps gives the same product.

\subsection{Comparison with the quadratic model}

Divide all raw stepsizes by a factor \(N_0>0\). Index the resulting
stepsizes \(h_i\) from zero, let \(t_i=\sum_{j<i}h_j\) and write
\(m=\sum_i h_i\) for the actual duration. The nominal duration
\(\rho=n^2/N_0\) satisfies \(m\asymp\rho\), meaning that each
duration bounds the other up to a numerical factor.
On a quadratic, consider a direction of curvature \(\xi\).
The first polynomial below multiplies the initial gradient component
to give the final one. The second multiplies its negative to give the
displacement.
\[
 P(\xi)=\prod_i(1-h_i\xi),\qquad
 \Phi(\xi)=\frac{1-P(\xi)}{\xi},\qquad \Phi(0)=m.
\]
At the root of phase zero there is a numerical \(c_0>0\) such that,
for \(0\le \xi\le N_0/8\),
\begin{equation}\label{eq:local-scalar}
 0\le P(\xi)\le1,\qquad
 1-P(\xi)^2\ge c_0\frac{m\xi}{1+m\xi},\qquad
 |\Phi(\xi)|\le \frac{2m}{1+m\xi}.
\end{equation}

\textbf{Local estimate.}
Take \(p=3\) for a Lipschitz Hessian and \(p=4\) for a Lipschitz
third derivative. Suppose \(f\) is convex,
\(0\preceq\nabla^2 f\preceq N_0I/8\) and
\(\operatorname{Lip}(\nabla^{p-1}f)\le1\). Let \(F\) be the difference between \(f\) and an affine minorant. For a fixed
vector \(v\), take the reference line \(x(t)=x(0)-tv\).
Assume that the slope of the minorant stays within a bounded distance
of \(v\) and that \(F(x(t))\) is bounded on \([-1,1]\).
Any fixed margin around the time interval of the word suffices.

Write the gradient iterates as \(x(t_i)+y_i\) and set
\(w(t,y)=\nabla f(x(t)+y)-v\). A gradient step changes the offset
according to \(y_{i+1}=y_i-h_i w(t_i,y_i)\). Start at \(y_0=0\) and denote the
final offset at time \(m\) by \(y_{\rm end}\).

To analyze this offset we use the Hessian \(A_t=\nabla^2 f(x(t))\)
along the line and a weight \(W_a(B)=I+aB\) for \(a>0\) and
\(B\succeq0\). At time \(m\) let \(w_*=w(m,0)\) and
\(U=\|W_m(A_m)^{-1/2}w_*\|\). For sufficiently small \(m\) we have
the following estimates, with both maxima including the final iterate.
\begin{equation}\label{eq:local-word}
 \begin{aligned}
 \max_i\|y_i\|&\lesssim\sqrt m,&
 \max_i F(x(t_i)+y_i)&\lesssim 1+(mN_0)^{1/3},\\
 \|W_m(A_m)^{1/2}(y_{\rm end}+\Phi(A_m)w_*)\|&\lesssim m^{3/2},&
 \sum_i h_i^2\|w(t_i,y_i)\|^2&\lesssim m^2(1+U^2).
 \end{aligned}
\end{equation}
The first row controls all intermediate iterates. The second bounds
the error of the quadratic prediction at the endpoint and the sum of
squared changes in the offsets. The constants and the upper bound on
\(m\) depend only on the bounds along the line and the margin.

We first fix the Hessian, then bound the errors due to its variation
through the recursion. We use \(Q(j)\) for polynomial bounds in \(j+2\)
that may change from line to line.

\subsection{Products with a fixed Hessian}

The full product acts on the initial gradient. Each intermediate error
is multiplied by the product of the remaining factors. We first omit all padding.
Put \(\lambda=\xi/N_0=\sin^2(\theta/2)\), \(0\le\theta\le\pi\).
At size \(l\), the products for \(\varphi>0\) and \(\varphi=0\) are
\[
 T_{l,\varphi}(\lambda)=
 \frac{\cos(l\theta)-\cos\varphi}
 {(1-\cos\varphi)(1-\lambda/\sin^2(\varphi/(2l)))},\qquad
 T_{l,0}(\lambda)=\frac{\sin^2(l\theta/2)}{l^2\lambda}.
\]
All removable singularities take their limiting values. The double-angle
formula factors the numerator into the two child numerators. Of the two
smallest roots omitted by the children, the connector restores the one
at angle \(2\beta/l\), leaving exactly the smallest parent root omitted.
Normalization at zero proves the formula by induction.

For \(0\le\lambda\le1\) the products satisfy
\[
 |T_{l,\varphi}(\lambda)|\le\min\{1,C/(1+l^2\lambda)\}.
\]
For \(\varphi>0\) set \(u=l\theta,\ z=\lambda/\sin^2(\varphi/(2l))\) and
\(b=\sin^2(u/2)/\sin^2(\varphi/2)\), so the quotient is \((1-b)/(1-z)\).
Up to \(u=2\pi-\varphi\) all remaining factors lie in \([0,1]\).
For \(2\pi-\varphi\le u\le2\pi\), \(b\le1,\ z\ge1\) and
\(b+z\ge\sin^2(u/2)+2\sin^2(u/4)\ge2\).
For this inequality first increase \(\varphi\) to \(\pi\), then decrease
\(l\) to two, using the decrease of \(x\cot x\) for the sine ratio.
For \(u\ge2\pi\) we have \(z\ge2\) by the same comparison at \(2\pi\),
and \(z\ge\csc^2(\varphi/2)\) by comparison at \(u=\pi,\ l=1\).
Thus \(z-1\ge\max(1,\cot^2(\varphi/2))\), which bounds \(|1-b|\).
For \(l^2\lambda\ge5\) the quotient also gives the inverse-power
bound. The case \(\varphi=0\) follows by continuity.

A prefix that includes the connector contains the whole left child.
A suffix that includes it contains the whole right child. Pairing either
child with the connector gives a product of modulus at most one.
For the right child the connector restores the complete factor
\((\cos(l\theta/2)-\cos\beta)/(1-\cos\beta)\), with \(\cos\beta\le0\).
For the left pair only \(c\lambda>1\) needs checking. In its quotient
the ratio of the two linear factors is bounded by the ratio of the
removed roots, so the modulus is at most
\[
 R_l(\alpha)=
 \left(\frac{\sin(\alpha/l)}{\sin(\beta/l)}\cot(\alpha/2)\right)^2
 \le 1 .
\]
At \(\alpha=0\) use the limit as \(\alpha\downarrow0\).
The bound decreases with \(l\) by monotonicity of \(x\cot x\) and
equals one at \(l=2\). Restoring complete padding words can only
reduce the modulus. Induction now gives the same bound for every prefix
and suffix, since the only incomplete child contributes a prefix or
suffix of its own.

We can now prove \eqref{eq:local-scalar}. At phase zero the unpadded
product and all extra padding products are nonnegative.
If \(n^2\lambda\le2\), the unpadded factors are nonnegative, and the
factor for the smallest remaining root \(\sin^2(\pi/n)\) bounds the
product by \(\exp(-n^2\lambda/\pi^2)\), regardless of its position.
For \(n^2\lambda\ge2\) the sine quotient is at most \(1/2\).
Together with \(n^2\lambda=\rho\xi\asymp m\xi\) this gives the lower
bound on \(1-P^2\). Telescoping gives \(1-P\le\min(1,m\xi)\), as
required for \(\Phi\).

At a node of nominal duration \(a=l^2/N_0=\rho4^{-j}\), let \(P_a\)
be the product for this node and \(\Phi_a(\xi)=(1-P_a(\xi))/\xi\),
with its limiting value at zero. The subscript identifies the node
as well as its duration. Each immediate padding word contributes one
extra power of decay to the unpadded bound. For \(0\le\xi\le N_0\),
\begin{equation}\label{eq:local-frozen}
 |P_a(\xi)|\le \frac{Q(j)}{(1+a\xi)^3},\qquad
 |\Phi_a(\xi)|\lesssim \frac{a}{1+a\xi}.
\end{equation}
Even an empty padding word satisfies \(1\le C f_j^2/(1+a\xi)\)
since then \(l\le f_j\). For the quotient use
\(|1-P_a|\le\min(2,Ca\xi)\).

For a suffix, scale by the remaining duration \(r_i\), \emph{including}
step \(i\). Let \(S_i\) be the product strictly after this step within
the node. Then
\begin{equation}\label{eq:local-suffix}
 |S_i(\xi)|\lesssim
 \frac{(2+j+|\log(r_i/a)|)^8}{(1+r_i\xi)^2}.
\end{equation}
Descend to the right child as long as it contains step \(i\).
At the resulting depth \(k\) and size \(l'\), \(r_i\asymp(l')^2/N_0\)
since a complete right child follows unless \(l'=2\). Thus
\(k\le j+C(1+|\log(r_i/a)|)\). At size two the spectral cap suffices.
For larger sizes, pair the connector, if still present, with the
unpadded factor of the right child. Both padding words \emph{inside}
that child remain available. Each contributes at most
\(C f_{k+1}^2/(1+r_i\xi)\), even for empty padding. All other factors
are complete products or suffixes of modulus at most one.

\subsection{Two matrix comparisons}

When we combine children, we must compare products evaluated at
different Hessians and norms taken at different durations.
Along the reference line set \(Z_t=(I+A_t)^{1/2}\). At time \(m\),
\(Z_m^2=I+A_m\) measures curvature on the original scale and
\(W_m(A_m)=I+mA_m\) on the scale of the word.
For a positive semidefinite matrix \(B\) define
\[
 \sigma=\frac38,\qquad
 H_a(B)=\sqrt a\,(I+B)^{1/2} W_a(B)^{-1/8}.
\]
First we bound the effect of changing the Hessian on both the final
iterate and its gradient. We rescale the spectral variable by \(a\).
For \(g(x)=P_a(x/a)\) or \(g(x)=xP_a(x/a)\), set \(q(x)=(1+x)^2g(x)\).
On \([0,l^2]\) we have \(|q|\le Q(j)\) by \eqref{eq:local-frozen},
and the degree is \(O(l)\) by the step count. For the contour argument
below we need this bound throughout the closed unit neighborhood of
the interval. Substitute \(x=l^2/2+l^2(w+w^{-1})/4\) and apply the maximum
principle to \(w^{-\deg q}q(x)\) on \(|w|\ge1\), including infinity.
The sum of distances to the two foci gives
\(\log|w|\le\operatorname{arcosh}(1+2/l^2)\le2/l\) throughout this
neighborhood. Thus the extra factor \(|w|^{\deg q}\) is bounded uniformly.

For positive semidefinite matrices \(U_1,U_2\) with spectra in
\([0,l^2]\), let \(E=(I+U_1)^{-1/2}(U_1-U_2)(I+U_2)^{-1/2}\).
Taking the boundary of the unit neighborhood counterclockwise gives
\[
 \begin{aligned}
 &(I+U_1)^{1/2}\bigl(g(U_1)-g(U_2)\bigr)(I+U_2)^{1/2}\\
 &\quad=\frac{1}{2\pi\mathrm i}\oint q(z)(zI-U_1)^{-1}E(zI-U_2)^{-1}\,dz\\
 &\qquad-(I+U_1)g(U_1)E-E(I+U_2)g(U_2).
 \end{aligned}
\]
To check the identity, subtract \((1+x)g(x)+(1+y)g(y)\) from the
divided difference of \(q\) at \(x,y\). The result is \((1+x)(1+y)\)
times the divided difference of \(g\). Apply this identity in the
two eigenbases. On each horizontal side, spectral decomposition bounds
the integral of the squared norm of either resolvent applied to a unit
vector by \(\pi\). Use Cauchy--Schwarz there and the unit distance to the
spectrum on the end arcs. The norm of the left side is thus at most
\(Q(j)\|E\|\) for both choices of \(g\).

Next we compare the weights at a parent and a child. For a common scalar
argument and \(0<b\le a\le1\), we have \(H_b\le W_b^\sigma\) and
\(H_b/H_a\le(b/a)^\sigma\). The identity
\[
 H_b(B)^2=W_b(B)^{2\sigma}-(1-b) W_b(B)^{2\sigma-1}
\]
shows that the left side is operator monotone in \(B\). Positive powers
up to one preserve order, as follows for \(0<\nu<1\) by integrating
\(X(X+sI)^{-1}s^{\nu-1}\) and normalizing at \(X=I\).
Negative powers down to minus one reverse order. Thus for \(B,B'\succeq0\) and \(\delta\ge0\), if
\(I+B'\preceq(1+\delta)(I+B)\), then
\(H_b(B')^2\preceq(1+\delta)H_b(B)^2\), by substituting the upper
bound and comparing in the eigenbasis of \(B\).

The rightmost descendants share the endpoint of the word.
To control errors near that endpoint, we sharpen the bound for a run
of right edges. After the first two such edges, the prefix leading to
the next right child contracts by a factor of \(1/2\) from the parent
norm \(\|H_a(B)y\|\) to the child norm \(\|H_{a/4}(B)y\|\) at the same
Hessian \(B\). For \(0\le\xi\le N_0/8\) put \(x=a\xi=l^2\lambda\).
The ratio of the weights is
\(\frac12((1+x)/(1+x/4))^{1/8}\le4^{-3/8}\).
If \(c\lambda\le1\), inclusion of the connector bounds the product by
\(\tfrac12\exp((3/32-1/\pi^2)x)\le1/2\).
If \(c\lambda>1\), then \(l\ge8\) at the spectral cap for a nonempty
right child. After two consecutive right edges the map
\(\alpha\mapsto(\pi-\alpha)/2\) puts \(\alpha\) in the invariant
interval \([\pi/4,3\pi/8]\).
The left-pair bound \(R_l\) increases with \(\alpha\), since
\[
 \frac{d}{d\alpha}\log\sqrt{R_l}
 =\frac{\cot(\alpha/l)+\cot(\beta/l)}{l}-\frac1{\sin\alpha}\ge0
\]
by comparison to \(l=2\). Consequently
\(R_l\le R_8(3\pi/8)<((3/5)(96/95)(3/2))^2<5/6<4^{-1/8}\).
Here \(5\pi/64<1/4\) bounds the sine ratio and
\(\cos(3\pi/8)<5/13\) bounds the cotangent. This proves the claimed
\(1/2\) estimate on every right edge after the first two in a run.

\subsection{Estimates along the reference line}

Bounds on function values along the line will control changes in the
gradient and Hessian uniformly in \(v\).
Let \(\eta=(p-2)/p\). Suppose \(F(x(t))\le K\) for \(K\ge1\) on an interval
and work a fixed distance from its ends. For a unit vector \(u\)
put \(a_s=u^\top A_s u\). For \(d>0\), adding the Taylor expansions at \(x(s)\pm du\)
and using the nonnegativity of each value gives
\[
 0\le F(x(s)\pm du)\le2K+d^2a_s+C d^p .
\]
Choose \(d_0^2=K/(a_s+K^\eta)\). At displacements up to \(d_0\)
both functions of time are \(O(K)\) on a fixed neighborhood of \(s\).
Indeed, each point is the average of the doubled displacement at \(s\)
and the undisplaced point at \(2t-s\). By convexity in time these
functions are \(O(K)\)-Lipschitz on a smaller interval. Convexity along \(u\)
also gives \(|\langle\nabla F(x(s)),u\rangle|\lesssim K/d_0\).

For \(r=|t-s|>0\), choose \(d=\min(d_0,(rK)^{1/p})\) to balance
the variation in time against the Taylor error.
Estimate the curvature and slope along \(u\) by centered differences
with step \(d\). For \(p=4\) combine the centered first differences
at steps \(d/2\) and \(d\) with weights \(4/3\) and \(-1/3\),
respectively, to cancel the cubic term.
The respective changes are bounded by \(C(rK/d^2+d^{p-2})\)
and \(C(rK/d+d^{p-1})\), including the Taylor errors. Therefore,
with \(\mathbb B\) the Euclidean unit ball,
\begin{equation}\label{eq:local-axis}
 \begin{aligned}
 \pm(A_t-A_s)&\preceq C\bigl(rA_s+(rK)^\eta I\bigr),\\
 \nabla f(x(t))-\nabla f(x(s))
 &\in C\bigl((rK)^{1-1/p}\mathbb B
                +r\sqrt K\,A_s^{1/2}\mathbb B\bigr).
 \end{aligned}
\end{equation}
The second assertion follows by comparing support functions in all
directions. For bounded \(K\) the preceding estimates give
\(\|Z_s^{-1}w(s,0)\|\lesssim1\) and comparability of \(Z_s^2,Z_t^2\).
In particular, changing the central time in the \(H_b\) norm of a
child within a parent of duration \(O(a)\) increases the norm by at
most a factor \(1+Ca^\eta\).

We next move off the line. Fix a point \(X\) and a displacement \(z\).
For \(p=3\) this translation changes the Hessian by at most
\(\|z\|\) and the gradient linearization error is at most \(\|z\|^2/2\).
For \(p=4\), take any vector \(u\). The nonnegative function
\(b(t)=z^\top\nabla^2 f(X+tu)z\) has a Lipschitz derivative with
constant at most \(\|z\|^2\|u\|^2\). Minimizing its quadratic upper bound gives
\(|b'|^2\le2\|z\|^2\|u\|^2 b\). For \(\varepsilon>0\), regularizing by \(b+\varepsilon\)
and passing to the limit shows that \(\sqrt b\) is Lipschitz with
constant \(\|z\|\|u\|/\sqrt2\). Integrate the resulting bound on
\(\nabla^3 f[u,z,z]\) along \(z\) and take a supremum over unit \(u\) to get
\begin{equation}\label{eq:local-quartic}
 \|\nabla f(X+z)-\nabla f(X)-\nabla^2 f(X)z\|
 \lesssim \|z\|\bigl(\|\nabla^2 f(X)^{1/2}z\|+\|z\|^2\bigr).
\end{equation}
In either case bounded translations preserve comparability of
\(I+\nabla^2 f\). For \(B=\nabla^2 f(X), B'=\nabla^2 f(X+z)\)
and bounded \(z\) they give
\(\pm b(B'-B)\preceq C\sqrt b\,W_b(B)\) for \(0<b\le1\).
For the quartic case, square the directional estimate and apply
\(2ab\le a^2+b^2\) to the cross term.

For the gradient estimate we will use a parallel line through the
final iterate. Take a bounded offset \(Y\) and a fixed central time \(s\).
The symmetric Taylor estimate and comparability of the matrices
\(Z_t^2\) give
\(F(x(t)+Y)\lesssim 1+\|Z_sY\|^2\) on a smaller interval with a
fixed margin. Hence \eqref{eq:local-axis} holds on this translated
line with \(K=C(1+\|Z_sY\|^2)\) and the translated Hessians. This statement is
uniform in \(Y\), including a displacement selected at the end of
the word.

\subsection{Entry bounds and estimates near the end of a word}

Entry offsets control the errors in each child and depend on the errors
in preceding children. To justify the bounds by continuity, vary
\(0\le\kappa\le1\) and replace \(w\) by
\[
 w_\kappa(t,y)=w(t,y)-(1-\kappa)w(t,0).
\]
At \(\kappa=0\) all offsets vanish. At \(\kappa=1\) the original
recursion is recovered. The derivative with respect to \(y\) is
independent of \(\kappa\).

The entry scale \(B_a\) depends on the path to a node of nominal
duration \(a\). Start with \(B_\rho=\sqrt\rho\). For a nonempty child
of nominal duration \(b\), set \(B_b=B_a(b/a)^{1/3}\). After two
consecutive right edges the stronger contraction permits the smaller
scale \(B_b=B_a(b/a)^{15/32}\) on each further right edge. Thus
\[
 \sqrt a\,4^{j/32}\le B_a\le\sqrt\rho\,4^{-j/3}.
\]
Along a chain of right edges, \(B_b/B_a\le C(b/a)^{15/32}\), because
there are at most two exceptions. Both choices of exponent leave room
for errors. At the parent Hessian, the prefix leading to a child
has norm at most \(\delta B_b/B_a\) from the \(H_a\) norm to the \(H_b\)
norm, where \(\delta=4^{-1/32}<1\). This follows from
\(3/8-1/3=1/24\) and the stronger right-edge estimate.
Ratios of parent and child durations in either direction are
bounded by \(Q(j)\).

At a nonempty node, use the subscript \({\rm in}\) for the entry
time and \({\rm end}\) for the final time. In particular,
\(A_{\rm in}=A_{t_{\rm in}}\) and \(Z_{\rm in}=Z_{t_{\rm in}}\). Write
\(w_{\kappa,i}=w_\kappa(t_i,y_i)\), including the endpoint when \(i={\rm end}\). For positive constants \(L,K_1,d\),
suppose provisionally that at every nonempty node
\begin{equation}\label{eq:local-provisional}
 \|H_a(A_{\rm in})y_{\rm in}\|\le L B_a,\qquad
 h_i\|w_{\kappa,i}\|\le K_1(j+2)^d B_a,
 \qquad \max_i\|y_i\|\le1.
\end{equation}
The middle bound applies at the connector step \(i\). We choose
\(L,K_1,d\) before decreasing \(\rho\). Write \(Q_*(j)\) for polynomial
bounds that may depend on these constants and \(Q(j)\) for bounds
independent of them. Each step is the connector of one node, so the
descendant count gives
\[
 \left(\sum_{i\text{ in node}}h_i^2\|w_{\kappa,i}\|^2\right)^{1/2}
 \le Q_*(j) B_a ,
\]
since \(\sum_{s\ge0}2^s4^{-2s/3}(2+s)^{2d}<\infty\).

For the distance estimate we need a point close to \(y_{\rm in}\)
whose norm after applying \(Z_{\rm in}\) is controlled. Take
\(q=W_a(A_{\rm in})^{-1}y_{\rm in}\). Scalar comparison gives
\(\|y_{\rm in}-q\|+\sqrt a\|Z_{\rm in}q\|\lesssim L B_a\).
Integrate the Hessian along the offset from zero to \(y_i\).
After adding the identity its quadratic form is comparable to \(Z_{t_i}^2\).
Using \(\|y_i\|,\|q\|\le1\), the bound on \(\|Z_{t_i}^{-1}w(t_i,0)\|\)
and Young's inequality, we obtain
\[
 \langle w_{\kappa,i},y_i-q\rangle
 \ge c\|Z_{t_i}y_i\|^2-C(1+\|Z_{t_i}q\|^2).
\]
Telescoping \(\|y_i-q\|^2\) along every prefix and using \(a\le B_a^2\)
therefore gives
\begin{equation}\label{eq:local-mean}
 \max_i\|y_i-y_{\rm in}\|+
 \left(\sum_i h_i\|Z_{t_i}y_i\|^2\right)^{1/2}\le Q_*(j) B_a .
\end{equation}
At the root this gives \(\max_i\|y_i\|\le Q_*(0)\sqrt\rho\).

Near the end of a node we also need a bound on the distance to its
final offset \(Y\). Group steps by their remaining duration \(r_i\)
into dyadic shells \(r/2<r_i\le r\), starting with \(r\) equal to the
duration of the node. The stepsizes in one shell sum to at most \(r\).
Set \(z=r/a\), \(\gamma=29/64\), and let
\(Y_r=(\sum_{i\text{ in shell}}h_i\|Z_{t_i}y_i\|^2)^{1/2}\)
measure the offsets in this shell. Then
\begin{equation}\label{eq:local-shell}
 \max_{i\text{ in shell}}\|y_i-Y\|
 +Y_r\le Q_*(j)B_a z^\gamma.
\end{equation}
For each nonempty shell take the smallest terminal right subtree
containing it. Its nominal duration is comparable to \(r\) because the
next right subtree has a fixed fraction of this duration, or the size is two.
Apply \eqref{eq:local-mean} there and use
\(15/32-\gamma=1/64>0\) to absorb all additional powers of
\(1+|\log z|\).

\subsection{Two expansions at the end of a node}

To estimate the final offset, fix the Hessian \(A=A_{t_{\rm end}}\)
at the endpoint of the reference line and put \(Z_{\rm end}=(I+A)^{1/2}\).
The linearization error is \(b_i=w_{\kappa,i}-Ay_i-\kappa w(t_{\rm end},0)\).
Expanding the updates gives
\[
 Y=P_a(A)y_{\rm in}-\kappa\Phi_a(A)w(t_{\rm end},0)
       -\sum_i h_i S_i(A)b_i .
\]
Split \(b_i\) into the gradient change along the line times \(\kappa\),
the Hessian change \((A_{t_i}-A)y_i\) and the Taylor remainder in \(y_i\).
Let \(R=\max_i\|y_i\|\) over the word. The table bounds each contribution
to \(\sum_i h_i S_i(A)b_i\) on one shell in the norm given by the first
column. We omit a common polynomial in \(2+j+|\log z|\).
Take \(\nu=0\) or \(\nu=\sigma=3/8\).
\[
 \begin{array}{c@{\quad}ccc}
 \toprule
 \text{Weight}&\text{Gradient change}&\text{Hessian change}&
    \text{Remainder }(p=3,\ p=4)\\
 \midrule
 Z_{\rm end}&r&\sqrt r\,Y_r+r^{(1+\eta)/2}R&
                 \sqrt r\,R^2,\ RY_r\\[2pt]
 W_a(A)^\nu&z^{-\nu}r^{3/2}&
 z^{-\nu}(rY_r+r^{1+\eta/2}R)&
 z^{-\nu}(rR^2,\ \sqrt r\,RY_r)\\
 \bottomrule
 \end{array}
\]
For the gradient change, \eqref{eq:local-axis} gives the set
\(r^{1-1/p}\mathbb B+rA^{1/2}\mathbb B\) up to constants.
By \eqref{eq:local-suffix} the norms of \(W_a(A)^\nu S_i(A)\) and
\(W_a(A)^\nu S_i(A) A^{1/2}\) are \(O(z^{-\nu})\) and
\(O(z^{-\nu}/\sqrt r)\), up to the polynomial. The stepsizes in the
shell sum to at most \(r\), giving \(z^{-\nu}r^{3/2}\).
With weight \(Z_{\rm end}\) the corresponding operator norms are
\(O(r^{-1/2})\) and \(O(r^{-1})\).
For the Hessian change, factor \(A_{t_i}-A\) as
\((rA+r^\eta I)^{1/2}D_i(rA+r^\eta I)^{1/2}\), with \(\|D_i\|\le C\)
by the form estimate. The input factor costs at most
\(C(\sqrt r\|Z_{t_i}y_i\|+r^{\eta/2}R)\) and the suffix absorbs the
output factor. Use \(\sum h_i\|Z_{t_i}y_i\|\le\sqrt r\,Y_r\) in the
shell. The remainder is \(O(R^2)\) for \(p=3\) and
\(O(R\|Z_{t_i}y_i\|)\) for \(p=4\) by \eqref{eq:local-quartic}.

After substitution of \eqref{eq:local-shell} all powers of \(z\)
are positive, so we can sum over the shells. For the first row,
\eqref{eq:local-frozen} and \eqref{eq:local-provisional} bound the
initial term by \(Q(j)L B_a/\sqrt a\). The dual bound on
\(\|Z_{\rm end}^{-1}w(t_{\rm end},0)\|\) gives \(O(1)\) for the
term involving \(w(t_{\rm end},0)\) in the first row and
\(O(\sqrt a)\) in the second. We obtain
\begin{equation}\label{eq:local-position}
 \begin{aligned}
 \|Z_{\rm end}Y\|&\le Q_*(j)B_a/\sqrt a,\\
 \|W_a(A)^\sigma(Y-P_a(A)y_{\rm in})\|
 &\le Q(j)\sqrt a+Q_*(j)\sqrt a B_a .
 \end{aligned}
\end{equation}

The gradient expansion introduces an extra Hessian factor on the
error sum. To compensate for it we use the decay of \(y_i-Y\) in
\eqref{eq:local-shell}. We therefore fix the Hessian at the final
iterate, \(B=\nabla^2 f(x(t_{\rm end})+Y)\).
Put \(c_1=w_{\kappa,\rm end}-BY\). The identity
\(I-B\Phi_a(B)=P_a(B)\) gives
\[
 w_{\kappa,\rm end}=P_a(B)(By_{\rm in}+c_1)
       - B\sum_i h_i S_i(B)(w_{\kappa,i}-By_i-c_1).
\]
Here \(c_1-\kappa w(t_{\rm end},0)=O(\|Z_{\rm end}Y\|)\)
in the Euclidean norm by a Taylor expansion about the final iterate.
Set \(E=1+\|Z_{\rm end}Y\|^2\), so \(\sqrt{aE}\le Q_*(j)B_a\).
Expand the bracket along the line translated by \(Y\), using
\(y_i-Y\) as the transverse displacement. The subtracted term
\((1-\kappa)w(t_i,0)\) satisfies the same variation bounds since
\(E\ge1\) and \(I+A,I+B\) are comparable.

After multiplication by \(aW_a(B)^\sigma\), the three contributions on
one shell are bounded as follows, up to \(Q_*(j)\) and powers of
\(1+|\log z|\).
\[
 \begin{array}{c@{\quad}c@{\quad}c}
 \text{Gradient change}&\text{Hessian change}&\text{Remainder}\\[2pt]
 aB_a z^{1/2-\sigma}& aB_a z^{\gamma-\sigma}&
 \begin{cases}
 a B_a^2 z^{2\gamma-\sigma},&p=3,\\
 \sqrt a B_a^2 z^{2\gamma-1/2-\sigma},&p=4 .
 \end{cases}
 \end{array}
\]
By \eqref{eq:local-suffix} the norm of \(aW_a(B)^\sigma B S_i(B)\)
is \(O((a/r)z^{-\sigma})\) up to the polynomial. This bound also holds
with the extra factor \((rB)^{1/2}\) since \(1+\sigma+1/2<2\).
Thus the gradient change gives the common operator bound times
\(O((rE)^{1-1/p}+\sqrt{rE})\) before summing with weights \(h_i\).
For the Hessian change use the factors from
\(rB+(rE)^\eta I\). Its input factor on \(y_i-Y\) has shell
mean, with weights \(h_i/r\), at most \(Q_*(j)B_a z^\gamma\).
In fact the \(\sqrt{rB}\) part costs
\(O(Y_r+\sqrt r\,\|Z_{\rm end}Y\|)\), and \((rE)^{\eta/2}\)
is at most polynomial in \(j\). For \(p=3\) use the squared
offset difference for the remainder. For \(p=4\) multiply the
supremum of this difference in norm by the mean of
\(\|Z_{t_i}(y_i-Y)\|\), at most \(Q_*(j)B_a z^\gamma/\sqrt r\).
The three powers for \(p=4\) are \(1/8,5/64,1/32\), and the last
becomes \(17/32\) for \(p=3\). Summing and bounding the term
\(aW_a(B)^\sigma P_a(B)c_1\) as in \eqref{eq:local-position} gives
\begin{equation}\label{eq:local-velocity}
 a\|W_a(B)^\sigma(w_{\kappa,\rm end}-BP_a(B)y_{\rm in})\|
 \le Q(j)\sqrt a+Q_*(j)\sqrt a B_a .
\end{equation}

\subsection{Verification of the provisional bounds}

We now combine the child estimates at a common Hessian. This lets
us apply the prefix contraction to the leading terms and bound the
errors separately. Fix \(A_{\rm p}\), the Hessian on the reference
line at the start of a parent of nominal duration \(a\). For a nonempty
child of nominal duration \(b\) with entry offset \(y\), the leading
terms in \eqref{eq:local-position}--\eqref{eq:local-velocity} are
\(P_b(A)y\) and \(bBP_b(B)y\). For either terminal Hessian \(D\) of
this child, the estimates along the line and for translations give
\[
 \pm b(D-A_{\rm p})\preceq C\sqrt a\,W_b(A_{\rm p}).
\]
The change along the reference line contributes \(b(a A_{\rm p}+a^\eta I)\) and the bounded
translation costs \(O(\sqrt b)\) in relative norm. For small enough
\(a\) we have \(W_b(A_{\rm p})\preceq 2W_b(D)\). As \(a\ge b\),
\(W_a(A_{\rm p})\preceq (2a/b)W_b(D)\). Operator monotonicity of the
power \(2\sigma=3/4\) therefore gives
\[
 \|W_a(A_{\rm p})^\sigma u\|\le (2a/b)^\sigma\|W_b(D)^\sigma u\|
\]
for every \(u\). This transfers both remainder bounds to the parent
norm without assuming commutativity. For the leading terms, the
divided difference estimate at \(bD,bA_{\rm p}\) bounds the error of
replacing \(D\) by \(A_{\rm p}\) in the parent \(W_a(A_{\rm p})^\sigma\)
norm by \(Q(j)\sqrt a\,\|y\|\). The polynomial includes the factors
from changing duration and depth.

Pair the connector of the parent with its preceding nonempty child
(the first padding word or the left child). For each child write \(h\) for
the stepsize of the following connector if paired, or zero otherwise.
The offset after this part of the word is
\[
 (I-hA_{\rm p})P_b(A_{\rm p})y+e_b,\qquad
 \|W_a(A_{\rm p})^\sigma e_b\|
 \le Q(j)\sqrt a + Q_*(j)\sqrt a B_a .
\]
This follows by subtracting \(h w_{\kappa,\rm end}\) from the final offset
of the child, using \(h/b\le Q(j)\) and \(\|y\|\le1\).
The connector displacement alone has the same error bound with
leading term \(-hA_{\rm p}P_b(A_{\rm p})y\). Each error crosses at most three
further complete parts with norm at most \(Q(j)\) by
\eqref{eq:local-frozen}. The leading product up to any child is
a full prefix and has the sharper contraction established earlier.
At a common matrix \(H_b\le W_a^\sigma\). At entry to the child this gives
\[
 \|H_b(A_{\rm in})y_{\rm in}\|
 \le(1+Ca^\eta)\delta L B_b
       +Q(j)\sqrt a+Q_*(j)\sqrt a B_a .
\]
For the parent connector use
\(b\xi|P_b(\xi)|\le Q(j)H_b(\xi)\) on its preceding child, which gives
a bound \(Q(j)(1+L)B_a+Q_*(j)\sqrt a B_a\).
At size two the same estimate follows directly. Indeed \(aN_0=4\)
so \(H_a(A_{\rm in})\asymp\sqrt a Z_{\rm in}\).
The term \(a w(t,0)\) has norm \(O(\sqrt a)\) by the spectral cap and the dual
bound. Integrating the Hessian along the offset gives
\(a\|w(t,y)-w(t,0)\|\lesssim\sqrt a\|Z_t y\|\) by the cap and
bounded translation comparability.

We can now make all three bounds in \eqref{eq:local-provisional}
strict. First choose \(L\) large enough for
\(Q(j)\sqrt a\le(1-\delta)L B_b/4\) on every edge. This is possible
since \(\sqrt a/B_b\le Q(j)4^{-j/32}\). Next choose \(K_1,d\) so that
\(K_1(j+2)^d\) exceeds twice the coefficient \(Q(j)(1+L)\) in the
connector estimate. Finally shrink \(\rho\). Since \(B_a/B_b\le Q(j)\)
and \(\sqrt a=\sqrt\rho\,2^{-j}\), the terms involving \(Q_*(j)\)
can be made uniformly small relative to the prescribed scales.
The root radius bound from \eqref{eq:local-mean} is then strict as well.

For each finite list the offsets depend continuously on \(\kappa\)
and vanish at \(\kappa=0\). Hence there is no first value of
\(\kappa\) at which a provisional bound becomes an equality.
This proves all three bounds at \(\kappa=1\) with uniform constants.

\subsection{Intermediate iterates, terminal error and squared displacements}

The radius bound in \eqref{eq:local-word} follows from
\eqref{eq:local-mean}. Every iterate is the first or last iterate of some
size-two node, since above size two both ordinary children are nonempty.
There \(a=4/N_0\), so the entry satisfies
\[
 \|Z_{\rm in}y_{\rm in}\|^2\lesssim B_a^2/a
 \le(\rho/a)^{1/3}.
\]
By the size-two displacement estimate and
\(\|Z_{\rm end}\|\lesssim a^{-1/2}\), we have
\(\|Z_{\rm end}Y\|\lesssim1+\|Z_{\rm in}y_{\rm in}\|\).
The symmetric Taylor estimate gives \(F(x(t)+y)\le C(1+\|Z_t y\|^2)\),
which proves the intermediate value bound since \(\rho/a\asymp mN_0\).

At the root use \(R\lesssim\sqrt\rho\),
\(Y_r\lesssim\sqrt\rho\,z^\gamma\) in the table for the iterate. The first
row sums to \(O(\rho)\), and the second with \(\nu=0\) to
\(O(\rho^{3/2})\). For example \(r^{(1+\eta)/2}R\) sums to
\(O(\rho^{1+\eta/2})\), and \(\sqrt r\,R Y_r\) sums to
\(O(\rho^{3/2})\). The root enters at zero, so these rows bound the
corresponding norms of \(y_{\rm end}+\Phi(A_m)w_*\).
Since \(\|W_m(A_m)^{1/2}u\|\le\|u\|+\sqrt m\,\|Z_{\rm end}u\|\),
this proves the terminal error bound in \eqref{eq:local-word} for the actual duration \(m\).

The provisional connector bounds would give only \(O(\rho)\) for
the sum of squared displacements. To recover the dependence on the
terminal gradient difference \(U\), we repeat the parent--child
comparison in the dual norm at the end of the root word.
For either terminal matrix \(D\) of any node of nominal duration \(a\)
and any central time \(s\) in the root,
\[
 \|W_a(D)^{-1/2}w(s,0)\|
 \lesssim \sqrt{\rho/a}\,(U+\sqrt\rho).
\]
Indeed \(W_a(D)\succeq c(a/\rho)W_\rho(A_m)\). In the latter dual
norm the change in the gradient on the reference line is \(O(\sqrt\rho)\) by
\eqref{eq:local-axis}, and \(W_m(A_m)\) is comparable to \(W_\rho(A_m)\).

Consequently, for a node with reference and actual terminal Hessians
\(A,B\), final offset \(Y\), entry offset \(y\) and terminal difference
\(w_{\rm end}=w(t_{\rm end},Y)\), we obtain
\[
 \begin{aligned}
 \|W_a(A)^\sigma(Y-P_a(A)y)\|
 &\le Q(j)\sqrt{\rho a}\,(1+U),\\
 a\|W_a(B)^\sigma(w_{\rm end}-BP_a(B)y)\|
 &\le Q(j)\sqrt{\rho a}\,(1+U).
 \end{aligned}
\]
To see this, apply the last dual estimate to the terms containing
\(\Phi_a(A)\) and \(aP_a(B)\) using \(\sigma+1/2<1\).
The term \(c_1-w(t_{\rm end},0)\) costs at most
\(Q(j)\sqrt a B_a\) after multiplication. All position shell errors
in the second row are bounded after summation by
\(Q(j)(a+aB_a+a^{1+\eta/2}+\sqrt a B_a)\).
All gradient shell errors are bounded by
\(Q(j)(aB_a+\sqrt a B_a^2)\). These bounds imply the estimates above since
\(a\le\rho,\ B_a\le\sqrt\rho\), with the continuation constants now fixed.

In the parent comparison the change of matrix costs
\(Q(j)\sqrt a\,\|y\|\le Q(j)\sqrt{\rho a}\).
Thus each paired error and the corresponding connector displacement
error cost at most \(Q(j)\sqrt{\rho a}(1+U)\). Let
\(D_a=\|H_a(A_{\rm in})y_{\rm in}\|\). Using ordinary prefix contraction
alone yields
\[
 D_b\le (1+Ca^\eta)(b/a)^\sigma D_a+Q(j)\sqrt{\rho a}(1+U).
\]
Divide by \((b/\rho)^\sigma\). The products of \(1+Ca^\eta\)
are bounded along every path. The additive terms are at most
\(Q(j)\rho(1+U)4^{-j(1/2-\sigma)}\). These are summable because
\(\sigma<1/2\) and depths increase strictly. Starting with \(D_\rho=0\)
gives \(D_a\lesssim\rho(1+U)4^{-j\sigma}\).
The connector displacement has this same bound up to \(Q(j)\)
by the preceding-child estimate. At size two the term \(a w(t,0)\) costs \(O(\sqrt{\rho a}(1+U))\) by the cap and the dual
estimate, and the transverse part costs \(O(D_a)\).

Each step is the connector of exactly one node. The count at depth
\(j\) is at most \(C 2^j\), so the sum of squared displacements is bounded by
\[
 C\rho^2(1+U^2)\sum_{j\ge0} Q(j)^2 2^j4^{-2j\sigma}
 \lesssim \rho^2(1+U^2),
\]
since \(2^j4^{-2j\sigma}=2^{-j/2}\). This proves
\eqref{eq:local-word} in both smoothness classes.

\needspace{11\baselineskip}\section{Guarded calls and the quartic rate}\label{sec:guarded}

A \emph{guarded call} is a recursive sequence of steps. Its middle
portion uses the words of Appendix~\ref{sec:local}. Gradient tests can
interrupt this portion, leaving more work for the right child.
We bound this extra work by the drop in squared gradient norm.
A call supplies an entire block for \(p=4\) and part of one for \(p=3\).

Apply the scaling in Appendix~\ref{app:transfer} once and write
\(f\) for the normalized objective \(\phi\) of Theorem~\ref{th:transfer}.
For \(p\in\{3,4\}\) assume that the initial distance to a minimizer is
at most one, \(0\preceq\nabla^2 f\preceq I/16\) and
\(\operatorname{Lip}(\nabla^{p-1}f)\le 1/16\).
If a gradient vanishes, we continue the analysis with zero displacements.

\subsection{Shifted comparisons and the reserved unit}

Each call reserves one unit step at its last query. To include this
step in distance comparisons, write \(G_x=\norm{\nabla f(x)}^2\) for
a point \(x\) and define the shifted point \(z_x=x-\nabla f(x)\) and
value \(\pi_x=f(x)-G_x/2\).
At an iterate \(x_i\) use the shorter subscripts \(G_i,z_i,\pi_i\).
Apply the descent inequality at \(x_j\)
to the difference between \(f\) and its tangent at \(x_i\). This gives
\[
 \begin{aligned}
 f(x_j)-f(x_i)-\ip{\nabla f(x_i)}{x_j-x_i}&\ge4\norm{\nabla f(x_j)-\nabla f(x_i)}^2,\\
 \pi_j-\pi_i&\ge\ip{\nabla f(x_i)}{z_j-z_i}.
 \end{aligned}
\]
Indeed a gradient Lipschitz bound \(1/8\) suffices for the first
inequality, and the shifted support error differs from the original one
by \(-\norm{\nabla f(x_j)-\nabla f(x_i)}^2/2\). Also \(f(z_i)\le\pi_i\).

A call starts at \(X\) and ends at its last gradient query \(e\).
Index the steps taken before reaching \(e\) by \(i\), with starting
points \(x_i\) and stepsizes \(h_i\). The \emph{mass} of the call
is \(b=1+\sum_i h_i\). The extra unit accounts for the step from \(e\)
to \(z_e\), which may be combined with an additional offset in a single
step. The following \emph{credit} measures the remainder in the
distance comparison for the full mass.
\begin{equation}\label{eq:guard-credit}
 \mathcal C=\sum_i h_i\bigl[2(f(x_i)-f(e))+(1-h_i)G_i\bigr]-b(b-1)G_e .
\end{equation}
Only the proof uses the credit and shifted values. For any comparison
point \(x_j\),
\begin{equation}\label{eq:guard-shift}
 \norm{X-z_j}^2-\norm{z_e-z_j}^2
 \ \ge\ 2b(\pi_e-\pi_j)+b^2 G_e+\mathcal C .
\end{equation}
In fact the decrease in squared distance in a step of size \(h_i\) is at
least \(h_i[2(f(x_i)-\pi_j)+(1-h_i)G_i]\) by shifted support. Add the
reserved step, which contributes at least \(2(f(e)-\pi_j)\), and sum.
With \(x_j=X\), write \(d=\norm{z_X-z_e}\). The left-hand side becomes
\(G_X-d^2\). Using \(\pi_X-\pi_e\le d\sqrt{G_X}\) and completing a
square gives the first of the bounds
\begin{equation}\label{eq:guard-start}
 \mathcal C+b^2G_e\le (1+b^2)G_X,\qquad
 f(X)-\pi_e\ge \frac b2 G_e+\frac{b-1}{2b}G_X+\frac{\mathcal C}{2b}.
\end{equation}
For the second bound, move \(d^2\) to the right and drop it.
In particular \(\mathcal C\ge0\) implies \(f(e)\le f(X)\).

The leaves of the recursion use stepsizes in \((0,1]\). Every prefix
of such a list has nonnegative credit. Indeed, appending a step of
size \(h\le1\) from \(e\) to \(y\) changes the credit by
\[
 2(b-1+h)(f(e)-f(y))+[b(b-1)+h(1-h)]G_e-(b+h)(b+h-1)G_y .
\]
This is nonnegative since \(G_e\ge G_y\) and
\(f(e)-f(y)\ge h\ip{\nabla f(y)}{\nabla f(e)}\ge hG_y\), using the mean Hessian.
The empty list has mass one and credit zero.

\subsection{The rule and its two scales}

At the start \(X\) of an outer block, let \(t=\norm{\nabla f(X)}\).
Fix a small cutoff \(t_0>0\). For \(t>t_0\) take one unit step.
For \(0<t\le t_0\), use the following parameters.
\begin{itemize}
\item For \(p=4\), set \(M=t^{-3/4}\). Run a call of mass \(M\),
then take its reserved unit step to reach the next block start.
\item For \(p=3\), Appendix~\ref{sec:cubic} partitions the outer block
recursively. A call at the frontier, where the partition stops, has
mass \(F\gtrsim t^{-\xi}\) with \(\xi=11006/20259\). It consists of a
guarded call of mass at most \(F\) followed by a reset list.
The norm \(t\) stays fixed throughout the outer block.
\end{itemize}
Let \(P_0\) be the mass limit and \(k\) the exponent of \(P_0^{-1}\)
in the first threshold. Set \((P_0,k)=(M,3/2)\) for \(p=4\) and
\((P_0,k)=(F,5/2)\) for \(p=3\). At mass \(n\le P_0\) the thresholds are
\[
 a_n=P_0^{-k}n^{-1/2},\qquad b_n=t(n/P_0)^{1/6}.
\]
The threshold \(a_n\) controls squared deviations from motion along
the initial negative gradient of the middle portion. The threshold
\(b_n\) limits the rise of the objective. The first two bounds below
control Taylor errors. The ratio lets us verify the tests at scale
\(b_n\) using estimates at scale \(a_n\).
\begin{equation}\label{eq:guard-scales}
 n^{p/(p-2)}a_n\le1,\qquad (n a_n)^{p/2}\le a_n,\qquad
 \frac{b_n}{a_n}=
 \begin{cases}
 n^{2/3}, &p=4,\\
 tF^{7/3}n^{2/3}, &p=3.
 \end{cases}
\end{equation}
The last ratio is at least \(n^{2/3}\) for small enough \(t\),
since \(7\xi/3>1\).

A nonterminal call runs a left child, advances through the middle
portion and gives the remaining mass to a right child. The stepsizes
sum to \(n-1\) before the reserved unit. Fix a sufficiently large base
mass \(n_0\), a mesh constant \(0<c\le 2^{-60}\), a constant \(C_*\)
larger than the duration of a raw size-two word and a movement
tolerance \(\kappa>0\). We specify the order of these choices below.
\begin{enumerate}
\item If \(1\le n\le n_0\), take unit steps and finish with a fractional step
if needed to reach duration \(n-1\). This ends the call.
Otherwise execute a left call of mass \(A=n/16\).
Let \(x_0\) be the last query of the left call. Indices in the
middle portion start at this point. The first middle step uses the left call's reserved unit to reach
\(z_0=x_0-\nabla f(x_0)\). The suffix from \(z_0\) has mass \(H=n-A\).
\item Limit the duration of the middle portion to \(n-2A+1\),
including that first unit. Apply the tests in step 3 before every middle step,
including the entrance steps. If a test fails, skip the proposed step
and go directly to step 4.
Let \(\ell\) be the elapsed duration of the middle portion and set
\(s=\ell/H\). Take unit steps while \(cHs^{5/4}<C_*\). Call these steps the entrance.
At each subsequent word boundary choose the largest power of two for which the
raw phase-zero word of Appendix~\ref{sec:local} has duration at most
\(cHs^{5/4}\). If the next whole word would exceed the cap, declare
success and end the middle portion. Otherwise use the raw stepsizes in order.
\item At the current middle iterate \(x_i\), let \(\ell_i=\sum_{j<i}h_j\)
be the elapsed duration and \(w_i=\nabla f(x_i)-\nabla f(x_0)\).
Track the weighted sum of gradient differences and the sum of its
squared increments. Write
\[
 d_i=\sum_{j<i}h_jw_j,\qquad \chi_i=\sum_{j<i}h_j^2\norm{w_j}^2.
\]
Before each proposed step \(h\), including entrance units, require
\begin{equation}\label{eq:guard-tests}
 \chi_i+h^2\norm{w_i}^2\le\kappa n a_n,\qquad
 \ip{w_i}{x_i-x_0}\le b_n,\qquad \norm{d_i}^2\le\ell_i b_n .
\end{equation}
When \(h>2\), use the preceding step to compute the curvature estimate \(R_i\) and test it as follows.
\begin{equation}\label{eq:guard-proxy}
 R_i=\frac{\ip{\nabla f(x_{i-1})}{\nabla f(x_{i-1})-\nabla f(x_i)}}{h_{i-1}},
 \qquad h^2R_i\le64\bigl[b_n+(h\norm{\nabla f(x_i)})^p\bigr].
\end{equation}
Keep every executed step. A failed middle test ends only this portion.
The outer tests in Appendix~\ref{app:transfer} still apply to every
update, and failure of an outer test ends the level.
\item With \(T\) the executed middle duration, run a right call of
mass \(B=H-T+1\) from the current iterate. Its last query \(e\) is the
last query of the parent.
\end{enumerate}

For the rest of this proof we analyze the normalized call on its own.
Appendix~\ref{app:transfer} handles the outer tests. For large \(n_0\)
the entrance fits within the cap. At its first proposal \(h=1\),
\(w_0=d_0=0\) and \(\ell_0=\chi_0=0\), so all middle tests pass.
Thus \(A\le B\le H\), with \(B\le A+cH\le n/8\) upon success.
The identity \((A-1)+T+(B-1)=n-1\) accounts for the full duration.
The recursion terminates because each child receives at most \(15/16\)
of the parent mass. The preceding step used in
\eqref{eq:guard-proxy} has size in \([1,2]\) by the word ordering.

\subsection{Credit of a suffix}

To bound the credit from \(z_0\) onward, we work backwards from the
right child. Consider a suffix of mass \(b\), credit \(\mathcal C\) of
either sign and last query \(e\). For \(0\le s<b\), suppose the suffix
starts at \(z_i-s\nabla f(x_i)\), the endpoint of a step of size \(1+s\)
from \(x_i\).
Write \(D_i=G_i-G_e\), \(P_i=\pi_i-\pi_e\), \(d=\norm{z_i-z_e}\).
Apply \eqref{eq:guard-shift} at \(i\) and \(e\), using
\(\ip{\nabla f(x_i)}{z_i-z_e}\ge P_i\) in the latter comparison. This yields
\begin{equation}\label{eq:guard-suffix}
 \mathcal C+b^2G_e\le s^2G_i+\min\{2bP_i-d^2,\ d^2-2sP_i\}.
\end{equation}
Averaging gives \((b-s)P_i\ge \mathcal C+b^2G_e-s^2G_i\).
Also \(D_i\ge \mathcal C/b^2\). For \(d\le(b+s)\sqrt{G_i}\), use the average
and \(P_i\le d\sqrt{G_i}\). Otherwise use the first term of the
minimum and the decrease of \(2bd\sqrt{G_i}-d^2\) past \(b\sqrt{G_i}\).

Write \(v^\pm=\max(\pm v,0)\) for the positive and negative parts
of a scalar \(v\). Prepend a step of size \(h=1+s\) from \(x_i\).
With \(K=1+2h/(b-s)\), the new credit satisfies
\begin{align*}
 \mathcal C'&=\mathcal C+2hP_i+(1-s^2)G_i+[b^2-(b+h)^2]G_e\\
   &\ge K\mathcal C+(1-Ks^2)D_i
    \ge (K+b^{-2})\mathcal C-Ks^2D_i^+ .
\end{align*}
For \(b\ge8\), \(h\le b/8\), the multiplier \(K+b^{-2}\) lies
between one and \(1+4h/b\le(1+h/b)^4\).
Now prepend all middle steps except the first unit in reverse order.
Each suffix has mass at least \(B\ge n/16\), so the mesh and the base
cutoff ensure \(b\ge8\) and \(h\le b/8\). The upper bounds on the
multipliers telescope to at most \((H/B)^4\le15^4\).
Write \(\mathcal C_n,\mathcal C_A,\mathcal C_B\) for the credits of the
parent and its left and right children. Assume \(\mathcal C_B\ge0\)
by induction. With \(L=2^{17}\), the credit \(\mathcal C_H\) of the
suffix of mass \(H\) starting at \(z_0\) satisfies
\begin{equation}\label{eq:guard-loss}
 \mathcal C_H\ge \mathcal C_B-L\sum_{h_i>1} h_i^2(G_i-G_e)^+.
\end{equation}
Every step contributing to the loss satisfies \(h_i\le c\ell_i\). The estimate
also covers an interrupted word.

\subsection{The chord determined by the actual endpoint}

To bound the loss in \eqref{eq:guard-loss} we compare the executed
steps with uniform motion along a chord. Its endpoints are the start
\(x_0\) of the middle portion and the last query \(e\) of the call.
Its duration is \(H=n-A\).
Write \(v=(x_0-e)/H\) and let \(\Delta=G_0-G_e\) be the drop in
squared gradient norm. At each \(x_i\) let \(J_i\) be the error of
the tangent to \(f\). We measure how well the initial gradient
describes the chord by \(S\), where
\[
 J_i(x)=f(x)-f(x_i)-\ip{\nabla f(x_i)}{x-x_i},\qquad
 S=\norm{\nabla f(x_0)-v}^2+J_0(e)/H .
\]
Let \(\chi=\sum_i h_i^2\norm{w_i}^2\) over the executed middle portion
and define \(E=\Delta^++\chi/n^2\). At normalized time
\(s_i=\ell_i/H\) the offset from the chord is
\(y_i=x_i-x_0+\ell_i v\).
Direct subtraction gives
\begin{align*}
 H\ip{w_i}{v}&=J_i(e)-J_i(x_0)-J_0(e),\\
 \ip{w_i}{y_i}&=J_0(x_i)+(1-s_i)J_i(x_0)
                    +s_i[J_i(e)-J_0(e)] .
\end{align*}
Use \(y_{i+1}=y_i-h_i(w_i+\nabla f(x_0)-v)\) and bound the squared increment
by \(2h_i^2(\norm{w_i}^2+\norm{\nabla f(x_0)-v}^2)\). Set \(Q=\chi+n^2 S\).
Since \(\sum h_i\le H\), each prefix satisfies
\[
 \tfrac12\norm{y_k}^2+\sum_{i<k} h_i s_i J_i(e)
 \le Q+\sqrt Q\,\max_i\norm{y_i}.
\]
Thus \(\max_i\norm{y_i}\le3\sqrt Q\) and the support sum is at most \(4Q\).
Expanding \(G_i\) around \(\nabla f(x_0)\) using the first identity above gives
\((G_i-G_e)^+\le\Delta^++2\norm{w_i}^2+S+2J_i(e)/H\).
Since \(h_i\le c\ell_i\) on loss steps, the sum in
\eqref{eq:guard-loss} is bounded by
\[
 2\chi+cn^2(\Delta^++S)+8cQ
 \le 3\chi+cn^2(\Delta^++9S).
\]

The loss bound still involves the error \(S\) of the chord.
We relate this error to the drop \(\Delta\) by applying
\eqref{eq:guard-shift} to the suffix from \(z_0\) with comparison at
\(x_0\). Completing a square gives
\begin{align*}
 \Delta&\ge \mathcal C_H/H^2+\norm{\nabla f(x_0)-(z_0-z_e)/H}^2\\
 &\qquad
      +2\bigl[J_0(e)-\norm{\nabla f(x_0)-\nabla f(e)}^2/2\bigr]/H\\
 &\ge \mathcal C_H/H^2+S/2 .
\end{align*}
Here \(J_0(e)\ge4\norm{\nabla f(x_0)-\nabla f(e)}^2\).
We next join this suffix to the left child. Averaging
\eqref{eq:guard-suffix} at \(s=0\) gives
\(H(\pi_0-\pi_e)\ge \mathcal C_H+H^2G_e\). Expanding the credit gives
\begin{align*}
 \mathcal C_n&=\mathcal C_A+\mathcal C_H+2A(\pi_0-\pi_e)+A^2G_0+(H^2-n^2)G_e\\
 &\ge \mathcal C_A+(1+2A/H)\mathcal C_H+A^2\Delta .
\end{align*}
Using \(H^{-2}\le2/n^2\) and \(18Lc\le1/4\) in succession gives
\begin{equation}\label{eq:guard-executed}
 \begin{aligned}
 \Delta&\ge S/4-2L(3\chi/n^2+c\Delta^+),&
 S&\le32LE,\qquad n^2\Delta^-\le6L\chi,\\
 \mathcal C_n&\ge \mathcal C_A+\mathcal C_B+n^2\Delta^+/512-8L\chi .
 \end{aligned}
\end{equation}
Indeed, after allowing \(6L\chi\) for the first loss term, the mesh
loss is at most \(578L^2cn^2E\) and the negative drop costs at most
\(6L\chi/256\). The choice \(c\le2^{-60}\) suffices. To prove that
the parent keeps the credits of both children, we still need to
control \(\chi\) by a small multiple of \(n^2\Delta^+\).

\subsection{Completing an interrupted word in the analysis}

Fix a small \(\eta>0\). For \(nE>\eta a_n\), the first test in
\eqref{eq:guard-tests} will bound \(\chi\) by a small multiple of \(n^2E\).
For \(nE\le\eta a_n\) we bound the movement directly and show that
every test passes.

If a test fails, extend the trajectory in the proof by the proposed
entrance step or the remaining steps of the current word. This lets
us apply the estimates for a complete word to the rejected proposal.
Keep the endpoint \(e\) of the executed right child in
\eqref{eq:guard-executed}. The rule uses no observations on the extension.
For large \(n_0\) even the extended trajectory fits within the cap and
ends by normalized time \(29/30\). If \(E=0\), use a positive upper bound
on \(E\) below and let that bound decrease to zero.

To normalize the chord and its error, use \(H\) as time unit,
\(H\sqrt E\) as space unit and \(HE\) as value unit. Divide gradients
and \(v\) by \(\sqrt E\). In these \emph{enclosing coordinates},
\(s=\ell/H\) is elapsed time and the line \(x(s)=x_0-sv\) ends at
\(x(1)=e\). By \eqref{eq:guard-executed} and convexity,
\[
 J_0(x(1))+\norm{\nabla f(x_0)-v}^2\le32L,\qquad
 J_0(x(s))\le32Ls\quad(0\le s\le1),\qquad
 0\preceq\nabla^2f\preceq HI/8.
\]
By \eqref{eq:guard-scales}, the higher derivative bound in these units is
\[
 \lambda=\operatorname{Lip}(\nabla^{p-1}f)\le
 \begin{cases}
 H^2\sqrt E\le\sqrt{\eta n^3a_n}\le\sqrt\eta,&p=3,\\
 H^3E\le\eta n^2a_n\le\eta,&p=4 .
 \end{cases}
\]

\paragraph{Curvature along a ray.}
To translate the chord to a parallel line through the start of a word,
we need the tangent error along a ray from the chord.
Fix a point \(X\) and vectors \(d,w\). Set
\(q(s)=d^\top\nabla^2 f(X+sw)d\). For \(p=4\) this nonnegative
function has a Lipschitz derivative with
constant \(\lambda\norm{d}^2\norm{w}^2\). Scalar descent gives
\(|q'|^2\le2\lambda\norm{d}^2\norm{w}^2q\), so \(\sqrt q\) is Lipschitz
with constant \(\sqrt{\lambda/2}\norm{d}\norm{w}\), by regularizing at zero.
For \(p=3\), \(q\) itself has Lipschitz constant \(\lambda\norm{d}^2\norm{w}\).
Put \(X=x(s)+y\) and \(r(a)=J_0(x(s)+ay)\). Then
\begin{equation}\label{eq:guard-ray}
 \sup_{0\le a\le2}r''(a)+|r'(1)|+r(2)
 \le C\bigl[1+J_0(X)+\lambda\norm{y}^p\bigr].
\end{equation}
Indeed, the midpoint Jensen difference on \([0,1]\) is the integral
of \(r''\) against a nonnegative tent with integral \(1/8\).
Thus the minimum of \(r''\) there is at most \(4(r(0)+r(1))\).
Propagate this bound on \(r''\) or its square root, then integrate from
the chord slope. The constant \(C\) is independent of the provisional
bound used below.

\paragraph{Entrance.}
In the enclosing coordinates each initial step has size \(a=1/H\)
and the entrance ends at
\(s_{\rm in}\asymp H^{-4/5}\), with constants depending on \(c,C_*\).
At the current iterate \(X=x(s)+y\), convexity and descent applied
to the nonnegative function \(J_0\) give
\[
 \ip{\nabla f(X)-v}{y}\ge J_0(X)-C(s+\norm{y}),\qquad
 \norm{\nabla f(X)-v}^2\le HJ_0(X)/2+C .
\]
Expanding \(\norm{y-a(\nabla f(X)-v)}^2\) over any entrance prefix of duration
\(s\ge a\) gives
\[
 \norm{y_{\rm end}}^2+\sum_i aJ_0(x_i)
 \le C(s^2+s\max_i\norm{y_i}).
\]
Maximize over prefixes to bound the left side by \(Cs^2\). Allowing
one extra unit for the estimate at the last entrance point gives
\(\max_i J_0(x_i)=O(Hs_{\rm in}^2)=o(1)\). Also
\(\sum_i a^2\norm{\nabla f(x_i)-\nabla f(x_0)}^2\le Cs_{\rm in}^2\) by descent on \(J_0\).
The same estimates cover a truncated entrance.

\paragraph{Translation to a word.}
We now rescale each word separately. Let it start at \(X=x(s)+y\)
and have duration \(u\) in enclosing coordinates. The raw duration
bounds and the choice of the largest admissible dyadic size give
\(u\asymp c s^{5/4}\). Set \(b=s/128\) so that the local time interval
has room on both sides of the word. Divide time by \(b\) and space by
\(\sqrt b\), keeping values unchanged. At local time \(\tau\) the
reference point is \(x(s+b\tau)+y\), so the initial offset is zero.
The duration and stepsize divisor in Appendix~\ref{sec:local} are
\(m=u/b\) and \(N_0=bH\). Thus \(m\le128c\), \(N_0\) tends uniformly to
infinity as \(n_0\) increases, the local Hessian is bounded by \(N_0I/8\),
and the local higher derivative bound is \(b^{p/2}\lambda\).
This change of units multiplies both \(\nabla f(x_0)\) and \(v\) by \(\sqrt b\).

At each boundary set \(V=J_0(X)+\norm{y}^2\). Suppose provisionally
that \(V\le D_0\) for a fixed \(D_0\ge1\). Write \(C_{D_0}\) for
constants that may depend on this bound. For \(|\tau|\le1\) the
translated line point is the average of
\(x(s)+2y\) and \(x(s+2b\tau)\), with \(s+2b\tau\in[0,1]\).
Thus \eqref{eq:guard-ray} bounds the tangent error in terms of \(D_0\).
This verifies the hypotheses of Appendix~\ref{sec:local} without a
separate bound on the reference velocity.

\paragraph{Dissipation at word boundaries.}
We bound the change in \(V\) in two stages. First move along the
translated line to \(X'=x(s+u)+y\). This is a convex combination of \(x(1)\) with
weight \(u/(1-s)\) and \(x(s)+y/(1-u/(1-s))\) with the remaining
weight. Using \(1-s\ge1/30\), the small size of \(u\) and
\eqref{eq:guard-ray}, we obtain
\[
 J_0(X')\le J_0(X)+Cu[1+J_0(X)+\lambda\norm{y}^p].
\]
Next move from \(X'\) to the final iterate of the word, written as
\(X'+\sqrt b\,d\). At the
reference endpoint \(X'\), the Hessian and gradient difference in
local units are \(A=b\nabla^2 f(X')\) and \(w_*=\sqrt b(\nabla f(X')-v)\).
With \(W_m(A)=I+mA\), set \(U=\norm{W_m(A)^{-1/2}w_*}\) as in
Appendix~\ref{sec:local}. Let \(d_0=-\Phi(A)w_*\) be the displacement
predicted by the word's quadratic model and \(r=d-d_0\) its error.
For a numerical constant \(\delta_0>0\),
\eqref{eq:local-scalar} and \eqref{eq:local-word} give
\begin{align*}
 \ip{w_*}{d_0}+\tfrac12\ip{d_0}{Ad_0}
   &\le-\delta_0mU^2,\\
 \norm{W_m(A)^{1/2}d_0}&\le2mU,\qquad
 \norm{W_m(A)^{1/2}r}\le C_{D_0}m^{3/2},\\
 \norm{d}&\le C_{D_0}\sqrt m .
\end{align*}
The first inequality follows from
the scalar factor \(-(1-P(\xi)^2)/(2\xi)\), extended at zero.
Replacing \(d_0\) by \(d\) in the quadratic costs at most
\(C_{D_0}(m^{3/2}U+m^2)\), since \(\norm{A^{1/2}W_m(A)^{-1/2}}\le1/\sqrt m\).
For \(p=4\), the square-root curvature estimate bounds the Taylor error
by
\[
 C\bigl[\norm{d}^2\norm{A^{1/2}d}+\norm{d}^4\bigr]
 \le C_{D_0}(m^{3/2}U+m^2).
\]
For \(p=3\) it is at most \(C\norm{d}^3\le C_{D_0}\sqrt m
(m^2U^2+m^3)\), which can be absorbed for small \(m\).

The excess contributes the additional linear term
\(\sqrt b\ip{v-\nabla f(x_0)}{d}\). Together with the change in \(\norm{y}^2\)
it costs at most \(C\sqrt b(1+\norm{y})\norm{d}+b\norm{d}^2\).
Use \(\norm{d}\le2mU+C_{D_0}m^{3/2}\), \(bm=u\), and Young's inequality.
For example, \(\sqrt b\,mU=\sqrt u\,\sqrt m U\), so the coefficient
of \(u(1+\norm{y}^2)\) can be kept independent of \(D_0\).
Let \(V_{\rm new}\) denote \(V\) at the next boundary. Absorbing at most half the dissipation yields
\begin{equation}\label{eq:guard-boundary}
 V_{\rm new}+\tfrac12\delta_0 mU^2
 \le V+Cu(1+V+\lambda\norm{y}^p)+C_{D_0}m^2.
\end{equation}
The error term involving \(D_0\) can be made small in total.
In a dyadic range of starting times \([r,2r)\) there are
\(O(1/(cr^{1/4}))\) words and \(m=O(cr^{1/4})\).
Summing over ranges gives \(\sum m^2=O(c)\).
Fix \(D_0\) larger than twice the bound obtained
by iterating \(V_{\rm new}\le V+Cu(1+2V)\) from \(V\le1\), allowing
one unit of total additive error. This bound is finite since
\(\prod(1+2Cu)\le\exp(2C)\). Choose \(\eta\) so small that
\(\lambda D_0^{(p-2)/2}\le1\), then take \(c\) small enough to ensure
\(\sum C_{D_0}m^2\le1\) and all the local duration requirements.
Equation~\eqref{eq:guard-boundary} excludes a first crossing of \(D_0\)
even at the end of a word completed only in the analysis. Summing gives
\(\sum mU^2\le C_{D_0}\).

\paragraph{All intermediate iterates.}
We now pass from word boundaries to individual steps.
By \eqref{eq:local-word} the maximum of \(J_0\) during a word is at most
\(C_{D_0}n^{1/3}\) in enclosing coordinates, and the offset changes
by at most \(C_{D_0}\sqrt u\) from the start of the word.
Over a complete word the change in offset satisfies
\[
 \norm{\sqrt b\,d}^2/u\le C mU^2+C_{D_0}m^2 .
\]
Cauchy--Schwarz over complete words and the entrance estimate give
\(\norm{y}^2\le C_{D_0}s\) at every boundary, hence also inside words
since \(u\le cs\). To control the support test at \(X=x(s)+y\),
write \(X+(X-x_0)/64\) as a convex combination of \(x(1)\),
\(x(s)+2y\) and \(X\). The first two weights are
\(s/[64(1-s)]\) and \(1/[64(1-s)]\), with sum at most \(59/64\).
By \eqref{eq:guard-ray} and support at \(X\), the enclosing value of
\(\ip{\nabla f(X)-\nabla f(x_0)}{X-x_0}\) is at most \(C_{D_0}n^{1/3}\).
Undoing the enclosing normalization and replacing the reference
velocity by \(\nabla f(x_0)\) in the displacement therefore gives
\begin{equation}\label{eq:guard-prefix}
 J_0(x_i),\quad \ip{w_i}{x_i-x_0},\quad
 \norm{d_i}^2/\ell_i
 \ \le C_{D_0}HE n^{1/3}
 \le C_{D_0}\eta a_n n^{1/3} .
\end{equation}
At \(\ell_i=0\) take the last ratio as zero.

It remains to bound the sum \(\chi_{\rm extended}\) of
\(h_i^2\norm{w_i}^2\) over the extended middle portion. Returning to
enclosing units multiplies the sum of squared offset changes in
\eqref{eq:local-word} by \(b\). Switching the reference from \(v\) to
\(\nabla f(x_0)\) costs a factor two and an additive \(C\sum(h_i/H)^2\),
where \(h_i\) are the raw steps. This sum is \(O(c)+o(1)\) since
the largest normalized step is at most \(c+1/H\). We obtain
\begin{equation}\label{eq:guard-movement}
 \frac{\chi_{\rm extended}}{H^2E}
 \le O_{D_0}(c)+o(1).
\end{equation}
Indeed \(\sum bm\le1\) and
\(\sum bm^2(1+U^2)\le O(c)(\sum bm+\sum mU^2)\).
The term tending to zero includes the entrance. These bounds hold
through the rejected proposal if one exists.

\subsection{Tests before a step, interruptions and accepted updates}

Return to the units of \(f\) before the enclosing normalization.
An upper bound on \(R_i\) will show that the test passes for small
\(nE\). The reverse bound controls the rise of \(f\) after an accepted step.
For a proposed step \(h>2\) at \(X=x_i\), let \(\theta=h_{i-1}\in[1,2]\).
Let \(A_0\) be the mean Hessian on the preceding step and write
\(q=\nabla f(x_{i-1})\), \(g=\nabla f(X)\) in this calculation.
We compare the observable \(R_i\) from \eqref{eq:guard-proxy} with
the directional curvature \(r=g^\top\nabla^2 f(X)g\). Then
\[
 g=(I-\theta A_0)q,\qquad R_i=q^\top A_0q,\qquad
 (7/8)^2R_i\le g^\top A_0g\le R_i,\qquad \norm{q}\le 8\norm{g}/7.
\]
For \(p=4\), applying the square-root curvature bound on the
preceding segment and taking the root mean square gives
\(\big|\sqrt r-\sqrt{g^\top A_0g}\big|\le(4/7)\norm{g}^2\).
For \(p=3\) the direct curvature difference is at most \(2\norm{g}^3\).
Consequently
\[
 \begin{array}{lll}
 p=4:&R_i\le3r+4\norm{g}^4,&r\le2R_i+3\norm{g}^4,\\
 p=3:&R_i\le2r+4\norm{g}^3,&r\le R_i+2\norm{g}^3 .
 \end{array}
\]
On the proposed displacement let
\(J_{\max}=\max(J_0(X),J_0(X-hg))\).
The midpoint Jensen estimate used in \eqref{eq:guard-ray} bounds the
minimum curvature in the segment parameter by \(8J_{\max}\).
Propagating to the start gives \(h^2r\le16J_{\max}+2(h\norm{g})^4\)
for \(p=4\) and \(h^2r\le8J_{\max}+(h\norm{g})^3\) for \(p=3\).
Thus \(h^2R_i\le48J_{\max}+10(h\norm{g})^p\) in both cases.
For \(nE\le\eta a_n\), \eqref{eq:guard-prefix} holds through the
proposed next iterate. Since \(b_n/a_n\ge n^{2/3}\) and \(1/3<2/3\),
the support, displacement and curvature tests all pass for large \(n_0\).

Fix \(\zeta=2^{-32}\) and \(\kappa=\eta\zeta\).
After choosing \(D_0\) and \(\eta\) as above, take
\(c\le2^{-60}\) sufficiently small, and finally \(n_0\)
large enough that the right side of \eqref{eq:guard-movement} is
less than \(\zeta\) and all preceding margins hold. Decrease \(t_0\)
as needed for the mass conditions. For \(nE\le\eta a_n\),
\(\chi_{\rm extended}\le\zeta n^2E\le\kappa n a_n\), so the movement
test also passes. An interruption therefore implies \(nE>\eta a_n\).

Whenever \(nE>\eta a_n\), the test on the executed steps gives
\(\chi\le\kappa n a_n<\zeta n^2E\). Thus in both regimes
\(\chi\le\zeta n^2E\). If \(\Delta\le0\), the definition of \(E\)
forces \(\chi=0\), then \(\Delta=0\) by \eqref{eq:guard-executed}.
Otherwise \(\chi\le\zeta n^2\Delta/(1-\zeta)\). Since
\(8L\zeta/(1-\zeta)<1/1024\), substitution proves
\begin{equation}\label{eq:guard-join}
 \begin{aligned}
 \Delta&\ge0,\qquad \mathcal C_n\ge \mathcal C_A+\mathcal C_B+n^2\Delta/1024,\\
 n^2\Delta&\ge(1-\zeta)\eta n a_n\qquad\text{on interruption}.
 \end{aligned}
\end{equation}
This completes the induction from ordinary leaves. The final gradient
norm of a call is at most the final norm of its left child and hence at
most its starting norm. By \eqref{eq:guard-start} the objective at the
end is also bounded by its starting value.

We also need to control each intermediate iterate, for any value of
\(E\). At the input of an accepted middle step, convexity and
\eqref{eq:guard-tests} give \(J_0(x_i)\le b_n\).
Since \(x_i-x_0=-\ell_i \nabla f(x_0)-d_i\),
\[
 f(x_i)-f(x_0)\le b_n-\ell_i\norm{\nabla f(x_0)}^2+\norm{\nabla f(x_0)}\sqrt{\ell_i b_n}\le5b_n/4.
\]
Steps of size at most two cannot increase the objective. For larger
steps, Taylor's formula and the reverse bounds on \(r\) give an
additional increase of at most
\(2h^2R_i+4(h\norm{\nabla f(x_i)})^p\). For \(p=4\) one may integrate the bound
on the square root of the directional curvature along the step.
Use \eqref{eq:guard-proxy}, \(h\norm{\nabla f(x_i)}\le n\norm{\nabla f(x_0)}+\sqrt{\kappa n a_n}\)
and \eqref{eq:guard-scales} to conclude
\begin{equation}\label{eq:guard-landing}
 f(x_i-h\nabla f(x_i))-f(x_0)\le C\bigl[b_n+(n\norm{\nabla f(x_0)})^p\bigr].
\end{equation}
This includes the last iterate before an interruption.

\subsection{Cost and objective bounds for prefixes of a guarded call}

Consider a guarded subtree of mass \(a\le P_0\) with last query \(e\)
and credit \(\mathcal C_a\) from \eqref{eq:guard-credit}. For a node of mass \(n\), write \(\Delta_n\)
for the decrease in squared gradient norm from the end of its left
child to the end of the node. Summing \eqref{eq:guard-join} gives
\(\sum n^2\Delta_n\le1024\mathcal C_a\) over all internal nodes.
On a path to any query, a right child's final norm is its parent's,
while moving left adds \(\Delta_n\) to the squared final norm.
At each internal node let \(g_{\rm left}=\nabla f(x_0)\) be the final
gradient of the left child, which starts the middle portion.
Each child has at most \(15/16\) of its parent's mass. Summing the
geometric contributions of each ancestor along the path gives
\begin{equation*}
 \sum_{\rm path} n^2\norm{g_{\rm left}}^2\lesssim a^2G_e+\mathcal C_a,\qquad
 \sum_{\rm path} b_n\lesssim t(a/P_0)^{1/6}.
 \tag{H.7a}\label{eq:guard-path}
\end{equation*}
Each completed sibling ends at an objective value no greater than
its initial value. Summing
\eqref{eq:guard-landing} along the path and using
\(\sum u_i^{p/2}\le(\sum u_i)^{p/2}\) for nonnegative \(u_i\)
bounds the rise at any prefix by
\begin{equation}\label{eq:guard-rise}
 C\bigl[t(a/P_0)^{1/6}+(a^2G_e+\mathcal C_a)^{p/2}\bigr].
\end{equation}
Ordinary leaves and the reserved unit step preserve this bound by descent.

To count steps, first consider the work at one node of mass \(n\),
excluding both children. Recall that \(H=15n/16\) and \(s=\ell/H\).
The entrance uses \(O_c(H^{1/5})\) steps. In a dyadic range \(r\le s<2r\)
there are \(O_c(r^{-1/4})\) words. A word of duration \(u\) in enclosing
units takes \(O(\sqrt{Hu})=O_c(\sqrt H\,r^{5/8})\) steps. Their total is
\(O_c(\sqrt H\,r^{3/8})\), including a possible interrupted word.
Summing gives \(O(\sqrt n)\) steps. The bounded leaves satisfy this
estimate too.

At an interruption the right child can receive up to \(15/16\) of
the mass. Delete the edge to each such child. At every remaining node
the square roots of the child mass fractions sum to at most
\(1/4+1/\sqrt8<1\). A component of mass \(a'\) thus costs
\(O(\sqrt{a'})\). Every detached component has mass at most its
interrupted parent's \(n\), and \(\sqrt n=P_0^k n a_n\).
Charging these costs to \eqref{eq:guard-join} bounds the total
number of steps, including the reserved unit if taken, by
\begin{equation}\label{eq:guard-work}
 O\bigl(\sqrt a+P_0^k \mathcal C_a\bigr).
\end{equation}

\subsection{The quartic exponent at every iterate}

For \(p=4\) and starting gradient norm \(0<t\le t_0\), a call and its
reserved step form a block. We bound the gap throughout the block and
the number of steps up to its end in terms of \(t\).

Take \(a=P_0=M=t^{-3/4}\) and let \(e\) be the last query of the call.
Equation~\eqref{eq:guard-start} gives
\(M^2G_e+\mathcal C_M\le(1+M^2)t^2\), so
\eqref{eq:guard-rise} is \(O(t+M^4t^4)=O(t)\). Comparison
\eqref{eq:guard-shift} at the minimizer, with \(f_*=\min f\), and
\(\pi_e\ge f_*\) show that the starting distance never increases
from block to block. Initial
unit steps above the cutoff decrease the objective by at least
\(t_0^2/2\) each and are Fej\'er monotone. Their count is bounded
because smoothness bounds the initial objective gap.
At each block start the objective gap is at most \(t\) by convexity,
so it is \(O(t)\) throughout the block.

Write \(f_{\rm start},f_{\rm next}\) for the objective values at two
successive block starts and \(t,t'\) for the gradient norms there. The
contraction following~\eqref{eq:guard-join}, the final unit step and
\eqref{eq:guard-start} give
\[
 t'\le t,\qquad f_{\rm start}-f_{\rm next}\ge M(t')^2/2,\qquad
 \mathcal C_M\le t^2+M^2(t^2-(t')^2).
\]
Since the norms are nonincreasing, all blocks in a band \(r\le t<2r\)
are consecutive. At the start of the first such block the objective gap
plus the gradient norm is at most \(4r\). This sum decreases by
\(\Omega(r^{5/4})\) per block. Use the objective decrease when
\(t'\ge t/2\) and the norm drop when \(t'<t/2\). Thus there are
\(O(r^{-1/4})\) blocks. Telescoping the squared norms with
\(M^2\le r^{-3/2}\) bounds their total credit by \(O(r^{1/2})\).
The two contributions to \eqref{eq:guard-work} have the same order.
\[
 O\bigl(r^{-1/4-3/8}+r^{1/2-9/8}\bigr)=O(r^{-5/8}).
\]
Sum the costs over all dyadic bands down to the one containing
\(t\), including the full current block. For every index \(N\)
in this block we obtain \(N+1\lesssim t^{-5/8}\).
The objective gap at the current iterate is \(O(t)\) and the smallest observed gradient norm
is at most \(t\). In the normalized units we have proved
\[
 f(x_N)-\min f
 +\min_{0\le k\le N}\norm{\nabla f(x_k)}
 \lesssim (N+1)^{-8/5}.
\]
A larger constant covers initialization, and the bound persists at
stationarity. Proposition~\ref{th:trade} gives the matching lower bound
for the objective exponent.

\needspace{11\baselineskip}\section{Contraction of decreasing Fej\'er blocks}\label{sec:round}

For a Lipschitz Hessian, the reset list in Appendix~\ref{sec:leaf}
uses sequences of progressively shorter Fej\'er blocks from Section~\ref{sec:order}.
We call one such sequence a \emph{round}. Here we bound the gradient norm
within a round and its decrease over the round.

The ordered prefixes of a block control the growth of the gradient.
A complete block also suppresses components in directions of high
curvature. We use this second property to control errors inherited
from the previous block. This is where the order of the blocks in
a round matters.

Assume $f$ is convex and
twice continuously differentiable, with $0\preceq\nabla^2 f\preceq I$
and a globally $1$-Lipschitz Hessian. All constants are numerical and
independent of the dimension. The value of $C$ may change between bounds.

\needspace{5\baselineskip}\subsection{The schedule and its polynomials}\label{sec:roundschedule}

Fix $0<h\le1/4$ and a power of two $n\ge2$. Recall from
Section~\ref{sec:order} that $\steps(n,h)$ visits trees of degrees
$r=1,2,4,\ldots,n/2$ in order, each with initial angle $\pi$.
A round consists of the blocks
\[
\operatorname{Steps}(n,h),\quad\operatorname{Steps}(n/2,h),\quad
\ldots,\quad\operatorname{Steps}(2,h).
\]
Each entry $h_i$ gives the update $x_{i+1}=x_i-h_i\nabla f(x_i)$. A zero gradient keeps the iterate fixed. Write $e$ for the number of steps, $S=\sum_{i=0}^{e-1}h_i$ for the sum of the stepsizes and $t=\|\nabla f(x_0)\|$ for the initial gradient norm.

\textbf{Round contraction.} If $\mu=S^2t$ is sufficiently small,
then $\|\nabla f(x_i)\|\le2t$ throughout the round and
$\|\nabla f(x_e)\|\le t$ at its end.
Appendix~\ref{sec:roundnonlinear} quantifies the decrease.

\needspace{4\baselineskip}\subsubsection*{Tree polynomials and stepsize sums}

On a quadratic, the multiplier of the gradient component at curvature
$\xi$ for a list of stepsizes is
$P(\xi)=\prod_i(1-h_i\xi)$. For a tree of degree $r$ and starting
angle $\varphi\in(0,\pi]$ it is
\[
P_{r,\varphi}(\xi)=\frac{T_r(1-2h\xi)-\cos\varphi}{1-\cos\varphi},
\qquad T_r(\cos\theta)=\cos(r\theta).
\]
For $r=1$ this gives the step $h/\sin^2(\varphi/2)$.
For $r>1$ the identity $T_r=2T_{r/2}^2-1$ gives the two children. The sum of its stepsizes is $-P_{r,\varphi}'(0)=hr^2/\sin^2(\varphi/2)$ since $T_r'(1)=r^2$. If this sum is $U$ then the left and right sums are $s=U\sin^2(\varphi/4)$ and $z=U\cos^2(\varphi/4)$.

Throughout $[0,1/h]$, a tree of angle at least $\pi/2$ has multiplier of modulus at most one. Every proper prefix of a tree is a concatenation of completed left subtrees, so its multiplier also has modulus at most one. We call such multipliers nonexpansive. The full right child has modulus at most $(1+\cos(\varphi/2))/(1-\cos(\varphi/2))=z/s$. Every prefix of a block or round is nonexpansive.

On symmetric matrices with spectra in $[0,1/h]$ each tree polynomial is Lipschitz in operator norm with constant at most its stepsize sum. Indeed squaring is $2$-Lipschitz on contractions by $X^2-Y^2=X(X-Y)+(X-Y)Y$. The double-angle formula therefore gives the constant $r^2$ for $T_r$ on symmetric contractions by doubling from $T_1$. Rescaling and dividing by $1-\cos\varphi$ give the claimed constant. Telescoping products of completed nonexpansive subtrees gives the same estimate with the sum of steps taken for any prefix of a tree, block or round.

\needspace{4\baselineskip}\subsubsection*{Fej\'er bounds}

A block has $n-1$ steps and sum $u=h(n^2-1)/3$. This follows by adding the root degrees and their stepsize sums. Consecutive block sums in a round decrease by factors in $(4,5]$. For $\sin^2\theta=h\xi$, $0\le\theta\le\pi/2$, the block polynomial is
\[
Q_n(\xi)=\prod_{r=1,2,4,\ldots,n/2}\cos^2(r\theta)
=\frac{\sin^2(n\theta)}{n^2\sin^2\theta},\qquad Q_n(0)=1,
\]
by repeated doubling. In particular $0\le Q_n\le1$ and $\xi Q_n\le1/(hn^2)$. We also have
\[
1-Q_n(\xi)\ge (u/4)\xi Q_n(\xi).
\]
For $0<\xi\le2/(hn^2)$, the bound $\sin\theta\ge2\theta/\pi$ gives $n\theta/2\le\pi\sqrt2/4$. The last factor in the product gives $1-Q_n\ge\sin^2(n\theta/2)\ge hn^2\xi/\pi^2\ge u\xi/4$. For larger $\xi$ use $Q_n\le1/2$ and $u\xi Q_n\le1/3$. These polynomial bounds also apply after dividing all steps and sums by $S$ and replacing $h$ by $d=h/S$.

\needspace{5\baselineskip}\subsection{A linear estimate for the concatenation}\label{sec:roundlinear}

We first bound the error caused by additive perturbations when the
matrix in the update varies slowly. Divide each stepsize by the sum
$S$ over the round. Then $a_i=h_i/S$ and $\sum_i a_i=1$. The first normalized stepsize in each block is $d=h/S$. Let $A,H_i$ be positive semidefinite matrices with norms at most $1/(4d)$. Suppose
\[
\|H_i-A\|\le 2\mu,\qquad
\|H_j-H_i\|\le2\mu\sum_{k=i}^{j-1}a_k\quad(i<j).
\tag{R1}\label{eq:R1}
\]
For given vectors $b_i$, consider the recurrence with initial vector $y_0=0$
\[
y_{i+1}=(I-a_i H_i)y_i+a_i b_i,\qquad F=\max_i\|b_i\|.
\]
We prove that, for sufficiently small numerical $\mu$,
\[
\|y_e\|+\sum_{i<e}a_i\|y_i\|\le CF. \tag{R2}\label{eq:R2}
\]
The first term measures the error in the final gradient. The second
bounds the error in the displacement, since each step multiplies
the incoming error by its stepsize. This leaves room for large
errors immediately before short steps.

We prove~\eqref{eq:R2} by assembling trees into blocks and then
blocks into a round. At each split we separate the error entering
from the left child from the error generated inside the right child.
The following weights let us combine the estimates without a factor
depending on the depth of the tree.

In this appendix and Appendix~\ref{sec:resetround}, the matrix
weight includes the power $\alpha=0.46$, so $\log_4(1+1/\sqrt2)<\alpha<1/2$.
For a positive scale $m$ and a positive semidefinite matrix $X$,
write $W_m(X)=(I+mX)^\alpha$ and $W_m=W_m(A)$. For positive $m,m'$, the spectral theorem gives $\|W_{m'}W_m^{-1}\|\le\max(1,(m'/m)^\alpha)$. For $m\le1$ and any $X,Y$ among the matrices in \eqref{eq:R1},
\[
\|W_m(X)^{-1}W_m(Y)\|\le (1+4\mu m)^\alpha.
\tag{R3}\label{eq:R3}
\]
Indeed $I+mY\preceq(1+4\mu m)(I+mX)$, and raising to $2\alpha\in(0,1)$ preserves that order. The latter fact follows by integrating the order-preserving functions $T(T+sI)^{-1}$ against $s^{2\alpha-1}ds$ and normalizing the scalar integral.

\needspace{4\baselineskip}\subsubsection*{Products without forcing}

For a degree-$r$ tree of starting angle $\varphi$, put
\[
m=dr^2,\qquad U=m/\sin^2(\varphi/2).
\]
Here $U$ is its stepsize sum. For a split write $s,z$ for the left and right sums. Then $m/4\le s\le m/2$, $s\le z$, $U=s+z$ and the child degree scales are $m/4$. By Appendix~\ref{sec:roundschedule} every proper prefix polynomial has supremum at most one on $[0,1/d]$. The full left child is nonexpansive and every right prefix has supremum at most $z/s$. All products below act in chronological order, with the latest matrix on the left.

We first compare two products, each with its matrix held fixed
over the entire prefix. The weight on the right will cancel the
inverse weight in the estimate for the incoming error.
For any two matrices $X,Y$ as in \eqref{eq:R3} and any prefix polynomial $P$ of this tree,
\[
\|(P(Y)-P(X))W_m(X)\|\le C U\|Y-X\|. \tag{R4}\label{eq:R4}
\]
For the full tree write $C_1=I-2dY$ and $C_2=I-2dX$.
Let $U_j$ be the Chebyshev polynomial of the second kind,
$U_j(\cos\theta)=\sin((j+1)\theta)/\sin\theta$. The recurrence gives
\[
T_r(C_1)-T_r(C_2)
=(C_1-C_2)U_{r-1}(C_2)
+2\sum_{k=1}^{r-1} T_k(C_1)(C_1-C_2)U_{r-1-k}(C_2).
\]
For $0\le d\xi\le1/4$ and $j<r$,
\[
|U_j(1-2d\xi)|\le\min(r,C/\sqrt{d\xi}),\qquad
|U_j(1-2d\xi)|(1+m\xi)^\alpha\le Cr .
\]
Use the first bound $r$ at zero. Dividing by $1-\cos\varphi$ proves \eqref{eq:R4}. A proper prefix consists of completed left subtrees, at most one per depth. Telescope with $Y$ on the left and $X$ on the right. At depth $k$ the stepsize sum is at most $2m4^{-k}$ and changing the weight to $W_m(X)$ costs at most $4^{k\alpha}$. Their sum is bounded by $Cm$, proving \eqref{eq:R4} also in this case.

We next allow the matrices to change from step to step. Let $V$
be the product with the actual $H_i$ over a tree prefix and $X$ the matrix at the tree's first step. We claim
\[
\|(V-P(X))W_m(X)\|\le C_0\mu U m . \tag{R5}\label{eq:R5}
\]
For a leaf the difference vanishes. We use induction on the tree
and keep the factors in their original order since the matrices
need not commute. If the prefix enters the right child, let $Y$ be its initial matrix, $V_L,V_R$ the two products and $P_L,P_R$ their polynomials. Write the difference as
\[
V_R(V_L-P_L(X))+(V_R-P_R(Y))P_L(X)
+(P_R(Y)-P_R(X))P_L(X).
\]
By induction $\|V_R\|\le z/s+C_0\mu z m/4$. The weighted first term is at most
$C_0\mu 4^{\alpha-1} z m(1+C_0\mu)$.
The weighted second term is at most
$C_0\mu 4^{\alpha-1} z m(1+4\mu)^\alpha$
by \eqref{eq:R3} and contraction of $P_L(X)$, which commutes with the weight. The last costs $C\mu z s$ by \eqref{eq:R4}, the factor $4^\alpha$ for the scale change and $\|X-Y\|\le2\mu s$. Since $2\cdot4^{\alpha-1}<1$, first choose $C_0$ sufficiently large and then $\mu$ sufficiently small to absorb the three terms. A prefix staying on the left costs at most $C_0\mu 4^{\alpha-1}s m$. This proves \eqref{eq:R5}. In particular \eqref{eq:R3}--\eqref{eq:R5} imply
\[
\|(V-P(A))W_m\|\le C\mu U . \tag{R6}\label{eq:R6}
\]

To bound the second term of~\eqref{eq:R2}, we sum the effect
of the same incoming error over all prefixes of a tree. Write $V_{<i}$ for the product from the start of the tree to just before step $i$ and $P_{<i}$ for the corresponding polynomial. Then
\[
\sum_{i\text{ in tree}}a_i\|V_{<i}W_m\|\le CU. \tag{R7}\label{eq:R7}
\]
It suffices by \eqref{eq:R6} to use frozen polynomials. For every step except the last, both adjoining prefixes are nonexpansive. Thus $|P_{<i}(\xi)|\le\min(1,2/(a_i\xi))$ and the weighted supremum is at most $C(1+(m/a_i)^\alpha)$. For the last step the full polynomial has supremum at most $2U/m$. The last step $d/\sin^2(\varphi/(2r))$ is at least $4U/\pi^2$, hence $|P_{<i}(\xi)|\le\min(1,C/(m\xi))$ and the weighted supremum is bounded. Finally
\[
\sum_i a_i^{1-\alpha}\le C U^{1-\alpha}.
\]
Indeed the leaf angles $\theta\in(0,\pi]$ solve $\cos(r\theta)=\cos\varphi$, counted with multiplicity. After the smallest, the $j$th angle in increasing order ($j\ge2$) is at least $(j-1)\pi/r$ by the explicit list $\varphi,2\pi-\varphi,2\pi+\varphi,\ldots$ divided by $r$. Each corresponding step is at most $m/(j-1)^2$. Sum the convergent series using $2(1-\alpha)>1$. This proves \eqref{eq:R7}.

\needspace{4\baselineskip}\subsubsection*{Forcing on a tree}

For each tree $T$, let $e_T$ be the final vector of the recurrence with zero initial vector and forcing terms $a_i b_i$ inside the tree. We show
\[
\|W_m^{-1}e_T\|\le C U F . \tag{R8}\label{eq:R8}
\]
The inverse weight in~\eqref{eq:R8} matches the weight on the
incoming error in~\eqref{eq:R7}. To prove~\eqref{eq:R8} by induction
we retain the dependence on the starting angle. For numerical
constants $B,K>0$ chosen below and every test vector $v$, we claim
\[
|\langle v,e_T\rangle|
\le UF\left[(1+K\mu m)\|v\|
+B(1+\cos(\varphi/2))\|(mA)^\alpha v\|\right].                 \tag{R9}\label{eq:R9}
\]
We choose $B$ first and then $K$, then take $\mu$ small enough that $K\mu\le1$. For any tree satisfying \eqref{eq:R9}, substitution of $v=W_m^{-1}u$ with $\|u\|=1$ gives \eqref{eq:R8} with constant $2+2B$, since $\|W_m^{-1}\|,\|(mA)^\alpha W_m^{-1}\|\le1$.

A leaf gives \eqref{eq:R9} directly. Write the output as $e_T=V_R e_L+e_R$, with full right product $V_R$. Use \eqref{eq:R6} on the right, with the same weight $W_{m/4}$ as for the left output. Replacing $V_R$ by $P_R(A)$ costs at most $C(2+2B)\mu zs F\|v\|$ in the pairing, by \eqref{eq:R8} for the left child alone.

Apply \eqref{eq:R9} to the left child at $P_R(A)v$ and to the right child at $v$. Telescoping the steps using proper prefix contraction gives $|P_R(\xi)-1|\le z\xi$. Also $|P_R|\le z/s$, so
\[
|P_R(\xi)-1|\le\min(z\xi,2z/s)\le 2(z/s)(m\xi)^\alpha
\]
by splitting at $m\xi=1$ and using $s\le m$. Thus the terms without $B$ cost at most
\[
F\left[(1+K\mu m/4)U\|v\|+4z\|(mA)^\alpha v\|\right].
\]
For the two terms with $B$, use commutation with $(mA)^\alpha$, the bound $z/s$ and the fact that the two child half-angle cosines sum to $\sin(\varphi/4)+\cos(\varphi/4)\le\sqrt2$. Their total is at most
\[
BFz\,4^{-\alpha}(2+\sqrt2)\|(mA)^\alpha v\|.
\]
The target coefficient is $2BFz$ because $U(1+\cos(\varphi/2))=2z$. Choose $B$ so $B[2-4^{-\alpha}(2+\sqrt2)]\ge4$. For the terms in $\|v\|$, the remaining allowance is $3K\mu mUF/4$. Since $zs\le mU/2$, choosing $K$ sufficiently large covers the cost of replacing $V_R$. This proves \eqref{eq:R9} by induction and hence \eqref{eq:R8}.

We can now combine the two child estimates. With zero input to
the tree, the sum over its prefixes satisfies
\[
\sum_{i\text{ in tree}}a_i\|y_i\|\le C U^2 F. \tag{R10}\label{eq:R10}
\]
Indeed the two child sums with zero inputs cost at most $C(s^2+z^2)F$ by induction. The additional sum due to the left output entering the right tree is at most $C' z s F$ by \eqref{eq:R7} and \eqref{eq:R8} at the common scale $m/4$. Choose $2C\ge C'$. The leaf sum is zero.

\needspace{4\baselineskip}\subsubsection*{Assembling blocks and the round}

A block of sum $u$ consists of consecutive root trees of angle $\pi$ and sums $m=d,4d,16d,\ldots$ through a largest sum between $3u/4$ and $u$. Their products have norm at most $1+C\mu m$ by \eqref{eq:R6}. For zero block input, the output $e_{\rm block}$ and the internal sum satisfy
\[
\|W_u^{-1}e_{\rm block}\|\le C u F,\qquad
\sum_{i\text{ in block}}a_i\|y_i\|\le C u^2 F.              \tag{R11}\label{eq:R11}
\]
For the first inequality measure the running output after each root in the norm $\|W_m^{-1}\cdot\|$. Changing scale to the next larger $m$ can only decrease this norm. Its propagation through that root costs a factor of at most $1+C\mu m$ by \eqref{eq:R6} and commutation of $P(A)$ with the weight. The new forcing costs $CmF$ by \eqref{eq:R8}. The product of factors is at most $e^{C\mu u}$ and the sums add to $u$. For the second inequality, apply \eqref{eq:R10} to each root and use \eqref{eq:R7} for its incoming vector, whose weighted norm is bounded by $CmF$ by the same argument.

For the product $V_{\rm block}$ without forcing one has
\[
\|V_{\rm block}\|\le e^{C\mu u},\qquad
\|V_{\rm block}W_u\|\le C,\qquad
\sum_{i\text{ in block}}a_i\|V_{<i}W_u\|\le Cu,                   \tag{R12}\label{eq:R12}
\]
where prefixes here start at the beginning of the block. Indeed any prefix differs from its frozen polynomial, after right multiplication by $W_u$, by at most
$C\mu\sum_m m(u/m)^\alpha\le C\mu u$.
Telescope root by root, using \eqref{eq:R6}, the norm bound on later actual products, and the contraction and commutation of earlier frozen factors. For the full frozen block the Fej\'er bound $|Q_n(\xi)|\le\min(1,1/(dn^2\xi))$ gives bounded norm after weighting, since $dn^2\ge3u$ for the block's own $n$. For the frozen prefixes use \eqref{eq:R7} root by root with scale factor $(u/m)^\alpha$, giving the last sum in \eqref{eq:R12}.

Take two successive blocks with sums $u$ and $u'$. Since
$4<u/u'\le5$, changing the weight from $W_u$ to $W_{u'}$ costs
at most a numerical factor. We can combine the output
estimate~\eqref{eq:R11} for the first block with the input
estimate~\eqref{eq:R12} for the second. Forcing in the first block
contributes at most $Cuu'F$ to the weighted sum in the second.
By the end of the second block its contribution has ordinary
norm at most $CuF$. Every later block propagates this norm with cumulative factor at most $e^{C\mu}$ and contributes at most $C u F$ times its own sum. For the final block itself, which is a single step, its own forcing has norm at most $uF$. Summing these contributions and \eqref{eq:R11} over the round of total sum one proves \eqref{eq:R2}.

\needspace{5\baselineskip}\subsection{Application to the nonlinear trajectory}\label{sec:roundnonlinear}

Consider the round of Appendix~\ref{sec:roundschedule} with $t>0$ and sufficiently small $\mu=S^2t$. Use the rescaled objective and iterates
\[
 \psi(X)=f(x_0+StX)/(St^2),\qquad X_i=(x_i-x_0)/(St),\qquad
 q_i=\nabla\psi(X_i).
\]
Then $X_0=0$, $\|q_0\|=1$ and $\nabla^2\psi$ is $\mu$-Lipschitz
with norm at most $S\le1/(4d)$, where $d=h/S$. In \eqref{eq:R1} take $A=\nabla^2\psi(0)$ and $H_i=\nabla^2\psi(X_i)$.

\needspace{4\baselineskip}\subsubsection*{Stability of prefixes}

To apply~\eqref{eq:R2} we must first justify the variation
bounds~\eqref{eq:R1} along the trajectory. We do this by proving
$\|q_i\|\le2$ and $\|X_i\|\le2$ by induction on the ordered trees. Within a block consider a tree or a list of consecutive roots. Let $x'$ be its starting point, $t'=\|\nabla\psi(x')\|$ and $U$ its sum of normalized stepsizes. If $\mu U^2t'\le10^{-4}$, then the gradient at the end of any prefix with polynomial $P$ differs from $P(\nabla^2\psi(x'))\nabla\psi(x')$ by at most $4\mu U^2(t')^2$.

For a leaf this follows by integrating the Hessian along the step. At a tree split use the sums $s,z$ from Appendix~\ref{sec:roundschedule}. For a list of several roots split off the first, of sum $s$, leaving sum $z\ge s$. In both cases all left prefixes are nonexpansive and each right prefix has norm at most $z/s$ on the spectral interval. A prefix confined to the left is covered by induction. Otherwise the left endpoint $y'$ has gradient norm at most $(1+4\mu s^2t')t'$ and displacement at most $1.0004\,s t'$ from $x'$, by summing the steps. Since
\[
z^2(1+4\mu s^2t')^2\le z^2+9\mu z^2t's^2
\le z^2+10^{-3}s^2\le U^2,
\]
the induction hypothesis applies to the right child. First model the right prefix at $y'$, then replace the left output gradient by its frozen value, then change the Hessian in the right polynomial from $\nabla^2\psi(y')$ to $\nabla^2\psi(x')$. By the right amplification bound and the operator Lipschitz estimate in Appendix~\ref{sec:roundschedule} these three errors sum to at most
\[
\mu(t')^2\big[4(z^2+10^{-3}s^2)+4sz+2sz\big]
\le4\mu U^2(t')^2.
\]
This completes the induction, including trees whose full polynomial may expand.

For each block of normalized sum $u$ all prefixes are nonexpansive, so relative norm growth is at most $1+8\mu u^2$ while the starting norm is at most two. The product is at most $e^{8\mu}$, closing the induction for sufficiently small $\mu$. Summing the lengths now gives $\|X_i\|\le2$. In particular \eqref{eq:R1} holds.

\needspace{4\baselineskip}\subsubsection*{Relative error on the round}

The decrease predicted by the quadratic model can be arbitrarily
small. To prove contraction we therefore compare the error to the
gradient change predicted by the model and to the curvature
along the chord joining the endpoints.

Let $P_i(\xi)=\prod_{k<i}(1-a_k\xi)$ be the polynomial for the prefix ending at $X_i$. Write $Q$ for the full polynomial, $\bar P$ for the stepsize-weighted
mean of the prefix polynomials and $\Delta_0$ for the change predicted
by the quadratic model. Set
\[
Q=P_e,\quad \bar P(\xi)=(1-Q(\xi))/\xi,\quad
\Delta_0=(I-Q(A))q_0,\quad Z=\|\Delta_0\|.
\]
Set $\bar P(0)=1$. All prefixes are nonexpansive, and $Q$ lies
between zero and the polynomial of the first block on $[0,1/d]$. The first block has sum at least $3/4$, so the scalar bound in Appendix~\ref{sec:roundschedule} gives
\[
1-Q(\xi)\ge (3/16)\xi Q(\xi).                      \tag{R13}\label{eq:R13}
\]
For $0\le\xi\le1$ all factors are nonnegative, so $0\le1-P_i(\xi)\le1-Q(\xi)$. Above one, \eqref{eq:R13} gives $1-Q\ge3/19$. Therefore
\[
\max_i\|P_i(A)q_0-q_0\|+\|\bar P(A)q_0-q_0\|\le CZ,                \tag{R14}\label{eq:R14}
\]
since $\bar P=\sum_{i<e}a_i P_i$ and $\sum_{i<e}a_i=1$.

Let $v=-X_e=\sum_i a_iq_i$ be the displacement back to the start
and $\Delta=q_0-q_e$ the actual gradient change. The chord gives
$E=\langle\Delta,v\rangle\ge0$ by convexity. We compare the iterates
with the quadratic model using the errors $y_i=q_i-P_i(A)q_0$ and their weighted sum
\[
T=\|y_e\|+\sum_{i<e}a_i\|y_i\|.
\]
By \eqref{eq:R14}, $\|v-q_0\|\le CZ+T$ and, with $\tau_i=\sum_{k<i}a_k$,
\[
\max_i\|X_i+\tau_i v\|\le C(Z+T).
\]
By interpolation, the same distance bound holds between each step
segment and the corresponding part of the chord. We use it to
compare Hessians along the two paths and prove
\[
T\le C\sqrt\mu\sqrt{E+Z^2}.                \tag{R15}\label{eq:R15}
\]

For $0\le r\le1$ consider $J(w)=\langle\nabla\psi(w)-\nabla\psi(w-rv),v\rangle$. This function is nonnegative by convexity, $J(0)\le E$ by monotonicity on the full chord, and its gradient has Lipschitz constant $2\mu\|v\|$ on $\|w\|\le1$. Also $\|\nabla J(0)\|\le \mu r\|v\|^2$. The descent step for $J$ at zero with this Lipschitz constant therefore has length at most $r\|v\|/2\le1$. Applying the descent bound gives
\[
\|(A-\nabla^2\psi(-rv))v\|\le C\sqrt{\mu E}.                 \tag{R16}\label{eq:R16}
\]
The cases $v=0$ and $\mu=0$ each follow directly.

Let $\bar H_i$ be the average of $\nabla^2\psi$ on the segment from $X_i$ to $X_{i+1}$. The exact error recurrence is
\[
\begin{aligned}
 y_{i+1}&=(I-a_i\nabla^2\psi(X_i))y_i+a_i b_i,\\
 b_i&=(A-\bar H_i)P_i(A)q_0+(\nabla^2\psi(X_i)-\bar H_i)y_i .
\end{aligned}
\]
By \eqref{eq:R14}, $\|P_i(A)q_0-v\|\le C(Z+T)$ and $\|A-\bar H_i\|\le2\mu$. Along each step replace its points by the corresponding chord points at cost at most $C\mu(Z+T)$ in the Hessian. Thus \eqref{eq:R16} controls the first term by $C(\sqrt{\mu E}+\mu(Z+T))$. The second term costs at most $2\mu a_i\|y_i\|\le2\mu T$. Using the Hessian at the start of each step in the recurrence
ensures~\eqref{eq:R1} even just before a long step. The variation
within that step has already been included in $b_i$. Applying \eqref{eq:R2} and absorbing $C\mu T$ proves \eqref{eq:R15}.

\needspace{4\baselineskip}\subsubsection*{Endpoint contraction}

We retain part of the chord term $E$ to absorb the nonlinear
error in~\eqref{eq:R15}. For the remaining terms we can work in
the eigenbasis of the initial Hessian.

We have $\|\Delta-\Delta_0\|+\|v-\bar P(A)q_0\|\le T$. The average Hessian $\widehat B$ on the segment from $0$ to $X_e$ satisfies $\Delta=\widehat Bv$ and $0\preceq\widehat B\preceq D_0:=1.01A+I/8$ for sufficiently small $\mu$. Hence $E\ge\langle\Delta,D_0^{-1}\Delta\rangle$. Indeed $\widehat B D_0^{-1}\widehat B\preceq\widehat B$ by conjugating the inequality $0\preceq D_0^{-1/2}\widehat B D_0^{-1/2}\preceq I$ after squaring this contraction. Expanding $\|q_0\|^2-\|q_e\|^2=2E+2\langle\Delta,q_0-v\rangle-\|\Delta\|^2$ gives
\[
\|q_0\|^2-\|q_e\|^2
\ge E/4+(7/4)\langle\Delta,D_0^{-1}\Delta\rangle
+2\langle\Delta,q_0-v\rangle-\|\Delta\|^2 .
\]
In the last three terms replace $\Delta,v$ by $\Delta_0,\bar P(A)q_0$. By \eqref{eq:R14} and \eqref{eq:R15} the cost is at most $C\sqrt\mu(E+Z^2)$. The resulting coefficient on each squared component of $\Delta_0$ at $\xi>0$ is
\[
\frac{7/4}{1.01\xi+1/8}
+\frac{1+Q(\xi)-2\bar P(\xi)}{1-Q(\xi)}
\ge \frac{7/4}{1.01\xi+1/8}+\max(-1,1-2/\xi)\ge1/2.
\]
The first comparison uses $\bar P\le1$ and $0\le Q<1$. For the second, use $1.01\xi+1/8\le1.135\max(1,\xi)$ and split at $\xi=1$. The zero eigenspace contributes zero. It follows that
\[
\|q_0\|^2-\|q_e\|^2\ge E/4+Z^2/2-C\sqrt\mu(E+Z^2)\ge0.
\]
Choosing $\mu$ small enough makes this at least $(E+Z^2)/8$. In the original units the decrease therefore satisfies
\[
 t^2-\|\nabla f(x_e)\|^2\ge t^2(E+Z^2)/8.
\] If $t=0$ every point of the round is unchanged.

\needspace{11\baselineskip}\section{Fej\'er lists with nonnegative credit}\label{sec:leaf}

For a Lipschitz Hessian, the \emph{Fej\'er reset list} in
Section~\ref{sec:given} combines the rounds of Appendix~\ref{sec:round}.
Within a round the block sums decrease. From one round to the next
the sums increase geometrically. Contraction in each round controls
the credit defined in~\eqref{eq:guard-credit}. The two orders serve
different purposes. Decreasing block lengths control the effect of
curvature on the final gradient. Increasing the mass gradually
lets us add each round while keeping the total credit nonnegative.

\needspace{5\baselineskip}\subsection{Guarantees for a reset list}

Let $f$ be convex and twice continuously differentiable on a Euclidean space, with $0\preceq\nabla^2 f\preceq I$ and a globally $1$-Lipschitz Hessian. A reset list starts at $x_0=x$ and ends at $y$. Its internal steps are $x_{i+1}=x_i-h_i\nabla f(x_i)$ with $h_i>0$. Write $G_z=\|\nabla f(z)\|^2$ for any point $z$. The mass $m$ includes one reserved unit at the end. A step into
$x$ from a preceding list, called a connector, is excluded. Thus
the mass $m$ and credit $\mathcal C$ are
\[
m=1+\sum_i h_i,\qquad
\mathcal C=\sum_i h_i\big[2(f(x_i)-f(y))+(1-h_i)G_{x_i}\big]-m(m-1)G_y.
\tag{L1}\label{eq:L1}
\]
\textbf{Reset list bound.} There are numerical constants $c,K>0$ such that for each real $m\ge1$ we can choose a deterministic list of mass $m$ with at most $K\sqrt m$ steps. The list depends only on $m$. Define $D$ according to the starting point.

\begin{itemize}
\item For a direct start, take $D=m\|\nabla f(x)\|$.
\item For a start after a connector, let $x=w-(1+H)\nabla f(w)$, $H\ge0$, and take $D=(1+H+m)\|\nabla f(w)\|$.
\end{itemize}

If $mD\le1$, the reset list satisfies
\[
\begin{split}
\mathcal C&\ge0,\qquad \mathcal C+m^2G_y\le KD^2,\\
\|\nabla^2 f(y)\nabla f(y)\|&\le K\frac{\sqrt{\mathcal C+m^2G_y}}{m^2},\\
\|x_i-x\|&\le KD,\qquad f(x_i)\le f(x)+KD^3
\quad\text{for every }i.
\end{split}                                                     \tag{L2}\label{eq:L2}
\]
For $m\ge4$ the stepsizes in the final round sum to a quantity comparable to $m$. If the round starts at $z$, then $\mathcal C+m^2G_y\ge c m^2G_z$. For $m=1$ the list is empty. All statements use exact arithmetic and remain valid if the iterate stays fixed after reaching a zero gradient. Executing the list requires only gradients.

We prove the three lines of~\eqref{eq:L2} in turn. For the first,
we compare the change in credit with the decrease in squared
gradient norm over each round. For the second, only the final
round matters. Its estimate will control a long step out of $y$.
For the third, we compare all iterates with one quadratic model
based at $x$. All implicit constants below are numerical.

\needspace{5\baselineskip}\subsection{A single round and its suffixes}\label{sec:resetround}

For a prescribed sum of stepsizes $s>0$ choose a power of two
$n\ge2$ and a base step $h>0$ as follows. The round consists of the blocks
\[
\operatorname{Steps}(n,h),\quad \operatorname{Steps}(n/2,h),\quad\ldots,\quad
\operatorname{Steps}(2,h)
\]
as defined in Appendix~\ref{sec:roundschedule}. Choose the smallest dyadic $n\ge2$ for which
\[
h=s\left(\sum_{k=n,n/2,\ldots,2}(k^2-1)/3\right)^{-1}\le1/4 .
\]
The round takes $O(1+\sqrt s)$ steps. The sums of the stepsizes in successive blocks decrease by factors in $(4,5]$. Every prefix polynomial is nonexpansive on $[0,1/h]$.

Consider a round of $e$ steps from $z$ to $y$. Set $t=\|\nabla f(z)\|$ and assume $\mu=s^2t\le\mu_0$ for a sufficiently small numerical constant $\mu_0$. The estimates hold immediately for $t=0$. For $t>0$ number the steps locally from $i=0$, translate $z$ to the origin and divide distances by $st$, function values by $st^2$ and stepsizes by $s$. Denote the rescaled objective by $\psi$, the iterates by $X_i$ and their gradients by $q_i=\nabla\psi(X_i)$. Then $\|q_0\|=1$ and $\nabla^2\psi$ is $\mu$-Lipschitz. Set $A=\nabla^2\psi(X_0)$, $a_i=h_i/s$ and $\tau_i=\sum_{j<i}a_j$. For the prefix polynomials $P_i(\xi)=\prod_{j<i}(1-a_j\xi)$ and $Q=P_e$, define
\[
E=\langle q_0-q_e,X_0-X_e\rangle,\qquad
Z=\|(I-Q(A))q_0\|,\qquad \omega=\sqrt{E+Z^2}.
\]

The endpoint contraction estimate in Appendix~\ref{sec:roundnonlinear} gives
\[
\max_i\|q_i\|\le2,\quad
\|q_0\|^2-\|q_e\|^2\ge c_0 \omega^2,\quad
\max_i\|P_i(A)q_0-q_0\|\le K_0Z.                                 \tag{L3}\label{eq:L3}
\]
Here $c_0,K_0>0$ are numerical constants. We decrease $\mu_0$ if needed.
The credit in~\eqref{eq:L1} compares every intermediate point with
the same endpoint. The displacement from an intermediate point to
that endpoint depends only on the remaining steps. We thus need
an estimate proportional to the sum of the remaining stepsizes.
For a numerical $K_1>0$, we claim
\[
\sum_{j=i}^{e-1}a_j\|q_j-q_e\|\le K_1(1-\tau_i)\omega
\qquad(0\le i<e).                                      \tag{L4}\label{eq:L4}
\]

To prove \eqref{eq:L4}, set $v_i=q_i-P_i(A)q_0$. With the forcing terms $b_i$ of Appendix~\ref{sec:round}, the errors satisfy
\[
v_{i+1}=(I-a_i\nabla^2\psi(X_i))v_i+a_i b_i,\qquad v_0=0.
\]
Set $T=\|v_e\|+\sum_i a_i\|v_i\|$ and $B_0=\max_i\|b_i\|$. The proof of \eqref{eq:R15}--\eqref{eq:R16} gives $T\lesssim\sqrt\mu \omega$ and $B_0\lesssim\sqrt{\mu E}+\mu(Z+T)\lesssim\sqrt\mu \omega$. We now bound the weighted sum of errors within each block.

For a block with normalized stepsizes summing to $u$, use $W_u=(I+uA)^\alpha$ from Appendix~\ref{sec:roundlinear}. Start the error recurrence at zero in this block and let $b$ be the error at its end. By \eqref{eq:R11}, $\|W_u^{-1}b\|\lesssim uB_0$ and the weighted sum of error norms within this block is $O(u^2B_0)$.
For the next block, if present, let $u'$ denote the sum of its normalized stepsizes. By \eqref{eq:R12} the homogeneous product has norm at most $\exp(K\mu u')$. After right multiplication by $W_{u'}$, its norm is at most $K$ and the weighted sum of the prefix operator norms is at most $Ku'$. Since $u/u'\le5$, we have $\|W_{u'}^{-1}W_u\|\le5^\alpha$. Thus $b$ contributes at most $K u'u B_0$ to the weighted sum in the next block and at most $K u B_0$ to the error norm at its end. In any later block of sum $r$, the corresponding bounds are $K' r u B_0$ for the weighted sum and $K' u B_0$ for the initial error norm. Summing these contributions and using $\sum u=1$ gives
\[
\sum_{j\text{ in block of sum }r}a_j\|v_j\|
\lesssim r B_0.
\]
Since $\|v_e\|\lesssim\sqrt\mu \omega$, \eqref{eq:L3} gives the same block bound for $q_j-q_e$ with $\omega$ in place of $B_0$. The suffix starting inside a block of sum $r$ contains its entire next block of sum at least $r/5$, unless it starts in the last block, which has just one step. The total sum starting from the beginning of this block is at most $4r/3$. Bounding the partial block by the entire block now proves \eqref{eq:L4}.

Monotonicity of the gradient gives $\langle q_i-q_e,X_i-X_e\rangle\ge0$. Since $X_i-X_e=(1-\tau_i)q_e+\sum_{j\ge i}a_j(q_j-q_e)$, estimate \eqref{eq:L4} yields
\[
\langle q_e,q_i-q_e\rangle\ge-K_1\omega\|q_i-q_e\|.              \tag{L5}\label{eq:L5}
\]
The factor $1-\tau_i$ in~\eqref{eq:L4} cancels when we divide
the monotonicity inequality by the remaining stepsize sum. Thus
\eqref{eq:L5} holds with the same constant even for the last step.

\needspace{5\baselineskip}\subsection{Credit losses of one round}

Appending a round changes the reference point in the credit of
the entire preceding list. We separate the contribution of this
change from that of the new steps. The three estimates below
bound the possible losses in terms of the same decrease in
squared gradient norm.

Return to the original units and let $D_G=G_z-G_y\ge0$. Let $K_2>0$ be a sufficiently large numerical constant. With all sums
restricted to this round, we claim
\[
\begin{aligned}
f(z)-f(y)-sG_y &\ge -K_2 s D_G,\\
\sum_i h_i(G_{x_i}-G_y)&\ge-K_2 s D_G,\\
\mathcal C_{\rm round}:=\sum_i h_i[2(f(x_i)-f(y))-h_i G_{x_i}]-s^2G_y
&\ge-K_2 s^2 D_G .
\end{aligned}                                                      \tag{L6}\label{eq:L6}
\]
In normalized units convexity gives $\psi(X_i)-\psi(X_e)\ge\sum_{j\ge i}a_j\langle q_e,q_j\rangle$. At $i=0$ this inequality and \eqref{eq:L4}--\eqref{eq:L5} give the first bound, since $t^2\omega^2\lesssim D_G$ by \eqref{eq:L3}. For the second, expand the difference of squared norms and use \eqref{eq:L4}--\eqref{eq:L5} again. For the third, interchange the two sums in the convexity bound. The terms in $\|q_e\|^2$ cancel, leaving
\[
\frac{\mathcal C_{\rm round}}{s^2t^2}\ge
2\sum_i a_i\tau_i\langle q_e,q_i-q_e\rangle
-\sum_i a_i^2\|q_i-q_e\|^2\ge -K \omega^2 .
\]
The last inequality uses $\sum a_i^2\|q_i-q_e\|^2\le(\sum a_i\|q_i-q_e\|)^2$. This proves \eqref{eq:L6}.

Suppose the prefix preceding this round has mass $\ell$ and ends at $z$. Write $\mathcal C_\ell$ for its credit. Expanding \eqref{eq:L1} gives
\[
\mathcal C_{\ell+s}-\mathcal C_\ell=\ell(\ell-1)D_G+2(\ell-1)(f(z)-f(y)-sG_y)
+\mathcal C_{\rm round}+\sum_i h_i(G_{x_i}-G_y).
\]
The positive term is quadratic in the preceding mass $\ell$.
By~\eqref{eq:L6}, we can make the losses smaller by limiting the
ratio $s/\ell$. Fix $0<\delta<1/4$ so that $2\delta^2\le\mu_0$ from
Section~\ref{sec:resetround} and $K_2(2\delta+\delta^2)\le1/4$.
Then whenever $\ell\ge2$ and $s\le\delta \ell$,
\[
\mathcal C_{\ell+s}-\mathcal C_\ell\ge \tfrac14 \ell^2 D_G.               \tag{L7}\label{eq:L7}
\]
Indeed $\ell(\ell-1)\ge \ell^2/2$ and the losses total at most $K_2[2(\ell-1)s+s^2+s]D_G$.

A single ordinary step $0<h\le1$ from $z$ to $y$ obeys
\[
\mathcal C_{\ell+h}-\mathcal C_\ell\ge \ell(\ell+h-1)(G_z-G_y)\ge0.            \tag{L8}\label{eq:L8}
\]
Indeed, smooth convex interpolation gives
\[
 f(z)-f(y)\ge h\langle \nabla f(y),\nabla f(z)\rangle+\tfrac12\|\nabla f(y)-\nabla f(z)\|^2
 \ge \tfrac h2(G_z+G_y).
\]
Insert this bound in \eqref{eq:L1}. Averaging the Hessian along the step gives $G_y\le G_z$. The interpolation inequality follows by applying a unit gradient step to $f(\cdot)-\langle\nabla f(y),\cdot\rangle$ at $z$ and using that $y$ minimizes this function.

\needspace{5\baselineskip}\subsection{Constructing the reset list}

No rounds are needed for $1\le m\le2$.
For $m=1$ use the empty list. For $1<m\le2$ use a single step of size $m-1$. For $m>2$ start with a unit step, reaching mass two. Let $J$ be the
number of rounds, $\rho$ the mass ratio and $\ell_j$ the mass after $j$ rounds.
Set
\[
J=\left\lceil\frac{\log(m/2)}{\log(1+\delta)}\right\rceil,
\qquad \rho=(m/2)^{1/J},\qquad \ell_j=2\rho^j\quad(0\le j\le J).
\]
Append rounds whose stepsizes sum to $s_j=\ell_{j+1}-\ell_j$ for $0\le j<J$. Thus $s_j\le\delta \ell_j$ and the final mass is $m$. If $J\ge2$ then $\rho\ge\sqrt{1+\delta}$, so $s_{J-1}$ is comparable to $m$ and $\sum_j(1+\sqrt{s_j})=O(\sqrt m)$. If $J=1$, both $s_0$ and the number of steps are bounded. For $m\ge4$ we always have $J\ge2$.

It remains to check that each new round starts with a sufficiently
small gradient for~\eqref{eq:L7} to apply. We obtain this bound
from the credit already accumulated. For a prefix of mass $\ell$
starting at $x$ and ending at $z$, smooth convex interpolation at any comparator $w$ yields
\[
\mathcal C_\ell+\ell(\ell-1)G_z+\|z-w+\ell \nabla f(w)\|^2
\le \|x-w+\nabla f(w)\|^2+\ell(\ell-1)G_w .                               \tag{L9}\label{eq:L9}
\]
In detail, expand the squared distances to $w$ in each update and use
$\langle \nabla f(x_i),x_i-w\rangle\ge f(x_i)-f(w)+\|\nabla f(x_i)-\nabla f(w)\|^2/2$.
Summing gives
\[
\|x-w\|^2-\|z-w\|^2
\ge \mathcal C_\ell+\ell(\ell-1)G_z+2(\ell-1)(f(z)-f(w))
+(\ell-1)G_w-2\langle x-z,\nabla f(w)\rangle.
\]
Now use $f(z)-f(w)\ge\langle \nabla f(w),z-w\rangle$ and complete squares. This proof applies even when the prefix ends inside a round, though we need nonnegative credit only at round boundaries.

In the connector case the first term on the right of \eqref{eq:L9} is $H^2G_w$. For a direct start use $w=x$ so it is $G_x$. In either case the right side is at most $2D^2$. At any boundary with $\mathcal C_\ell\ge0$ and $\ell\ge2$ it follows that
\[
\ell\|\nabla f(z)\|\le 2D,\qquad \|z-x\|\lesssim D.                \tag{L10}\label{eq:L10}
\]
At mass one, $\|\nabla f(x)\|\le D$ as well. For a connector this follows from $\nabla f(x)=(I-(1+H)\bar A)\nabla f(w)$, where $\bar A$ is the average Hessian on the segment from $w$ to $x$ and $0\preceq\bar A\preceq I$. The initial ordinary step preserves nonnegative credit by \eqref{eq:L8}. At the start of each subsequent round, \eqref{eq:L10} gives $s^2\|\nabla f(z)\|\le2\delta^2 \ell D\le2\delta^2\le\mu_0$ by our choice of $\delta$. Thus \eqref{eq:L7} preserves nonnegative credit by induction. Taking $\ell=m$ in \eqref{eq:L9} gives $\mathcal C+m^2G_y\lesssim D^2$ for $m\ge2$. For $1\le m<2$ use the same inequality and the contraction of the gradient norm in the ordinary step.

At the start of the final round of a reset list with $m\ge4$, $\ell\ge m/(1+\delta)$. Hence \eqref{eq:L7} shows
\[
\mathcal C+m^2G_y\ge c m^2G_z.                           \tag{L11}\label{eq:L11}
\]

\needspace{5\baselineskip}\subsection{Hessian times the final gradient}

We use the Hessian at the endpoint for every block in the final
round. This allows us to move the Hessian through all the block
polynomials and to bound each error using the block that follows it.

For $m\ge4$ the stepsizes in the final round sum to $s\asymp m$. Write $t=\|\nabla f(z)\|$ for its initial gradient norm and $A=\nabla^2 f(y)$ for the Hessian at its end, both in the original units. For a block from $a$ to $b$ with stepsizes summing to $u$, let $Q_u$ denote its polynomial. Then
\[
\nabla f(b)=Q_u(A)\nabla f(a)+r_u,\qquad \|r_u\|\lesssim u^2 t^2.
\]
By Appendix~\ref{sec:roundnonlinear} the bound holds with $\nabla^2 f(a)$ in place of $A$, since $\|\nabla f(a)\|\le2t$. The remaining stepsizes from $a$ to $y$ sum to at most $4u/3$, so $\|a-y\|\le8ut/3$. The product estimate of Appendix~\ref{sec:roundschedule} gives an operator Lipschitz constant of at most $u$ for $Q_u$ on this spectral interval. Replacing $\nabla^2 f(a)$ by $A$ therefore changes the estimate by at most $O(u^2t^2)$.

All $Q_u(A)$ commute with $A$ and have norm at most one. Moreover $\|A Q_u(A)\|\le1/(3u)$ by the Fej\'er bound. The first block has sum at least $3s/4$, so the contribution of the initial norm to $\|A\nabla f(y)\|$ is $O(t/s)$. Each error $r_u$, except the last, is followed by a block of sum $u'\ge u/5$. Its contribution after multiplication by $A$ is $O(ut^2)$. The last block is a single step $u=h\le1/4$ and $\|A\|\le1$, so this bound also holds there. Thus
\[
\|A\nabla f(y)\|\lesssim t/s+st^2\lesssim t/s
\lesssim \frac{\sqrt{\mathcal C+m^2G_y}}{m^2},
\]
using $s^2t\le\mu_0$ and \eqref{eq:L11}. For $1\le m<4$ the same conclusion follows from $\|A\|\le1$, $\mathcal C\ge0$ and the bounded mass.

\needspace{5\baselineskip}\subsection{The objective at every internal step}

By \eqref{eq:L10} and the round bound $\|\nabla f(x_i)\|\le2\|\nabla f(z)\|$, we have $\|x_i-x\|\lesssim D$ throughout the reset list. A round starting at mass $\ell$ has path length at most $2s\|\nabla f(z)\|\lesssim D$. At iterate $x_i$ the mass $r=1+\sum_{k<i}h_k$ satisfies $\ell\le r\le(1+\delta)\ell$ within a round, so $\|\nabla f(x_i)\|\lesssim D/r$. These estimates also cover the initial ordinary step.

Adding a separate cubic error for each round could introduce a
factor equal to the number of rounds. To obtain one error of
order $D^3$ for the whole list, use the quadratic Taylor model
$q$ of $f$ at $x$ for all rounds. Set $A_0=\nabla^2 f(x)$ and let $Y_0=x$, $Y_{i+1}=Y_i-h_i\nabla q(Y_i)$. Each prefix polynomial is nonexpansive on the spectrum of $A_0$, so $q(Y_i)\le q(x)$. On the null space of $A_0$, the model is affine and decreases by the sum of the stepsizes times the squared norm of the gradient component in that space.

The gradient remainders $b_i=\nabla f(x_i)-\nabla q(x_i)$ have norm $O(D^2)$ by Taylor's formula. On any one round their total variation is $O(D^2)$, because on its path $\|\nabla^2 f-A_0\|\lesssim D$ and the length is $O(D)$. For the position error $d_i=x_i-Y_i$,
\[
d_{i+1}=(I-h_iA_0)d_i-h_i b_i .                         \tag{L12}\label{eq:L12}
\]
We first bound the response to a constant forcing term on an
arbitrary subinterval. This lets us treat a changing forcing term
as a sum of increments, each acting on a suffix.

Consider a block of total stepsize $u$ and a subinterval of that block. In \eqref{eq:L12} the map from a constant forcing term to the final error on this subinterval, starting from zero, has norm at most $2u$.
To see this, fix an eigenvalue $\xi$ of $A_0$. In a tree or list of roots with stepsizes summing to $b$, every subinterval has scalar multiplier of modulus at most $\max(1,b\xi)$. This holds for a single step. Split a tree into its children or a list into its first root and the remaining roots. Let $s_1,s_2$ be the left and right stepsize sums. For a subinterval crossing the split, induction bounds the left suffix by $\max(1,s_1\xi)$ and the right prefix by $\max(1,s_2\xi)$. The right prefix is also bounded by $s_2/s_1$. Use $s_2/s_1$ if $s_1\xi\ge1$ and the inductive bound otherwise. This proves the claim.
For $u\xi\le1$ all factors lie in $[0,1]$ and their product lies between $1-u\xi$ and one. For $u\xi>1$ the claim bounds the absolute value of the product by $u\xi$. In either case, subtracting the product from one and dividing by $\xi$ gives a bound of $2u$ in absolute value, also at zero by continuity.

For a subinterval ending within a round, split the subinterval at block boundaries. After the first partial block, each remaining block or final prefix is nonexpansive. The response to a constant forcing term therefore has norm at most $2s$ per unit of forcing. Decompose the forcing sequence into its first value and successive increments, each acting on a suffix. By the variation bound, the error generated within the round is $O(sD^2)$. The incoming error is multiplied by a nonexpansive model prefix. Sum over the earlier rounds and use $s\le\delta \ell$ for the full current round, even at an intermediate iterate. This yields
\[
\|x_i-Y_i\|\lesssim rD^2.
\]
The initial ordinary step has zero model error. Since $rD\le mD\le1$, it follows that $\|Y_i-x\|\lesssim D$. Convexity at the actual point and Taylor's upper bound at the model point give
\[
f(x_i)\le f(Y_i)+\langle \nabla f(x_i),x_i-Y_i\rangle
\le q(Y_i)+O(D^3)+O((D/r)\,rD^2)
\le f(x)+O(D^3).
\]
Using one model for all rounds gives a single cubic error term in \eqref{eq:L2}.

To compare with the point $w$ before a connector, set $a=1+H$ and apply Taylor's formula at $w$ to obtain
\[
f(x_i)\le f(w)-aG_w+\tfrac12a^2\langle \nabla^2 f(w)\nabla f(w),\nabla f(w)\rangle+O(D^3).
\]
Here $a^3\|\nabla f(w)\|^3\le D^3$. The terminal estimate \eqref{eq:L2} for the preceding reset list bounds the Hessian term.

\needspace{11\baselineskip}\section{The cubic rule and its exponent}\label{sec:cubic}

Let \(\phi\) be the normalized objective, with \(0\preceq\nabla^2\phi\preceq I/16\),
\(\operatorname{Lip}(\nabla^2\phi)\le1/16\) and initial distance at most
one from a minimizer. For this Lipschitz Hessian class (\(p=3\)) we prove
\(\phi(x_N)-\min\phi=O((N+1)^{-20259/14009})\) at every iterate.

The rule splits a block into smaller calls, called children.
\citet[Section~4.3]{divilkovskiy2026adaptive} uses a price per observation
to score two possible continuations of a block and selects the one
with the higher score. \citet[Sections~6.1--6.4]{li2026choice}
allows a child to return less than the requested mass and uses gradients
to choose among four stopping points.

When our rule allows the mass to vary, the gradients and step counts
of the first two children determine whether to run a third.
At the bottom of the recursion we
combine a guarded call from Appendix~\ref{sec:guarded} with a
Fej\'er reset list from Appendix~\ref{sec:leaf}. We assign each call
an allowance for the number of steps and compare any excess with
its credit, which may have either sign.

The first three subsections specify the rule. The next three prove
that this comparison passes from the children to the parent.
We then verify it at the bottom of the recursion, bound the gap
inside a block and sum the step counts over blocks.

\subsection{Accounting for a call}
For any point \(x\), set \(G_x=\norm{\nabla\phi(x)}^2\),
\(z_x=x-\nabla\phi(x)\) and \(\pi_x=\phi(x)-G_x/2\).
A call starts at \(X\), takes internal steps of sizes \(h_i\) from
points \(x_i\), and ends at its last query \(y\). Its mass is
\(m=1+\sum_i h_i\), including one reserved unit. When joining two
children with offset \(h\ge0\), the rule uses the reserved unit
of the first child in a single step of size \(1+h\) from \(y\)
to \(z_y-h\nabla\phi(y)\). Only the last child passes its reserved unit
to the parent. As in Appendices~\ref{sec:guarded} and~\ref{sec:leaf},
the credit is
\[
 \mathcal C=\sum_i h_i\bigl(2(\phi(x_i)-\phi(y))+(1-h_i)G_{x_i}\bigr)
               -m(m-1)G_y .
\]
Applying a unit gradient step to the difference between \(\phi\) and its
tangent at \(u\) gives \(\pi_v\ge \pi_u+\ip{\nabla\phi(u)}{z_v-z_u}\).
Summing the squared-distance identities, including the reserved unit, gives
\begin{equation}\label{eq:cubic-shift}
 \norm{X-z_v}^2-\norm{z_y-z_v}^2
 \ge 2m(\pi_y-\pi_v)+m^2G_y+\mathcal C .
\end{equation}
At \(v=X\), use \(\pi_X-\pi_y\le\norm{\nabla\phi(X)}\norm{z_X-z_y}\)
and complete the square to obtain the first inequality below.
Dropping \(\norm{z_y-z_X}^2\) gives the second.
\begin{equation}\label{eq:cubic-own}
 m^2G_y+\mathcal C\le(1+m^2)G_X,\qquad
 \phi(X)-\pi_y\ge \frac m2 G_y+\frac{m-1}{2m}G_X+\frac{\mathcal C}{2m}.
\end{equation}
Thus the objective at the last query exceeds its initial value
by at most \((-\mathcal C)_+/(2m)\). This allows negative credit
as long as its magnitude is controlled. The credit is used only
in the proof. The rule makes its decisions from gradients and step
counts.

\subsection{Parameters and stopping the recursion}
At the start \(X\) of an outer block, set \(t=\norm{\nabla\phi(X)}\).
Keep the current iterate fixed if \(t=0\). If \(t\) exceeds a fixed
small cutoff \(t_0\), take a unit step. For \(0<t\le t_0\), use the same small
constant \(\epsilon>0\) in every block. Let \(D\) be the displacement scale and \(M\) the outer mass.
To compare work with credit, we multiply the work by a positive
weight called its price. The initial price \(\zeta_0\) depends on
the starting norm through the following relations
\[
 D=t^{1/3},\quad M=t^{-2/3},\quad
 q=\frac{1753}{2500},\quad \theta=\frac{2q-1}{5},\quad
 \zeta_0^{1+\theta}M^q=\epsilon t .
\]
Thus \(D=Mt\). The rule runs a call of exact mass \(M\) at price
\(\zeta_0\) and then takes its reserved unit step.
Use the fixed coefficients $s=0.997706$, $r=0.525925$ and $\eta=10^{-8}$
in the work allowance and split formulas below. The admissible interval
for the ratio of actual to nominal mass is $\mathcal I=[0.965706,1.0001]$.
All terminating decimals here are exact.

A call has nominal mass \(n\) and price \(\zeta>0\). An exact call
has actual mass \(m=n\). A variable call can have any \(m/n\in\mathcal I\)
allowed by the rule. Let \(W\) be the number of steps, including
the reserved unit, divided by a fixed large constant \(K\). We specify
a provisional counting convention below. The work allowance \(P\)
depends on the actual mass. Let \(e\) be the weighted allowance. Each call reports the ratio
\(m/n\) and the weighted excess work \(L\). These quantities satisfy
\begin{equation}\label{eq:cubic-report}
 P=\begin{cases}
     m^q\zeta^\theta &\text{exact},\\
     s m^q\zeta^\theta &\text{variable},
   \end{cases}
 \qquad e=\zeta P,\qquad L=\zeta(W-P).
\end{equation}
A positive \(L\) means that the call exceeded its allowance.
Our goal is to prove \(\mathcal C\ge L\) for every completed call.
Then a call with negative credit must have used less than its
allowance, and the saving bounds the possible increase in the
objective in~\eqref{eq:cubic-own}.

Write \(W_i\) for the work of child \(i\). A connector uses a
reserved unit, so \(W=\sum_i W_i\) at each split.

\paragraph{First crossing.}
Stop splitting at the first call on a branch with \(\zeta n^{5/2}\le1\).
We call the set of such calls the frontier. A call there has mass
\(F=n\). It combines a guarded call with a reset list. The first
part controls the work, and the second controls the effect of
curvature on a subsequent connector. For a fixed \(0<\delta_0\le1\),
reserve the following mass for a reset list,
\[
 S_F=\delta_0 D^{-1}\sqrt{M/F}.
\]
Run the guarded call of Appendix~\ref{sec:guarded} for \(p=3\)
at mass \(F-S_F\). At each internal mass \(l\) use the thresholds
\[
 a_l=F^{-5/2}l^{-1/2},\qquad b_l=t(l/F)^{1/6}.
\]
Take the reserved unit step from the final query \(w\) to \(z_w\).
If
\(S_F(1+S_F)\norm{\nabla\phi(w)}\le1\), start the Fej\'er reset list of
Appendix~\ref{sec:leaf} directly at \(z_w\) with mass \(S_F\).
If the test fails, take unit steps and a final fractional step if needed
so that the stepsizes sum to \(S_F-1\). In both cases reserve one final
unit. The test is the condition for~\eqref{eq:L2} after a
connector, with \(m=S_F\) and \(H=0\). In \(W\) use the step
count of the intended reset list on both branches. This count
depends only on \(S_F\) and requires no oracle call. The outer counters
in Appendix~\ref{app:transfer} always count actual updates.
The provisional count lets us analyze the two branches together.
We will show that for small enough \(t_0\) we have \(4\le S_F<F-1\)
and the test always passes. Then the provisional and actual counts
agree.

\subsection{Splits above the frontier}
An exact request fixes the total mass in advance. A variable
request leaves room to decide after the second child whether
to stop or to add a third child. Both choices must return a mass
in the prescribed interval relative to the requested mass.

We express child masses and connector offsets as fractions of the
parent's nominal mass \(n\). In the variable split, \(nA,nB,nC\)
are the actual masses of the first, second and optional third children.
For a fraction \(u\), the offset in the comparison is \(nu\) and the
stepsize is \(1+nu\).
Assign each child \(i\) a multiplier \(\nu_i\) and price
\(\zeta_i=\zeta/\nu_i\). Denote its reported mass ratio and
weighted excess work by \(\rho_i\) and \(L_i\). The first child starts at the parent's initial point
with \(\nu_1=1\). At the last query \(y_i\) of child \(i\), write
\(G_i=G_{y_i}\), \(z_i=z_{y_i}\) and \(\pi_i=\pi_{y_i}\).

\paragraph{Exact request.}
Run a variable child of nominal mass \(0.61221n\). From its reported
mass ratio \(\rho_1\) compute
\[
 A=0.61221\rho_1,\qquad d=\frac{1-A}{1+A}+\eta,\qquad u=1-A-d .
\]
Take a step of size \(1+nu\), then run an exact child of mass
\(nd\) with \(\nu_2=d^{-2}\). The parent has mass \(n\).

\paragraph{Variable request.}
Run a variable child of nominal mass \(0.60733n\). From its reported
mass ratio \(\rho_1\) compute
\[
 A=0.60733\rho_1,\qquad u=\frac{A(1-A)}{1+A},\qquad b=0.973848-A-u,\qquad
 \nu_2=(A/u)^2-\eta .
\]
Take a step of size \(1+nu\), then run a variable child of
nominal mass \(nb\). Its reported ratio \(\rho_2\) gives the fraction
\(J\) used after two children and the fraction \(T\) needed if we
add the third child. Compute
\begin{align*}
 B&=b\rho_2,\quad J=A+u+B,\quad
 \lambda=(A/u)^2-\frac{\eta B^2}{B^2-u^2},\quad V=(\lambda-1)/2,\\
 T&=A+2u+(A+u)/V,\qquad
 C=\frac{T(T-J)}{T+rJ},\qquad v=T-J-C,\\
 \omega&=\frac{2V(B+u)(T-J)}{(1-r^2)J^2-\eta(T^2-r^2J^2)},\qquad
 \alpha=\frac{A+u}{B},\qquad d_2=\frac{\eta u^2 B^2}{B^2-u^2}.
\end{align*}
The parent can stop at
mass \(nJ\) or continue to mass \(nT\).
The optional third child would have exact mass \(nC\)
and multiplier \(\nu_3=(T/C)^2\).
Let \(P_J,P_T\) be the parent's allowances in \eqref{eq:cubic-report}
for these two choices. Write \(P_i\) for the children's allowances.
The exact mass of the optional third child determines \(P_3\) in
advance. This is why the decision can include the allowance for
that child before taking any of its steps. Using the second child's report \(L_2\), compute the common
term \(H\) and the scores \(\Psi_0\) for stopping and \(\Psi_1\) for continuing.
\begin{align*}
 H={}&n^2\bigl[(A^2-(1+\alpha)u^2)G_1+
      ((1+\alpha)B^2-J^2)G_2-d_2(G_1-G_2)\bigr]\\
     &+\alpha\norm{z_1-z_2}^2+(1+\alpha-\lambda)L_2,\\
 \Psi_0={}&H+\zeta(P_J-P_1-P_2),\\
 \Psi_1={}&-\frac{1-\omega}{\omega}H+\zeta(P_T-P_1-P_2-P_3).
\end{align*}
Both scores use only data available at the end of the second child.
The terms in \(H\) cancel in the weighted mean with weights
\(1-\omega\) and \(\omega\). We will prove that this mean is positive,
so choosing the larger score guarantees a positive margin.
If \(\Psi_0\ge\Psi_1\), finish this call at \(y_2\). Otherwise take a step of
size \(1+nv\) from \(y_2\) and run the third child with the specified
mass and multiplier.

\subsection{The scalar inequalities and their certificate}\label{sec:certificate}
The certificate verifies inequalities involving only the split
parameters and the reported mass ratios. We use the bounds on
the fractions to prove that the recursion terminates and the
margins to compare the work allowances. The inequalities for
the actual iterates will follow separately from convexity.

For the exact request define \(k=(1+A)/(d-u)\) and
\(d_2^{\rm ex}=\eta(1+A)(1-d)/(d-u)\). In the variable rule put
\[
 Z=V/\omega,\qquad U=\tfrac12\bigl((1-\eta)(T/C)^2-1\bigr),\qquad
 d_3=\eta T^2.
\]
The following bounds hold for all reported mass ratios \(\rho_1,\rho_2\in\mathcal I\).
\begin{itemize}
\item In the exact rule \(0<u<\min(A,d)\), \(k>1\), and
\(d_2^{\rm ex}>10^{-11}\). In the variable rule \(J,T\in\mathcal I\),
\(0<u<\min(A,B)\), \(0<v<\min(B,C)\), and \(d_2,d_3>10^{-11}\).
\item All nominal child fractions and all ratios of actual child to
actual parent mass lie in \((.01,.7)\). Each multiplier \(\nu_i\)
with \(i>1\) lies in \((1,10^4)\). In the variable rule \(0<\omega<1\),
\(0<Z<U\), \((1-\omega)\alpha<V\), and
\[
 1<1+\alpha<\min\left(\lambda,\,
                 1+\frac{2V-(1-\omega)\alpha}{\omega}\right).
\]
\item The margins in the respective rules satisfy
\begin{align}
 1-sA^q-d^{q+2\theta}&>8\cdot10^{-6},
     \label{eq:cubic-fixed-margin}\\
 (1-\omega)(J/T)^q+\omega-(A/T)^q
 -(B/T)^q\nu_2^{-\theta}-\frac{\omega}{s}(C/T)^{q+2\theta}
 &>8\cdot10^{-6}.\label{eq:cubic-mean-margin}
\end{align}
\end{itemize}

To verify the scalar inequalities, run \texttt{python3 anc/cubic.py}
with assertions enabled. In the script, \texttt{x}, \texttt{y}, \texttt{H}
and \texttt{pi} denote $\rho_1$, $\rho_2$, $T$ and $\omega$, respectively.
The script uses the Python standard library and verifies the bounds for the entire range \(\eta\in[10^{-9},10^{-7}]\)
by outward rounding on \(10^{-20}\mathbb Z\). For a rational exponent \(b>0\) and \(0<x\le1\) bound \(x^b\) from below
by rounding the exponent up to a multiple of \(2^{-30}\), and from
above by rounding it down. Multiply the successive square roots
selected by the exponent bits, rounding every operation outwards.
Enclose derivatives using \(b x^b/x\) with the original rational \(b\).
For tight enclosures use
\[
 J=0.973848+b(\rho_2-1),\qquad V_0=((A/u)^2-1)/2,\qquad
 T=1+(A+u)(V_0-V)/(V_0 V),
\]
forming \(V_0-V=\eta B^2/(2(B^2-u^2))\) directly.
For either left side \(Q\) of the margin inequalities use this recursion.
\begin{enumerate}
\item Start at depth zero with box \(\mathcal I\) or \(\mathcal I^2\). Enclose all
parameters and the partial derivatives of \(Q\) on the box by the
product and quotient rules.
\item Let \(c\) be the grid midpoint rounded down in each coordinate,
and \(w_i\) the larger distance from \(c_i\) to the two endpoints.
Accept if all the stated parameter bounds are verified and
\(\inf Q(c)-\sum_i w_i\sup|\partial_i Q|>8\cdot10^{-6}\),
using interval enclosures also at \(c\).
\item If any check is inconclusive, bisect at the grid midpoint,
alternating coordinates by depth, and verify both closed halves.
Fail if still inconclusive at depth 30.
\end{enumerate}
The mean value bound proves the margin on each accepted box.
The exact and variable rules require 18 and 2,734 accepted boxes
at maximum depths 6 and 18, respectively. The bounds on the child
fractions ensure termination. Induction from the frontier, where the
mass ratio is one, then proves that every reported ratio is admissible.

\subsection{Credit comparisons for the two choices}
We first relate the credit of a child to the change in squared
gradient norm across that child and its incoming connector.
We then use this estimate to compare the parent's credit with
the credits of its children.
In this calculation, \(h\) denotes the actual offset, for example
\(h=nu\) at the first connector. For child \(j\) let \(X_j,m_j,\mathcal C_j\)
be its starting point, actual mass and credit. Define
\begin{align*}
 \mathcal D_{ji}&=\norm{X_j-z_i}^2-\norm{z_j-z_i}^2
                   +2m_j(\pi_i-\pi_j)-m_j^2G_j,\\
 \mathcal R_{ji}&=\mathcal D_{ji}-\mathcal C_j,\qquad
 \mathcal H_{ij}=\pi_j-\pi_i+\ip{\nabla\phi(y_i)}{z_i-z_j}.
\end{align*}
Both \(\mathcal R_{ji}\) and \(\mathcal H_{ij}\) are nonnegative by
\eqref{eq:cubic-shift} and the shifted support inequality. When \(X_j=z_i-h\nabla\phi(y_i)\)
with \(0\le h<m_j\), put \(l=\norm{z_i-z_j}\) and \(P'=\pi_i-\pi_j\).
Applying \eqref{eq:cubic-shift} at both endpoints yields
\[
 \mathcal C_j+m_j^2G_j
 \le h^2 G_i+\min\{2m_j P'-l^2,\ l^2-2hP'\}.
\]
Averaging and using \(P'\le l\sqrt{G_i}\) for
\(l\le(m_j+h)\sqrt{G_i}\) gives \(\mathcal C_j+m_j^2G_j\le m_j^2G_i\).
For larger \(l\) the first term alone suffices by monotonicity of
\(2m_jl\sqrt{G_i}-l^2\) there. Thus for consecutive children
\begin{equation}\label{eq:cubic-drop}
 \Delta_j=G_{j-1}-G_j\ge\mathcal C_j/m_j^2 .
\end{equation}

Suppose a prefix of mass \(a'\) ends at \(y_i\). Appending child \(j\)
of mass \(b'\) across offset \(h\) adds its own credit and the cross term
\[
 \mathcal W(a',h,b')=2(a'+h)(\pi_i-\pi_j)+(a'^2-h^2)G_i+
       [b'^2-(a'+h+b')^2]G_j .
\]
In the exact rule insert \(a'=nA,h=nu,b'=nd\). The preceding averaged
inequality bounds \(\pi_i-\pi_j\) from below by
\((\mathcal C_j+b'^2G_j-h^2G_i)/(b'-h)\). Consequently
\[
 \mathcal C\ge\mathcal C_1+k\mathcal C_2+n^2d_2^{\rm ex}\Delta_2,
 \quad d_2^{\rm ex}=1-kd^2=A^2-ku^2 .
\]

In the variable rule write
\(W_0=\mathcal W(nA,nu,nB)\) and \(W_1=\mathcal W(nJ,nv,nC)\).
Stopping adds only \(W_0\), while continuing adds \(W_0+W_1\).
To obtain the two bounds with the same weights as the scores, we
first expand their weighted mean on the branch that takes the
third child.
\begin{align}
 W_0+\omega W_1={}&V(\mathcal D_{21}+\mathcal D_{23}+2nu\mathcal H_{13})
       +\omega Z(\mathcal D_{31}+2nv\mathcal H_{21})\notag\\
    &+\omega(U-Z)\mathcal D_{32}
       +\omega U(\mathcal D_{33}+2nv\mathcal H_{23})\notag\\
    &+n^2(d_2\Delta_2+\omega d_3\Delta_3).
    \label{eq:cubic-weighted}
\end{align}
To check it, substitute \(X_2=z_1-nu\nabla\phi(y_1),\ X_3=z_2-nv\nabla\phi(y_2)\).
The inner products cancel and \(V=\omega Z\) cancels the squared distances.
The coefficients of \(\pi_1,\pi_3\), divided by \(2n\), reduce to
\[
 V(B-u+C+v)=A+u,\qquad
 V(B+u)-\omega U(C-v)=-\omega(J+v).
\]
The first follows from \(T=A+2u+(A+u)/V\), the second by inserting
\(C,v,\omega,U\). The coefficients of the three shifted values sum to zero. The first
two lines of \eqref{eq:cubic-weighted} give squared-gradient coefficients
\(2Vu^2,-2VB^2+2\omega Uv^2,-2\omega UC^2\) in units of \(n^2\).
The last line supplies the difference since
\(A^2-(1+2V)u^2=d_2\) and \(T^2-(1+2U)C^2=d_3\).
For the middle coefficient, the same identities give
\[
 (B+u)\big[(1+2V)(B-u)-(A+J)\big]+2V(B+u)(T-J)=0.
\]
Retaining \(V\mathcal R_{21}\) and dropping the other nonnegative
remainders gives
\[
 W_0+\omega W_1\ge 2V\mathcal C_2+2\omega U\mathcal C_3+
       n^2(d_2\Delta_2+\omega d_3\Delta_3)+V\mathcal R_{21}.
\]
Let \(\Phi=H-(1+\alpha-\lambda)L_2\). Directly from
\(\mathcal D_{21}\) one also has
\[
 W_0=\alpha\mathcal C_2+n^2d_2\Delta_2+\Phi+\alpha\mathcal R_{21}.
\]
If the rule stops, drop the last term. If it continues, subtract
\(1-\omega\) times this equality from the preceding lower bound and divide
by \(\omega\). The remaining coefficient of \(\mathcal R_{21}\) is
nonnegative since \(V\ge(1-\omega)\alpha\).

\subsection{Propagation with signed credit}
The preceding comparisons concern credit. To turn them into a
bound on work we need to match the coefficients of the child
credits with the multipliers used to set their prices.

Collect the coefficients of child credits and gradient drops as
\(b_i\) and \(D_i\), respectively. Let \(\Phi_*\) be the remaining term.
The three cases above give
\begin{equation}\label{eq:cubic-join}
 \mathcal C\ge\sum_i b_i\mathcal C_i+\Phi_*+
                      \sum_{i>1}D_i\Delta_i,\qquad
 \widehat b_i=b_i+D_i/m_i^2 .
\end{equation}
In all cases \(b_1=1,D_1=0\). For the exact rule use
\(b_2=k,\ D_2=n^2d_2^{\rm ex},\ \Phi_*=0\).
For a variable rule use \(D_i=n^2d_i\) for \(i>1\) and
\[
\begin{array}{c|ccc}
 &b_2&b_3&\Phi_*\\ \hline
 \text{stop} &1+\alpha&\text{absent}&\Phi\\
 \text{continue}&1+(2V-(1-\omega)\alpha)/\omega&1+2U&-(1-\omega)\Phi/\omega
\end{array}
\]
Use subscripts \(0,1\) for stopping and continuing, respectively.
We have \(\widehat b_i=\nu_i\) except at the second child of a
variable call, where
\[
 (1-\omega)\widehat b_{2,0}+\omega\widehat b_{2,1}
 =\lambda+d_2/B^2=\nu_2 .
\]
Thus the rule can fix \(\nu_2\) before running the second child.
In all three cases the chosen score satisfies
\[
 \Psi=\Phi_*+\sum_i(\widehat b_i-\nu_i)L_i+
                     \zeta\bigl(P-\textstyle\sum_i P_i\bigr)\ge0 .
\]
For an exact call divide by \(n^q\zeta^{1+\theta}\) and use
\eqref{eq:cubic-fixed-margin}. In a variable call the displayed
expression gives precisely \(\Psi_0,\Psi_1\) on the two paths.
Divide \((1-\omega)\Psi_0+\omega\Psi_1\) by \(s(nT)^q\zeta^{1+\theta}\)
to obtain the left side of \eqref{eq:cubic-mean-margin}. The larger
score is at least the positive weighted mean of the two scores.

We compare the credit \(\mathcal C\) with the weighted excess work
\(L=\zeta(W-P)\). Define \(R=\mathcal C-L\) and \(E=\mathcal C+e=R+\zeta W\).
Proving \(R\ge0\) will bound the work by \(E/\zeta\).
Subtracting \(L\) in \eqref{eq:cubic-join}, using
\(\zeta W=\sum_i\nu_i\zeta_iW_i\), and dropping \(\Psi\) gives
\begin{equation}\label{eq:cubic-residual}
 R\ge\sum_i\widehat b_i R_i+
         \sum_{i>1}D_i(\Delta_i-\mathcal C_i/m_i^2).
\end{equation}
By \eqref{eq:cubic-drop} this propagates \(R\ge0\) from the frontier.
Add back \(\zeta W\). Both terms \(R_i\) and \(\zeta_iW_i\) in \(E_i\)
are nonnegative, so we can bound both coefficients below by their minimum.
This gives
\begin{align}
 E&\ge\sum_i\bigl(\min(\widehat b_i,\nu_i)-D_i/m_i^2\bigr)E_i
           +\sum_{i>1}D_i(\Delta_i+e_i/m_i^2)\notag\\
  &\ge\sum_i E_i+c m^2\sum_{i>1}(\Delta_i)_+ .
  \label{eq:cubic-energy}
\end{align}
Indeed, the coefficients of \(E_i\) are at least one, since
\(\min(b_{2,0},b_{2,1},\lambda)>1\) in the variable case.
By \eqref{eq:cubic-drop} and \(E_i\ge0\), each
\(\Delta_i+e_i/m_i^2\) is at least \((\Delta_i)_+\).
Each \(D_i\) with \(i>1\) exceeds \(10^{-11}n^2\).
This argument allows either sign of \(\mathcal C_i\).
The last child, indexed by \(j\), also satisfies
\(\widehat b_j\ge m/m_j\). For stopping this follows from
\(1+\alpha=J/B\). In the other two cases \(\widehat b_j=(m/m_j)^2\).

\subsection{Initialization and actual work}
Set
\[
 \xi=\frac{1+2q/3}{2+q}=\frac{11006}{20259},\qquad
 \zeta_0=\epsilon^{1/(1+\theta)}t^{5\xi/2}.
\]
Thus \(\zeta_0 M^{5/2}\to\infty\) as \(t\to0\).
At the first crossing, the nominal mass fractions and price multipliers
are bounded away from zero and infinity. Let \(\zeta_F\) be the price
of the frontier call. Since prices cannot increase,
\[
 \zeta_F F^{5/2}\asymp1,\qquad
 F\gtrsim t^{-\xi},\qquad
 S_F/F=\delta_0 t^{-2/3}F^{-3/2}=o(1).
\]
The constants may depend on the fixed parameters of the rule.
The estimates so far use only the recursion parameters. In particular
\(S_F\ge\delta_0 D^{-1}\), \(l^3a_l\le1\) and
\(b_l/a_l=t F^{7/3}l^{2/3}\gtrsim l^{2/3}\), as needed for the guard.

Let \(w,y\) be the final queries of the guarded call and the reset,
respectively. Write \(\mathcal C_g,\mathcal C_s\) for their credits.
Both credits are nonnegative. For the reset list this follows from
the test and \(\norm{\nabla\phi(z_w)}\le\norm{\nabla\phi(w)}\).
For the alternative list of ordinary steps it follows from \eqref{eq:L8}.
Let \(\mathcal C_F\) be the credit of the full frontier call.
The averaged comparison for two children at offset zero gives
\begin{align*}
 \mathcal C_F&\ge\mathcal C_g+(2F/S_F-1)\mathcal C_s+
                         (F-S_F)^2(G_w-G_y),\\
 G_w-G_y&\ge\mathcal C_s/S_F^2,\qquad
 \mathcal C_F\ge (F/S_F)^2\mathcal C_s .
\end{align*}
For the frontier call, write \(W_F,P_F\) for the work and allowance,
\(e_F=\zeta_F P_F\) and \(R_F=\mathcal C_F-\zeta_F(W_F-P_F)\).
The guarded work bound and the intended reset cost give
\(K W_F\lesssim\sqrt F+F^{5/2}\mathcal C_F\). Since
\(P_F\asymp F^{q-5\theta/2}=\sqrt F\), a fixed sufficiently large
\(K\) ensures
\[
 \zeta_F W_F\le(\mathcal C_F+e_F)/2,\qquad
 R_F\ge(\mathcal C_F+e_F)/2 .
\]
This starts the inductions for \(R\) and \(E\) using the provisional
count. Both conclusions hold whether or not the reset test passes.
We can therefore use them to check the test along the actual path.

\subsection{Bounds at every iterate, including the endpoints of connectors}
Write \(G_{\rm end}\) and \(\pi_{\rm end}\) for the squared gradient norm
and shifted value at the last query of the root call, before its reserved
unit step. Denote the root's value of \(E\) by \(E_{\rm root}\).
By \eqref{eq:cubic-own},
\[
 M^2G_{\rm end}+E_{\rm root}\le(1+M^2)t^2+\epsilon t\lesssim D^2 .
\]
To control an intermediate iterate, we need an estimate along the
path from the root to that iterate. This estimate serves twice.
It bounds the gradient before a reset, and it controls the total
increase in the objective from connectors.

On a path to any iterate, include the chosen child and all earlier
siblings at each visited split. With \(l\) the actual parent mass,
one has
\begin{equation}\label{eq:cubic-path}
 \sum_{\rm path} l^2\sum_{i\ {\rm included}} G_i\lesssim D^2 .
\end{equation}
Let \(G_{\rm parent}\) denote the squared gradient norm at the parent's
last query. Then \(G_i=G_{\rm parent}+\sum_{j>i}\Delta_j\). Bound each
drop by its positive part. A drop may appear several times along the path. The sum
of the squared masses multiplying it is bounded by a constant times
the squared parent mass. Indeed, above the frontier each child
receives less than \(.7\) of the parent mass. The masses of guarded
children also decrease geometrically, and only the zero-offset join
can contribute an exceptional edge. Each node has a bounded number
of children. The sum of
the mass-weighted drops is bounded by a constant times the root energy.
Above the frontier telescope \eqref{eq:cubic-energy}. At the frontier,
\(F-S_F\ge F/2\) for small enough \(t_0\), so the zero-offset inequality
gives
\[
 E_F\ge\mathcal C_F\ge\mathcal C_g+\mathcal C_s+
                  \tfrac14 F^2(G_w-G_y).
\]
Below it, telescope \eqref{eq:guard-join} using the nonnegative credits.
The same argument covers the last query of the left child before
each middle portion on the path.

\medskip\noindent\textbf{Validity of the reset test.}
At the last query \(w\) of a guarded call just before a reset,
the path estimate gives
\(\norm{\nabla\phi(w)}\lesssim D/F\). Hence
\[
 S_F(1+S_F)\norm{\nabla\phi(w)}\lesssim\delta_0^2D^{-1}M/F^2
  \lesssim t^{2\xi-1},\qquad 2\xi-1=1753/20259>0 .
\]
For a small enough cutoff the test always passes, and \(KW\)
counts the actual steps. In a reset, \(S_F D/F\lesssim D\), so
Appendix~\ref{sec:leaf} bounds the displacement from the start of
the reset by \(O(D)\) and the increase in the objective by \(O(D^3)\).

\medskip\noindent\textbf{Increase along connectors.}
Consider a connector above the frontier taken from the last query \(y\)
of a child of mass \(m\). Follow the last child at each split until
reaching the frontier call of mass \(F\). All these calls end at \(y\).
With subscripts denoting masses, \eqref{eq:cubic-residual}
and the last-child coefficients give
\[
 \mathcal C_F\le2R_F\le2(F/m)R_m\le2(F/m)E_m.
\]
The factor \(\sqrt{M/F}\) in the reset mass compensates for the
single power of \(F/m\) in this estimate. The terminal estimate
of Appendix~\ref{sec:leaf} now gives
\begin{align*}
 \norm{\nabla^2\phi(y)\nabla\phi(y)}^2
 &\lesssim S_F^{-2}(G_y+\mathcal C_s/S_F^2)
 \le S_F^{-2}(G_y+\mathcal C_F/F^2)\\
 &\le \delta_0^{-2}D^2(G_y+2E_m/m^2),
\end{align*}
using \(S_F^{-2}=\delta_0^{-2}D^2 F/M\) and \(m\le M\).
The connector has stepsize \(h=O(m)\). In Taylor's formula its linear
term is nonpositive, the quadratic term is \(O(D(m^2G_y+E_m))\)
and the remainder is \(O((m\norm{\nabla\phi(y)})^3)\).
The completed siblings along the path are disjoint subtrees, so
their energies sum to at most \(E_{\rm root}\).
Together with \eqref{eq:cubic-path}, this bounds the total objective
increase along these connectors by \(O(D^3)\).

\medskip\noindent\textbf{Remaining parts of the path.}
By \eqref{eq:cubic-own}, each completed sibling above the frontier can
increase the objective by at most \(e_i/(2m_i)\). Since prices and masses decrease,
\(e_i\le\epsilon t\). Along the path the reciprocal masses of these
siblings sum to \(O(t^\xi)\) by geometric contraction and the frontier
lower bound. Inside the active guarded subtree, further increases can
occur only in the middle portions. Let \(g_{\rm left}\) denote the
gradient at the last query of the left child preceding each such portion
of a call of mass \(l\). The bounds of Appendix~\ref{sec:guarded} sum to
\[
 O\left(\sum_l b_l+\sum_l(l\norm{g_{\rm left}})^3\right)
 =O(t+D^3)
\]
by geometric shrinkage and \eqref{eq:cubic-path}. This proves
\(\phi(x_i)\le\phi(X)+O(t)\) at every iterate \(x_i\) of the block.
If the rule reaches a zero gradient, the same estimates hold by
formally completing the remaining calls with zero displacements.

\subsection{Outer progress and counting}
We first count blocks whose starting gradient norms lie in the
same dyadic interval. Their costs can differ, so we next sum
the root energies over this interval and use the prices to convert
that sum into a count of steps.

Consider a recursive block from \(X\) to \(X'\), with gradient norms
\(t=\norm{\nabla\phi(X)}\), \(t'=\norm{\nabla\phi(X')}\) and mass \(M=t^{-2/3}\).
Use the potential \(\phi(X)-\min\phi+\norm{\nabla\phi(X)}\).
The reserved unit step and \eqref{eq:cubic-own} give
\begin{align*}
 M^2(t')^2+E_{\rm root}&\le(1+M^2)t^2+\epsilon t,\\
 \phi(X)-\phi(X')&\ge M(t')^2/2-\epsilon t/(2M),\\
 (t'-t)_+&\le (t+\epsilon)t^{4/3}/2 .
\end{align*}
For \(t'\ge t/2\) the objective decreases by at least
\(t^{4/3}/8-\epsilon t^{5/3}/2\) before accounting for any increase in
the gradient norm. For \(t'<t/2\) the gradient norm decreases by more than \(t/2\).
Thus for small enough \(\epsilon\) and \(t_0\) the potential decreases
by at least \(c t^{4/3}\). For \(t>t_0\) a unit step decreases the
potential by at least \(t^2/2\) and contracts the gradient norm.
Only a bounded number of such steps can occur.

As long as outer blocks start within distance two of the minimizer,
convexity bounds the potential at a block start by \(3t\). For each dyadic \(b>0\), the band
\(b\le t<2b\) therefore contains \(O(b^{-1/3})\) recursive starts,
including the block that could first leave this ball at its endpoint.
Take \(v\) to be the minimizer in \eqref{eq:cubic-shift} and use
\(\pi_{\rm end}\ge\min\phi\). In each recursive block the squared distance
to the minimizer increases by at most \(\epsilon t\) between block
boundaries. A unit step cannot increase it. Summing over bands gives at most
\(C\epsilon\sum_b b^{2/3}<1\) for small \(\epsilon\), so no block can
end outside the ball. The constant \(C\) can be chosen uniformly for
sufficiently small \(\epsilon\) and \(t_0\).

To bound the energy for one band, cap the squared norm at the
upper edge of that band. This avoids counting any increase while
the norm is above the band. Telescope \(\min(t^2,4b^2)\) over all block starts. Above the band this
quantity cannot increase. In and below the band its decrease over a
recursive block is at least
\[
 E_{\rm root}/M^2-(t^2+\epsilon t)/M^2
 \ge E_{\rm root}/M^2-O(t^{7/3}).
\]
The errors for \(t<2b\) sum to \(O(b^2)\) by the band counts. Hence
\(\sum_{b\le t<2b}E_{\rm root}=O(b^{2/3})\).
For these blocks \(\zeta_0\asymp b^{5\xi/2}\) with \(\xi=11006/20259\).
Since \(E_{\rm root}\ge\zeta_0 W\), their total step count, including
the final steps, is
\[
 O(b^{2/3-5\xi/2})=O(b^{-14009/20259}).
\]
At the current iterate \(x_N\), let \(b_0\) be the smallest gradient
norm at a block start so far. Before stationarity, summing over dyadic
bands from \(b_0\) upward gives \(N+1\lesssim b_0^{-14009/20259}\).
At the first start attaining this minimum the potential is at most \(3b_0\).
Its monotonicity at block starts and the bound within each block give
an objective gap of \(O(b_0)\) at \(x_N\). Thus
\[
 \phi(x_N)-\min\phi+\min_{0\le k\le N}\norm{\nabla\phi(x_k)}
 \lesssim (N+1)^{-20259/14009}.
\]
In particular, for a block with initial gradient norm \(t>0\), we have
\(t\le3b_0\). The objective gap stays \(O(t)\) throughout the block
and the cumulative number of steps through its end is \(O(t^{-14009/20259})\).
The gradient norms at block starts may vary nonmonotonically.

Fix the split, guard and Fej\'er parameters. Choose \(\epsilon\) small
enough for progress and confinement, then \(\delta_0\in(0,1]\) and
\(K\) large enough for the frontier bound. Finally reduce the gradient
cutoff as needed. All choices are independent of dimension and horizon.

\needspace{6\baselineskip}\section{Verification of the transfer conditions}\label{sec:verifyhigher}
Appendices~\ref{sec:guarded} and~\ref{sec:cubic} give the counts
and objective bounds for the two orders. To apply the same transfer
theorem to both, we collect these bounds and prove a displacement
estimate that covers every prefix, including the last step before
an interruption.

\subsection{Behavior at the start of a block}
We verify \eqref{trans:input} in the normalized setting of
Appendix~\ref{app:transfer}, with \(\min\phi=0\) and
\(0\preceq\nabla^2\phi\preceq I/16\).
Let \(u\) be the initial gradient norm, \(X\) the current block start,
\(t=\norm{\nabla\phi(X)}>0\) and \(n_{\rm end}\)
the cumulative step count through this block. For a Lipschitz
Hessian take \(\beta=14009/20259\) and for a Lipschitz third derivative
take \(\beta=5/8\). In both cases the outer bounds give
\[
 t\lesssim u,\qquad n_{\rm end}+1\lesssim t^{-\beta},
 \qquad \sup_{\text{block}}\phi\lesssim t.
\]
The potential \(\phi+\norm{\nabla\phi}\) decreases at block boundaries,
which stay within distance two of the minimizer. Let \(r\) be the smallest
gradient norm at any block start so far. At a start attaining this norm,
the potential is at most \(3r\). Thus \(t\le3r\), and summing over dyadic
bands gives \(O(r^{-\beta})\) steps through the end of the current block.

Every stepsize greater than two is immediately preceded by a
stepsize at most two in the same outer block. Inside a word, this
follows from the size-two nodes. In a Fej\'er block, each leaf with a
stepsize above two is the right leaf of a pair whose left step has
size at most \(2h\le1/2\).
Each connector above the cubic frontier follows a reset
ending with \(\operatorname{Steps}(2,h)\), \(h\le1/4\). A reset using
ordinary steps ends with a stepsize at most one.

\subsection{Displacement within an outer block}
Set \(D=t^{1/p}\). A unit step moves the iterate by at most \(D\).
A recursive block has mass \(M=t^{-1+1/p}\), so \(Mt=D\).
Write \(y_i\) for its iterates. We prove
\(V=\max_i\norm{y_i-X}\lesssim D\).
Decompose the path to a point attaining this maximum into completed
siblings, connectors, middle portions and a final unfinished leaf.
For each completed sibling we estimate the change in squared
distance in one comparison. This leaves only the steps outside
these siblings to be bounded individually.

Consider a completed sibling of mass \(a\) starting at \(Z\) with
last query \(w\). For \(v\in\{X,w\}\), write \(G_v=\norm{\nabla\phi(v)}^2\),
\(z_v=v-\nabla\phi(v)\) and \(\pi_v=\phi(v)-G_v/2\).
With \(h_i\) the stepsize at \(y_i\), the sibling's credit is
\[
 \mathcal C_a=\sum_{\rm internal}h_i\big[2(\phi(y_i)-\phi(w))+
      (1-h_i)\norm{\nabla\phi(y_i)}^2\big]-a(a-1)G_w.
\]
The shifted comparison~\eqref{eq:guard-shift}, including the reserved unit, gives
\begin{equation}\label{eq:A6}
 \norm{z_w-z_X}^2-\norm{Z-z_X}^2
 \le 2a(\pi_X-\pi_w)-a^2G_w-\mathcal C_a
 \le 2at(V+t)+(-\mathcal C_a)_+ .
\end{equation}
Here we used \(\pi_w\ge\pi_X+\ip{\nabla\phi(X)}{z_w-z_X}\).
For this calculation, split a connector of stepsize \(1+b\) at its
reserved unit. The intermediate point \(z_w\) lies on the actual
segment. Since \(\ip{\nabla\phi(w)-\nabla\phi(X)}{z_w-z_X}\ge0\),
the remaining offset increases the squared distance to \(z_X\) by at most
\(2bt(V+t)+b^2G_w\).
Count the reserved unit once, as the first unit of a middle portion,
the unit before a reset or the unit within a connector.
If the path ends at \(w\), the unit is only formal. Averaging the Hessian on
the segment from \(X\) to \(w\) gives
\((15/16)\norm{w-X}\le\norm{z_w-z_X}\le\norm{w-X}\le V\).
Only completed calls above the cubic frontier can have negative credit.
Each loss is \(O(t)\) and there are \(O(1+\log M)\) such siblings,
so their total loss is \(O(D^2)\).

Exclude the units already counted in \eqref{eq:A6}. For each remaining step
the squared distance to \(z_X\) increases by at most
\(O(h_i t(V+t))+h_i^2\norm{\nabla\phi(y_i)}^2\), by monotonicity of the gradient
at \(X\) and \(\norm{\nabla\phi(y_i)}\le t+V/16\).
At a join let \(n\) denote the actual parent mass and \(g_{\rm left}\)
the gradient at the last query of the preceding child. Above the cubic
frontier, the ratio of actual to nominal mass belongs to
\([.965706,1.0001]\), so every connector offset is \(O(n)\).
The path bounds \eqref{eq:guard-path} and~\eqref{eq:cubic-path} give \(\sum n^2\norm{g_{\rm left}}^2\lesssim D^2\)
over the joins on the path, including earlier sibling endpoints.
This bounds the sum of the squared displacements due to offsets.
For a middle portion starting with gradient \(g_{\rm left}\),
recall the movement tolerance \(\kappa\) and the threshold \(a_n\)
from Appendix~\ref{sec:guarded}. The first test in~\eqref{eq:guard-tests} gives
\(\sum h_i^2\norm{\nabla\phi(y_i)-g_{\rm left}}^2\le\kappa n a_n\).
Its squared displacements therefore sum to at most
\(2n^2\norm{g_{\rm left}}^2+2\kappa n a_n\).
For \(p=4\), \(a_n=M^{-3/2}n^{-1/2}\). For \(p=3\),
\(a_n=F^{-5/2}n^{-1/2}\) with frontier mass
\(F\gtrsim t^{-11006/20259}\). The guarded masses decrease geometrically,
so \(\sum n a_n\) is \(O(M^{-1})\) or \(O(F^{-2})\), respectively.
Both are \(O(D^2)\).

Ordinary leaves have bounded mass and contract the gradient norm.
Their prefixes satisfy \eqref{eq:A6} with nonnegative credit after a
formal final unit. An unfinished cubic reset adds a displacement of
\(O(D)\) by~\eqref{eq:L2} and \(\norm{\nabla\phi(w)}\lesssim D/F\)
at the last query \(w\) before the reset.
The stepsizes along the path sum to at most \(M\).
Summing the changes in squared distance, then adding the
displacement of any unfinished reset, gives
\((15/16)V\le C D+\sqrt{t^2+C Mt(V+t)+C D^2}\), hence \(V=O(D)\) since \(Mt=D\) and \(t\le D\).

For any other sequence of observed gradients, the rule declares failure
before using an invalid mass or a nonpositive stepsize. The cutoffs
are numerical. This verifies the hypotheses of Theorem~\ref{th:transfer}
for the two normalized rules. In the transfer, \eqref{trans:end}
controls the elapsed count even if the next block fails before
moving. The separate recovery cap in Appendix~\ref{app:tests}
bounds the additional steps. This proves the estimates used in
Theorem~\ref{th:given}.

\clearpage

\pdfbookmark[0]{References}{bibliography}
\bibliographystyle{abbrvnat}
\bibliography{references}
\end{document}